\documentclass[11pt,reqno]{amsart}

\usepackage[a4paper,margin=1in]{geometry}
\usepackage{amsmath}
\usepackage{amssymb}
\usepackage{amsthm}
\usepackage{enumitem}
\usepackage{mathtools}
\usepackage{microtype}
\usepackage{indentfirst}
\usepackage{booktabs}
\usepackage{placeins}
\usepackage{float}
\usepackage{mathrsfs}
\usepackage{array,tabularx}
\usepackage{xcolor}
\usepackage{lmodern}

\newcommand{\SnSmRef}[2]{\hyperref[#2]{#1~\ref*{#2}}}
\usepackage[numbers,compress,sort]{natbib}
\usepackage[colorlinks=true,
	linkcolor=blue,
	citecolor=blue,
	urlcolor=blue,
	filecolor=blue,
	menucolor=blue,
	runcolor=blue]{hyperref}
\usepackage[nameinlink,capitalise,noabbrev]{cleveref}

\allowdisplaybreaks[4]
\newtheorem{theorem}{Theorem}[section]
\newtheorem{lemma}[theorem]{Lemma}

\newtheorem{proposition}[theorem]{Proposition}
\newtheorem{corollary}[theorem]{Corollary}
\theoremstyle{definition}
\newtheorem{example}[theorem]{Example}

\theoremstyle{remark}
\newtheorem{remark}[theorem]{Remark}
\newtheorem*{remark*}{Remark}
\crefname{remark}{remark}{remarks}
\Crefname{remark}{Remark}{Remarks}

\numberwithin{equation}{section}

\title[Isoparametric hypersurfaces in
\(\mathbb{S}^{\lowercase{n}}\times \mathbb{S}^{\lowercase{m}}\)]{Isoparametric hypersurfaces in
\(\mathbb{S}^{\lowercase{n}}\times \mathbb{S}^{\lowercase{m}}\)}

\author{Huixin Tan}
\address{School of Mathematical Sciences, Laboratory of Mathematics and Complex Systems, Beijing Normal University, Beijing 100875, P. R. China}
\email{hxtan@mail.bnu.edu.cn}

\author{Yuquan Xie}
\address{School of Mathematics, Hangzhou Normal University, Hangzhou 311121, P. R. China}
\email{yuqxie@hznu.edu.cn}

\author{Wenjiao Yan}
\address{School of Mathematical Sciences, Laboratory of Mathematics and Complex Systems, Beijing Normal University, Beijing 100875, P. R. China}
\email{wjyan@bnu.edu.cn}

\thanks{The project is partially supported by the NSFC (No. 12271038, 12526205), and Open Project of Key Lab. of Mathematics and Complex System, BNU (No. K202503).}
\begin{document}\raggedbottom

\begin{abstract}
	In this paper, we give a complete classification of globally isoparametric hypersurfaces and connected locally isoparametric hypersurfaces in $\mathbb S^n\times\mathbb S^m$. Apart from product hypersurfaces and the case $n=m=1$, the global models arise from inner products, Hopf maps, Clifford systems and octonion multiplication. In particular, the non-product models with $n\neq m$ occur only in $\mathbb S^d\times\mathbb S^{2d-1}$ ($d=2,4,8$), up to interchanging the factors, while those in $\mathbb S^n\times\mathbb S^n$ whose spherical slices have $g=3,4,6$ distinct principal curvatures occur only when $n=7$. The local models not contained in global ones occur only when $n=m=1$. Moreover, we classify homogeneous hypersurfaces and show that every connected locally isoparametric hypersurface has constant principal curvatures.

\end{abstract}

\maketitle

\section{Introduction}
The classification of isoparametric hypersurfaces is a classical problem in differential geometry.
Let $\widetilde{M}$ be a Riemannian manifold. A nonconstant smooth function $F$ on \(\widetilde{M}\) is called \emph{transnormal} if \(\lVert\nabla F\rVert^2=b(F)\) for some smooth function $b$. If, moreover, $\Delta F=a(F)$ for some continuous function $a$, then $F$ is called \emph{isoparametric}.
A \emph{globally isoparametric (transnormal) hypersurface} is a connected component of a regular level set of an isoparametric (transnormal) function defined on \(\widetilde{M}\).
We take connected components because a regular level need not be connected.

On the regular set of \(F\), the transnormal equation makes the integral curves of \(\nabla F/\lVert\nabla F\rVert\) unit-speed geodesics, so nearby level hypersurfaces are parallel. The Laplacian equation further gives constant mean curvature on each level hypersurface \cite{Ge-Tang-Yan-2015}.
This motivates the local definition: an immersed hypersurface is \emph{locally isoparametric} if it and all its nearby parallel hypersurfaces have constant mean curvatures. 
Global isoparametricity thus implies local isoparametricity, but we find that the converse need not hold (see \Cref{thm:local-class-SnSm}\ref{item:local-torus}).
We omit ``global'' when the meaning is clear and equip all products with the product metric.

In a real space form, Cartan's theorem states that a hypersurface is locally isoparametric if and only if it has constant principal curvatures.
In 1938, Segre and Cartan classified the Euclidean and hyperbolic cases, respectively, whereas the spherical case proved far more intricate.
For spheres, M\"unzner \cite{Munzner-1980-1981} showed that the number \(g\) of distinct principal curvatures belongs to \(\{1,2,3,4,6\}\).
The spherical classification, proposed as Problem~34 in Yau's list \cite{Schoen-Yau-2010}, was completed in 2020, building on extensive 
contributions  \cite{Ferus-Karcher-Munzner-1981,Tang-1991,Fang-1999,Stolz-1999,Cecil-Chi-Jensen-2007,Immervoll-2008,Chi-2011,Chi-2013,Miyaoka-2013-Annals, Chi-2020-JDG}.

A natural question is to classify isoparametric hypersurfaces in products of real space forms.
In this paper, we complete the global and local classification in the product \(\mathbb S^n\times\mathbb S^m\) of unit spheres, and determine which hypersurfaces are homogeneous.

Urbano \cite{Urbano-2019} classified locally isoparametric hypersurfaces in \(\mathbb S^2\times\mathbb S^2\) using frames adapted to the parallel complex structures of the two factors.
A series of works \cite{Julio-Batalla-2018,dos-Santos-dos-Santos-2023,Gao-Ma-Yao-2024-b,Gao-Ma-Yao-2024-a} completed the local classification for the other products of two-dimensional space forms with factor curvatures in \(\{-1,0,1\}\), not both zero.
De Lima and Pipoli used the \((M_s,\phi)\)-graph construction of \cite{de-Lima-Roitman-2021} to classify connected locally isoparametric hypersurfaces in \(\mathbb S^n\times\mathbb R\) and \(\mathbb H^n\times\mathbb R\) for \(n\geq2\) \cite{de-Lima-Pipoli-2024}, and subsequently oriented ones in \(\mathbb S^n\times\mathbb R^m\), \(\mathbb S^n\times\mathbb H^m\), and \(\mathbb H^n\times\mathbb R^m\) for \(n,m\geq2\) \cite{de-Lima-Pipoli-2025}.
Our earlier work \cite{Tan-Xie-Yan-2026} gives the global classification in \(\mathbb S^n\times\mathbb R^m\) and \(\mathbb H^n\times\mathbb R^m\) for \(m\geq2\), whose local counterpart for \(n,m\geq2\) is precisely the classification in \cite{de-Lima-Pipoli-2025}. 
Chen, Liu, and Yang \cite{Chen-Liu-Yang-2026} obtained the same local classification as in \cite{de-Lima-Pipoli-2025} by a different argument.

We now recall the definition of the angle function.
Let \(M_1^n\) and \(M_2^m\) be Riemannian manifolds.
Denote by \(P\) the product structure on \(M_1\times M_2\), given by
\[
P:T(M_1\times M_2)\longrightarrow T(M_1\times M_2),
\qquad P(v_1,v_2)=(v_1,-v_2).
\]
Let \(\Sigma\) be an immersed hypersurface in \(M_1\times M_2\)
with a local unit normal \(N\).
Following Urbano \cite{Urbano-2019}, we define its
\emph{angle function} by
\[
C:\Sigma\longrightarrow[-1,1],
\qquad C=\langle PN,N\rangle.
\]
Clearly, \(C\) is independent of the choice of the local unit normal
and is therefore well defined on \(\Sigma\).
We say that \(\Sigma\) has \emph{constant angle} if \(C\) is constant.
If \(C\equiv\pm1\), then \(N\) lies entirely in one factor,
and \(\Sigma\) is locally of product type.

The first step is to establish the constancy of the angle function.
This was proved in the surface-factor cases in
\cite{Urbano-2019,Gao-Ma-Yao-2024-a,Gao-Ma-Yao-2024-b}.
In \cite{Tan-Xie-Yan-2026}, we extended the Jacobi-field method of
de Lima and Pipoli \cite{de-Lima-Pipoli-2024} from
\(\mathbb S^n\times\mathbb R\) and \(\mathbb H^n\times\mathbb R\)
to \(\mathbb S^n\times\mathbb R^m\) and
\(\mathbb H^n\times\mathbb R^m\).
We also announced the analogous result for
\(\mathbb S^n\times\mathbb S^m\),
\(\mathbb S^n\times\mathbb H^m\), and
\(\mathbb H^n\times\mathbb H^m\)
in Remark~1.2 of \cite{Tan-Xie-Yan-2026}.
Subsequently, de Lima and Pipoli \cite{de-Lima-Pipoli-2025}
proved that locally isoparametric hypersurfaces in products of
two space forms have constant angle, provided that each factor
has dimension at least two and the two factors are not both flat.
An alternative proof using Jacobi matrices was given by
Chen, Liu and Yang \cite{Chen-Liu-Yang-2026}.

For \(\mathbb S^n\times\mathbb S^m\), the following proposition
is a special case of \cite{de-Lima-Pipoli-2025} when \(n,m\geq2\).
When exactly one factor is \(\mathbb S^1\), it follows from
the product description in
\Cref{prop:local-S1Sm}\ref{item:local-circle-factor}.

\begin{proposition}\label[proposition]{prop-Isop->CA}
	Let \(\max\{n,m\}\geq2\).
	Every connected locally isoparametric hypersurface immersed in \(\mathbb S^n\times\mathbb S^m\) has constant angle function \(C\). 
\end{proposition}

\begin{remark}\label{rem:flat-two-torus-angle}
	By \Cref{thm-class-isop-SnSm-SnHm}, every globally isoparametric
	curve in the flat torus \(\mathbb S^1\times\mathbb S^1\)
	is a closed geodesic and hence has constant angle.
	Among the additional local models in
	\Cref{thm:local-class-SnSm}\ref{item:local-torus},
	curves whose lifts lie in Euclidean circles have nonconstant angle,
	whereas those contained in irrational geodesics have constant angle.
	Thus local isoparametricity alone does not imply constant angle,
	and the dimension assumption in \Cref{prop-Isop->CA} is sharp.
	\hfill$\Box$
\end{remark}

Assume now that \(\max\{n,m\}\geq2\).
By \Cref{prop-Isop->CA}, the angle function \(C\) is constant.
If \(|C|=1\), the normal lies entirely in one factor.
A local defining equation can then be chosen to depend only on
that factor, so the hypersurface is locally of product type.
If \(|C|<1\), both normal components are nonzero, and
\Cref{prop:local-S1Sm}\ref{item:local-circle-factor}
implies that \(n,m\geq2\).

For the global classification in the case \(|C|<1\), we use the
slice method of \cite{Tan-Xie-Yan-2026}.
After rescaling the normal parameters, the two spherical slice
families have the same focal times and equal multiplicities
at corresponding times
(see \Cref{prop-SnSm-class-step1-moreover}).
The classification of isoparametric hypersurfaces in spheres
gives the possibilities for each slice family separately.
It remains to determine which horizontal and vertical families
can occur together in a single hypersurface.
The following theorem gives the global classification in
products of unit spheres.

\begin{theorem}\label{thm-class-isop-SnSm-SnHm}
	Up to ambient congruence and interchange of the factors,
	the following is a complete list of globally isoparametric
	hypersurfaces in the product \(\mathbb S^n\times\mathbb S^m\)
	of unit spheres:
	\begin{enumerate}[label=\textup{(\roman*)},itemsep=5pt,parsep=0pt,
		before={\setlength{\abovedisplayskip}{6pt}\setlength{\belowdisplayskip}{6pt}
			\setlength{\abovedisplayshortskip}{4pt}\setlength{\belowdisplayshortskip}{4pt}}]
		\item A product hypersurface \(K_1\times\mathbb S^m\) or \(\mathbb S^n\times K_2\), where \(K_1\subset\mathbb S^n\) and \(K_2\subset\mathbb S^m\) are globally isoparametric hypersurfaces.
		\label{item:class-product}

		\item In \(\mathbb S^1\times\mathbb S^1\), the non-product closed geodesic
		\[
			\Gamma_{p,q}
			=\left\{(z,w)\in\mathbb S^1\times\mathbb S^1\mid z^pw^q=1\right\},
		\]
		where \(p\geq q\geq1\) are relatively prime integers and \(\mathbb S^1\subset\mathbb C\). 
		The function \(G_{p,q}(z,w)=\operatorname{Im}(z^pw^q)\) is isoparametric on \(\mathbb S^1\times\mathbb S^1\), and \(\Gamma_{p,q}\) is one of the two connected components of its regular level \(G_{p,q}^{-1}(0)\).
		\label{item:class-circle-type}

		\item The hypersurface \(M_{t}=\{(x,y)\in \mathbb{S}^{n}\times \mathbb{S}^{n}\mid \langle x,y \rangle =t\}\) with \(-1<t<1\) and \(n\geq 2\). \label{item:class-xy=t}

		\item The Clifford-type hypersurface
		\[
			M_t^{\mathrm{Cl}}=\Bigg\{(x,y)\in\mathbb S^n\times\mathbb S^n \;\Bigg|\;
			\langle x,y\rangle^2+\sum_{\alpha=1}^{p-1}\langle E_\alpha x,y\rangle^2=t\Bigg\},
			\qquad 0<t<1,
		\]
		where \(p\) is an integer with \(2\leq p\leq n-1\) and \(E_1,\ldots,E_{p-1}\) are skew-symmetric orthogonal endomorphisms of \(\mathbb R^{n+1}\) satisfying
		\(E_\alpha E_\beta+E_\beta E_\alpha=-2\delta_{\alpha\beta}I\) for \(1\leq\alpha,\beta\leq p-1\).
		\label{item:class-Clifford-type}

		\item\label{item:class-Hopf-type} The Hopf-type hypersurface
		\[
			M_{t}^{\mathrm{Hopf}}
			=\left\{
			(x,y)\in \mathbb S^d\times\mathbb S^{2d-1}
			\mid
			\langle x,\eta_{\mathbb{F}}(y)\rangle=t
			\right\},
			\quad -1<t<1,
		\]
		where \(\mathbb F\in\{\mathbb C,\mathbb H,\mathbb O\}\), \(d=\dim_{\mathbb R}\mathbb F\), and \(\eta_{\mathbb F}:\mathbb S^{2d-1}\to\mathbb S^d\subset\mathbb F\oplus\mathbb R\) is the Hopf map
		\begingroup
		\setlength{\belowdisplayskip}{-2pt}
		\setlength{\belowdisplayshortskip}{-2pt}
		\[
			\eta_{\mathbb F}(u,v)=\bigl(2u\overline v,\ \lVert u\rVert^2-\lVert v\rVert^2\bigr),
			\qquad (u,v)\in\mathbb S^{2d-1}\subset\mathbb F^2.
		\]
		\endgroup

		\item\label{item:class-double-Hopf-type} The double Hopf-type hypersurface
		\begingroup
		\setlength{\belowdisplayskip}{0pt}
		\setlength{\belowdisplayshortskip}{0pt}
		\[
			M_t^{\mathrm{DHopf}}
			=\{(x,y)\in\mathbb S^{15}\times\mathbb S^{15}\mid
			\langle\eta_{\mathbb O}(x),\eta_{\mathbb O}(y)\rangle=t\},
			\qquad -1<t<1.
		\]
		\endgroup

		\item\label{item:class-octonion-type} The octonion-type hypersurface
		\[
			M_{g,t}^{\mathbb O}
			=\{(x,y)\in\mathbb S^7\times\mathbb S^7
			\mid\Phi_g(xy)=t\},
			\qquad -1<t<1,
		\]
		where \(xy\) denotes octonion multiplication under an orthogonal identification \(\mathbb R^8\cong\mathbb O\), and \(\Phi_g\) is the normalized Cartan--M\"unzner polynomial of degree \(g\in\{3,4,6\}\) specified in \Cref{ex:octonion-type}.
	\end{enumerate}
\end{theorem}

\begin{remark}
	For \(n,m\geq2\) with \(n\neq m\), the non-product models in
	\Cref{thm-class-isop-SnSm-SnHm} are precisely the Hopf-type families
	in \(\mathbb S^2\times\mathbb S^3\),
	\(\mathbb S^4\times\mathbb S^7\), and
	\(\mathbb S^8\times\mathbb S^{15}\), up to interchanging the factors.
	
	Suppose now that \(n=m\geq2\).
	By \Cref{prop-SnSm-class-step1-moreover}, the two spherical slice
	families of a non-product globally isoparametric hypersurface
	have the same number \(g\) of distinct principal curvatures and
	the same alternating multiplicities \((m_1,m_2)\), with
	\(m_1=m_2\) when \(g\) is odd.
	The case \(g=2\) includes the double Hopf-type family in
	\(\mathbb S^{15}\times\mathbb S^{15}\).
	For \(g=3,4,6\), necessarily \(n=7\), and the multiplicity pairs
	are \((2,2)\), \((1,2)\), and \((1,1)\), respectively,
	up to interchanging the entries.
	In each of these three cases, every such hypersurface is
	ambiently congruent to a member of the corresponding
	octonion-type family in \ref{item:class-octonion-type}.
	\hfill$\Box$
\end{remark}

\begin{remark}
The inner-product family in
\Cref{thm-class-isop-SnSm-SnHm}\ref{item:class-xy=t}
generalizes Urbano's model in
\(\mathbb S^2\times\mathbb S^2\) \cite{Urbano-2019}.
Its homogeneous geometry and principal curvatures were described
by Qian and Tang \cite{Qian-Tang-2016}.
The formal choice \(p=1\) in the Clifford-type equation
of \ref{item:class-Clifford-type} gives the squared inner product.
For \(0<t<1\), the level \(\langle x,y\rangle^2=t^2\) has two
connected components, \(M_t\) and \(M_{-t}\), whereas \(M_0\)
is a critical level of the squared function.
The Hopf-type model \(M_t^{\mathrm{Hopf}}\)
in \ref{item:class-Hopf-type} is the inverse image of the
inner-product level \(\langle x,z\rangle=t/2\) under
\(\operatorname{id}\times(\eta_{\mathbb F}/2)\).
This map is a Riemannian submersion onto the product of a unit sphere
and a round sphere of radius \(1/2\); see \Cref{ex:Hopf-type}.

For non-product isoparametric foliations of
\(\mathbb S^n\times\mathbb S^n\), \(n\geq2\), Wang \cite{Wang-2026}
obtained a representation by bihomogeneous polynomials of bidegree
\((g,g)\). He identified the \((1,1)\) case with the inner-product family.
Cui \cite{Cui-2025} constructed the Clifford-type families
in \ref{item:class-Clifford-type} by restricting OT--FKM polynomials
to the product.
In bidegree \((2,2)\), \Cref{prop-SnSm-class-g=2} also gives
the double Hopf-type family in \ref{item:class-double-Hopf-type}.
This family is not ambiently congruent to any Clifford-type family
and is absent from the list in Theorem~C
of \cite{Wang-2026}.

The octonionic pullback construction was also given by
Wang \cite{Wang-2026}, using the map
\((x,y)\mapsto\overline{x}y\).
After conjugation in the first factor, this agrees with
the construction in \ref{item:class-octonion-type}.
For \(g=3,4,6\), we determine the dimension and the slice
multiplicities, and prove that these models exhaust
the corresponding cases up to ambient congruence.

The principal curvatures of regular leaves in the non-product
case with equal factor dimensions were also computed
in \cite{Wang-2026}.
By \Cref{cor:local-cpc}, every connected locally isoparametric
hypersurface immersed in \(\mathbb S^n\times\mathbb S^m\)
has constant principal curvatures, including when \(n\neq m\).
\hfill$\Box$
\end{remark}

By \Cref{prop:local-S1Sm,prop:local-continuation},
when \(\max\{n,m\}\geq2\), the image of every connected locally
isoparametric immersion is an open subset of a globally
isoparametric hypersurface.
Thus the local classification in these dimensions follows from
\Cref{thm-class-isop-SnSm-SnHm}.
The only additional local models occur on the flat two-torus.

\begin{theorem}\label{thm:local-class-SnSm}
	Let \(\iota:\Sigma\to\mathbb S^n\times\mathbb S^m\) be a hypersurface immersion with connected domain.
	Then \(\iota\) is locally isoparametric if and only if exactly one
	of the following holds:
	\begin{enumerate}[label=\textup{(\roman*)}]
		\item\label{item:local-global-model}
		The immersion \(\iota\) is a local isometry onto an open subset
		of a globally isoparametric hypersurface \(\widehat\Sigma\).
		Up to ambient congruence and interchange of the factors,
		\(\widehat\Sigma\) is one of the models in
		\Cref{thm-class-isop-SnSm-SnHm}.
		
		\item\label{item:local-torus}
		\(n=m=1\).
		Let \(q:\widetilde\Sigma\to\Sigma\) be the universal covering.
		Either \(\iota\circ q\) has a lift to \(\mathbb R^2\) whose image
		lies in a Euclidean circle, or, after a translation of the torus,
		\[
		\iota(\Sigma)\subset
		\bigl\{(e^{\mathrm i t},e^{\mathrm i\alpha t})
		\mid t\in\mathbb R\bigr\}
		\]
		for some \(\alpha\in\mathbb R\setminus\mathbb Q\).
	\end{enumerate}
\end{theorem}

\begin{remark}\label[remark]{rem:arbitrary-radii}
	Write \(\mathbb S^k(a)\) for the round sphere of radius \(a>0\),
	with \(\mathbb S^k=\mathbb S^k(1)\).
	The radial normalization
	\(\mathcal R_{a,b}(x,y)=(x/a,y/b)\)
	preserves global isoparametricity and homogeneity in both directions.
	Thus the models for arbitrary radii are the inverse images of
	the unit-radius models, with either ordering of the factors.
	
	For \(\max\{n,m\}\geq2\), the constant-angle conclusion of
	\Cref{prop-Isop->CA} and the local extension in
	\Cref{thm:local-class-SnSm}\ref{item:local-global-model}
	remain valid for arbitrary radii.
	The map \(\mathcal R_{a,b}\) also preserves local isoparametricity
	in both directions.
	On the two-torus, this last property holds precisely when \(a=b\).
	Indeed, unequal rescalings send the circular lifts in
	\Cref{rem:flat-two-torus-angle} to noncircular ellipses.
	See \Cref{sec:class-S1Sm,subsec:local-extension-and-radii}.
	\hfill$\Box$
\end{remark}

Recall that a homogeneous hypersurface in
\(\mathbb S^n\times\mathbb S^m\) is a principal orbit of a
cohomogeneity-one action by a closed connected subgroup of
the ambient isometry group.
In \Cref{sec:homogeneous}, we classify these orbits and show
that each is globally isoparametric.
Our proof is independent of \Cref{thm-class-isop-SnSm-SnHm}.
By adjoining the two radial coordinates, we obtain a reducible
orthogonal action on \(\mathbb R^{n+1}\oplus\mathbb R^{m+1}\)
of cohomogeneity three.
We then apply the classification of Hsiang and Lawson
\cite{Hsiang-Lawson-1971}, with Uchida's correction
\cite{Uchida-1980}.

\begin{corollary}\label[corollary]{coro-class-homo-SnSm-SnHm}
	Up to ambient congruence and interchange of the factors,
	the homogeneous hypersurfaces in
	\(\mathbb S^n\times\mathbb S^m\) are precisely the following
	models in \Cref{thm-class-isop-SnSm-SnHm}:
	\begin{enumerate}
		\item
		The products \(K_1\times\mathbb S^m\) in
		\ref{item:class-product}, where \(K_1\) is a homogeneous
		hypersurface of \(\mathbb S^n\).
		
		\item
		All models in \ref{item:class-circle-type},
		\ref{item:class-xy=t}, and \ref{item:class-Hopf-type}.
		
		\item
		The Clifford-type models in \ref{item:class-Clifford-type}
		that are congruent to a complex or quaternionic Hermitian
		level \(M_t^{\mathbb F}\) in \Cref{ex:FF}.
	\end{enumerate}
\end{corollary}

For the non-product global models with \(n=m\geq2\), \Cref{prop-SnSm-class-step1-moreover} gives \(C=0\), and \Cref{lem:SnSn-CPC-Twin} yields constant principal curvatures.
The Hopf-type models have constant principal curvatures by homogeneity (\Cref{coro-class-homo-SnSm-SnHm}).
The product models have the principal curvatures of the spherical hypersurface factor, together with zeros.
The closed geodesics on the flat two-torus have zero geodesic curvature.
By \Cref{thm:local-class-SnSm}, a locally isoparametric hypersurface inherits the principal curvatures of its global model, except for the additional local curves on the flat two-torus.
These have lifts contained in lines or circles and hence have constant geodesic curvature.

\begin{corollary}\label[corollary]{cor:local-cpc}
	Every connected locally isoparametric hypersurface immersed in
	\(\mathbb S^n\times\mathbb S^m\) has constant
	principal curvatures.
\end{corollary}

\begin{remark}
For \(\max\{n,m\}\geq2\),
\Cref{prop-Isop->CA,cor:local-cpc} show that every connected
locally isoparametric hypersurface in
\(\mathbb S^n\times\mathbb S^m\) has constant angle and
constant principal curvatures.
In a subsequent paper \cite{Tan-Xie-Yan-Finite-Products},
we will prove that these two conditions imply local
isoparametricity in any product of two real space forms.
For reasons of space, we defer the proof to that paper.

\hfill$\Box$
\end{remark}

We outline the proof of the global classification.
The structural reductions for
\Cref{thm-class-isop-SnSm-SnHm} are given in
\Cref{sec:basic-structure}, beginning with the circle-factor
cases in \Cref{cor:global-S1Sm}.
For \(n,m\geq2\), the angle function is constant by
\Cref{prop-Isop->CA}.
If \(|C|=1\), compactness and the product case of
\Cref{prop:local-continuation} give the product models.

The non-product case with \(n,m\geq2\) is therefore
characterized by \(|C|<1\).
The slices are transnormal by
\Cref{prop-Nk0-const-tildeF-trans}, and hence isoparametric
by the spherical case of Miyaoka's theorem
(\Cref{lem-Miyaoka-thm1.5}).
Alternatively, the normal focal data of \(\Sigma\) determine
the slice principal curvatures
(\Cref{prop:slices-space-forms}), and Cartan--M\"unzner
theory gives the same conclusion.
The flow of \(V=PN-CN\) matches the rescaled focal times
and ordered multiplicity pairs of the two families
(\Cref{prop-SnSm-class-step1-moreover}).
Let \(g_1\) and \(g_2\) denote the numbers of distinct principal
curvatures of the horizontal and vertical slices, respectively.
Comparing their focal spacings and dimensions, we obtain
\[
C=\frac{g_1^2-g_2^2}{g_1^2+g_2^2},
\qquad
C=0\ \Longleftrightarrow\ g_1=g_2\ \Longleftrightarrow\ n=m.
\]
By \Cref{lem:general-bi-CM}, the normalized Cartan--M\"unzner
polynomials of the slices combine to give a single polynomial
of bidegree \((g_1,g_2)\).
The hypersurface \(\Sigma\) is a connected component of
a regular level of its restriction to the product.

Each common focal submanifold admits two fibrations, one over
each sphere factor, with the corresponding spherical focal
submanifolds as fibers
(\Cref{lem:projection-fibrations-focal}).
The mixed Hessian of the defining function identifies the
spherical normal bundles of the two families of focal fibers
(\Cref{cor:general-focal-Hessian}).
We can therefore compare their characteristic classes.
When a congruence-frame bundle is trivial, the same
identification transfers a focal-normal frame to orthonormal
tangent fields on the base sphere
(\Cref{prop:orbit-bundle-principle}).

After interchanging the factors if necessary, we may assume
\(g_1\leq g_2\).
The case \(g_1=1\) is treated in \Cref{sec:basic-structure}.
By \Cref{prop:g1-classification}, the oriented centers of
the horizontal slices define a submersion
\(\eta:\mathbb S^m\to\mathbb S^n\) with constant horizontal
dilation \(g_2\).
If \(g_2=1\), then \(\eta\) is an isometry, giving the
inner-product model.
If \(g_2>1\), rescaling the target to radius \(1/g_2\)
makes \(\eta\) a Riemannian submersion with connected fibers.
The classification of Gromoll--Grove and Wilking identifies
it with a Hopf fibration whose spherical base has radius
\(1/2\).
Thus \(g_2=2\), and we obtain a Hopf-type model.

The cases \(g_1=g_2\geq2\) are treated in
\Cref{sec:classification-C=0,sec:rigidity-C=0}.
For \(g_1=g_2=2\), \Cref{prop-SnSm-class-g=2} extends the
biquadratic defining polynomial to two quartic
Cartan--M\"unzner polynomials on
\(\mathbb R^{n+1}\oplus\mathbb R^{n+1}\).
These induce the same parallel family on the product,
with opposite focal labels.
Comparison of their spherical multiplicities leaves one
exceptional case and the cases admitting at least one
OT--FKM extension.
After excluding the exceptional case, the configuration of
the two coordinate subspaces in the OT--FKM focal cone
yields the Clifford-type and double Hopf-type models.
Although these two types may have the same slice
multiplicities, their spherical extensions show that
they are not ambiently congruent.
For \(g_1=g_2\in\{3,4,6\}\),
\Cref{prop:equal-angle-g346-multiplicity-reduction}
determines the admissible multiplicities.
\Cref{prop:rigidity-C0} then identifies each case with
the corresponding octonion-type family on
\(\mathbb S^7\times\mathbb S^7\).

For \(2\leq g_1<g_2\), the horizontal and vertical focal
fibrations have the same total space.
Their Wang exact sequences must therefore give compatible
descriptions of its integral cohomology.
In \Cref{prop:four-incidence-exclusions}, we obtain
contradictions by showing that one fibration forces
a cohomology group of the total space to vanish, whereas
the other forces it to be nonzero.
This leaves only certain multiplicities for
\((g_1,g_2)=(2,4)\) or \((3,6)\).
For \((2,4)\), characteristic classes and restrictions
on the focal normal bundles exclude the exceptional
homogeneous and OT--FKM cases
(\Cref{prop:exclude-2-4-exceptional-45,prop:exclude-2-4-OTFKM-eight}).
For \((3,6)\), the horizontal fibration forces a primitive
transgression in the vertical fibration, whereas the structure
of the latter forces its coefficient to be even
(\Cref{prop:exclude-3611}).
Thus all cases with \(2\leq g_1<g_2\) are excluded in
\Cref{subsec:SnSmC!=0}.

The paper is organized as follows.
In \Cref{sec:preliminaries}, we recall the basic facts on
isoparametric hypersurfaces in spheres and the geometry of
hypersurfaces in products.
\Cref{sec:basic-structure} treats the circle-factor and
linear-slice cases, and establishes the slice reductions
and local extension results.
In \Cref{sec:classification-C=0}, we classify the quadratic
case and determine the admissible multiplicities for
\(g_1=g_2\in\{3,4,6\}\).
The rigidity of these three cases is proved in
\Cref{sec:rigidity-C=0}.
In \Cref{subsec:SnSmC!=0}, we exclude the remaining cases
with \(2\leq g_1<g_2\), completing the global and local
classifications.
Finally, in \Cref{sec:ex}, we describe the geometry of
the models, classify the homogeneous hypersurfaces,
and prove the constant-principal-curvature corollary.

\section{Preliminaries}\label{sec:preliminaries}

\subsection{Isoparametric theory in spheres}\label{subsec:spherical-isoparametric-theory}

In real space forms, Cartan characterized locally
isoparametric hypersurfaces by the constancy of their
principal curvatures.
Let \(M\subset\mathbb S^n\) be a connected isoparametric
hypersurface, and fix a unit normal along \(M\).
M\"unzner~\cite{Munzner-1980-1981} proved that the number
\(g\) of distinct principal curvatures belongs to
\(\{1,2,3,4,6\}\), and that the principal curvatures
have the form
\[
\lambda_k=\cot\left(\theta_1+\frac{(k-1)\pi}{g}\right),
\qquad 1\leq k\leq g,
\]
for some \(\theta_1\in(0,\pi/g)\).
Their multiplicities \(m_k\) satisfy \(m_{k+2}=m_k\),
with indices modulo \(g\).
Consequently, \(n-1=\frac{g}{2}(m_1+m_2)\), and
\(m_1=m_2\) when \(g\) is odd.

The complete parallel family determined by \(M\) is
described by the level sets of \(f=\Phi|_{\mathbb S^n}\),
where \(\Phi\) is a normalized homogeneous
Cartan--M\"unzner polynomial of degree \(g\)
on \(\mathbb R^{n+1}\).
Its regular leaves are \(f^{-1}(t)\), \(-1<t<1\).
Choose the sign of \(\Phi\) so that the focal submanifolds \(F_+=f^{-1}(1)\) and \(F_-=f^{-1}(-1)\) have codimensions \(m_1+1\) and \(m_2+1\) in \(\mathbb S^n\), respectively.
Then
\[
\lVert\nabla f\rVert^2=g^2(1-f^2),
\qquad
\Delta f=\frac{g^2}{2}(m_2-m_1)-g(n+g-1)f.
\]
Each regular leaf is a tube of constant radius around either focal submanifold, with normal sphere fibers \(\mathbb S^{m_1}\) over \(F_+\) and \(\mathbb S^{m_2}\) over \(F_-\).
Along a unit-speed normal geodesic, consecutive focal times differ by \(\pi/g\)~\cite{Munzner-1980-1981}.

For \(g=1\), the regular levels are totally umbilical hyperspheres, and \(F_\pm\) are antipodal points.
For \(g=2\), they are generalized Clifford tori \(\mathbb S^{m_1}(r)\times\mathbb S^{m_2}(s)\subset\mathbb S^n\), with \(r,s>0\) and \(r^2+s^2=1\); the focal submanifolds \(F_+=\mathbb S^{m_2}\) and \(F_-=\mathbb S^{m_1}\) are unit spheres.
For \(g=3\), one has \(m_1=m_2=\mu\in\{1,2,4,8\}\), and \(F_\pm\) are the two antipodal standard Veronese embeddings of \(\mathbb F P^2\) in \(\mathbb S^{3\mu+1}\), where \(\mu=\dim_{\mathbb R}\mathbb F\) \cite{Cartan-1939}. 
For \(g=6\), both multiplicities equal \(\mu\in\{1,2\}\) \cite{Munzner-1980-1981,Abresch-1983}, and the two families are homogeneous. 
When \(\mu=1\), the two focal submanifolds are embeddings of \(\mathbb RP^2\times\mathbb S^3\) in \(\mathbb S^7\) \cite{Miyaoka-1993}. 
When \(\mu=2\), it is the adjoint \(G_2\) family \cite{Takagi-Takahashi-1972}.
The focal submanifolds are \(Q^5\cong G_2/\operatorname{U}(2)_-\) and \(Z_{G_2}\cong G_2/\operatorname{U}(2)_+\) \cite{Kotschick-Thung-2020}.
Here \(Q^5\) is the complex quadric and \(Z_{G_2}\) is the twistor space of \(G_2/\operatorname{SO}(4)\).

For \(g=4\), we recall the focal geometry in more detail for later use.
Every isoparametric hypersurface in \(\mathbb{S}^{n}\) with \(g=4\) is of OT--FKM type or belongs to one of the two exceptional homogeneous families with multiplicity pairs \((2,2)\) and \((4,5)\).
The OT--FKM families \cite{Ozeki-Takeuchi-1975,Ferus-Karcher-Munzner-1981} arise from the following homogeneous polynomial of degree \(4\) on \(\mathbb{R}^{2l}\), restricted to \(\mathbb{S}^{2l-1}\):
\[
F(Z)=\lVert Z\rVert^{4}
-2\sum_{\alpha=0}^{p}\langle P_{\alpha}Z,Z\rangle^{2}
\]
Here \(\{P_{0},\ldots,P_{p}\}\) is a symmetric Clifford system on \(\mathbb{R}^{2l}\), with \(p\geq1\): the \(P_{\alpha}\) are symmetric orthogonal matrices of order \(2l\) satisfying \( P_{\alpha}P_{\beta}+P_{\beta}P_{\alpha}=2\delta_{\alpha\beta}I_{2l}. \)
Decompose \(\mathbb{R}^{2l}\) into the \(\pm 1\) eigenspaces of \(P_0\).
Suitable orthonormal bases give the standard block form associated with a skew-symmetric Clifford algebra representation \(\{E_{1},\ldots,E_{p-1}\}\) on \(\mathbb{R}^{l}\):
\[
P_{0}=\begin{pmatrix}
	I_{l} & 0 \\
	0 & -I_{l} \\
\end{pmatrix},
\quad
P_{1}
=\begin{pmatrix}
	0 & I_{l} \\
	I_{l} & 0 \\
\end{pmatrix},
\quad
P_{\alpha+1}=\begin{pmatrix}
	0 & E_{\alpha} \\
	-E_{\alpha} & 0 \\
\end{pmatrix}
\quad (1 \leq \alpha \leq p-1),
\]
where the \(E_{\alpha}\) are skew-symmetric orthogonal matrices of order \(l\) satisfying \(E_{\alpha}E_{\beta} + E_{\beta}E_{\alpha} = -2\delta_{\alpha\beta}I_{l}\).

Assume throughout that \(l-p-1>0\).
By \cite[Theorem~4.1]{Ferus-Karcher-Munzner-1981}, the regular levels of \(F|_{\mathbb S^{2l-1}}\) form an isoparametric family with $g=4$ and \((m_{1},m_{2})=(p,l-p-1)\).
Clifford representation theory gives \(l=k\delta(p)\) for \(k\in\mathbb{Z}_+\), where \(\delta(p)\) is the dimension of an irreducible module of \(\mathcal{C}_{p-1}\).
The following values, together with the periodicity \(\delta(p+8)=16\delta(p)\), determine \(\delta(p)\).

\begin{table}[h]
	\centering
	\label{tab:delta_values}
	\begin{tabular}{c ccccccccc} %
		\toprule
		\(p\) & 1 & 2 & 3 & 4 & 5 & 6 & 7 & 8 & \(\cdots p+8\)\\
		\midrule
		\(\delta(p)\) & 1 & 2 & 4 & 4 & 8 & 8 & 8 & 8& \(\cdots 16\delta(p)\) \\
		\bottomrule
	\end{tabular}
\end{table}

When \(p\equiv 0\pmod 4\) and \(l=k\delta(p)\), there are two algebraic equivalence classes of irreducible Clifford systems.
The geometric equivalence class of a system is determined by \(\left|\operatorname{tr}(P_0P_1\cdots P_p)\right|\in\left\{2\delta(p)(k-2r)\mid0\leq r\leq \left\lfloor k/2\right\rfloor\right\}\).
Consequently, there are precisely \(\left\lfloor k/2\right\rfloor+1\) geometric equivalence classes.
The maximal value \(2l\) gives the unique definite class; all other classes are indefinite. 

From the defining polynomial, we have
\[
F_+
=
\left\{
z\in\mathbb S^{2l-1}
\ \middle|\
\langle P_\alpha z,z\rangle=0
\text{ for all }\alpha=0,\ldots,p
\right\}.
\]
Equip \(\mathcal C=\operatorname{span}\{P_0,\ldots,P_p\}\) with the inner product \(\langle P,Q\rangle_{\mathcal C}=\frac{1}{2l}\operatorname{tr}(PQ)\), and let \(S(\mathcal C)\cong\mathbb S^p\) be its unit sphere.
Then
\[
F_-
=
\left\{
z\in\mathbb S^{2l-1}
\ \middle|\
Pz=z
\text{ for some }P\in S(\mathcal C)
\right\}.
\]
Each \(z\in F_-\) determines a unique \(P\).
The codimensions of \(F_+\) and \(F_-\) in \(\mathbb S^{2l-1}\) are \(p+1\) and \(l-p\), respectively.

For \(P\in S(\mathcal C)\), the \(l\)-dimensional eigenspaces \(\xi_P=\ker(P-I)\subset\mathbb R^{2l}\) form a vector bundle \(\xi\to S(\mathcal C)\).
The map \((P,z)\mapsto z\) identifies its unit sphere bundle with \(F_-\) \cite[Theorem~4.2]{Ferus-Karcher-Munzner-1981}.
For \(x\in\mathbb S^{l-1}\), put \(\eta_x=(\operatorname{span}\{x,E_1x,\ldots,E_{p-1}x\})^\perp\subset\mathbb R^l\), with the list \(E_1,\ldots,E_{p-1}\) empty when \(p=1\).
Since \(x,E_1x,\ldots,E_{p-1}x\) are orthonormal, these spaces form a vector bundle of rank \((l-p)\), denoted by \(\eta\to\mathbb S^{l-1}\).
From the block representation, the map \(S(\eta)\to F_+\), \((x,y)\mapsto(x,y)/\sqrt2\), is a diffeomorphism.
Thus the focal submanifolds have sphere-bundle structures
\[
\mathbb S^{l-1}\longrightarrow F_-=S(\xi)\longrightarrow\mathbb S^p,
\qquad
\mathbb S^{l-p-1}\longrightarrow F_+=S(\eta)\longrightarrow\mathbb S^{l-1}.
\]
The normal bundle of \(F_+\) in \(\mathbb S^{2l-1}\) is trivial, with global orthonormal frame \(z\mapsto P_i z\), \(0\leq i\leq p\).
	
The two exceptional homogeneous families are defined by the Cartan--M\"unzner polynomials~\cite{Solomon-1992}
\[
F(Z)=\lVert Z\rVert^4-2\lVert Z\wedge Z\rVert^2,
\qquad Z\in\Lambda^2(\mathbb F^5)\cong\mathbb F^{10}, \quad \mathbb F=\mathbb R ~\text{or}~ \mathbb C.
\]
For \(\mathbb F=\mathbb R\), the ordered multiplicity pair is \((2,2)\).
For \(\mathbb F=\mathbb C\), the focal submanifold \(F^{-1}(1)\cap\mathbb S^{19}\) consists of decomposable unit two-vectors and has codimension \(6\) in \(\mathbb S^{19}\).
Hence the ordered multiplicity pair is \((5,4)\) for \(F\) and \((4,5)\) for \(-F\).

\subsection{Hypersurface geometry in product spaces}
Let \(\Sigma\) be a hypersurface in the product \(M_1^n\times M_2^m\) of two connected Riemannian manifolds, with local unit normal \(N\).
Denote the ambient and induced Levi-Civita connections by \(\overline\nabla\) and \(\nabla^\Sigma\), respectively, and write \(\nabla^\Sigma f\) for the gradient of a function \(f\) on \(\Sigma\).
Our conventions for the shape operator and mean curvature are \(AX=-\overline\nabla_X N\) and \(H=\operatorname{tr}A\).
Let \(P\) be the product structure and \(C=\langle PN,N\rangle\) the angle function.
The tangential component \(V:=PN-CN\) of \(PN\) satisfies
\[
\lVert V\rVert^2=1-C^2,
\qquad
\nabla^\Sigma C=-2AV,
\]
where the second identity follows from \(\overline\nabla P=0\).
In particular, \(AV=0\) for constant \(C\).
If also \(|C|<1\), the field \(V\) never vanishes and defines a principal direction with principal curvature zero.

Our curvature convention is
\[
\overline R(X,Y)Z
=\overline\nabla_X\overline\nabla_Y Z
-\overline\nabla_Y\overline\nabla_X Z
-\overline\nabla_{[X,Y]}Z.
\]
Put \(\overline R(X,Y,Z,W)=\langle\overline R(X,Y)Z,W\rangle\).
For orthonormal \(X,Y\), the sectional curvature of their plane is \(\overline R(X,Y,Y,X)\).
With respect to a local ambient orthonormal frame \(\{e_\alpha\}\), the Ricci tensor and scalar curvature are given by
\[
\overline{\operatorname{Ric}}(X,Y)
=\sum_\alpha \overline R(e_\alpha,X,Y,e_\alpha),
\qquad
\overline{\operatorname{Scal}}
=\sum_\alpha \overline{\operatorname{Ric}}(e_\alpha,e_\alpha).
\]
We use the same convention for \(R^\Sigma\).
Write \(\operatorname{Ric}\) and \(\operatorname{Scal}\) for the intrinsic Ricci tensor and scalar curvature, with a subscript when the hypersurface needs to be specified.

For \(X\in T_{(x,y)}(M_1\times M_2)\), write \(X=(X^h,X^v)\), with horizontal and vertical components \(X^h\in T_xM_1\) and \(X^v\in T_yM_2\).
If the factors have constant sectional curvatures \(c_1\) and \(c_2\), respectively, then
\[
\begin{aligned}
	\overline R(X,Y)Z
	=c_1\bigl(\langle Y^h,Z^h\rangle X^h-\langle X^h,Z^h\rangle Y^h\bigr)
	+c_2\bigl(\langle Y^v,Z^v\rangle X^v-\langle X^v,Z^v\rangle Y^v\bigr).
\end{aligned}
\]
Writing the unit normal as \(N=(N^h,N^v)\), we obtain
\begin{equation}\label{C1C2}
	C_{1} := \lVert N^{h}\rVert = \sqrt{\frac{1+C}{2}},
	\qquad
	C_{2} := \lVert N^{v}\rVert = \sqrt{\frac{1-C}{2}}.
\end{equation}
Let \(\pi_{1}\) and \(\pi_{2}\) be the coordinate projections onto \(M_{1}^{n}\) and \(M_{2}^{m}\):
\[
\begin{aligned}
	\pi_{1}:M_{1}^{n} \times M_{2}^{m}~
	&\longrightarrow ~M_{1}^{n},
	&
\qquad	\pi_{2}:M_{1}^{n} \times M_{2}^{m}~
	&\longrightarrow ~M_{2}^{m}, \\
\qquad	(x,y)~
	&\longmapsto ~x,
	&
	(x,y)~
	&\longmapsto~ y.
\end{aligned}
\]
For \((x,y)\in\Sigma\), we identify the horizontal slice \((\pi_{2}|_{\Sigma})^{-1}(y)\) with its projection \(\pi_{1}\big((\pi_{2}|_{\Sigma})^{-1}(y)\big)\) and denote both by \(\Sigma_{y}\).
Likewise, \(\Sigma_{x}\) denotes the vertical slice \((\pi_{1}|_{\Sigma})^{-1}(x)\) and its projection \(\pi_{2}\big((\pi_{1}|_{\Sigma})^{-1}(x)\big)\).

We recall two propositions from \cite{Tan-Xie-Yan-2026} on transnormal hypersurfaces in Riemannian products.

\begin{proposition}\textup{(\cite[Proposition 3.1]{Tan-Xie-Yan-2026})}\label[proposition]{prop-Nk0-const-tildeF-trans}
	Let \(\Sigma\) be a connected complete transnormal hypersurface in the Riemannian product \(M_{1}\times M_{2}\).
	If the angle function \(C\) is constant with \(-1<C<1\), then for any \((x_0,y_0)\in\Sigma\), the connected components of the slices \(\Sigma_{x_0}\) and \(\Sigma_{y_0}\) are transnormal hypersurfaces in \(M_2\) and \(M_1\), respectively.

	Moreover, if \((x,y)\in M_1\times M_2\) is a focal point of \(\Sigma\), then it is a focal point of the corresponding horizontal and vertical slices in \(M_1\times\{y\}\) and \(\{x\}\times M_2\), respectively. Conversely, if \((x,y)\) is a focal point of either corresponding slice, then it is a focal point of \(\Sigma\).
\end{proposition}

In \Cref{prop-Nk0-const-tildeF-trans}, only \(\Sigma\) needs to be assumed complete; completeness of \(M_1\) and \(M_2\) follows.
Indeed, for constant \(C\in(-1,1)\), the differential of \(\pi_2|_\Sigma\) has the right inverse \(Y\mapsto(-C_1^{-2}\langle Y,N^v\rangle N^h,Y)\), whose norm is at most \(C_1^{-1}\).
Completeness of \(\Sigma\) gives global path lifting, with endpoint limits for finite-length lifts.
Thus unit-speed geodesics in \(M_2\) extend for all time, and \(M_2\) is complete.
The same argument applies to \(M_1\).
Let \(F\) be a global transnormal function defining \(\Sigma\).
A shortest normal geodesic from \(\Sigma\) to a regular point of \(F\) outside \(\Sigma\) is also normal to the level through that point.
As \(P\) is parallel, every regular level component of \(F\) has the same angle \(C\).

\begin{proposition}\textup{(\cite[Proposition 3.3]{Tan-Xie-Yan-2026})}\label[proposition]{prop-AXiXj-AYiYj}
	Let \(\Sigma\) be a connected complete transnormal hypersurface with constant angle function \(C\) in a Riemannian product \(M_{1}^{n}\times M_{2}^{m}\), and set \(V=PN-CN\).
	If \(-1<C<1\), then at each \(p=(x,y)\in\Sigma\), there exists an orthonormal basis of \(T_p\Sigma\) of the form
	\[
		\left\{ \frac{1}{\sqrt{1-C^{2}}}V, ~(X_{1}, 0), \ldots, (X_{n-1}, 0), ~(0, Y_{n}), \ldots, (0, Y_{n+m-2}) \right\}
	\]
	with respect to which the shape operator \(A\) of \(\Sigma\) satisfies
	\[%
		\begin{cases}
			\qquad \qquad AV&=0, \\
			\langle A(X_{i}, 0), (X_{j}, 0) \rangle
			&= C_{1}\kappa_{i} \delta_{ij},
			\quad i,j=1,\ldots,n-1, \\
			\langle A(0, Y_{\alpha}), (0, Y_{\beta}) \rangle
			&= C_{2}\kappa_{\alpha} \delta_{\alpha \beta},
			\quad \alpha,\beta=n,\ldots,n+m-2.
		\end{cases}
	\]
	Here, \(\kappa_{i}\) \((i=1,\ldots,n-1)\) are the principal curvatures of \(\Sigma_{y}\) in \(M_{1}^{n}\), and \(\kappa_{\alpha}\) \((\alpha=n,\ldots,n+m-2)\) are the principal curvatures of \(\Sigma_{x}\) in \(M_{2}^{m}\).
	The principal curvatures of the horizontal and vertical slices are computed with respect to the unit normals \(N^h/C_1\) and \(N^v/C_2\), respectively.
	Moreover, the mean curvature of \(\Sigma\) is \(H=C_1\sum_{i=1}^{n-1}\kappa_i+C_2\sum_{\alpha=n}^{n+m-2}\kappa_\alpha\).
\end{proposition}

For \(|C|<1\), the field \(V\) is nowhere zero and changes sign with \(N\).
A choice of global unit normal therefore makes it a global field.
Suppose that \(\Sigma\) is two-sided and \(C\in(-1,1)\) is constant.
Choose a global unit normal \(N\).
On their respective domains, define the normal maps
\[
f_t(p)=\exp_p(tN_p),\qquad
f_t^h(p)=\exp_p\bigl(t(N_p^h,0)\bigr),\qquad
f_t^v(p)=\exp_p\bigl(t(0,N_p^v)\bigr).
\]
Let \(g_s\) be the local flow of \(V=PN-CN\).
Since \(C\) is constant, \(AV=0\) and hence \(\overline\nabla_V N=0\).
Since \(P\) is parallel,
\(\overline\nabla_V V=(P-CI)\overline\nabla_V N=0\).
Thus the integral curves of \(V\) are ambient geodesics along which \(N\) is parallel.
The identity \(V=((1-C)N^h,-(1+C)N^v)\) determines the two components of \(f_t(g_s(p))\):
they lie at parameters \(t+(1-C)s\) and \(t-(1+C)s\) on the geodesics with initial velocities \(N_p^h\) and \(N_p^v\), respectively.
Taking \(s=t/(1+C)\) and \(s=-t/(1-C)\) gives
\begin{equation}\label{equ:general-bi-CM-partial-full-flow}
	f^h_{\frac{2t}{1+C}}
	=f_t\circ g_{\frac{t}{1+C}},
	\qquad
	f^v_{\frac{2t}{1-C}}
	=f_t\circ g_{-\frac{t}{1-C}}
\end{equation}
on their respective common domains.
If \(\Sigma\) is complete, then \(V\), being of constant length, has a complete flow.
Hence \(g_s\) is a diffeomorphism of \(\Sigma\) for every \(s\in\mathbb R\).

As \(C_1,C_2>0\), both slices through \(p=(x,y)\in\Sigma\) are hypersurfaces in the corresponding factors.
The identity \(\pi_2\circ f_s^h=\pi_2|_\Sigma\) implies that every vector in \(\ker(df_s^h)_p\) lies in \(T_p\Sigma_y\).
The restriction to this slice is its normal map at signed parameter \(sC_1\), with unit normal \(N^h/C_1\).
Applying the same argument to the vertical slice gives
\begin{equation}\label{equ:partial-slice-kernels}
	\ker(df_s^h)_p=\ker d(f_s^h|_{\Sigma_y})_p,
	\qquad
	\ker(df_s^v)_p=\ker d(f_s^v|_{\Sigma_x})_p.
\end{equation}
Thus the full normal time \(t\) in \eqref{equ:general-bi-CM-partial-full-flow} corresponds to the signed unit-normal parameters \(t/C_1\) and \(t/C_2\) on the slices.
The nullities agree at the points related by the flow.

At the corresponding times and points in \eqref{equ:general-bi-CM-partial-full-flow}, the full and partial normal maps have the same differential rank on \(\Sigma\).
By \eqref{equ:partial-slice-kernels} and the rank--nullity theorem, restricting the horizontal and vertical maps to their slices lowers the rank by \(m\) and \(n\), respectively, without changing the nullity.
The hypotheses of \Cref{prop-Nk0-const-tildeF-trans} make the flow global.
For \(q=(x,y)=f_t(p)\), the initial points of the corresponding slice normal maps are \(g_{-t/(1+C)}(p)\in\Sigma_y\) and \(g_{t/(1-C)}(p)\in\Sigma_x\), respectively.
Thus \(q\) is a focal point of \(\Sigma\) if and only if it is a focal point of one of \(\Sigma_y,\Sigma_x\), and then of both.
We have thus proved the focal correspondence in Proposition~3.1 of \cite{Tan-Xie-Yan-2026}.

The coordinate projections give the following fibrations of the hypersurface and its focal submanifolds.

\begin{lemma}\label[lemma]{lem:projection-fibrations-focal}
	Let \(\Sigma\subset M_{1}^{n}\times M_{2}^{m}\) be a closed embedded hypersurface whose angle function is the constant \(C\), with \(-1<C<1\).
		Assume that \(\pi_2|_\Sigma:\Sigma\to M_2^m\) is proper, that is, inverse images of compact sets are compact. Then
		\[
		\Sigma_y\longrightarrow \Sigma \overset{\pi_2|_\Sigma}{\longrightarrow} M_2^m
		\]
		is a smooth fiber bundle.
	   If, in addition, \(\Sigma\) is complete and globally isoparametric, denote by \(M_+\) the connected focal component reached from \(\Sigma\) on a chosen focal side. Then
		\[
		F_h\longrightarrow M_+ \overset{\pi_2|_{M_+}}{\longrightarrow} M_2^m
		\]
		is a smooth fiber bundle with fiber \(F_h=(\pi_2|_{M_{+}})^{-1}(y_{+})=M_+\cap(M_1^n\times\{y_+\})\) over \(y_+\in M_2^m\).
		All fibers within either bundle are mutually diffeomorphic.
		
		Properness of \(\pi_2|_\Sigma\) is automatic when \(M_1^n\) is compact.
		The corresponding $\pi_1$ statements follow by interchanging the factors.
	\end{lemma}
	
\begin{proof}
	Fix \(p=(x,y)\in\Sigma\) and a unit normal \(N=(N^h,N^v)\) at \(p\).
	Since \(\lVert N^h\rVert=C_1>0\), each \(Y\in T_yM_2^m\) has the tangent lift \(\left(-C_1^{-2}\langle Y,N^v\rangle N^h,\,Y\right)\in T_p\Sigma\).
	Thus \(\pi_2|_\Sigma\) is a submersion and has open image.
	The image is also closed by properness, so the connectedness of \(M_2^m\) implies surjectivity.
	Ehresmann's theorem~\cite{Kolar-Michor-Slovak-1993,Ehresmann-1951} gives the first smooth fiber bundle.
	
	For the focal assertion, choose the global unit normal determined by a defining isoparametric function.
	The observation after \Cref{prop-Nk0-const-tildeF-trans} shows that both factors are complete.
	Wang's tube theorem~\cite[Theorem~A\textup{(b)}]{Wang-1987} identifies the normal map \(f_{t_+}\) at the signed focal time \(t_+\) with the tube projection on the chosen side.
	Fix \(p\in\Sigma\).
	For any point of \(M_+\), choose a path from \(f_{t_+}(p)\) to it in \(M_+\).
	The lift from \(p\) stays in \(\Sigma\), since it is a connected component of the regular level.
	Consequently, \(f_{t_+}(\Sigma)\) equals \(M_+\), whether or not the focal level has other components.
	
	Set \(f^h=f^h_{2t_+/(1+C)}\).
	By \eqref{equ:general-bi-CM-partial-full-flow}, \(f^h=f_{t_+}\circ g_{t_+/(1+C)}\).
	Since \(g_{t_+/(1+C)}\) is a diffeomorphism of \(\Sigma\), we have \(f^h(\Sigma)=M_+\).
	Moreover, \(f^h\) preserves the second coordinate, so \((\pi_2|_{M_+})\circ f^h=\pi_2|_\Sigma\).
	It follows that \(\pi_2|_{M_+}\) is surjective.
	Differentiation at \(p\in\Sigma\) also shows that \(d(\pi_2|_{M_+})_{f^h(p)}\) is surjective.
	As \(f^h\) is onto \(M_+\), the projection \(\pi_2|_{M_+}\) is a submersion.
	For each compact \(K\subset M_2^m\),
	\[
	(\pi_2|_{M_+})^{-1}(K)
	=f^h\bigl((\pi_2|_\Sigma)^{-1}(K)\bigr).
	\]
	The right-hand side is compact because \(\pi_2|_\Sigma\) is proper.
	Thus \(\pi_2|_{M_+}\) is proper, and Ehresmann's theorem gives the second smooth fiber bundle.
	Connectedness of the base makes the fibers of each bundle mutually diffeomorphic.
	
	Finally, suppose that \(M_1^n\) is compact.
	For each compact \(K\subset M_2^m\), the product \(M_1^n\times K\) is compact.
	Since \(\Sigma\) is closed, \((\pi_2|_\Sigma)^{-1}(K)=\Sigma\cap(M_1^n\times K)\) is a closed subset of that product.
	Hence \(\pi_2|_\Sigma\) is proper.
\end{proof}

When no confusion can arise, we also write \(\pi_1\) and \(\pi_2\) for their restrictions to \(\Sigma\), its focal submanifolds, and the corresponding fiber bundles.

For a fiber bundle \(F\to E\to B\), the homotopy exact sequence contains
\[
\pi_1(B)\longrightarrow \pi_0(F)\longrightarrow \pi_0(E).
\]
If \(B\) is simply connected and \(E\) is connected, then \(\pi_0(F)\) is a singleton.
Applying this observation to the preceding bundles gives the following corollary.

\begin{corollary}\label[corollary]{coro:connected-fibers}
	Let \(E\to B\) be a smooth fiber bundle in \Cref{lem:projection-fibrations-focal}.
	If \(E\) is connected and \(B\) is simply connected, all fibers of \(E\to B\) are connected.
\end{corollary}

We shall use Miyaoka's refinement \cite{Miyaoka-2013} of Wang's criterion \cite{Wang-1987} for the isoparametricity of transnormal hypersurfaces in real space forms.

\begin{lemma}[{\cite[Theorem~1.5]{Miyaoka-2013}}]\label[lemma]{lem-Miyaoka-thm1.5}
Let \(M_c^n\) denote \(\mathbb R^n\), \(\mathbb S^n\), or \(\mathbb H^n\), with its standard complete metric, according as \(c=0,1,-1\). 
	Let \(F\) be a transnormal function on \(M_c^n\), where \(c\in\{-1,0,1\}\).
	Then the following assertions hold.
	\begin{enumerate}[label=\textup{(\roman*)}]
		\item If \(c=0\) or \(c=1\), every connected component of a regular level set of \(F\) has constant mean curvature and is an isoparametric hypersurface.
		\label{item:c=01}
		\item If \(c=-1\) and all principal curvatures of some connected component of a regular level set of \(F\) have absolute values at least \(1\), every connected component of a regular level set of \(F\) has constant mean curvature and is an isoparametric hypersurface.
		\label{item:c=-1}
		\item If \(c=-1\) and \(n\geq2\) , there exists a transnormal function with a connected component of a regular level set that is not an isoparametric hypersurface.
		\label{item:c=-1ex}
	\end{enumerate}
\end{lemma}

These conclusions apply to connected level components; they do not assert that \(F\) itself is isoparametric.

In parallel frames along the normal geodesic from \(p\), the tangential Jacobi tensor \(B_p(t)\) represents the differential \((df_t)_p\) of the normal map.
The focal times are the zeros of \(\det B_p(t)\), with focal multiplicity \(\dim\ker B_p(t_0)\) at \(t_0\).
We show below that \(t\mapsto\det B_p(t)\) is independent of \(p\), and that its order of vanishing at a zero equals the focal multiplicity.
Together with the comparison of normal maps above, the lemma recovers the principal curvatures of the spherical slices in \Cref{prop:slices-space-forms} and gives equality of the ordered multiplicity pairs in \Cref{prop-SnSm-class-step1-moreover}.
We shall also use the common normal Jacobian in the local extension argument of \Cref{prop:local-continuation}.

\begin{lemma}\label[lemma]{lem:jacobi-focal-multiplicity}
	Let \(\Sigma\) be a connected two-sided locally isoparametric hypersurface in a complete locally symmetric manifold.
	For \(p\in\Sigma\), let \(A_p\) be the shape operator and \(B_p(t)\) the tangential Jacobi tensor along the normal geodesic from \(p\).
	Then \(\det B_p(t)=J(t)\), where \(J\) is real-analytic and independent of \(p\).
	Each zero \(t_0\) of \(J\) has multiplicity \(\dim\ker B_p(t_0)\).
\end{lemma}

\begin{proof}
	Set \(J_p(t)=\det B_p(t)\).
	On each sufficiently small connected open set \(U\subset\Sigma\), the nearby parallel hypersurfaces have constant mean curvature.
	The identities
	\[
	\frac{d}{dt}\log J_p(t)=-\operatorname{tr}A_t,
	\qquad J_p(0)=1,
	\]
	show that \(J_p(t)\) is independent of \(p\in U\) for \(t\) near zero.
	Local symmetry makes the normal Jacobi operator \(\overline R_N X=\overline R(X,N)N\) parallel along each normal geodesic.
	In a parallel frame, the Jacobi equation \(B_p''+\overline R_N B_p=0\) has constant coefficients.
	Hence \(J_p\) extends to a real-analytic function on \(\mathbb R\).
	By analyticity, \(J_p=J_q\) on \(\mathbb R\) for all \(p,q\in U\).
	The connectedness of \(\Sigma\) then gives a common function \(J\).
	
	Fix \(p\in\Sigma\) and write \(B=B_p\).
	The Jacobi equation and the self-adjointness of \(\overline R_N\) imply that \(B^*B'-(B')^*B\) is constant.
	It vanishes at \(t=0\), since \(B(0)=I\) and \(B'(0)=-A_p\) is self-adjoint.
	For a zero \(t_0\) of \(J\), set \(K=\ker B(t_0)\) and \(L=\operatorname{im}B(t_0)\).
	Evaluating \(B^*B'=(B')^*B\) at \(t_0\) gives \(B'(t_0)K\subset L^\perp\).
	If \(v\in K\) and \(B'(t_0)v=0\), the Jacobi field \(t\mapsto B(t)v\) has zero initial data at \(t_0\) and vanishes identically.
	Thus \(v=B(0)v=0\).
	Since \(\dim K=\dim L^\perp\), the restriction \(D:=B'(t_0)|_K\) is an isomorphism from \(K\) onto \(L^\perp\).
	
	With respect to the domain splitting \(K^\perp\oplus K\) and the range splitting \(L\oplus L^\perp\),
	\[
	B(t_0+\tau)=
	\begin{pmatrix}
		B(t_0)|_{K^\perp}+O(\tau) & O(\tau) \\
		O(\tau) & \tau D+O(\tau^2)
	\end{pmatrix}.
	\]
	For \(\tau\) near zero, the upper-left block is invertible, with Schur complement \(\tau D+O(\tau^2)\).
	Since \(D\) is invertible, the block determinant formula gives
	\(J(t_0+\tau)=\tau^{\dim K}(c+O(\tau))\) for some \(c\neq0\).
	Thus \(J\) vanishes at \(t_0\) to order exactly \(\dim K\).
\end{proof}

We apply these results to the spherical slices, proving isoparametricity and congruence within each factor.

\begin{proposition}\label[proposition]{prop:slices-space-forms}
	Let \(\Sigma\subset \mathbb S^{n}\times\mathbb S^{m}\) \((n,m\geq2)\) be a globally isoparametric hypersurface with constant angle \(C\in(-1,1)\).
	Every horizontal slice \(\Sigma_y\subset\mathbb S^n\) and every vertical slice \(\Sigma_x\subset\mathbb S^m\) is globally isoparametric.
	In \(\mathbb S^n\), the horizontal slices are mutually congruent.
	Relative to \(N^h/C_1\), their principal curvatures and multiplicities agree.
	The corresponding assertions hold for the vertical slices in \(\mathbb S^m\), with unit normals \(N^v/C_2\).
\end{proposition}

\begin{proof}
	Being a connected regular level component of an isoparametric function, \(\Sigma\) is closed and embedded in the compact product, and is therefore compact.
	By \Cref{lem:projection-fibrations-focal}, both coordinate projections \(\pi_2|_\Sigma\) and \(\pi_1|_\Sigma\) are smooth fiber bundles.
	The total space \(\Sigma\) is connected, and the base spheres are simply connected.
	By \Cref{coro:connected-fibers}, the slices are connected.
	Each is closed in its ambient sphere, hence complete.
	It is transnormal by \Cref{prop-Nk0-const-tildeF-trans}, and isoparametric by the spherical case of \Cref{lem-Miyaoka-thm1.5}\ref{item:c=01}.
	
	We compare the focal data.
	By \Cref{lem:jacobi-focal-multiplicity}, the normal geodesics of \(\Sigma\) have a common Jacobi determinant \(J(t)\).
	Its zeros give the focal times, and their orders give the focal multiplicities.
	As \(\Sigma\) is complete, each \(g_s\) is a diffeomorphism.
	We may therefore transfer these data to the slices by \eqref{equ:general-bi-CM-partial-full-flow} and \eqref{equ:partial-slice-kernels}.
	The zeros of \(J(C_1\rho)\), counted with their orders, give the horizontal focal parameters and multiplicities.
	The corresponding function for the vertical slices is \(J(C_2\rho)\).
	The spherical Jacobi factor \(\cos\rho-\kappa\sin\rho\) has a unique simple zero in \((0,\pi)\), where \(\kappa=\cot\rho\).
	Hence the slices in each family have the same principal curvatures and multiplicities.
	
	The same data give another proof of global isoparametricity, independent of slice transnormality.
	The Cartan--M\"unzner extension theorem \cite{Abresch-1983} extends each constant-principal-curvature germ uniquely to a spherical isoparametric family.
	By uniqueness on overlaps and connectedness, each slice lies in one regular leaf.
	The slice is open and closed in that leaf, and hence equals it.
	
	Congruence follows from a finiteness argument.
	For fixed multiplicities, the spherical classification gives finitely many families up to ambient congruence, each homogeneous or of OT--FKM type~\cite{Qian-Tang-2026,Ferus-Karcher-Munzner-1981}.
	In each family, only finitely many regular leaves have the prescribed principal curvatures.
	Let \(M_1,\ldots,M_r\subset\mathbb S^n\) represent the possible congruence classes of horizontal slices.

	Join any two points of \(\mathbb S^m\) by a smooth path \(\gamma:[0,1]\to\mathbb S^m\).
	A trivialization of the pullback of \(\pi_2|_\Sigma\) along \(\gamma\) gives a smooth family of embeddings of a fixed compact manifold into \(\mathbb S^n\).
	Writing their images as \(L_t=\Sigma_{\gamma(t)}\), we see that \(t\mapsto L_t\) is continuous in the Hausdorff metric.
	For each \(s\), the orbit of \(M_s\) under \(\operatorname{O}(n+1)\) is compact in this metric, as the continuous image of a compact group.
	Thus its preimage 
	\[
	A_s=\{t\in[0,1]\mid L_t\text{ is congruent to }M_s\}
	\]
	is closed.
	The sets \(A_1,\ldots,A_r\) form a finite disjoint closed cover of the connected interval \([0,1]\).
	One of them is therefore the whole interval, and \(L_0\) and \(L_1\) are congruent.
	As the endpoints were arbitrary, the horizontal slices are mutually congruent.
	Interchanging the factors proves the vertical assertion.
\end{proof}

\section{Structural reductions and spherical slices}\label{sec:basic-structure}

\subsection{Products with an \texorpdfstring{$\mathbb S^1$}{S1} factor}\label{sec:class-S1Sm}

By interchanging the factors, we may work in \(\mathbb S^1\times\mathbb S^m\).
For \(m=1\), consider the Riemannian covering
\[
\Pi:\mathbb R^2\longrightarrow\mathbb S^1\times\mathbb S^1,
\qquad
\Pi(s,t)=\left(e^{\mathrm i s},e^{\mathrm i t}\right).
\]
We use the following lemma to lift globally defined isoparametric functions through Riemannian coverings.

\begin{lemma}[\cite{Ge-Tang-2013}]\label[lemma]{lem-Ge-Tang-2013-prop2.9}
	Let \(\pi: E \to B\) be a Riemannian submersion with minimal fibers.
	If \(f\) is an isoparametric function on \(B\), then \(F= f \circ \pi\) is an isoparametric function on \(E\).
\end{lemma}

\begin{proposition}\label[proposition]{prop:local-S1Sm}
	Let \(\iota:\Sigma\to\mathbb S^1\times\mathbb S^m\) be a connected locally isoparametric hypersurface.
	Then the following assertions hold.
	\begin{enumerate}[label=\textup{(\roman*)}]
		\item If \(m=1\), let \(q:\widetilde\Sigma\to\Sigma\) be the universal covering.
		The map \(\iota\circ q\) lifts through \(\Pi\) to an immersion into \(\mathbb R^2\) whose image lies in an affine line or a Euclidean circle.
		\item\label{item:local-circle-factor} If \(m\geq2\), the image \(\iota(\Sigma)\) is open in a hypersurface \(\widehat\Sigma\) of the form \(\{z_0\}\times\mathbb S^m\) or \(\mathbb S^1\times K\).
		Here \(K\subset\mathbb S^m\) is a global isoparametric hypersurface, and \(\iota:\Sigma\to\widehat\Sigma\) is a local isometry.
	\end{enumerate}
\end{proposition}

\begin{proof}
	
	Let \(q:\widetilde\Sigma\to\Sigma\) be the universal covering.
	When \(m=1\), the immersion \(\iota\circ q\) lifts through \(\Pi\) to a curve in \(\mathbb R^2\).
	Its signed curvature is locally constant by local isoparametricity.
	The connectedness of \(\widetilde\Sigma\) makes the curvature constant, so the lifted image lies in a line or a circle.
	Conversely, the nearby parallels of both types have constant curvature.
	As \(\Pi\) is a local isometry, each type projects to a locally isoparametric curve.

	Now suppose that \(m\geq2\).
	Through the Riemannian covering
	\[
	\mathbb R\times\mathbb S^m\longrightarrow\mathbb S^1\times\mathbb S^m,
	\qquad
	(s,y)\longmapsto\left(e^{\mathrm i s},y\right)
	\]
	\(\iota\circ q\) lifts to a locally isoparametric immersion into \(\mathbb R\times\mathbb S^m\).
	By \cite[Theorem~1]{de-Lima-Pipoli-2024}, each embedded local sheet of the lift lies in a constant-height slice \(\{s_0\}\times\mathbb S^m\) or a cylinder over a complete spherical isoparametric hypersurface. 
	The normal components in the line direction distinguish the two types.
	Connectedness therefore fixes the type.
	
	In the first case, the height is constant on the connected lift, since it is locally constant.
	The image in the original product therefore lies in \(\{z_0\}\times\mathbb S^m\).
	In the second case, each local sheet lies in \(\mathbb R\times K_U\), where \(K_U\subset\mathbb S^m\) is a connected complete isoparametric hypersurface.
	On overlapping sheets, the spherical hypersurfaces share a nonempty open subset.
	By the Cartan--M\"unzner theorem~\cite{Munzner-1980-1981}, this common open subset extends uniquely to a complete spherical isoparametric leaf, which is a regular level set of a Cartan--M\"unzner function on \(\mathbb S^m\).
	Thus \(K_U=K_V\) whenever \(U\cap V\neq\varnothing\), and the connectedness of \(\widetilde\Sigma\) yields a single globally isoparametric hypersurface \(K\subset\mathbb S^m\) with \(\iota(\Sigma)\subset\mathbb S^1\times K\).
	
	In either case, the immersion into the indicated product hypersurface preserves the induced metrics and is a local diffeomorphism, so its image is open.
	For the slice, choose a height function on \(\mathbb S^1\) with \(z_0\) on a regular level, and for the cylinder, choose a Cartan--M\"unzner function on \(\mathbb S^m\) with regular level \(K\).
	Their pullbacks under the respective coordinate projections are isoparametric by \Cref{lem-Ge-Tang-2013-prop2.9}, since the projections have totally geodesic fibers.
	Each model is a connected component of a regular level set of the corresponding pullback and is therefore globally isoparametric. Its open subsets are locally isoparametric.
	
\end{proof}

\begin{proof}[Proof of \Cref{prop-Isop->CA}]
For \(n,m\geq2\), the assertion follows from \cite[Theorem~1]{de-Lima-Pipoli-2025}.
In the remaining case, interchange the factors so that \(n=1\) and \(m\geq2\).
By \Cref{prop:local-S1Sm}\ref{item:local-circle-factor}, the image is open in \(\{z_0\}\times\mathbb S^m\) or \(\mathbb S^1\times K\).
The normal lies entirely in the first factor in the former case and in the second factor in the latter, giving \(C=1\) or \(C=-1\), respectively.
Interchanging the factors reverses the sign of \(C\) but preserves its constancy.

\end{proof}

\begin{corollary}\label[corollary]{cor:global-S1Sm}
	Let \(\Sigma\subset\mathbb S^1\times\mathbb S^m\) be a globally isoparametric hypersurface.
	Up to ambient isometry, the following assertions hold.
	\begin{enumerate}[label=\textup{(\roman*)}]
		\item If \(m=1\), then
		\[
		\Sigma=
		\left\{
		(z,w)\in\mathbb S^1\times\mathbb S^1
		\;\middle|\;
		z^pw^q=1
		\right\},
		\]
		where \(p,q\in\mathbb Z\) are relatively prime and not both zero.
		\label{item:S1Sm-m=1}
		\item If \(m\geq2\), then \(\Sigma=\{z_0\}\times\mathbb S^m\) or \(\Sigma=\mathbb S^1\times K\), where \(K\subset\mathbb S^m\) is a global isoparametric hypersurface.
		\label{item:S1Sm-m>1}
	\end{enumerate}
\end{corollary}

\begin{proof}
	Since \(\Sigma\) is a connected component of a regular level set of a global isoparametric function, it is closed and embedded in the compact product, and hence is compact.
	For \(m\geq2\), \Cref{prop:local-S1Sm} identifies \(\Sigma\) with an open subset of a connected product hypersurface.
	It is also closed there by compactness, and hence equals that hypersurface.
	The two models are defined by pulling back a circle height function and a spherical Cartan--M\"unzner function, respectively.
	The coordinate projections have totally geodesic fibers, so these pullback functions are isoparametric by \Cref{lem-Ge-Tang-2013-prop2.9}.
	
	Suppose that \(m=1\).
	The lift \(f\circ\Pi\) is globally isoparametric.
	The components of \(\Pi^{-1}(\Sigma)\) are complete and therefore are lines or circles by \Cref{prop:local-S1Sm}.
	By transnormality, a geodesic normal to a regular level remains normal at every regular intersection \cite{Miyaoka-2013}.
	If a component were a circle, a nontrivial deck translation would produce another circle with a different center.
	Choose a line through the first center that crosses the second circle without passing through its center.
	This line is normal to the first circle but not to the second, a contradiction.
	Thus every component is a line, and the compact curve \(\Sigma\) is a closed geodesic.
	
	In angular coordinates, its direction is parallel to a nonzero integer vector.
	After rotating the factors, \(\Sigma=\pi_{p,q}^{-1}(1)\), where \(\pi_{p,q}(z,w)=z^pw^q\) and \(p,q\in\mathbb Z\) are relatively prime and not both zero.
	An integral change of angular coordinates makes \(\pi_{p,q}\) a coordinate projection, so its fibers are connected.
	
	For the converse, note that \((\pi_{p,q}\circ\Pi)(s,t)=e^{\mathrm i(ps+qt)}\).
	After rescaling the target metric by \((p^2+q^2)^{-1}\), the map \(\pi_{p,q}\) is a Riemannian submersion with totally geodesic fibers.
	Hence \(\operatorname{Im}\circ\pi_{p,q}\) is globally isoparametric by \Cref{lem-Ge-Tang-2013-prop2.9}.
	The fiber \(\pi_{p,q}^{-1}(1)\) is a connected component of its regular zero level.
	
\end{proof}

The same arguments apply to \(\mathbb S^1(a)\times\mathbb S^m(b)\) for \(a,b>0\).
For \(m\geq2\), use the Riemannian covering \((s,y)\mapsto(ae^{\mathrm i s/a},y)\) on \(\mathbb R\times\mathbb S^m(b)\).
The homothety \((s,y)\mapsto(s/b,y/b)\) reduces the lifted problem to \(\mathbb R\times\mathbb S^m\) and gives the same product descriptions.

For \(m=1\), use the Riemannian covering \(\Pi_{a,b}(s,t)=(ae^{\mathrm i s/a},be^{\mathrm i t/b})\).
After passage to its universal cover, a connected locally isoparametric curve again lifts into a line or a circle.
In the global case, the deck-translation argument excludes circles.
Up to rotations, the closed geodesics are the fibers over \(1\) of \(\pi_{p,q}(z,w)=(z/a)^p(w/b)^q\), with \(p,q\in\mathbb Z\) relatively prime and not both zero.
The pullback argument again gives global isoparametricity, now with target metric scaled by \((p^2/a^2+q^2/b^2)^{-1}\).

\subsection{Spherical slices and common focal geometry}

Throughout this and the next two subsections, assume \(n,m\geq2\).
For \(|C|<1\), \Cref{prop:slices-space-forms} shows that the slices \(\Sigma_y\subset\mathbb S^n\) and \(\Sigma_x\subset\mathbb S^m\) are isoparametric.
The principal curvatures and their multiplicities are constant within each family.
Let \(g_1,g_2\) be the numbers of distinct principal curvatures of the horizontal and vertical slices, respectively.
Write \((m_{i,1},m_{i,2})\) for the corresponding ordered multiplicity pair, with \(m_{i,1}=m_{i,2}\) for odd \(g_i\).
The following comparison determines \(C\).

\begin{proposition}\label[proposition]{prop-SnSm-class-step1-moreover}
	Let \(\Sigma\) be a globally isoparametric hypersurface in \(\mathbb S^{n} \times \mathbb S^{m}\) with \(n,m\geq 2\) and \(C\in(-1,1)\).
	Fix a global unit normal \(N\).
	Number the horizontal and vertical slice multiplicities according to the first two positive focal distances along \(N^h/C_1\) and \(N^v/C_2\), respectively.
	Then
	\[
	C=\frac{g_{1}^{2}-g_{2}^{2}}{g_{1}^{2}+g_{2}^{2}} \quad \text{and}\quad (m_{1,1},m_{1,2})=(m_{2,1},m_{2,2}).
	\]
	In particular,
	\[
	C=0 \quad\Longleftrightarrow\quad g_1=g_2
	\quad\Longleftrightarrow\quad n=m.
	\]
\end{proposition}

\begin{proof}
	By \Cref{prop:slices-space-forms}, each slice family has common focal data.
	Let \(\rho_h,\rho_v\) be the first positive focal distances in the directions \(N^h/C_1,N^v/C_2\), respectively.
	By the flow and kernel identities \eqref{equ:general-bi-CM-partial-full-flow} and \eqref{equ:partial-slice-kernels}, the slice normal maps correspond to \(f_t\):
	a slice focal parameter \(\rho\) gives time \(C_1\rho\) or \(C_2\rho\), respectively, with the same multiplicity.
	For all normal geodesics of \(\Sigma\), these times and multiplicities agree by \Cref{lem:jacobi-focal-multiplicity}.
	The spherical focal spacing in \Cref{subsec:spherical-isoparametric-theory} therefore gives
	\[
	\left\{C_1\left(\rho_h+\frac{k\pi}{g_1}\right)\;\middle|\;k\in\mathbb Z\right\}
	=
	\left\{C_2\left(\rho_v+\frac{k\pi}{g_2}\right)\;\middle|\;k\in\mathbb Z\right\}.
	\]
	Comparing consecutive spacings gives \(C_1\pi/g_1=C_2\pi/g_2\).
	Since \(C_1^2+C_2^2=1\), it follows that
	\[
	C=C_1^2-C_2^2=\frac{g_1^2-g_2^2}{g_1^2+g_2^2}.
	\]

For every common focal time \(t\), the two slice multiplicities are both \(\dim\ker df_t\).
As \(C_1,C_2>0\), rescaling leaves the order of the positive focal times unchanged.
Since the multiplicities alternate, comparison at the first two positive times gives \((m_{1,1},m_{1,2})=(m_{2,1},m_{2,2})\).

Denote the common pair by \((m_1,m_2)\).
The dimension formulas in \Cref{subsec:spherical-isoparametric-theory} give
	\[
	n-1=\frac12g_1(m_1+m_2),\qquad m-1=\frac12g_2(m_1+m_2).
	\]
It follows that \(n=m\) if and only if \(g_1=g_2\); by the preceding formula, this is equivalent to \(C=0\).

\end{proof}

Choose a common focal time \(t_+\) and put \(M_+=f_{t_+}(\Sigma)\).
By the comparison of normal maps in \eqref{equ:general-bi-CM-partial-full-flow}, the signed slice distances are \(t_+/C_1\) and \(t_+/C_2\).
Let \(F_y^{h,+}\) and \(F_x^{v,+}\) be the corresponding horizontal and vertical focal submanifolds.
The partial normal maps are onto \(M_+\) and preserve the complementary coordinate.
Consequently, as sets,
\[
M_+\cap(\mathbb S^n\times\{y\})=F_y^{h,+}\times\{y\},\qquad
M_+\cap(\{x\}\times\mathbb S^m)=\{x\}\times F_x^{v,+}.
\]
The slice focal multiplicities agree by \Cref{prop-SnSm-class-step1-moreover}.
Write \(m_1\) for their common value, interchanging \(m_1\) and \(m_2\) in both families if necessary.
The positive focal submanifolds then have codimension \(m_1+1\) in their respective spheres.

Normalize each slice Cartan--M\"unzner function to take the value \(1\) on its positive focal submanifold.
The common time \(t_+\) fixes the signs in both families.
The identity \(g_1/C_1=g_2/C_2\) makes their formulas agree near \(\Sigma\) in the product normal parameter.
We use this agreement to construct a single bihomogeneous polynomial for both families.
Write \(\mathcal P_d(\mathbb R^k)\) for the space of real homogeneous polynomials of degree \(d\) and \(\mathcal H_d(\mathbb R^k)\) for its harmonic subspace.

\begin{lemma}\label[lemma]{lem:general-bi-CM}
	Let \(\Sigma\subset\mathbb S^{n}\times\mathbb S^{m}\) be a globally isoparametric hypersurface with \(n,m\geq 2\) and \(C\in(-1,1)\).
	There is a bihomogeneous polynomial \(\mathscr P\) of bidegree \((g_1,g_2)\) whose restriction \(u=\mathscr P|_{\mathbb S^n\times\mathbb S^m}\) has the following properties.
	The functions \(u(\,\cdot\,,y)\) and \(u(x,\,\cdot\,)\) are the normalized Cartan--M\"unzner functions of the respective slice foliations.
	Moreover, \(M_\pm=u^{-1}(\pm1)\), where \(M_-\) is the other common focal submanifold.
		The hypersurface \(\Sigma\) is a connected component of \(u^{-1}(c)\) for a regular value \(c\in(-1,1)\).

		The partial gradients satisfy
		\begin{equation}
			\left\lVert\nabla_{x}\mathscr P(x,y)\right\rVert^{2}
			=
			g_{1}^{2}\lVert x\rVert^{2g_{1}-2}\lVert y\rVert^{2g_{2}}, \quad
			\left\lVert\nabla_{y}\mathscr P(x,y)\right\rVert^{2}
			=
			g_{2}^{2}\lVert x\rVert^{2g_{1}}\lVert y\rVert^{2g_{2}-2}.
			\label{equ:general-bi-CM-gradient}
		\end{equation}
		If \(m_1\ne m_2\), both \(g_1\) and \(g_2\) are even.
		The partial Laplacians are
		\begin{equation}\label{equ:general-bi-CM-Laplacians}
			(\Delta_x\mathscr P,\Delta_y\mathscr P)
			=
			\begin{cases}
				(0,0), & m_1=m_2,\\[2pt]
				\dfrac{m_2-m_1}{2}
				\bigl(g_1^2\lVert x\rVert^{g_1-2}\lVert y\rVert^{g_2},
				g_2^2\lVert x\rVert^{g_1}\lVert y\rVert^{g_2-2}\bigr), & m_1\ne m_2.
			\end{cases}
		\end{equation}
		If \(m_1=m_2\), set \(\mathscr H=\mathscr P\); otherwise, set
		\begin{equation}\label{equ:general-centered-bi-CM}
			\mathscr H(x,y)
			:=
			\mathscr P(x,y)
			-
			\frac{m_{2}-m_{1}}{m_{1}+m_{2}+2}
			\lVert x\rVert^{g_{1}}\lVert y\rVert^{g_{2}}.
		\end{equation}
		In either case, \(\mathscr H\in\mathcal H_{g_1}(\mathbb R^{n+1})\otimes\mathcal H_{g_2}(\mathbb R^{m+1})\).
	\end{lemma}

\begin{proof}
	
	By \Cref{prop:slices-space-forms}, the slices are connected spherical isoparametric hypersurfaces, with common focal data within each family.
	Use the unit normals \(\nu^h=N^h/C_1\) and \(\nu^v=N^v/C_2\).
	Let \(P_y\) and \(Q_x\) be the Cartan--M\"unzner polynomials of \(\Sigma_y\) and \(\Sigma_x\), respectively.
	Normalize them to take the value \(1\) on \(F_y^{h,+}\) and \(F_x^{v,+}\), respectively.
	The normalization fixes their formulas along normal geodesics in open tubes about the slices.
	The polynomials are then uniquely determined by homogeneity.
	
	Put \(\rho_h=t_+/C_1\) and \(\rho_v=t_+/C_2\).
	By \Cref{prop-SnSm-class-step1-moreover} and \eqref{C1C2}, we have
	\[
	\gamma:=\frac{g_1}{C_1}=\frac{g_2}{C_2}=\sqrt{g_1^2+g_2^2}.
	\]
	The compact embedded hypersurface \(\Sigma\) admits a connected tubular neighborhood
	\[
	\mathcal U=\{f_t(p)\mid p\in\Sigma,\ |t|<\varepsilon\}.
	\]
	Choose \(\varepsilon\) small enough that the corresponding displacements remain in the regular tubes of both slice families.
	For \(f_t(p)=(x,y)\in\mathcal U\), the flow identities \eqref{equ:general-bi-CM-partial-full-flow} express the displacements along \(\nu^h\) and \(\nu^v\).
	The signed distances are \(t/C_1\) from \(\Sigma_y\) to \(x\), and \(t/C_2\) from \(\Sigma_x\) to \(y\).
	Hence the spherical formulas give
	\[
	P_y(x)
	=\cos\left(g_1\left(\rho_h-\frac{t}{C_1}\right)\right)
	=\cos\bigl(\gamma(t_+-t)\bigr)
	=\cos\left(g_2\left(\rho_v-\frac{t}{C_2}\right)\right)
	=Q_x(y).
	\]
	Thus the two families agree on \(\mathcal U\).
	
	First choose an open product box \(B=U\times W\subset\mathcal U\) and construct a polynomial on it.
	Set \(d_1=\dim\mathcal P_{g_1}(\mathbb R^{n+1})\).
	The evaluations on \(U\) span the dual space.
	Indeed, a homogeneous polynomial vanishing on \(U\) vanishes on the open cone over it, and hence identically.
	Choose \(x_1,\ldots,x_{d_1}\in U\) whose evaluations form a basis of the dual.
	Fix a basis \(R_1,\ldots,R_{d_1}\) of the polynomial space.
	Let \(a_{\alpha j}\) be the constants recovering the coefficients in this basis from the evaluations, and set
	\[
	A_\alpha^B(y):=\sum_{j=1}^{d_1}a_{\alpha j}Q_{x_j}(y),
	\qquad
	\mathscr P_B(x,y):=\sum_{\alpha=1}^{d_1}A_\alpha^B(y)R_\alpha(x).
	\]
	Since each \(Q_{x_j}\) is homogeneous of degree \(g_2\), the polynomial \(\mathscr P_B\) is bihomogeneous of bidegree \((g_1,g_2)\).
	For \(y\in W\), the equality \(Q_{x_j}(y)=P_y(x_j)\) gives \(\mathscr P_B(\,\cdot\,,y)=P_y\).
	For \(x\in U\), the resulting identity \(\mathscr P_B(x,y)=Q_x(y)\) on \(W\) extends to all \(y\) by homogeneity and polynomial uniqueness.

	On overlapping boxes, the polynomials agree on a product of open subsets of the spheres.
	Uniqueness in each variable then makes them identical.
	Since \(\mathcal U\) is connected, any two boxes can be joined by a chain of overlapping boxes.
	Thus the polynomials \(\mathscr P_B\) define a single polynomial
	\[
	\mathscr P\in\mathcal P_{g_1}(\mathbb R^{n+1})\otimes\mathcal P_{g_2}(\mathbb R^{m+1}).
	\]
	By \Cref{lem:projection-fibrations-focal}, the projections of \(\Sigma\), and hence of \(\mathcal U\), are surjective.
	Therefore \(\mathscr P(\,\cdot\,,y)=P_y\) for every \(y\in\mathbb S^m\) and \(\mathscr P(x,\,\cdot\,)=Q_x\) for every \(x\in\mathbb S^n\).
	The restriction \(u=\mathscr P|_{\mathbb S^n\times\mathbb S^m}\) has the required slice functions.

	The slice identities preceding the lemma show that \(M_+\) and \(u^{-1}(1)\) have identical sections \(F_y^{h,+}\times\{y\}\) over every \(y\).
	Hence \(M_+=u^{-1}(1)\).
	At the adjacent focal time \(t_+-\pi/\gamma\), the slice parameters shift by \(-\pi/g_1\) and \(-\pi/g_2\).
	These slice focal submanifolds are the \(-1\) levels of the normalized functions.
	The same argument gives \(M_-=u^{-1}(-1)\).
	Setting \(t=0\) in the cosine formula gives \(u|_\Sigma\equiv c:=\cos(\gamma t_+)\).
	The common focal times form \(t_++(\pi/\gamma)\mathbb Z\).
	Since \(0\) is not focal, \(c\) lies in \((-1,1)\).
	
	The partial equations for \(\mathscr P\) follow from the Cartan--M\"unzner equations of the slices.
	For \(y\ne0\), write \(\mathscr P(x,y)=\lVert y\rVert^{g_2}P_{y/\lVert y\rVert}(x)\).
	The Euclidean gradient equation for \(P_{y/\lVert y\rVert}\) gives
	\[
	\lVert\nabla_x\mathscr P(x,y)\rVert^2=g_1^2\lVert x\rVert^{2g_1-2}\lVert y\rVert^{2g_2}.
	\]
	As both sides are polynomial, the identity also holds at \(y=0\).
	Interchange the variables to obtain the second identity in \eqref{equ:general-bi-CM-gradient}.
	By the multiplicity rule in \Cref{subsec:spherical-isoparametric-theory}, odd \(g_i\) implies \(m_1=m_2\).
	If \(m_1=m_2\), the Euclidean Laplacians of \(P_y\) and \(Q_x\) vanish for either parity.
	Otherwise, both degrees are even, and \(m_2-m_1\) is a factor of the Euclidean Laplacians.
	Homogeneity extends the equations to give \eqref{equ:general-bi-CM-Laplacians}.
	
	To prove regularity of \(c\), project the Euclidean gradients onto the tangent spaces of the two spheres.
	Euler's identities and \eqref{equ:general-bi-CM-gradient} give
	\[
	\lVert\nabla u\rVert^2=(g_1^2+g_2^2)(1-u^2)=\gamma^2(1-u^2).
	\]
	This is positive on \(u^{-1}(c)\), since \(c\in(-1,1)\).
	Let \(L\) be the connected component of \(u^{-1}(c)\) containing \(\Sigma\).
	The inclusion \(\Sigma\subset L\) is open, since the two embedded hypersurfaces have the same dimension.
	It is closed because \(\Sigma\) is compact.
	Therefore \(\Sigma=L\).
	
	It remains to verify the harmonicity assertion.
	When \(m_1=m_2\), the polynomial \(\mathscr H=\mathscr P\) is harmonic in each variable.
	For \(m_1\ne m_2\), both degrees are even, so the correction term in \eqref{equ:general-centered-bi-CM} is polynomial.
	Combining \(n-1=\frac{g_1}{2}(m_1+m_2)\) with \(\Delta_x\lVert x\rVert^{g_1}=g_1(g_1+n-1)\lVert x\rVert^{g_1-2}\) gives
	\[
	\Delta_x\left(\frac{m_2-m_1}{m_1+m_2+2}\lVert x\rVert^{g_1}\lVert y\rVert^{g_2}\right)
	=\frac{g_1^2}{2}(m_2-m_1)\lVert x\rVert^{g_1-2}\lVert y\rVert^{g_2}
	=\Delta_x\mathscr P.
	\]
	The dimension formula \(m-1=\frac{g_2}{2}(m_1+m_2)\) gives the corresponding identity in \(y\).
	Thus \(\Delta_x\mathscr H=\Delta_y\mathscr H=0\) in either case.
	Expanding in bases of the two homogeneous polynomial spaces and comparing coefficients, we obtain
	\(\mathscr H\in\mathcal H_{g_1}(\mathbb R^{n+1})\otimes\mathcal H_{g_2}(\mathbb R^{m+1})\).
\end{proof}

By the spherical Cartan--M\"unzner equations, \(u\) is transnormal and \(\Delta u\) is affine in \(u\).
Thus \(u\) is globally isoparametric, with focal levels \(M_\pm=u^{-1}(\pm1)\).
By \Cref{lem:projection-fibrations-focal}, each \(M_\pm\) fibers over each sphere factor, with the corresponding spherical focal submanifolds as fibers.
Using the polynomial in \Cref{lem:general-bi-CM}, we now relate the spherical focal-normal spaces to the normal space of \(M_+\).

\begin{corollary}\label[corollary]{cor:general-focal-Hessian}
	Let \(u\) be as in \Cref{lem:general-bi-CM} and put \(\gamma=\sqrt{g_1^2+g_2^2}\).
	At \(p=(x,y)\in M_+\), let \(\mathcal N_p^h\) and \(\mathcal N_p^v\) be the spherical normal spaces of \(F_y^{h,+}\) at \(x\) and \(F_x^{v,+}\) at \(y\), respectively.
	Each has dimension \(m_1+1\).
	There is a smooth family of orthogonal isomorphisms \(\mathcal T_p:\mathcal N_p^v\to\mathcal N_p^h\) such that
	\begin{equation}\label{equ:general-focal-Hessian-block}
		\left.\operatorname{Hess}_{p}u\right|_{\mathcal N_{p}^{h}\oplus\mathcal N_{p}^{v}}
		=
		-
		\begin{pmatrix}
			g_{1}^{2}I&g_{1}g_{2}\mathcal T_{p}\\
			g_{1}g_{2}\mathcal T_{p}^{*}&g_{2}^{2}I
		\end{pmatrix}
		=-\gamma^{2}
		\begin{pmatrix}
			C_{1}^{2}I&C_{1}C_{2}\mathcal T_{p}\\
			C_{1}C_{2}\mathcal T_{p}^{*}&C_{2}^{2}I
		\end{pmatrix}.
	\end{equation}
	The normal space and the tangent space within \(\mathcal N_p^h\oplus\mathcal N_p^v\) are
	\begin{align}
		\nu_{p}M_{+}
		&=
		\left\{
		(C_{1}\mathcal T_{p}\eta,C_{2}\eta)
		\;\middle|\;
		\eta\in\mathcal N_{p}^{v}
		\right\},
		\label{equ:general-focal-normal-graph}\\
		T_{p}M_{+}\cap
		(\mathcal N_{p}^{h}\oplus\mathcal N_{p}^{v})
		&=
		\left\{
		(C_{2}\mathcal T_{p}\eta,-C_{1}\eta)
		\;\middle|\;
		\eta\in\mathcal N_{p}^{v}
		\right\}.
		\label{equ:general-focal-tangent-graph}
	\end{align}
	The same formulas hold on \(M_-\), with \(u\) replaced by \(-u\) and \(m_1\) by \(m_2\).
	If both \(g_1\) and \(g_2\) are even, these maps induce orthogonal isomorphisms between the descended focal-normal bundles over \(M_\pm/(\mathbb Z_2\times\mathbb Z_2)\).
\end{corollary}

\begin{proof}
	Fix \(p=(x,y)\in M_+\).
	The stated dimensions of the normal spaces follow from the codimension \(m_1+1\) of the spherical focal submanifolds.
	By \Cref{prop-SnSm-class-step1-moreover} and \eqref{C1C2}, \(g_i=\gamma C_i\) for \(i=1,2\).
	The proof of \Cref{lem:general-bi-CM} gives \(\lVert\nabla u\rVert^2=\gamma^2(1-u^2)\).
	Thus \(u(p)=1\) and \(\nabla u(p)=0\).
	Let \(H_p\) represent \(\operatorname{Hess}_p u\) as a self-adjoint endomorphism.
	Taking the Hessian of the transnormal identity at \(p\) yields
	\[
	2\langle H_p Z,H_p W\rangle=-2\gamma^2\langle H_p Z,W\rangle
	\]
	for all ambient tangent vectors \(Z,W\) at \(p\).
	Hence \(H_p^2=-\gamma^2H_p\), and \(\Pi_p:=-\gamma^{-2}H_p\) is an orthogonal projection.
	
	Since \(\nabla u\) vanishes along \(M_+\), differentiation in tangent directions gives \(T_pM_+\subset\ker\Pi_p\).
	The fiber identities preceding \Cref{lem:general-bi-CM} imply
	\[
	T_xF_y^{h,+}\oplus T_yF_x^{v,+}\subset\ker\Pi_p.
	\]
	Self-adjointness makes the orthogonal complement \(\mathcal N_p^h\oplus\mathcal N_p^v\) invariant under \(\Pi_p\).
	
	For a unit vector \(\xi\in\mathcal N_p^h\), we have \(u(\cos s\,x+\sin s\,\xi,y)=\cos(g_1s)\) near \(s=0\), by the spherical normal formula.
	Differentiating twice and polarizing gives the horizontal Hessian block \(-g_1^2I\).
	The vertical block is \(-g_2^2I\) by the same calculation.
	Since \(g_i=\gamma C_i\), the restriction of \(\Pi_p\) to this invariant sum is
	\[
	\left.\Pi_{p}\right|_{\mathcal N_{p}^{h}\oplus\mathcal N_{p}^{v}}
	=
	\begin{pmatrix}
		C_{1}^{2}I&S_{p}\\
		S_{p}^{*}&C_{2}^{2}I
	\end{pmatrix}.
	\]
	Here \(S_p:\mathcal N_p^v\to\mathcal N_p^h\).
	Comparing diagonal blocks in \(\Pi_p^2=\Pi_p\) and using \(C_1^2+C_2^2=1\) gives
	\[
	S_pS_p^*=C_1^2C_2^2I,\qquad S_p^*S_p=C_1^2C_2^2I.
	\]
	As \(C_1C_2>0\), \(\mathcal T_p=(C_1C_2)^{-1}S_p\) is an orthogonal isomorphism.
	The fiber tangent spaces form smooth bundles by \Cref{lem:projection-fibrations-focal}.
	Their normal complements and the Hessian are smooth, so \(\mathcal T_p\) varies smoothly.
	Multiplying the block formula for \(\Pi_p\) by \(-\gamma^2\) proves \eqref{equ:general-focal-Hessian-block}.
	
	To describe the image of \(\Pi_p\), set \(L_p\eta=(C_1\mathcal T_p\eta,C_2\eta)\) for \(\eta\in\mathcal N_p^v\).
	The orthogonality of \(\mathcal T_p\) and the identity \(C_1^2+C_2^2=1\) make \(L_p\) an isometric embedding.
	The block formula gives \(\Pi_p=L_pL_p^*\) on \(\mathcal N_p^h\oplus\mathcal N_p^v\), while \(\Pi_p=0\) on its orthogonal complement.
	Hence \(\operatorname{rank}\Pi_p=m_1+1\).
	By \Cref{lem:projection-fibrations-focal}, \(\pi_2|_{M_+}\) is a fiber bundle with fiber \(F_y^{h,+}\times\{y\}\) over \(y\).
	Thus \(\dim M_+=m+\dim F_y^{h,+}=n+m-m_1-1\).
	Comparing dimensions now gives equality in \(T_pM_+\subset\ker\Pi_p\).
	Consequently, \(\nu_pM_+=\operatorname{im}\Pi_p=\operatorname{im}L_p\), which proves \eqref{equ:general-focal-normal-graph}.
	Within \(\mathcal N_p^h\oplus\mathcal N_p^v\), the tangent space equals the kernel of \(L_p^*\).
	The equation \(L_p^*(\xi,\eta)=C_1\mathcal T_p^*\xi+C_2\eta=0\) therefore gives \eqref{equ:general-focal-tangent-graph}.
	
	Replacing \(u\) by \(-u\) gives the assertions on \(M_-\).
	When both degrees are even, bihomogeneity makes \(u\) invariant under the separate antipodal maps.
	For a product \(a=(a_h,a_v)\) of these maps, \(da\) carries the spherical focal-normal spaces to those at \(a(p)\).
	Invariance gives \(H_{a(p)}\circ da_p=da_p\circ H_p\).
	Comparing mixed blocks yields \(\mathcal T_{a(p)}\circ da_v=da_h\circ\mathcal T_p\).
	The antipodal actions on \(M_\pm\) are free, so the equivariant isomorphisms descend to the quotient bundles.
\end{proof}

\subsection{Classification for \(g_1=1\)}

When \(g_1=1\), the horizontal slices are hyperspheres, and their oriented centers define a map from \(\mathbb S^m\) to \(\mathbb S^n\).
Its horizontal dilation determines the classification in this case.

\begin{proposition}\label[proposition]{prop:g1-classification}
	In the setting of \Cref{lem:general-bi-CM}, assume \(g_1=1\leq g_2\).
	Then there are a smooth map \(\eta:\mathbb S^m\to\mathbb S^n\) and \(t\in(-1,1)\) such that
	\begin{equation}\label{equ:g1-global-level}
		\Sigma=\bigl\{(x,y)\in\mathbb S^{n}\times\mathbb S^{m}\mid \langle x,\eta(y)\rangle=t\bigr\}.
	\end{equation}
	With respect to the unit-sphere metrics,
	\begin{equation}\label{equ:g1-homothetic-submersion}
		d\eta_{y}\,d\eta_{y}^{*}=g_{2}^{2}I_{T_{\eta(y)}\mathbb S^{n}}, \qquad y\in\mathbb S^{m}.
	\end{equation}
	\begin{itemize}
		\item[(i)] If \(g_2=1\), then \(n=m\) and \(\eta\) is an isometry.
		Thus \(\Sigma\) is ambiently congruent to the inner-product model \(M_t\) in \Cref{thm-class-isop-SnSm-SnHm}\ref{item:class-xy=t}.
		
		\item[(ii)] If \(g_2>1\), then \(g_2=2\) and \((n,m)=(d,2d-1)\), where \(d=\dim_{\mathbb R}\mathbb F\) for some \(\mathbb F\in\{\mathbb C,\mathbb H,\mathbb O\}\).
		The map \(\eta\) is metrically congruent to the Hopf map \(\eta_{\mathbb F}:\mathbb S^{2d-1}\to\mathbb S^d\).
		Hence \(\Sigma\) is ambiently congruent to the Hopf-type model \(M_t^{\mathrm{Hopf}}\) in \Cref{thm-class-isop-SnSm-SnHm}\ref{item:class-Hopf-type}.
	\end{itemize}
\end{proposition}

\begin{proof}
	The polynomial \(\mathscr P\) in \Cref{lem:general-bi-CM} is linear in \(x\), so \(u(x,y)=\langle x,\eta(y)\rangle\) for a smooth map \(\eta:\mathbb S^m\to\mathbb R^{n+1}\).
	The first identity in \eqref{equ:general-bi-CM-gradient} gives \(\lVert\eta(y)\rVert=1\).
	By the same lemma, \(\Sigma\) is a connected component of \(u^{-1}(t)\) for some \(t\in(-1,1)\).
	The map
	\[
	(y,\xi)\longmapsto\bigl(t\eta(y)+\sqrt{1-t^2}\,\xi,y\bigr)
	\]
	identifies the unit sphere bundle of \(\eta^*T\mathbb S^n\) with \(u^{-1}(t)\).
	For the inverse, recover \(\xi\) by dividing the component of \(x\) orthogonal to \(\eta(y)\) by \(\sqrt{1-t^2}\).
	As \(m,n\geq2\), the base \(\mathbb S^m\) and fiber \(\mathbb S^{n-1}\) are connected.
	Hence \(u^{-1}(t)\) is connected, which proves \eqref{equ:g1-global-level}.
	
	Fix \(y\in\mathbb S^m\) and \(\xi\in T_{\eta(y)}\mathbb S^n\).
	Euler's identity gives \(\langle\nabla_y\mathscr P(\xi,y),y\rangle=g_2\langle\xi,\eta(y)\rangle=0\), so the Euclidean gradient in \(y\) is tangent to \(\mathbb S^m\).
	Differentiating \(\mathscr P(\xi,y)=\langle\xi,\eta(y)\rangle\) along the sphere, with \(\xi\) fixed, identifies this gradient with \(d\eta_y^*\xi\).
	It follows from the second identity in \eqref{equ:general-bi-CM-gradient} that \(\lVert d\eta_y^*\xi\rVert^2=g_2^2\lVert\xi\rVert^2\).
	Polarizing gives \eqref{equ:g1-homothetic-submersion}.
	
	If \(g_2=1\), then \(m=n\) by \Cref{prop-SnSm-class-step1-moreover}.
	By bihomogeneity, \(\eta\) extends to a linear map.
	This map preserves the unit sphere and is therefore orthogonal.
	The isometry \((x,y)\mapsto(x,\eta(y))\) takes \eqref{equ:g1-global-level} to \(M_t\).
	
	Now assume \(g_2>1\).
	The dimension formulas in the proof of \Cref{prop-SnSm-class-step1-moreover} give \(m>n\).
	By \eqref{equ:g1-homothetic-submersion}, \(g_2^{-1}d\eta_y^*\) is an isometry onto \((\ker d\eta_y)^\perp\).
	Hence \(\eta\) is a submersion with horizontal dilation \(g_2\).
	Its image is open by submersivity and closed by compactness; hence \(\eta\) is onto.
	Ehresmann's theorem applies by properness and gives a smooth fiber bundle.
	Since the total space is connected and the base is simply connected, the homotopy sequence gives connected fibers, as in \Cref{coro:connected-fibers}.
	
	Rescaling the target metric by \(g_2^{-2}\) makes \(\eta\) a Riemannian submersion with connected fibers of positive dimension.
	By Gromoll--Grove and Wilking \cite{Gromoll-Grove-1988,Wilking-2001}, it is metrically congruent to a generalized Hopf fibration.
	The base supplied by the classification has diameter \(\pi/2\).
	Here it is a round sphere of radius \(1/g_2\), and consequently \(g_2=2\).
	Of the projective bases, only \(\mathbb CP^1\) and \(\mathbb HP^1\) are spheres, since the higher-dimensional ones have nonzero intermediate cohomology.
	Thus the possibilities are
	\[
	\mathbb S^3\to\mathbb S^2(1/2),\qquad
	\mathbb S^7\to\mathbb S^4(1/2),\qquad
	\mathbb S^{15}\to\mathbb S^8(1/2).
	\]
	Returning to unit metrics gives isometries \(A\) of the domain sphere and \(B\) of the target sphere with \(B\circ\eta=\eta_{\mathbb F}\circ A\).
	The product isometry \((x,y)\mapsto(Bx,Ay)\) then takes \eqref{equ:g1-global-level} to \(M_t^{\mathrm{Hopf}}\).

\end{proof}

\subsection{Focal bundles and congruence frames}
For \(g_1=2\), the common focal submanifolds admit sphere-bundle structures.
We identify these bundles, together with the spherical normal bundles of their horizontal and vertical slices, in the next lemma.

\begin{lemma}\label[lemma]{lem:quadratic-side}
	In the setting of \Cref{lem:general-bi-CM}, assume \(g_1=2\leq g_2\).
	There is a unique homogeneous polynomial map \(R:\mathbb R^{m+1}\to\operatorname{Sym}(\mathbb R^{n+1})\) of degree \(g_2\) such that
	\begin{equation}\label{equ:quadratic-side-representation}
		\mathscr P(x,y)=\langle R(y)x,x\rangle,
		\qquad
		R(y)^{2}=\lVert y\rVert^{2g_{2}}I.
	\end{equation}
	For \(y\in\mathbb S^m\), set \(R_y=R(y)\) and \(E_\pm(y)=\ker(R_y\mp I)\).
	These spaces form smooth orthogonal subbundles of the trivial bundle, with ranks \(m_2+1\) for \(E_+\) and \(m_1+1\) for \(E_-\).
	The common focal submanifolds are their unit sphere bundles:
	\begin{equation}\label{equ:quadratic-side-focal-incidence}
		M_{+}=S(E_{+}),
		\qquad
		M_{-}=S(E_{-}).
	\end{equation}
	Let \(\mathcal N^vM_\pm\) denote the bundles with fiber \(\mathcal N_p^v\) at \(p\in M_\pm\), as in \Cref{cor:general-focal-Hessian}.
	There are smooth orthogonal bundle isomorphisms
	\begin{equation}\label{equ:quadratic-side-normal-bundles}
		\mathcal N^{v}M_{+}\cong\bigl(\pi_{2}|_{M_{+}}\bigr)^{*}E_{-},
		\qquad
		\mathcal N^{v}M_{-}\cong\bigl(\pi_{2}|_{M_{-}}\bigr)^{*}E_{+}.
	\end{equation}
\end{lemma}

\begin{proof}
	By \Cref{lem:general-bi-CM}, the polynomial \(\mathscr P\) is quadratic in \(x\).
	Polarization defines a unique self-adjoint endomorphism \(R(y)\) by
	\[
	\langle R(y)v,w\rangle:=\frac{1}{4}\bigl(\mathscr P(v+w,y)-\mathscr P(v-w,y)\bigr),
	\qquad
	v,w\in\mathbb R^{n+1}.
	\]
	Setting \(v=w=x\) recovers \(\mathscr P(x,y)=\langle R(y)x,x\rangle\).
	In a fixed orthonormal basis, the entries of \(R(y)\) are therefore linear combinations of homogeneous polynomials of degree \(g_2\) in \(y\).
	
	The self-adjointness of \(R(y)\) gives \(\nabla_x\mathscr P(x,y)=2R(y)x\).
	Substituting in \eqref{equ:general-bi-CM-gradient}, we obtain
	\[
	\langle R(y)^2x,x\rangle=\lVert R(y)x\rVert^2
	=\lVert y\rVert^{2g_2}\lVert x\rVert^2.
	\]
	The second identity in \eqref{equ:quadratic-side-representation} follows by polarization.
	It follows that \(R_y\) is a self-adjoint involution for \(y\in\mathbb S^m\).
	
	The complementary orthogonal projections onto \(E_\pm(y)\) are \(\frac{1}{2}(I\pm R_y)\).
	Since \(\Delta_x\mathscr P=2\operatorname{tr}R(y)\), \eqref{equ:general-bi-CM-Laplacians} gives \(\operatorname{tr}R_y=m_2-m_1\).
	The dimension formula in the proof of \Cref{prop-SnSm-class-step1-moreover} gives \(n+1=m_1+m_2+2\).
	The rank assertions now follow by taking traces.
	The projections are smooth.
	A basis of \(E_\pm(y_0)\), after projection, remains independent for \(y\) near \(y_0\).
	Since the ranks are constant, these vectors give local frames for the two orthogonal subbundles.
	
	For \(x\in\mathbb S^n\), decompose \(x=x_++x_-\) according to the two eigenspaces.
	Then
	\[
	u(x,y)=\lVert x_{+}\rVert^{2}-\lVert x_{-}\rVert^{2}=1-2\lVert x_{-}\rVert^{2}=2\lVert x_{+}\rVert^{2}-1.
	\]
	Thus \(u(x,y)=\pm1\) precisely when \(x\in S(E_\pm(y))\).
	Equation \eqref{equ:quadratic-side-focal-incidence} follows from \(M_\pm=u^{-1}(\pm1)\) in \Cref{lem:general-bi-CM}.
	
	For \(p=(x,y)\in M_\pm\), the horizontal focal submanifold \(S(E_\pm(y))\) has the tangent and spherical normal decomposition
	\[
	T_{x}\mathbb S^{n}
	=x^{\perp}
	=\bigl(E_\pm(y)\cap x^\perp\bigr)\oplus E_\mp(y).
	\]
	The first summand equals \(T_xS(E_\pm(y))\); hence \(\mathcal N_p^h=E_\mp(y)\).
	Consequently, \(\mathcal N^hM_\pm=(\pi_2|_{M_\pm})^*E_\mp\).
	By \Cref{cor:general-focal-Hessian}, applied to \(u\) and \(-u\), the maps \(\mathcal T_p\) give \eqref{equ:quadratic-side-normal-bundles}.
\end{proof}

When the slice foliations belong to one orthogonal congruence class, their congruence frames form a principal bundle over the other sphere factor.
We construct this bundle and identify the common focal submanifold with an associated bundle.

\begin{proposition}\label[proposition]{prop:orbit-bundle-principle}
	Under the hypotheses of \Cref{lem:general-bi-CM}, choose a normalized Cartan--M\"unzner polynomial \(\Phi\) for one vertical slice foliation.
	Write \(Q_x=\mathscr P(x,\,\cdot\,)\), and choose the sign of \(\Phi\) so that all \(Q_x\) lie in \(\mathcal O=\operatorname{O}(m+1)\cdot\Phi\).
	Put \(H=\operatorname{Stab}_{\operatorname{O}(m+1)}(\Phi)\), \(G=H^0\), and \(F_0^+=\Phi^{-1}(1)\cap\mathbb S^m\).
	The smooth coefficient map \(\mathcal F:x\mapsto Q_x\) takes values in \(\mathcal O\).
	The pullback of the orbit bundle is the principal \(H\)-bundle
	\begin{equation}\label{equ:model-congruence-frame-bundle}
		\widehat{\mathcal P}
		=\left\{(x,A)\in\mathbb S^n\times\operatorname{O}(m+1)
		\;\middle|\;Q_x=\Phi\circ A^{-1}\right\}\longrightarrow\mathbb S^n.
	\end{equation}
	It admits a \(G\)-reduction \(\mathcal P\subset\widehat{\mathcal P}\):
	\begin{equation}\label{equ:model-principal-bundle}
		G\longrightarrow\mathcal P\longrightarrow\mathbb S^{n}.
	\end{equation}
	The congruence frames induce the following isomorphisms of associated bundles
	\begin{align}
		\mathcal P\times_{G}\mathbb R^{m+1}&\cong\mathbb S^{n}\times\mathbb R^{m+1},\label{equ:model-ambient-trivial}\\
		\mathcal P\times_{G}F_{0}^{+}&\cong M_{+}.\label{equ:model-focal-associated}
	\end{align}
	For a central Lie group extension \(1\to Z\to\widetilde G\to G\to1\), the bundle \(\mathcal P\) lifts if \(Z\) is finite and \(H^2(\mathbb S^n;Z)=0\).
	A lift also exists if \(Z=\operatorname{U}(1)\) and \(H^3(\mathbb S^n;\mathbb Z)=0\).
	In both cases, the associated bundles are unchanged, with \(\widetilde G\) acting through \(G\).
	If \(\mathcal P\) is trivial, then \(\mathbb S^n\) admits \(m_1+1\) smooth pointwise orthonormal tangent fields.
	The horizontal version follows by interchanging the factors.
\end{proposition}

\begin{proof}
	By \Cref{prop:slices-space-forms}, the vertical slices, and hence their parallel foliations, are mutually congruent.
	Since a foliation determines its normalized Cartan--M\"unzner polynomial up to sign, each \(Q_x\) lies in the orbit of \(\Phi\) or \(-\Phi\).
	The coefficient map is smooth by \Cref{lem:general-bi-CM}.
	The two orbits are compact and are either equal or disjoint.
	The connectedness of \(\mathbb S^n\) therefore allows one choice of sign for \(\Phi\) throughout.
	Since the group is compact, \(\mathcal O\cong\operatorname{O}(m+1)/H\) is an embedded orbit in the polynomial space.
	Thus \(\mathcal F\) is smooth as a map into \(\mathcal O\).
	
	The orbit map \(q(A)=\Phi\circ A^{-1}\) is the quotient by the right action of \(H\).
	Its pullback under \(\mathcal F\) is \eqref{equ:model-congruence-frame-bundle}, where the action is \((x,A)\cdot h=(x,Ah)\).
	
	The compact Lie group \(H\) has finite component group \(H/G\).
	Thus \(\widehat{\mathcal P}/G\to\mathbb S^n\) is a finite covering.
	As \(n\geq2\), the base is simply connected, and the covering has a smooth section.
	Its inverse image in \(\widehat{\mathcal P}\) is the principal \(G\)-subbundle \eqref{equ:model-principal-bundle}.
	
	We use the convention \((pg,z)\sim(p,gz)\) for associated bundles.
	The frames define
	\[
	\Theta:\mathcal P\times_{G}\mathbb R^{m+1}\longrightarrow\mathbb S^{n}\times\mathbb R^{m+1},
	\qquad
	\Theta([(x,A),y])=(x,Ay).
	\]
	By \((Ag)y=A(gy)\), the map \(\Theta\) is well defined.
	On each fiber it is given by the orthogonal map \(A\).
	For a local section \(x\mapsto(x,A(x))\), its inverse is \((x,y)\mapsto[(x,A(x)),A(x)^{-1}y]\).
	This proves \eqref{equ:model-ambient-trivial}.
	For every frame \((x,A)\), \(Q_x(Ay)=\Phi(y)\) implies \(A(F_0^+)=F_x^{v,+}\).
	The focal section identities preceding \Cref{lem:general-bi-CM} show that \(\Theta\) restricts to \eqref{equ:model-focal-associated}.

	For the lifting assertion, the map \(B\widetilde G\to BG\) has homotopy fiber \(BZ\), which is \(K(Z,1)\) when \(Z\) is finite and \(K(\mathbb Z,2)\) when \(Z=\operatorname{U}(1)\).
	The obstruction coefficients are untwisted because \(\mathbb S^n\) is simply connected.
	The classifying map of \(\mathcal P\) therefore has a single possible lifting obstruction, in degree two or three, respectively.
	It vanishes by the stated cohomology assumptions.

	Either lift \(\widetilde{\mathcal P}\) satisfies \(\widetilde{\mathcal P}/Z\cong\mathcal P\).
	Since \(Z\) acts trivially on \(\mathbb R^{m+1}\) and \(F_0^+\), the associated bundles remain unchanged.

	Finally, suppose that \(\mathcal P\) is trivial.
	Choose a global section \(x\mapsto(x,A(x))\) and fix \(y_0\in F_0^+\).
	The frame \(A(x)\) carries the spherical normal space at \(y_0\) onto \(\mathcal N_{(x,A(x)y_0)}^v\).
	Composing with \(\mathcal T\) from \Cref{cor:general-focal-Hessian} gives the smooth isometric embedding
	\[
	\mathbb S^n\times\nu_{y_0}^{\mathbb S^m}F_0^+\longrightarrow T\mathbb S^n,
	\qquad
	(x,\eta)\longmapsto\mathcal T_{(x,A(x)y_0)}(A(x)\eta).
	\]
	Since the normal space at \(y_0\) has dimension \(m_1+1\), the image of a constant orthonormal frame gives the required tangent fields.
	Interchanging the factors and replacing \(\mathcal T_p\) by \(\mathcal T_p^*\) proves the horizontal version.
\end{proof}

\subsection{Local extension and radial normalization}\label{subsec:local-extension-and-radii}

We prove that the image of a locally isoparametric immersion is an open subset of a global model.
Arbitrary radii are treated in the proof of \Cref{rem:arbitrary-radii}.

\begin{proposition}\label[proposition]{prop:local-continuation}
	Let \(n,m\geq2\), and let \(\iota:\Sigma\to\mathbb S^n\times\mathbb S^m\) be a connected locally isoparametric immersion of a hypersurface. 
	Its image is an open subset of a globally isoparametric hypersurface \(\widehat\Sigma\) of the same product, and \(\iota:\Sigma\to\widehat\Sigma\) is a local isometry.
\end{proposition}

\begin{proof}
	Pass to the connected unit normal cover if necessary.
	This leaves the image unchanged and provides a global unit normal \(N\).
	By \Cref{prop-Isop->CA}, the angle function \(C\) is constant.
	If \(C=1\), the normal is horizontal, and each local sheet is a product with an open subset of \(\mathbb S^m\).
	The parallel products have constant mean curvature.
	Hence the horizontal germ is isoparametric in \(\mathbb S^n\).
	By the spherical extension theorem \cite{Abresch-1983} and uniqueness on overlaps, these germs lie in one complete connected leaf \(K\subset\mathbb S^n\).
	Pulling back a spherical defining function makes \(\widehat\Sigma=K\times\mathbb S^m\) globally isoparametric.
	The immersion into \(\widehat\Sigma\) preserves the induced metrics and has the same source and target dimensions.
	It is therefore a local isometry with open image.
	The case \(C=-1\) follows by interchanging the factors.
	
Suppose \(|C|<1\), and put \(C_1=\lVert N^h\rVert\), \(C_2=\lVert N^v\rVert\), and \(V=PN-CN\), using the given product metric.
		By \eqref{C1C2}, \(C_1\) and \(C_2\) are constant, with \(C_1,C_2>0\) and \(C_1^2+C_2^2=1\).
		The identity \(\nabla^\Sigma C=-2AV\) gives \(AV=0\).
		Since \(P\) is parallel, \(\overline\nabla_VN=\overline\nabla_VV=0\), as in the derivation of \eqref{equ:general-bi-CM-partial-full-flow}.
		The integral curves of \(V\) are therefore ambient geodesics along which \(N\) is parallel.
	On an embedded patch, set \(\Phi_s(p)=\exp_{\iota(p)}(sV_p)\).
	Let \(N_s(p)\) be the parallel translate of \(N(p)\) along this geodesic.
	For small \(s\), these coincide with the local \(V\)-flow and its unit normal.
	For fixed \(p\), the geodesic formulas and their variations depend real-analytically on \(s\).
	Consequently, \(N_s\) remains orthogonal to \(d\Phi_s(T_p\Sigma)\) for every \(s\).
	
	For fixed \(p\), let \(B_s(t)\) be the differential at \(p\) of
	\[
	q\longmapsto\exp_{\Phi_s(q)}(tN_s(q)).
	\]
	Use parallel orthonormal frames along the \(s\)- and \(t\)-geodesics.
	The variation fields are orthogonal to the \(t\)-geodesic, since it starts normally and the geodesics all have unit speed.
	For small \(s\), the local flow and \Cref{lem:jacobi-focal-multiplicity} give
	\[
	\det B_s(t)=J(t)\det B_s(0),
	\]
	where \(J(t)\) is the common normal Jacobi determinant of \(\Sigma\).
	For each \(p\), real analyticity of both sides in \(s,t\) extends the identity to all \(s,t\in\mathbb R\).
	
	The factor geodesic flows at times \((1-C)s\) and \(-(1+C)s\) carry \((\iota,N)\) to \((\Phi_s,N_s)\).
	As the flows are invertible, \((\Phi_s,N_s)\) is an immersion, and hence \(\ker B_s(0)\cap\ker B_s'(0)=\{0\}\).
	Differentiating \(N_s\perp d\Phi_s(T_p\Sigma)\) and using the torsion-free connection gives
	\[
	B_s(0)^*B_s'(0)=B_s'(0)^*B_s(0).
	\]
	Put \(K=\ker B_s(0)\) and \(I=\operatorname{im}B_s(0)\).
	These identities imply that \(B_s'(0)|_K:K\to I^\perp\) is an isomorphism.
	Relative to the splittings \(K^\perp\oplus K\) and \(I\oplus I^\perp\), the upper-left block is invertible at \(t=0\).
	The off-diagonal blocks are \(O(t)\), and the lower-right block has leading term \(t B_s'(0)|_K\).
	As in the proof of \Cref{lem:jacobi-focal-multiplicity}, this gives
	\[
	\det B_s(t)=c_s t^{\dim K}+O(t^{\dim K+1}),\qquad c_s\ne0.
	\]
	The determinant identity therefore forces \(\det B_s(0)\ne0\).
	Thus every \(\Phi_s\) is an immersion, with normal Jacobi tensor \(B_s(t)B_s(0)^{-1}\) of determinant \(J(t)\).
	For the nearby parallels, \((\log J)'(t)=-\operatorname{tr}A_t\), as in the proof of \Cref{lem:jacobi-focal-multiplicity}.
	The mean curvature depends only on \(t\), so each \(\Phi_s\) is locally isoparametric.
	For fixed \(s\), it follows from \Cref{lem:jacobi-focal-multiplicity} that \(\Phi_s\) and \(\Sigma\) have the same focal times, with the same multiplicity at each time.

	We recover the slice data from \(J\) on the chosen embedded patch.
	For \(\iota(p)=(x,y)\), take \(s=t/(2C_1^2)\).
	The product geodesic formulas give
	\[
	\exp_{\Phi_s(p)}(tN_s(p))=(\exp_x(tN_p^h/C_1^2),y).
	\]
	The fixed second coordinate forces the kernel to lie in the tangent space to \(\Sigma_y\), as in \eqref{equ:partial-slice-kernels}.
	The restriction is the slice normal map at signed distance \(t/C_1\).
	Thus the zeros of \(J(C_1\rho)\), with their orders, give the horizontal focal distances and multiplicities.
	Taking \(s=-t/(2C_2^2)\) similarly gives the vertical data from \(J(C_2\rho)\).
	In either sphere, the Jacobi factor \(\cos\rho-\lambda\sin\rho\) has a unique simple zero in \((0,\pi)\).
	The zero determines \(\lambda\), while its order in the slice determinant determines the multiplicity of \(\lambda\).
	Thus each slice family has common principal curvatures and multiplicities.
	These germs extend uniquely to complete spherical isoparametric families \cite[p.~286, Corollary~(i)]{Abresch-1983}.
	Their numbers \(g_1,g_2\) of distinct principal curvatures lie in \(\{1,2,3,4,6\}\) by \Cref{subsec:spherical-isoparametric-theory}.
	The slice focal spacings are \(\pi/g_1\) and \(\pi/g_2\).
	Converting both spacings to the full normal parameter gives
	\[
	\frac{C_1}{g_1}=\frac{C_2}{g_2},
	\qquad
	\gamma:=\frac{g_1}{C_1}=\frac{g_2}{C_2},
	\qquad
	\gamma^2=g_1^2+g_2^2.
	\]
	
	Let \(t_+\) be the first positive zero of \(J\), and let \(r\) be the signed normal coordinate on a small tube over an embedded patch.
	Set \(w=\cos(\gamma(t_+-r))\).
	Since \(P\) is parallel, normal parallel translation preserves \(C_1,C_2\).
	For small \(r\), apply the preceding partial-map identities using the inverse local \(V\)-flow.
	A point at full signed distance \(r\) then lies at slice distances \(r/C_1\) and \(r/C_2\).
	Normalize the slice functions by assigning \(+1\) to the focal sides corresponding to \(t_+\).
	As \(g_1/C_1=g_2/C_2=\gamma\), both cosine formulas equal \(w\) in the full normal parameter.
	Choose a product box about the image of the patch center so small that the feet of both displacements stay in their local slice charts.
	On this box, both slice restrictions of \(w\) are normalized Cartan--M\"unzner functions.
	
	Apply the interpolation argument in the proof of \Cref{lem:general-bi-CM} on that box.
	This is a local argument; completeness and a globally defined isoparametric function are not required.
	Evaluations at finitely many points of the first sphere determine the coefficients of a homogeneous polynomial of degree \(g_1\).
	Each evaluation extends to a homogeneous polynomial of degree \(g_2\) in the second variable.
	Taking the corresponding linear combinations produces a bihomogeneous polynomial \(\mathscr P\) of bidegree \((g_1,g_2)\) that agrees with \(w\) on the box.
	
	Set \(u=\mathscr P|_{\mathbb S^n\times\mathbb S^m}\).
	On the product box, the spherical Cartan--M\"unzner equations give
	\begin{equation}\label{equ:SnSm-continuation-partial-CM}
		\begin{aligned}
			\lVert\nabla^h u\rVert^2&=g_1^2(1-u^2),
			&\Delta_hu&=\alpha_h(u),\\
			\lVert\nabla^v u\rVert^2&=g_2^2(1-u^2),
			&\Delta_vu&=\alpha_v(u),
		\end{aligned}
	\end{equation}
	where \(\nabla^h u\) and \(\nabla^v u\) are the horizontal and vertical
		components of \(\nabla u\), and \(\Delta_h\) and \(\Delta_v\) are the
		Laplace--Beltrami operators on the first and second unit spheres, respectively.
	The functions \(\alpha_h,\alpha_v\) are affine, with coefficients determined by \(g_1,g_2\) and the multiplicities ordered by \(t_+\).
	The identities extend to the connected unit product by real analyticity.
	Adding the gradient identities and the Laplacian identities shows that \(u\) is globally isoparametric.
	
	Shrink each source patch so that its image lies in the chosen box.
	On two patches that overlap in \(\Sigma\), the oriented normal coordinates agree near a common point.
	The polynomials therefore agree on an open product set, and hence everywhere by bihomogeneity.
	By connectedness, they give one polynomial along \(\Sigma\).
	At \(r=0\), we obtain \(u\circ\iota=c:=\cos(\gamma t_+)\).
	The focal times have spacing \(\pi/\gamma\), and zero is not a focal time.
	Hence \(0<\gamma t_+<\pi\) and \(c\in(-1,1)\).
	The gradient equations in \eqref{equ:SnSm-continuation-partial-CM} make \(c\) a regular value of \(u\).
	
	Let \(\widehat\Sigma\) be the component of \(u^{-1}(c)\) containing the image of \(\Sigma\).
	It is compact, complete, and globally isoparametric.
	The immersion into \(\widehat\Sigma\) preserves the induced metrics and is a local diffeomorphism.
	It is therefore a local isometry with open image.
\end{proof}

\begin{proof}[Proof of \Cref{rem:arbitrary-radii}]
	Assume \(n,m\geq2\) and fix \(a,b>0\).
	First adapt the proof of \Cref{prop:local-continuation} to \(\mathbb S^n(a)\times\mathbb S^m(b)\).
	Let \(\iota:\Sigma\to\mathbb S^n(a)\times\mathbb S^m(b)\) be a locally isoparametric immersion with connected domain.
	Pass to the connected unit normal cover if necessary.
	By \cite[Theorem~1]{de-Lima-Pipoli-2025}, the angle function \(C\) is constant.
	If \(|C|=1\), the proof of \Cref{prop:local-continuation} gives a global product extension.
	Its radial image is globally isoparametric by rescaling a spherical defining function.
	For \(|C|<1\), put \(C_1=\lVert N^h\rVert\) and \(C_2=\lVert N^v\rVert\) in the given metric.
	The arguments with the \(V\)-flow, Jacobi determinants, and kernels apply without change.
	They yield a common normal Jacobi determinant \(J\), with focal data equal to the slice data at distances \(t/C_1\) and \(t/C_2\).
	The spherical Jacobi factors are now
	\[
	\cos(\rho/a)-a\lambda\sin(\rho/a),
	\qquad
	\cos(\rho/b)-b\lambda\sin(\rho/b),
	\]
	where \(\lambda\) denotes a principal curvature of the corresponding slice.
	The constant principal curvatures and multiplicities of the slice germs are determined by these zeros.
	The complete spherical extensions have focal spacings \(a\pi/g_1\) and \(b\pi/g_2\), so
	\[
	\frac{aC_1}{g_1}=\frac{bC_2}{g_2},
	\qquad
	\gamma:=\frac{g_1}{aC_1}=\frac{g_2}{bC_2},
	\qquad
	\gamma^2=\frac{g_1^2}{a^2}+\frac{g_2^2}{b^2}.
	\]
	
	Let \(t_+\) be the first positive zero of \(J\).
	On a small normal tube with signed distance coordinate \(r\), set \(w=\cos(\gamma(t_+-r))\).
	Normalize the slice functions to take \(+1\) on the focal sides corresponding to \(t_+\).
	The slice distances given by the partial normal maps are \(r/C_1\) and \(r/C_2\).
	Radial normalization changes them to \(r/(aC_1)\) and \(r/(bC_2)\).
	Choose a sufficiently small product box in the unit product.
	On each horizontal and vertical section, \(w\circ\mathcal R_{a,b}^{-1}\) agrees with the corresponding normalized Cartan--M\"unzner function.
	Interpolation as in \Cref{prop:local-continuation} gives a bihomogeneous polynomial \(\mathscr P\) of bidegree \((g_1,g_2)\) agreeing with this function on the box.
	Put \(u=\mathscr P|_{\mathbb S^n\times\mathbb S^m}\) and \(U=u\circ\mathcal R_{a,b}\).
	The partial Cartan--M\"unzner equations \eqref{equ:SnSm-continuation-partial-CM} hold on the box and extend to the unit product by real analyticity.
	Thus \(u\) is globally isoparametric.
	Rescaling the two metrics gives
	\begin{equation}\label{equ:SnSm-continuation-global-equations}
		\lVert\nabla U\rVert^2=\gamma^2(1-U^2),
		\qquad
		\Delta U=\frac{1}{a^2}\alpha_h(U)+\frac{1}{b^2}\alpha_v(U).
	\end{equation}
	Thus \(U\) is globally isoparametric as well.
	The same overlap argument gives one polynomial along \(\Sigma\), for which \(U\circ\iota=c:=\cos(\gamma t_+)\in(-1,1)\).
	The gradient equations make \(c\) a regular value of both \(u\) and \(U\).
	Let \(L\) be the component of \(u^{-1}(c)\) containing \(\mathcal R_{a,b}(\iota(\Sigma))\).
	Then \(\widehat\Sigma=\mathcal R_{a,b}^{-1}(L)\) is a compact global extension with globally isoparametric radial image.
	The induced immersion into \(\widehat\Sigma\) is a local isometry with open image, as in \Cref{prop:local-continuation}.
	
	We now establish the global correspondence.
	Let \(L\) be a globally isoparametric hypersurface in the unit product.
	Its angle is constant by \Cref{prop-Isop->CA}.
	For \(|C|=1\), the product case of \Cref{prop:local-continuation} and compactness give a product leaf.
	Its inverse image under \(\mathcal R_{a,b}\) is globally isoparametric by rescaling the defining function on the spherical hypersurface factor.
	If \(|C|<1\), \Cref{lem:general-bi-CM} realizes \(L\) as a component of a regular level of \(u\) satisfying \eqref{equ:SnSm-continuation-partial-CM}.
	Equation \eqref{equ:SnSm-continuation-global-equations} makes \(U=u\circ\mathcal R_{a,b}\) globally isoparametric.
	Since \(\mathcal R_{a,b}\) is a diffeomorphism, \(\mathcal R_{a,b}^{-1}(L)\) is a component of the corresponding regular level of \(U\).
	
	Conversely, let \(\Sigma\) be a globally isoparametric hypersurface in the product of radii \(a,b\).
	The extension just proved contains it as an open subset and has a globally isoparametric radial image.
	By compactness, \(\Sigma\) is also closed in this connected extension, so the two coincide.
	The radial image is therefore globally isoparametric.
	
	We have proved local extension for both sets of radii.
	In either direction, radial rescaling sends an open subset of a global model to an open subset of the corresponding model.
	It therefore preserves local isoparametricity for \(n,m\geq2\).
	
	When exactly one factor is a circle, the product descriptions in \Cref{sec:class-S1Sm} give the same correspondence and local extension.
	The angle is constant because the normal lies in one factor.
	When both factors are circles, the global models are closed geodesics, as in \Cref{rem:flat-two-torus-angle}.
	Their angular equations are unchanged by radial normalization.
	On the Euclidean covers, the normalization is \((s,t)\mapsto(s/a,t/b)\).
	For \(a=b\), it preserves lines and circles; for \(a\ne b\), circular lifts become noncircular ellipses.
	By the line-or-circle description in \Cref{sec:class-S1Sm}, local isoparametricity on the flat torus is preserved in both directions exactly when \(a=b\).
	The global correspondence transfers the models of \Cref{thm-class-isop-SnSm-SnHm} to arbitrary radii, with both factor orders allowed.
	
	Finally, connected isometry groups act by product orthogonal transformations; on the flat torus, the identity component acts by translations.
	Such transformations act isometrically for all radii and satisfy \(\mathcal R_{a,b}(Ax,By)=(A,B)\mathcal R_{a,b}(x,y)\).
	Thus normalization preserves homogeneity in both directions.
	Factor interchange exchanges the two orders and is a self-isometry of the product only when \(n=m\) and \(a=b\).
\end{proof}

\Cref{tab:SnSm-degree-cases} lists the proofs for the non-product cases in the unit product.

\begin{table}[!hbp]
	\centering
	\caption{Classification by the numbers \(g_1,g_2\) of distinct slice principal curvatures.}
	\label{tab:SnSm-degree-cases}
	\begingroup \small
	\renewcommand{\arraystretch}{1.18}
	\setlength{\tabcolsep}{3pt}
	\setlength{\arrayrulewidth}{0.4pt}
	\renewcommand{\tabularxcolumn}[1]{m{#1}}
	\hypersetup{linkcolor=black}
	\footnotesize
	\linespread{1}\selectfont
	\begin{tabularx}{\textwidth}{|>{\centering\arraybackslash}m{0.06\textwidth}|*{5}{>{\centering\arraybackslash}X|}}
		\hline
		& \multicolumn{5}{c|}{\textbf{Horizontal slices} (\(g_1\))} \\
		\hline
		\(g_2\) & \(1\) & \(2\) & \(3\) & \(4\) & \(6\) \\
		\hline
		\(1\)
		& \(\checkmark\)\newline \SnSmRef{Prop.}{prop:g1-classification}\newline \(M_t\)
		& \(\leftrightarrow\)
		& \(\leftrightarrow\)
		& \(\leftrightarrow\)
		& \(\leftrightarrow\) \\
		\hline
		\(2\)
		& \(\checkmark\)\newline \SnSmRef{Prop.}{prop:g1-classification}\newline Hopf type\newline \(M_t^{\mathrm{Hopf}}\)
		& \(\checkmark\)\newline \SnSmRef{Prop.}{prop-SnSm-class-g=2}\newline \(M_t^{\mathrm{Cl}}\), \(M_t^{\mathrm{DHopf}}\)
		& \(\leftrightarrow\)
		& \(\leftrightarrow\)
		& \(\leftrightarrow\) \\
		\hline
		\(3\)
		& \(\times\)\newline \SnSmRef{Prop.}{prop:g1-classification}
		& \(\times\)\newline \(\mu\in\{1,2,4,8\}\)\newline \SnSmRef{Prop.}{prop:four-incidence-exclusions}\ref{item:incidence-four-pairs}
		& \(\checkmark\)\newline \((2,2)\) only\newline \SnSmRef{Prop.}{prop:equal-angle-g346-multiplicity-reduction}\newline \(\longrightarrow\) \SnSmRef{Prop.}{prop:rigidity-C0}\newline \(M_{3,t}^{\mathbb O}\)
		& \(\leftrightarrow\)
		& \(\leftrightarrow\) \\
		\hline
		\(4\)
		& \(\times\)\newline \SnSmRef{Prop.}{prop:g1-classification}
		& \(\times\)\newline \((2,2)\): \SnSmRef{Prop.}{prop:four-incidence-exclusions}\ref{item:incidence-24-22}\newline
		\((4,5),(5,4)\): \SnSmRef{Prop.}{prop:exclude-2-4-exceptional-45}\newline
		OT--FKM:\newline \SnSmRef{Prop.}{prop:exclude-2-4-OTFKM-eight}
		& \(\times\)\newline \(\mu\in\{1,2\}\)\newline \SnSmRef{Prop.}{prop:four-incidence-exclusions}\ref{item:incidence-four-pairs}
		& \(\checkmark\)\newline \((1,2)\) only\newline \SnSmRef{Prop.}{prop:equal-angle-g346-multiplicity-reduction}\newline \(\longrightarrow\) \SnSmRef{Prop.}{prop:rigidity-C0}\newline \(M_{4,t}^{\mathbb O}\)
		& \(\leftrightarrow\) \\
		\hline
		\(6\)
		& \(\times\)\newline \SnSmRef{Prop.}{prop:g1-classification}
		& \(\times\)\newline \(\mu\in\{1,2\}\)\newline \SnSmRef{Prop.}{prop:four-incidence-exclusions}\ref{item:incidence-four-pairs}
		& \(\times\)\newline \(\mu=1\): \SnSmRef{Prop.}{prop:exclude-3611}\newline \(\mu=2\): \SnSmRef{Prop.}{prop:four-incidence-exclusions}\ref{item:incidence-36-2}
		& \(\times\)\newline \(\mu\in\{1,2\}\)\newline \SnSmRef{Prop.}{prop:four-incidence-exclusions}\ref{item:incidence-four-pairs}
		& \(\checkmark\)\newline \((1,1)\) only\newline \SnSmRef{Prop.}{prop:equal-angle-g346-multiplicity-reduction}\newline \(\longrightarrow\) \SnSmRef{Prop.}{prop:rigidity-C0}\newline \(M_{6,t}^{\mathbb O}\) \\
		\hline
	\end{tabularx}
	
	\medskip
	\noindent
	\begin{minipage}{\textwidth}
		\footnotesize Here \(n,m\geq2\), both spheres have unit radius, and \(|C|<1\).
		The slice families have common ordered multiplicities, and \(C=0\) if and only if \(g_1=g_2\) (\SnSmRef{Prop.}{prop-SnSm-class-step1-moreover}).
		The symbols \(\checkmark\), \(\times\), and \(\leftrightarrow\) indicate classified cases, excluded cases, and factor interchange, respectively.
		The displayed pairs are slice multiplicities, with \(\mu=m_1=m_2\).
		Excluded diagonal cases are listed in \Cref{tab:SnSm-multiplicity-cases}.
	\end{minipage}
	\endgroup
\end{table}
\FloatBarrier

\section{The case \texorpdfstring{\(C=0\)}{C=0}: quadratic models and multiplicity restrictions}
\label{sec:classification-C=0}

Throughout this section, let \(\Sigma\subset\mathbb S^n\times\mathbb S^m\) be globally isoparametric, with \(n,m\geq2\) and \(C=0\).
By \Cref{prop-SnSm-class-step1-moreover}, \(n=m\).
The two slice families have a common number \(g:=g_1=g_2\) of distinct principal curvatures and a common ordered multiplicity pair \((m_1,m_2)\).
The case \(g=1\) is settled by \Cref{prop:g1-classification}.

We first determine the principal curvatures of \(\Sigma\) and then show that the \(g=2\) case consists of the Clifford-type and double Hopf-type families.
For \(g=3,4,6\), obstructions from bundles and characteristic classes leave three possible cases for the slice multiplicities in \(\mathbb S^7\times\mathbb S^7\).
These cases are realized by the octonion-type construction in \Cref{ex:octonion-type}; their rigidity is proved in \Cref{sec:rigidity-C=0}.

\subsection{Principal curvatures}

\begin{lemma}\label[lemma]{lem:SnSn-CPC-Twin}
	\predisplaypenalty=0
	Let \(\Sigma\) be a globally isoparametric hypersurface in \(\mathbb S^n\times\mathbb S^n\), with \(n\geq2\) and \(C=0\).
	The two slice families have the same number \(g\in\{1,2,3,4,6\}\) of distinct principal curvatures.
	Then \(\ker A=\mathbb RV\), and the remaining principal curvatures are the \(2g\) distinct constants
	\begin{equation}\label{paired}
		\lambda_i=\frac1{\sqrt2}\cot\frac{\theta_i}{2},
		\qquad
		\widetilde\lambda_i
		=\frac1{\sqrt2}\cot\left(\frac{\theta_i}{2}+\frac{\pi}{2}\right)
		=-\frac1{2\lambda_i},
	\end{equation}
	where \(\theta_i=\theta_1+(i-1)\pi/g\), \(0<\theta_1<\pi/g\), and \(1\leq i\leq g\).
	The two curvatures in each pair \((\lambda_i,\widetilde\lambda_i)\) occur with equal multiplicities.
	In particular, \(\Sigma\) has \(2g+1\) distinct principal curvatures.
\end{lemma}

\begin{proof}
	Since \(C=0\), we have \(C_1=C_2=1/\sqrt2\), and \(V=PN\) is unit.
	By \Cref{prop-AXiXj-AYiYj}, \(AV=0\), so \(V^\perp\) is \(A\)-invariant.
	By \Cref{prop:slices-space-forms,prop-SnSm-class-step1-moreover}, the slices have common focal angles \(\theta_i\), measured along \(\sqrt2N^h\) and \(\sqrt2N^v\).
	By spherical isoparametric theory, these angles are constant, with \(g\in\{1,2,3,4,6\}\) and the stated spacing.
	The comparisons of the normal maps in \eqref{equ:general-bi-CM-partial-full-flow} and \eqref{equ:partial-slice-kernels} preserve the focal multiplicities.
	Hence the focal times of \(f_t\) are \(t=(\theta_i+k\pi)/\sqrt2\), \(k\in\mathbb Z\), with the corresponding slice multiplicities.
	
	For \(Z\in T_p\Sigma\) orthogonal to \(V\), we have \(Z\perp N,PN\).
	The product curvature formula gives \(\overline R(Z,N)N=Z/2\) and \(\overline R(V,N)N=0\).
	In parallel frames, the Jacobi equation gives \(B_p(t)V=V\) and
	\[
	B_p(t)Z
	=\left(\cos\frac{t}{\sqrt2}
	-\sqrt2\lambda\sin\frac{t}{\sqrt2}\right)Z,
	\qquad A_pZ=\lambda Z,\quad Z\perp V.
	\]
	For a fixed \(\lambda\), consecutive zeros of the scalar factor differ by \(\sqrt2\,\pi\).
	The eigenvalues of \(A_p|_{V^\perp}\) and their multiplicities are therefore determined by the common focal data.
	At \(t=(\theta_i+k\pi)/\sqrt2\), setting the scalar factor equal to zero gives \(\lambda=\frac1{\sqrt2}\cot((\theta_i+k\pi)/2)\).
	For even and odd \(k\), we obtain \(\lambda_i\) and \(\widetilde\lambda_i\) in \eqref{paired}, respectively.
	Each has the focal multiplicity corresponding to \(\theta_i\).
	Since \(0<\theta_1<\cdots<\theta_g<\pi\), the \(\lambda_i\) are distinct and positive, whereas the \(\widetilde\lambda_i\) are distinct and negative.
	Thus all principal curvatures and their multiplicities are constant, and \(\ker A=\mathbb RV\).
\end{proof}

\subsection{Classification for \texorpdfstring{\(g=2\)}{g=2}}

Fix the orthogonal splitting \(\mathbb R^{2n+2}=\mathbb R_x^{n+1}\oplus\mathbb R_y^{n+1}\), so that \(\mathbb S^n\times\mathbb S^n\subset\mathbb S^{2n+1}(\sqrt2)\).
When \(g_1=g_2=2\), the common biquadratic polynomial admits two quartic Cartan--M\"unzner extensions to this Euclidean space.
We first give a characteristic-class obstruction for the exceptional homogeneous family.

\begin{lemma}\label{lem:decomposable-focal-w4}
	The manifold of unit decomposable two-vectors
	\[
	M_{\mathrm{dec}}=\{Z\in\mathbb S^{19}\subset\Lambda^2\mathbb C^5\mid Z\wedge Z=0\}
	\cong\frac{\operatorname{U}(5)}{\operatorname{SU}(2)\times\operatorname{U}(3)}
	\]
	satisfies
	\begin{equation}\label{eq:decomposable-focal-w4}
		w_4(TM_{\mathrm{dec}})\neq0.
	\end{equation}
\end{lemma}

\begin{proof}
	Let \(\mathcal S\) and \(\mathcal Q\) be the tautological and quotient bundles on \(G=\operatorname{Gr}_2(\mathbb C^5)\), and put \(h=c_1(\mathcal S^*)\).
	The projection \(p:M_{\mathrm{dec}}\to G\) is the unit circle bundle of \(\det\mathcal S\), with Euler class \(-h\).
	Since \(TG=\mathcal S^*\otimes\mathcal Q\) and \(c(\mathcal S)c(\mathcal Q)=1\), the splitting principle gives
	\[
	c_2(TG)=11h^2+c_2(\mathcal S).
	\]
	The identity \(w_{2j}(E_{\mathbb R})=c_j(E)\bmod2\) gives \(w_4(TG)=h^2+c_2(\mathcal S)\); see \cite{Milnor-Stasheff-1974}.
	The mod-\(2\) Gysin sequence contains
	\[
	H^2(G;\mathbb Z_2)\overset{\smile h}{\longrightarrow}
	H^4(G;\mathbb Z_2)\overset{p^*}{\longrightarrow}
	H^4(M_{\mathrm{dec}};\mathbb Z_2).
	\]
	Bases for the first two groups are \(h\) and \(h^2,c_2(\mathcal S)\), respectively.
	Thus \(p^*h^2=0\), whereas \(p^*c_2(\mathcal S)\neq0\).
	A connection gives \(TM_{\mathrm{dec}}\cong p^*TG\oplus\underline{\mathbb R}\), and hence
	\(w_4(TM_{\mathrm{dec}})=p^*c_2(\mathcal S)\neq0\).
\end{proof}

\begin{proposition}\label[proposition]{prop-SnSm-class-g=2}
	In the setting of \Cref{lem:SnSn-CPC-Twin}, assume \(g=2\).
	Let \(u\) be the normalized function in \Cref{lem:general-bi-CM}.
	The parallel family of \(\Sigma\) comes from an OT--FKM family in \(\mathbb S^{2n+1}(\sqrt2)\).
	After an ambient isometry and, if necessary, replacement of \(u\) by \(-u\), exactly one of the following holds.
	\begin{enumerate}[label=\textup{(\roman*)}]
		\item For some \(2\leq p\leq n-1\), there are skew-symmetric orthogonal endomorphisms \(E_1,\ldots,E_{p-1}\) satisfying \(E_\alpha E_\beta+E_\beta E_\alpha=-2\delta_{\alpha\beta}I\), such that
		\begin{equation}\label{equ:SnSn-g2-normal-form}
			u(x,y)=2f(x,y)-1,
			\qquad
			f(x,y)=\langle x,y\rangle^2+\sum_{\alpha=1}^{p-1}\langle E_\alpha x,y\rangle^2.
		\end{equation}
		The common slice multiplicities are \(p-1\) and \(n-p\).
		\item One has \(n=15\) and
		\begin{equation}\label{equ:SnSn-g2-double-Hopf}
			u(x,y)=\langle\eta_{\mathbb O}(x),\eta_{\mathbb O}(y)\rangle.
		\end{equation}
		The common slice multiplicities are \((7,7)\).
	\end{enumerate}
	The regular levels of both forms are connected.
	Thus \(\Sigma\) is congruent to a Clifford-type model \(M_t^{\mathrm{Cl}}\) or a double Hopf-type model \(M_t^{\mathrm{DHopf}}\), respectively; see \Cref{thm-class-isop-SnSm-SnHm}\ref{item:class-Clifford-type} and \ref{item:class-double-Hopf-type}.
\end{proposition}

\begin{proof}
	We begin by constructing the two quartic extensions and comparing their multiplicities.
	By the spherical classification, both can fail to be of OT--FKM type only in one homogeneous case, which the preceding lemma excludes.
	The positions of the two coordinate subspaces in the focal cones of an OT--FKM extension then give the two normal forms.
	We conclude by proving that the regular levels are connected and that the two families are not congruent.
	
	\medskip
	\noindent
	\emph{Step 1. Two quartic extensions.}
	Let \(\mathscr P\) be the biquadratic polynomial defining \(u\) in \Cref{lem:general-bi-CM}.
	\Cref{lem:quadratic-side} gives a homogeneous quadratic map \(R:\mathbb R^{n+1}\to\operatorname{Sym}(\mathbb R^{n+1})\) with
	\[
	\mathscr P(x,y)=\langle R(y)x,x\rangle,
	\qquad
	R(y)^2=\lVert y\rVert^4I.
	\]
	For unit \(y\), set \(E_\pm(y)=\ker(R(y)\mp I)\) and \(p_\pm=\operatorname{rank}E_\pm\).
	These ranks are constant and satisfy \(p_++p_-=n+1\).
	Since the slice multiplicities are positive, \(p_+,p_-\geq2\).
	
	Set \(a=\lVert x\rVert^2\), \(b=\lVert y\rVert^2\), \(\rho=a+b\), and \(\sigma=a-b\).
	From the partial Cartan--M\"unzner equations and Euler's identities, we obtain
	\begin{equation}\label{equ:SnSn-g2-partial-CM}
		\begin{aligned}
			\lVert\nabla_x\mathscr P\rVert^2&=4ab^2,
			&\lVert\nabla_y\mathscr P\rVert^2&=4a^2b,\\
			\Delta_x\mathscr P&=2(p_+-p_-)b,
			&\Delta_y\mathscr P&=2(p_+-p_-)a,\\
			\langle\nabla_x\mathscr P,x\rangle&=2\mathscr P,
			&\langle\nabla_y\mathscr P,y\rangle&=2\mathscr P.
		\end{aligned}
	\end{equation}
	The gradient identities follow from \Cref{lem:general-bi-CM}, while \(\Delta_x\mathscr P=2\operatorname{tr}R(y)=2(p_+-p_-)b\).
	Since the focal labels are synchronized, the vertical Laplacian has the same coefficient.
	
	We must retain both signs of \(\mathscr P\), as they may give different spherical multiplicities.
	Define
	\begin{equation}\label{equ:SnSn-g2-two-quartics}
		\begin{aligned}
			Q_\pm(x,y)&=\frac12\bigl(ab\pm\mathscr P(x,y)\bigr),\\
			\Phi_\pm(x,y)&=\rho^2-2\bigl(\sigma^2+4Q_\pm(x,y)\bigr)
			=-\sigma^2\mp4\mathscr P(x,y).
		\end{aligned}
	\end{equation}
	For \(y\neq0\), the operator \(\frac12(bI\pm R(y))\) is \(b\) times the orthogonal projection onto \(E_\pm(y/\lVert y\rVert)\).
	Thus \(Q_\pm\geq0\), and continuity gives the same conclusion at \(y=0\).
	
	Write \(\Phi_\varepsilon=-\sigma^2-4\varepsilon\mathscr P\), where \(\varepsilon=\pm1\).
	Then
	\[
	\nabla_x\Phi_\varepsilon=-4(\sigma x+\varepsilon\nabla_x\mathscr P),
	\qquad
	\nabla_y\Phi_\varepsilon=4(\sigma y-\varepsilon\nabla_y\mathscr P).
	\]
	By \eqref{equ:SnSn-g2-partial-CM}, the mixed terms cancel, and we obtain
	\[
	\begin{aligned}
		\lVert\nabla\Phi_\varepsilon\rVert^2
		&=16(\sigma^2\rho+4ab\rho)
		+32\varepsilon\sigma
		\bigl(\langle\nabla_x\mathscr P,x\rangle-\langle\nabla_y\mathscr P,y\rangle\bigr)\\
		&=16\rho(\sigma^2+4ab)=16\rho^3.
	\end{aligned}
	\]
	Since \(\Delta\sigma^2=8\rho\) and \(\Delta\mathscr P=2(p_+-p_-)\rho\), we also have
	\[
	\Delta\Phi_+=8(p_--p_+-1)\rho,
	\qquad
	\Delta\Phi_-=8(p_+-p_--1)\rho.
	\]
	Since \(p_+,p_-\geq2\), these equations give quartic Cartan--M\"unzner polynomials \(\Phi_+\) and \(\Phi_-\); see \cite[Definition~1.1 and Remark~1.2]{Tkachev-2014}.
	Their ordered multiplicities are \((p_+,p_--1)\) and \((p_-,p_+-1)\), respectively.
	On the product, \eqref{equ:SnSn-g2-two-quartics} becomes
	\begin{equation}\label{equ:SnSn-g2-quartic-restrictions}
		\Phi_+=-4u,\qquad \Phi_-=4u.
	\end{equation}
	Hence the two extensions induce the given parallel family, with opposite focal labels.
	
	\medskip
	\noindent
	\emph{Step 2. Existence of an OT--FKM extension.}
	In the spherical \(g=4\) classification, there are only two families which are not of OT--FKM type.
	They are homogeneous, with multiplicity pairs \((2,2)\) and \((4,5)\), up to interchanging the entries; see \cite{Cecil-Chi-Jensen-2007,Immervoll-2008,Chi-2011,Chi-2013,Chi-2020-JDG}.
	If one extension has multiplicities \((2,2)\), the other has ordered multiplicities \((3,1)\).
	If one has ordered multiplicities \((4,5)\), the other has \((6,3)\).
	If one has \((5,4)\), then \(p_+=p_-=5\), and the other also has \((5,4)\).
	Consequently, both extensions can fail to be of OT--FKM type only when \(n=9\) and \(p_+=p_-=5\).
	In that case, both have ordered multiplicities \((5,4)\).
	
	For this case, \eqref{equ:SnSn-g2-two-quartics} identifies the positive focal submanifold with
	\[
	D:=\Phi_+^{-1}(4)\cap\mathbb S^{19}(\sqrt2)
	=\{(x,y)\in\mathbb S^9\times\mathbb S^9\mid x\in E_-(y)\}.
	\]
	Indeed, \(\rho=2\) and \(Q_+\geq0\) force \(\sigma=Q_+=0\).
	On the product, \(Q_+=0\) is equivalent to \(x\in E_-(y)\).
	Thus \(D=S(E_-)\) is the sphere bundle of a rank-five vector bundle over \(\mathbb S^9\).
	Writing \(\pi\) for its projection, we have the stable tangent-bundle identity
	\[
	TD\oplus\underline{\mathbb R}
	\cong\pi^*(T\mathbb S^9\oplus E_-).
	\]
	Since \(H^j(\mathbb S^9;\mathbb Z_2)=0\) for \(1\leq j\leq4\), we obtain \(w_4(TD)=0\).
	For the exceptional family with ordered multiplicities \((5,4)\), this focal submanifold is congruent to \(\sqrt2 M_{\mathrm{dec}}\); see \cite{Takagi-Takahashi-1972,Solomon-1992}.
	This contradicts \eqref{eq:decomposable-focal-w4}.
	At least one of \(\Phi_+\) and \(\Phi_-\) is therefore of OT--FKM type.
	
	\medskip
	\noindent
	\emph{Step 3. The Clifford-type restrictions.}
	Choose an OT--FKM extension \(\Psi\) among \(\Phi_+,\Phi_-\).
	Pulling back by an orthogonal congruence, we can write
	\begin{equation}\label{equ:SnSn-g2-FKM-polynomial}
		\Psi=\delta F,\qquad
		F(Z)=\lVert Z\rVert^4-2\sum_{\alpha=0}^{\mu}\langle P_\alpha Z,Z\rangle^2,
		\qquad \delta\in\{1,-1\},
	\end{equation}
	where \(P_0,\ldots,P_\mu\) form a symmetric Clifford system.
	Its multiplicities are \((\mu,n-\mu)\).
	Set \(L_+=\mathbb R^{n+1}\oplus\{0\}\) and \(L_-=\{0\}\oplus\mathbb R^{n+1}\).
	Equation \eqref{equ:SnSn-g2-two-quartics} gives
	\(F|_{L_\pm}=-\delta\lVert Z\rVert^4\).
	We now determine how these subspaces lie in the corresponding focal cone.
	
	If \(\delta=-1\), every Clifford quadratic form vanishes on both \(L_+\) and \(L_-\).
	Polarization gives
	\[
	P_\alpha(x,y)=(A_\alpha y,A_\alpha^{\mathsf T}x),
	\qquad A_\alpha\in\operatorname O(n+1).
	\]
	After a product isometry, we may take \(A_0=I\).
	It follows from the Clifford relations that
	\(A_\alpha^{\mathsf T}=-A_\alpha\) and
	\(A_\alpha A_\beta+A_\beta A_\alpha=-2\delta_{\alpha\beta}I\) for \(\alpha,\beta\geq1\).
	Setting \(p=\mu+1\) and \(E_\alpha=A_\alpha\), we obtain on the product
	\begin{equation}\label{equ:SnSn-g2-FKM-restriction}
		F|_{\mathbb S^n\times\mathbb S^n}=4-8f.
	\end{equation}
	
	Now suppose that \(\delta=1\) and \(2\mu\leq n\).
	The unit spheres of \(L_+\) and \(L_-\) lie in the negative focal submanifold \(F^{-1}(-1)\cap\mathbb S^{2n+1}\).
	For \(L=L_\pm\), the sphere \(\mathbb S(L)\) is totally geodesic in the ambient sphere.
	Its tangent space is therefore totally isotropic for every focal shape operator \(S_\xi\).
	For unit \(\xi\), the eigenvalues of \(S_\xi\) are \(1,-1,0\), with multiplicities \(\mu,\mu,n-\mu\).
	A totally isotropic subspace has dimension at most \(n\).
	In the equality case, the subspace must contain \(\ker S_\xi\), since the quotient by this kernel has maximal isotropic dimension \(\mu\).
	Since \(\dim\mathbb S(L)=n\), it follows that \(\ker S_\xi\subset T_z\mathbb S(L)\) for every \(z\in\mathbb S(L)\) and \(\xi\neq0\).
	
	By \cite[Theorem~4.6]{Ferus-Karcher-Munzner-1981}, the Clifford element \(P_z\) fixing \(z\) satisfies
	\[
	E_+(P_z)=\mathbb Rz+\operatorname{span}_{\xi\neq0}\ker S_\xi.
	\]
	This space is contained in \(L\). Since both have dimension \(n+1\), we have \(L=E_+(P_z)\).
	Thus \(L_+,L_-\) are the two eigenspaces of a single Clifford element.
	Choose it as \(P_0\); the remaining generators are then off-diagonal.
	Taking \(A_1=I\) and \(E_\alpha=A_{\alpha+1}\), now with \(p=\mu\), again gives \eqref{equ:SnSn-g2-FKM-restriction}.
	
	It remains to consider \(\delta=1\) and \(2\mu>n\), for which we use the Clifford dimension restrictions.
	The inequalities \(\mu+2\leq n+1\leq2\mu\) and the Clifford dimension table leave only
	\[
	(\mu,n-\mu)=(2,1),(4,3),(5,2),(6,1),(8,7),(9,6).
	\]
	By \cite[Section~6.5]{Ferus-Karcher-Munzner-1981}, the presentations \((2,1),(5,2),(6,1)\), and indefinite \((4,3)\) admit congruent presentations with the multiplicities interchanged.
	In each new presentation, \(\Psi=-F\), and the argument for \(\delta=-1\) applies.
For the \((9,6)\) presentation, the other quartic has ordered multiplicities \((7,8)\), by the multiplicity formulas for \(\Phi_+\) and \(\Phi_-\).
	The spherical classification gives a \((7,8)\) presentation with \(\delta=1\), or an \((8,7)\) presentation with \(\delta=-1\).
	Both cases have already been treated.
	
	For the definite \((4,3)\) presentation, we use the quaternionic model.
	Write \(Z\in\mathbb R^{16}\) as a quaternionic \(2\times2\) matrix with columns \(v_1,v_2\in\mathbb H^2\).
	The standard Clifford representation gives
	\[
	F(Z)=-\lVert Z\rVert^4
	+8\bigl(\lVert v_1\rVert^2\lVert v_2\rVert^2
	-|\langle v_1,v_2\rangle_{\mathbb H}|^2\bigr);
	\]
	see \cite[Sections~3.5 and~6.1]{Ferus-Karcher-Munzner-1981}.
	The term in parentheses equals the product of the squared singular values. Hence the negative focal cone consists of matrices of quaternionic rank at most one.
	The polynomial is invariant under left and right multiplication by \(\operatorname{Sp}(2)\) and under \(Z\mapsto Z^*\).
	
	Every real eight-dimensional linear subspace \(L\) of this cone has a fixed quaternionic image line or kernel line.
	To see this, take a nonzero member to \(\operatorname{diag}(1,0)\) by invertible quaternionic row and column operations.
	For \(Z=(z_{ij})\in L\), the rank condition on \(Z+t\operatorname{diag}(1,0)\) gives
	\[
	z_{22}=z_{21}(z_{11}+t)^{-1}z_{12}
	\]
	for all sufficiently large real \(t\).
	Letting \(t\to\infty\) gives \(z_{22}=0\), and the division property of \(\mathbb H\) then gives \(z_{21}=0\) or \(z_{12}=0\).
	It follows that \(L\) is the union of the two linear subspaces defined by these conditions.
	Since a real vector space is not the union of two proper linear subspaces, one of these conditions holds throughout \(L\).
	Since it has dimension eight, \(L\) is the full subspace with the indicated image or kernel line.
	Its orthogonal complement corresponds to the orthogonal quaternionic line.
	The symmetries of \(F\) therefore take \(L_+,L_-\) to the two column subspaces.
	On their product of unit spheres,
	\(F=4-8|\langle x,y\rangle_{\mathbb H}|^2\).
	This is \eqref{equ:SnSn-g2-FKM-restriction} with \(p=4\).
	
	In each case, \eqref{equ:SnSn-g2-quartic-restrictions} and \eqref{equ:SnSn-g2-FKM-polynomial} give \eqref{equ:SnSn-g2-normal-form}, up to sign.
	This leaves only \(\delta=1\) with multiplicities \((8,7)\).
	
	\medskip
	\noindent
	\emph{Step 4. The remaining \((8,7)\) presentations.}
	Here \(n+1=16\).
	The two presentations have the form
	\[
	P_i=\operatorname{diag}(C_i,\varepsilon C_i),\qquad
	0\leq i\leq8,\qquad \varepsilon\in\{1,-1\},
	\]
	where \(C_0,\ldots,C_8\) are the standard octonionic Clifford generators on \(\mathbb R^{16}\); see \cite[Section~3.5]{Ferus-Karcher-Munzner-1981}.
	In the coordinates \(Z=(X,Y)\), the images of \(L_+,L_-\) remain orthogonal complementary sixteen-dimensional subspaces of the negative focal cone.
	Put
	\[
	q(X)=(\langle C_iX,X\rangle)_{i=0}^8.
	\]
	Then \(q|_{\mathbb S^{15}}=\eta_{\mathbb O}\), \(\lVert q(X)\rVert^2=\lVert X\rVert^4\), and
	\[
	F(X,Y)=-(\lVert X\rVert^2-\lVert Y\rVert^2)^2
	-4\varepsilon\langle q(X),q(Y)\rangle.
	\]
	For \(X\neq0\), write \(h(X)=q(X)/\lVert X\rVert^2\).
	For \(c\in\mathbb S^8\), put \(C_c=\sum_{i=0}^8c_iC_i\).
	From the Clifford relations, we obtain
	\[
	h(X)=c\quad\Longleftrightarrow\quad C_cX=X.
	\]
	Indeed, \(\lVert h(X)\rVert=1\), and equality in
	\(\langle C_cX,X\rangle\leq\lVert X\rVert^2\) characterizes \(E_+(C_c)\).
	For nonzero \(X,Y\), the negative focal condition is thus \(h(Y)=\varepsilon h(X)\).
	
	To classify \(L=L_\pm\), we consider the rank of the first projection.
	If \(\pi_1|_L=0\), then \(L\) is the second coordinate subspace.
	If \(\pi_1|_L\) is injective, dimension gives
	\[
	L=\{(X,TX)\mid X\in\mathbb R^{16}\}
	\]
	for a linear map \(T\).
	The focal condition gives \(T(E_\pm(C_c))\subset E_{\pm\varepsilon}(C_c)\), hence \(C_iT=\varepsilon TC_i\).
	The generators \(C_0,\ldots,C_7\) generate the algebra \(\operatorname{Mat}_{16}(\mathbb R)\)~\cite[Corollary~15.21 and Table~15.27]{Porteous-1995}.
	Thus \(T=\lambda I\) if \(\varepsilon=1\).
	If \(\varepsilon=-1\), the identity \(C_0\cdots C_8=\pm I\) gives \(T=-T\), so \(T=0\).
	
	Suppose next that \(\pi_1|_L\) has nonzero image and nonzero kernel.
	Choose \((0,v)\in L\), \(v\neq0\), and put \(c=h(v)\).
	Apply the focal condition to \((X,Y+sv)\). On letting \(s\to\infty\), we obtain \(h(X)=\varepsilon c\) whenever \(X\neq0\).
	Fixing one such \(X\) and varying \(v\) also gives
	\[
	\operatorname{im}(\pi_1|_L)\subset E_\varepsilon(C_c),
	\qquad
	\ker(\pi_1|_L)\subset\{0\}\oplus E_+(C_c).
	\]
	Both eigenspaces have dimension eight. The rank--nullity formula therefore gives equality in both inclusions.
	For \(X\neq0\), the focal condition also implies that \(Y\) belongs to \(E_+(C_c)\).
	Hence
	\[
	L=E_\varepsilon(C_c)\oplus E_+(C_c).
	\]
	This is an eigenspace of \(\operatorname{diag}(C_c,\varepsilon C_c)\), with orthogonal complement the opposite eigenspace.
	Adapting the Clifford system to this decomposition gives the Clifford form with \(p=8\), by the off-diagonal calculation in Step 3.
	
	The decompositions still to be considered are the coordinate subspaces or, when \(\varepsilon=1\), a scalar graph and its orthogonal complement.
	An orthogonal rotation of the two copies takes the scalar graph to a coordinate subspace, preserving \(q(X)+q(Y)\) and hence \(F\).
	On the product of the coordinate unit spheres,
	\[
	F=-4\varepsilon\langle\eta_{\mathbb O}(x),\eta_{\mathbb O}(y)\rangle.
	\]
	Equation \eqref{equ:SnSn-g2-quartic-restrictions} gives \eqref{equ:SnSn-g2-double-Hopf}, up to sign.
	Thus both presentations give the double Hopf form.
	
	\medskip
	\noindent
	\emph{Step 5. Connectedness and noncongruence.}
	For the Clifford form, fix a unit \(y\).
	The vectors \(y,E_1^{\mathsf T}y,\ldots,E_{p-1}^{\mathsf T}y\) are orthonormal, and \(f(\,\cdot\,,y)\) is squared projection onto their span.
	The slice multiplicities \(p-1,n-p\) are positive, so \(2\leq p\leq n-1\).
	The same projection description applies in the other variable, giving
	\[
	\lVert\nabla f\rVert^2=8f(1-f),
	\qquad
	\Delta f=4p-4(n+1)f.
	\]
	Thus \(f\) is globally isoparametric.
	For \(0<t<1\), projection of \(f^{-1}(t)\) onto the second sphere is a sphere-product bundle with fiber \(\mathbb S^{p-1}\times\mathbb S^{n-p}\).
	The two sphere factors lie in the indicated \(p\)-plane and its orthogonal complement.
	Since the base and fiber are connected, \(f^{-1}(t)=M_t^{\mathrm{Cl}}\) is connected.
	
	For the double Hopf form, fix a unit \(y\).
	The matrix \(C_{\eta_{\mathbb O}(y)}\) is a trace-free symmetric involution with two eight-dimensional eigenspaces.
	Its spherical quadratic form satisfies
		\(\lVert\nabla^h u\rVert^2=4(1-u^2)\) and \(\Delta_h u=-32u\).
	The same identities hold in the other variable.
	Hence
	\begin{equation}\label{equ:SnSn-g2-normalized-equations}
		\lVert\nabla u\rVert^2=8(1-u^2),\qquad \Delta u=-64u.
	\end{equation}
	Every regular level is globally isoparametric, with \(C=0\) and slice multiplicities \((7,7)\).
	It is an \(\mathbb S^7\times\mathbb S^7\)-bundle over
	\[
	\{(z,w)\in\mathbb S^8\times\mathbb S^8\mid\langle z,w\rangle=t\}.
	\]
	The base and fiber are connected, so the level is connected.
	
	Finally, we show that the double Hopf levels are not congruent to Clifford-type levels.
	The Clifford form with \(n=15\) and \(p=8\) is the only one with the same slice multiplicities.
	One of its quartic extensions is the negative of a \((7,8)\) OT--FKM polynomial.
	For the double Hopf form, the two extensions are the two \((8,7)\) families.
	
	We first prove that a congruence between individual levels identifies their normalized functions up to sign.
	For the Clifford form, substituting \(n=15\), \(p=8\), and \(u=2f-1\) gives the same equations \eqref{equ:SnSn-g2-normalized-equations}.
	With \(N=\nabla u/\lVert\nabla u\rVert\), a regular level has
	\[
	\operatorname{tr}A=\frac{14\sqrt2\,u}{\sqrt{1-u^2}}.
	\]
	Let \(T\) carry the level \(u_1=t_1\) to \(u_2=t_2\), with gradient normals \(N_i\).
		Connectedness gives \(T_*N_1=\varepsilon N_2\) for a constant sign \(\varepsilon\).
		The mean curvature formula and strict monotonicity of \(t/\sqrt{1-t^2}\) give \(t_1=\varepsilon t_2\).
		Along the same oriented normal geodesics, \(u_1\) and \(\varepsilon(u_2\circ T)\) solve \(v'=\sqrt{8(1-v^2)}\) with the same initial value.
		They therefore agree on a common tube.
	Ambient isometries act orthogonally on the factors, up to interchange.
	Independent positive rescalings of the two factors of the tube give an open set in \(\mathbb R^{16}\oplus\mathbb R^{16}\).
	By bihomogeneity, the identity holds on this open set; polynomial uniqueness then extends it globally.
	Hence any such congruence identifies the normalized functions up to sign.
	
	These ambient isometries also preserve \(\sigma^2\).
	By bihomogeneity and \eqref{equ:SnSn-g2-two-quartics}, any such congruence would therefore identify the unordered pairs of quartic extensions.
	This is impossible by \cite[Theorem~6.6(iii)]{Ferus-Karcher-Munzner-1981}.
	The two normal forms are distinct and exhaust the possibilities for \(\Sigma\).
\end{proof}

\subsection{A bundle obstruction to the slice multiplicities}

We next use a bundle obstruction to exclude three sets of common slice data.

\begin{proposition}\label[proposition]{prop:equal-angle-model-bundle-obstruction}
	In the setting of \Cref{lem:SnSn-CPC-Twin}, the common slice data satisfy
	\[
	(g,m_1,m_2,n)\notin\{(3,1,1,4),\ (4,2,2,9),\ (6,2,2,13)\}.
	\]
\end{proposition}

\begin{proof}
	Let \(G^0\) be the identity component of the orthogonal stabilizer of a normalized vertical slice polynomial.
	For the three models, these groups are \(\operatorname{SO}(3)\), \(\operatorname{SO}(5)\), and \(G_2\), respectively.
	These identifications follow from the maximality of the isotropy representations of the corresponding irreducible rank-two symmetric spaces \cite[Section~3.1]{Dominguez-Vazquez-2016}.
	By \Cref{prop:orbit-bundle-principle}, the vertical family defines a principal \(G^0\)-bundle \(\mathcal P\to\mathbb S^n\).
	Its associated ambient bundle is trivial:
	\[
	\mathcal P\times_{G^0}\mathbb R^{n+1}\cong\mathbb S^n\times\mathbb R^{n+1}.
	\]
	
	\emph{\(g=3,\ (m_1,m_2)=(1,1)\).}
	Here \(n=4\), and the normalized Cartan cubic is the determinant on \(\operatorname{Sym}_0^2(\mathbb R^3)\).
	Set \(E=\mathcal P\times_{\operatorname{SO}(3)}\mathbb R^3\).
	The ambient-bundle identity becomes
	\begin{equation}\label{equ:equal-angle-g3-m1-sym-square}
		\operatorname{Sym}_0^2(E)\cong\varepsilon^5.
	\end{equation}
	Under the splitting principle, \(E_{\mathbb C}\) has weights \(0,\pm x\), while \(\operatorname{Sym}_0^2(E)_{\mathbb C}\) has weights \(0,\pm x,\pm2x\).
	Hence \(p_1(\operatorname{Sym}_0^2(E))=5p_1(E)\).
	It follows from \eqref{equ:equal-angle-g3-m1-sym-square} and the torsion-freeness of \(H^4(\mathbb S^4;\mathbb Z)\) that \(p_1(E)=0\).
	
	Let \(j\in\pi_3(\operatorname{SO}(3))\cong\mathbb Z\) be the clutching class of \(E\).
	Since \(H^2(\mathbb S^4;\mathbb Z_2)=0\), \(\mathcal P\) lifts through the covering \(\operatorname{SU}(2)\to\operatorname{SO}(3)\), which induces an isomorphism on \(\pi_3\).
	The associated complex rank-two bundle \(V\) has \(c_1(V)=0\) and \(c_2(V)=ju\), for a suitable generator \(u\) of \(H^4(\mathbb S^4;\mathbb Z)\).
	Since \(E_{\mathbb C}\cong\operatorname{Sym}^2V\), writing \(\pm z\) for the Chern roots of \(V\) gives
	\[
	c_2(E_{\mathbb C})=-4z^2=4c_2(V),
	\qquad
	p_1(E)=-4ju.
	\]
	Thus \(j=0\), so \(E\) and its oriented frame bundle \(\mathcal P\) are trivial \cite{Milnor-Stasheff-1974}.
	
	\emph{\(g=4,\ (m_1,m_2)=(2,2)\).}
	Here \(n=9\), and the homogeneous quartic is the adjoint model of \(\operatorname{SO}(5)\) on \(\mathfrak{so}(5)\cong\mathbb R^{10}\).
	The clutching class of \(\mathcal P\) lies in \(\pi_8(\operatorname{SO}(5))\), identified with \(\pi_8(\operatorname{Sp}(2))\) by the covering \(\operatorname{Sp}(2)=\operatorname{Spin}(5)\to\operatorname{SO}(5)\).
	The fibration
	\[
	\operatorname{Sp}(2)\longrightarrow\operatorname{Sp}(3)\longrightarrow\mathbb S^{11}
	\]
	gives \(\pi_8(\operatorname{Sp}(2))\cong\pi_8(\operatorname{Sp}(3))\), since \(\pi_8(\mathbb S^{11})=\pi_9(\mathbb S^{11})=0\).
	For \(k\geq3\), the fibrations \(\operatorname{Sp}(k)\to\operatorname{Sp}(k+1)\to\mathbb S^{4k+3}\) identify this group with the stable group \(\pi_8(\operatorname{Sp})\).
	By Bott periodicity, \(\pi_8(\operatorname{Sp})=0\).
	Therefore \(\pi_8(\operatorname{SO}(5))=0\), and \(\mathcal P\) is trivial; see also \cite{Mimura-1967}.
	
	\emph{\(g=6,\ (m_1,m_2)=(2,2)\).}
	The regular slice levels are connected closed isoparametric hypersurfaces in \(\mathbb S^{13}\).
	By \cite[Theorem~1.1]{Qian-Tang-2026} and the homogeneous classification \cite{Takagi-Takahashi-1972}, their normalized sextics are the adjoint \(G_2\) model on \(\mathfrak g_2\cong\mathbb R^{14}\), up to sign and orthogonal congruence.
	The two choices of sign give at most two compact orthogonal orbits.
	Continuity of \(x\mapsto Q_x\) and connectedness of \(\mathbb S^{13}\) imply that all \(Q_x\) lie in one orbit.
	Choose a representative \(\Phi\), whose connected orthogonal stabilizer is \(G_2\).
	The clutching class of \(\mathcal P\) lies in \(\pi_{12}(G_2)=0\) \cite[p.~132]{Mimura-1967}.
		Hence \(\mathcal P\) is trivial.

		In each case, the positive focal submanifold has codimension \(m_1+1\) in \(\mathbb S^n\), namely \(2,3,3\), respectively.
		By the final assertion of \Cref{prop:orbit-bundle-principle}, a focal-normal frame gives orthonormal tangent fields on the base sphere.
		If \(\mathcal P\) were trivial, we would obtain two such fields on \(\mathbb S^4\) and three on each of \(\mathbb S^9\) and \(\mathbb S^{13}\).
		This contradicts Adams' theorem \cite{Adams-1962}, which gives
		\[
		\operatorname{span}(\mathbb S^4)=0,\qquad
		\operatorname{span}(\mathbb S^9)=1,\qquad
		\operatorname{span}(\mathbb S^{13})=1.
		\]
	\end{proof}

\subsection{Multiplicity restrictions for \(g=4\)}

For \(g=4\), we begin by excluding the exceptional homogeneous slice family with multiplicity pair \((4,5)\), up to interchange of the entries.

\begin{proposition}\label[proposition]{prop:g4-exclude-exceptional-45}
	In the setting of \Cref{lem:SnSn-CPC-Twin}, if \(g=4\), then \((m_1,m_2)\) is neither \((4,5)\) nor \((5,4)\).
\end{proposition}

\begin{proof}
	We first determine the stabilizer of the exceptional quartic and then use the mixed Hessian to reduce the model bundle over \(\mathbb RP^{19}\).
	Comparing the two focal-normal bundles gives a characteristic-class identity which contradicts the Wu formula.
	
	Suppose that \((m_1,m_2)=(4,5)\) or \((5,4)\).
	Interchange the common focal labels, if necessary, to arrange \((m_1,m_2)=(4,5)\).
	By \Cref{prop-SnSm-class-step1-moreover}, \(n=2(m_1+m_2)+1=19\).
	Let \(\mathscr P\) be the bihomogeneous polynomial of bidegree \((4,4)\) from \Cref{lem:general-bi-CM}, and put
	\[
	u=\mathscr P|_{\mathbb S^{19}\times\mathbb S^{19}}.
	\]
	Both the horizontal and the vertical focal fibers of \(M_-=u^{-1}(-1)\) have codimension \(6\) in the corresponding spheres.
	
	\medskip
	\noindent
	\emph{Step 1. The stabilizer and normal orientations.}
	Set \(E=\mathbb C^5\) and \(W=\Lambda^2E\), and equip \(W_{\mathbb R}\) with its Euclidean metric and complex orientation.
	The exceptional quartic is
	\[
	F(Z)=\lVert Z\rVert^4-2\lVert Z\wedge Z\rVert^2,\qquad Z\in W.
	\]
	The negative focal submanifold of \(\Phi=-F\) is
	\[
	F_-^\Phi=\{Z\in\mathbb S(W_{\mathbb R})\mid Z\wedge Z=0\}.
	\]
	Its spherical codimension is \(6\), and hence \(\Phi\) has ordered multiplicities \((4,5)\).
	
	Let \(H=\operatorname{Stab}_{\operatorname{SO}(W_{\mathbb R})}(\Phi)\).
	Denote the induced action by \(\rho(A)=\Lambda^2A\), for \(A\in\operatorname U(5)\), and denote by \(\kappa\) complex conjugation on \(W\).
	Both \(\rho(\operatorname U(5))\) and \(\kappa\) preserve \(\Phi\), and \(\det_{\mathbb R}\kappa=(-1)^{10}=1\).
	We claim that
	\[
	H=\rho(\operatorname U(5))\rtimes\langle\kappa\rangle,
	\qquad
	H^0=\rho(\operatorname U(5))\cong\operatorname U(5)/\{\pm I\}.
	\]
	
	At \(z=e_1\wedge e_2\), put \(S=\operatorname{span}_{\mathbb C}\{e_1,e_2\}\) and \(Q=S^\perp\).
	By normalizing \((e_1+q_1)\wedge(e_2+q_2)\) and including the phase direction, we obtain
	\[
	T_zF_-^\Phi=\mathbb R(\mathrm iz)\oplus(S\wedge Q)_{\mathbb R},
	\qquad
	\nu_z^{\mathbb S(W_{\mathbb R})}F_-^\Phi=(\Lambda^2Q)_{\mathbb R}.
	\]
	For \(q_1,q_2,r_1,r_2\in Q\), the spherical second fundamental form satisfies
	\[
	\operatorname{II}_z
	\bigl(q_1\wedge e_2+e_1\wedge q_2,\,
	r_1\wedge e_2+e_1\wedge r_2\bigr)
	=q_1\wedge r_2+r_1\wedge q_2.
	\]
	If the first argument is nonzero, we can choose \(r_1,r_2\) so that the right-hand side is nonzero.
	The phase direction belongs to the kernel of every shape operator. Thus the relative nullity space is exactly \(\mathbb R(\mathrm iz)\).
	
	Since \(\operatorname U(5)\) acts transitively, \(F_-^\Phi\) is connected.
	Every \(T\in H\) preserves its relative nullity line field, so
	\[
	T(\mathrm iz)=\varepsilon(T)\mathrm iTz
	\qquad(z\in F_-^\Phi)
	\]
	where the sign \(\varepsilon(T)\) is independent of \(z\).
	Since decomposable two-vectors span \(W\), we have \(T\mathrm i=\varepsilon(T)\mathrm iT\) on \(W\).
	It follows that each element of \(H\) is complex linear or complex antilinear.
	
	A complex-linear \(T\) preserves the decomposable cone.
	By Westwick's theorem \cite[Theorem]{Westwick-1964}, \(T=c\Lambda^2A\) for some \(A\in\operatorname{GL}(E)\) and \(c\in\mathbb C^*\).
	Orthogonality implies \(|c|^2\Lambda^2(A^*A)=I\).
	Thus the eigenvalues \(\lambda_i>0\) of \(A^*A\) satisfy
	\(\lambda_i\lambda_j=|c|^{-2}\) for \(i\ne j\).
	They are all equal, so \(A=rU\) with \(r>0\), \(U\in\operatorname U(5)\), and \(|cr^2|=1\).
	Choose \(\alpha\in\mathbb S^1\) with \(\alpha^2=cr^2\).
	Then \(T=\Lambda^2(\alpha U)\in\rho(\operatorname U(5))\).
	Moreover, \(\Lambda^2A=I\) for unitary \(A\) forces \(A=\pm I\), so \(\ker\rho=\{\pm I\}\).
	For an antilinear \(T\), composition with \(\kappa\) gives a complex-linear map. This proves the claim and \(H/H^0\cong\mathbb Z_2\).
	
	Each spherical normal space has complex dimension \(3\).
	Elements of \(H^0\) act complex linearly and preserve the induced real orientations, whereas elements of \(H\setminus H^0\) act antilinearly and reverse them.
	We use this orientation distinction to descend the model bundle.
	
	\medskip
	\noindent
	\emph{Step 2. Descent to \(\mathbb RP_y^{19}\).}
	For \(p=(x,y)\in M_-\), write the horizontal and vertical spherical focal-normal spaces as \(\mathcal N_p^{h,-}\) and \(\mathcal N_p^{v,-}\).
	Applying \Cref{cor:general-focal-Hessian} to \(-\mathscr P\), we obtain smooth orthogonal isomorphisms
	\[
	\mathcal T_p^-:\mathcal N_p^{v,-}\longrightarrow\mathcal N_p^{h,-}.
	\]
	These isomorphisms satisfy
	\[
	\operatorname{Hess}_pu\bigl((\xi,0),(0,\eta)\bigr)
	=16\langle\xi,\mathcal T_p^-\eta\rangle
	\qquad
	(\xi\in\mathcal N_p^{h,-},\ \eta\in\mathcal N_p^{v,-}).
	\]
	
	For unit \(y\) and \(x\), respectively, put
	\(P_y=\mathscr P(\,\cdot\,,y)\) and \(Q_x=\mathscr P(x,\,\cdot\,)\).
	By the spherical classification \cite{Chi-2013}, each polynomial is orthogonally congruent to \(\Phi\).
	Choose orientations of the two ambient Euclidean spaces so that reference slices belong to the \(\operatorname{SO}(W_{\mathbb R})\)-orbit of \(\Phi\).
	By connectedness, each coefficient map lies in this orbit, and we obtain
	\[
	q_h:\mathbb S_y^{19}\longrightarrow\mathcal O,
	\qquad
	q_v:\mathbb S_x^{19}\longrightarrow\mathcal O,
	\qquad
	\mathcal O=\operatorname{SO}(W_{\mathbb R})/H.
	\]
	Since \(\mathbb S^{19}\) is simply connected, \(q_h,q_v\) lift through the double covering \(\operatorname{SO}(W_{\mathbb R})/H^0\to\mathcal O\).
	Denote the lifts by \(\widehat q_h,\widehat q_v\) and the nontrivial deck transformation by \(\tau\).
	
	Evenness of \(\mathscr P\) in \(y\) gives \(P_{-y}=P_y\).
	Thus, for a constant \(\delta_h\in\{0,1\}\),
	\[
	\widehat q_h(-y)=\tau^{\delta_h}\widehat q_h(y).
	\]
	Since \(H^0\) preserves the model normal orientations, these lifts orient the focal-normal bundles.
	By \Cref{lem:projection-fibrations-focal}, \(M_-\) fibers over \(\mathbb S^{19}\) with connected fiber \(F_-^\Phi\).
	Hence \(M_-\) is connected, and the orientation sign of \(\mathcal T_p^-\) is constant.
	
	Let \(\iota_y(x,y)=(x,-y)\).
	Naturality of the Hessian gives
	\[
	\mathcal T_{\iota_y p}^-\circ(-I_W)=I_W\circ\mathcal T_p^-.
	\]
	On the vertical normal spaces, \(-I_W=\rho(\mathrm iI_5)\in H^0\) preserves the induced orientations.
	On the horizontal normal spaces, the identity has orientation sign \((-1)^{\delta_h}\), since \(\tau\) reverses their orientations by Step 1.
	Comparison of the orientation signs in this identity gives \(\delta_h=0\).
	
	Thus \(\widehat q_h\) is even and descends to
	\[
	\widetilde q_h:B:=\mathbb RP_y^{19}
	\longrightarrow\operatorname{SO}(W_{\mathbb R})/H^0.
	\]
	Pulling back \(\operatorname{SO}(W_{\mathbb R})\to\operatorname{SO}(W_{\mathbb R})/H^0\) defines a principal \(H^0\)-bundle \(\mathcal P_h\to B\).
	
	\medskip
	\noindent
	\emph{Step 3. Comparison of determinant lines.}
	Let \(\lambda\) be the tautological real line bundle over \(B\).
	Put \(\mu=\lambda\otimes_{\mathbb R}\mathbb C\) and \(t=w_1(\lambda)\).
	The representation \((\det E)^2\) acts trivially on \(\{\pm I\}\), and therefore defines the line bundle
	\[
	\mathcal L=\mathcal P_h\times_{H^0}(\det E)^2.
	\]
	Write \(c_1(\mathcal L)\bmod2=\varepsilon t^2\), where \(\varepsilon\in\mathbb Z_2\).
	We claim that \(\varepsilon=1\).
	
	Taking the quotient \(\widehat M_-=M_-/\langle\iota_y\rangle\) by the free involution \(\iota_y\), we obtain the bundle
	\[
	F_-^\Phi\longrightarrow\widehat M_-\overset{\pi}{\longrightarrow}B.
	\]
	The fiber is simply connected.
	Indeed,
	\[
	F_-^\Phi\cong\operatorname U(5)/
	\bigl(\operatorname{SU}(2)\times\operatorname U(3)\bigr),
	\]
	and the block inclusion induces an isomorphism
	\(\pi_1(\operatorname{SU}(2)\times\operatorname U(3))\to\pi_1(\operatorname U(5))\).
	The five-term exact sequence of the mod-\(2\) Serre spectral sequence thus gives an injection
	\[
	\pi^*:H^2(B;\mathbb Z_2)\longrightarrow H^2(\widehat M_-;\mathbb Z_2).
	\]
	
	The \(H^0\)-reductions equip both rank-six real focal-normal bundles with complex structures.
	The horizontal structure descends since \(\delta_h=0\); the vertical structure descends since \(\iota_y\) acts by \(-I_W\in H^0\).
	Let \(\mathcal E_h,\mathcal E_v\) be the resulting complex rank-three bundles over \(\widehat M_-\).
	The equivariant Hessian maps descend to a real-bundle isomorphism
	\[
	(\mathcal E_v)_{\mathbb R}\cong(\mathcal E_h)_{\mathbb R}.
	\]
	We now compare the determinant lines, retaining the fact that this isomorphism need not be complex linear.
	
	Locally lift the horizontal model bundle to \(\operatorname U(5)\).
	Let \(S\subset E\) be the two-plane represented by a decomposable focal vector, and put \(Q=E/S\), \(D=\Lambda^2S\).
	Since the horizontal vector \(x\) is not projectivized, it gives a nowhere-zero section of \(D\).
	Thus \(D\) is trivial.
	Since the normal representation is \(\Lambda^2Q\), we obtain
	\[
	\det\mathcal E_h
	\cong\det(\Lambda^2Q)
	\cong(\det Q)^2
	\cong(\det E)^2
	\cong\pi^*\mathcal L.
	\]
	The even-degree representations descend through \(\{\pm I\}\), so this argument does not require a global \(\operatorname U(5)\)-lift.
	
	For the vertical bundle, \(y\) is projectivized, so \(D\cong\pi^*\mu\).
	The projective normal representation is \(D^*\otimes\Lambda^2Q\).
	The determinant-square line \(\mathcal L_v\) of the vertical reduction over \(\mathbb S_x^{19}\) is trivial, since \(H^2(\mathbb S^{19};\mathbb Z)=0\).
	Using \(\det Q=(\det E)\otimes D^{-1}\), we obtain
	\[
	\det\mathcal E_v
	\cong D^{-3}\otimes\det(\Lambda^2Q)
	\cong D^{-5}
	\cong\pi^*\mu^{-5}.
	\]
	
	For a complex bundle, the class \(w_2\) of its underlying real bundle is the mod-\(2\) reduction of \(c_1\).
	Since \(\mu_{\mathbb R}\cong\lambda\oplus\lambda\), we have \(c_1(\mu)\bmod2=t^2\).
	The real-bundle isomorphism above gives
	\[
	\pi^*(\varepsilon t^2)
	=w_2((\mathcal E_h)_{\mathbb R})
	=w_2((\mathcal E_v)_{\mathbb R})
	=\pi^*(t^2).
	\]
	Injectivity of \(\pi^*\) gives \(\varepsilon=1\), and hence
	\[
	\overline c_1(\mathcal L):=c_1(\mathcal L)\bmod2=t^2.
	\]
	Since \(H^2(B;\mathbb Z)\cong\mathbb Z_2\), the unique nontrivial complex line bundle over \(B\) is \(\mu\).
	Hence \(\mathcal L\cong\mu\) and \(\mathcal L^{\otimes2}\) is trivial.
	
	\medskip
	\noindent
	\emph{Step 4. The characteristic-class contradiction.}
	The representations \(\Lambda^2E\) and \(\Lambda^4E\) descend to \(H^0\), defining complex bundles
	\[
	\mathcal W=\mathcal P_h\times_{H^0}\Lambda^2E,
	\qquad
	\mathcal A=\mathcal P_h\times_{H^0}\Lambda^4E
	\]
	over \(B\).
	By construction of \(\mathcal P_h\), the real bundle \(\mathcal W_{\mathbb R}\) is canonically trivial.
	Moreover,
	\[
	\det\mathcal A\cong(\det E)^4
	\cong\mathcal L^{\otimes2}\cong\underline{\mathbb C},
	\]
	so \(\overline c_1(\mathcal A)=0\).
	
	The identity \(\Lambda^4E\cong E^*\otimes\det E\) gives
	\[
	\begin{aligned}
		\Lambda^2(\Lambda^4E)&\cong(\Lambda^2E)^*\otimes(\det E)^2,\\
		\mathcal W&\cong(\Lambda^2\mathcal A)^*\otimes\mathcal L.
	\end{aligned}
	\]
	Put \(\ell=\overline c_1(\mathcal L)=t^2\) and \(a_j=\overline c_j(\mathcal A)\).
	By the mod-\(2\) splitting principle, write \(r_1,\ldots,r_5\) for the formal Chern roots of \(\mathcal A\).
	Write \(q_j\) for the elementary symmetric functions of the ten sums \(r_i+r_j\), \(i<j\), with \(q_0=1\).
	Since \(a_1=0\), expansion gives
	\[
	q_1=0,\qquad q_2=a_2,\qquad q_3=a_3,\qquad q_4=a_2^2+a_4.
	\]
	The roots of \(\mathcal W\) modulo \(2\) are \(\ell+r_i+r_j\).
	For \(k\leq4\), the shift formula yields
	\[
	\overline c_k(\mathcal W)
	=\sum_{j=0}^k\binom{10-j}{k-j}\ell^{\,k-j}q_j.
	\]
	Reducing the coefficients modulo \(2\), we obtain
	\[
	\overline c_2(\mathcal W)=a_2+\ell^2,\qquad
	\overline c_3(\mathcal W)=a_3,\qquad
	\overline c_4(\mathcal W)=a_4+a_2^2+\ell a_3.
	\]
	Since \(\mathcal W_{\mathbb R}\) is trivial, these classes vanish, and hence
	\[
	a_2=\ell^2,\qquad a_3=0,\qquad a_4=\ell^4.
	\]
	
	The Wu formula for mod-\(2\) Chern classes \cite{Milnor-Stasheff-1974} gives
	\[
	\operatorname{Sq}^4(a_4)=a_2a_4+a_6=\ell^6,
	\]
	where \(a_6=0\) because \(\mathcal A\) has complex rank five.
	On the other hand, \(a_4=\ell^4=t^8\).
	The Steenrod squares on \(H^*(\mathbb RP^{19};\mathbb Z_2)\) satisfy
	\[
	\operatorname{Sq}^4(a_4)
	=\operatorname{Sq}^4(t^8)
	=\binom84t^{12}=0.
	\]
	Thus \(t^{12}=\ell^6=0\), contrary to
	\[
	H^*(\mathbb RP^{19};\mathbb Z_2)=\mathbb Z_2[t]/(t^{20}).
	\]
	This excludes \((m_1,m_2)=(4,5)\).
	Replacement of \(\mathscr P\) by \(-\mathscr P\) interchanges the common focal labels and also excludes \((5,4)\).
\end{proof}

For \(g=4\), \Cref{prop:equal-angle-model-bundle-obstruction,prop:g4-exclude-exceptional-45} exclude the two non-OT--FKM families.
It remains to treat the OT--FKM slice families. We shall show that only \((1,2)\) can occur, up to interchange of the common focal labels.

The next proposition gives the bundle identities needed for Clifford presentations with \(m_1<m_2\).
Throughout the proposition, these presentations must represent the normalized slice polynomials with the common focal labels.
We apply the identities first when \(m_1=1\) and then when \(2\leq m_1<m_2\).
The definite \((4,3)\) family, the \((9,6)\) family, and the two \((8,7)\) families will be treated separately, using their original Clifford systems.

Consider \(\overline M_\pm=M_\pm/(\mathbb Z_2\times\mathbb Z_2)\), where the two generators act by \((x,y)\mapsto(-x,y)\) and \((x,y)\mapsto(x,-y)\).
Let \(\nu_h^\pm\) and \(\nu_v^\pm\) denote the bundles on \(\overline M_\pm\) obtained by descending the horizontal and vertical spherical focal-normal bundles, respectively.
The action on each fiber is given by the corresponding antipodal differential.

\begin{proposition}\label[proposition]{prop:g4-OTFKM-incidence-package}
	In the setting of \Cref{lem:SnSn-CPC-Twin}, assume \(g=4\) and \(m_1<m_2\).
	Suppose that, for the common focal labels, each normalized slice polynomial admits an OT--FKM presentation with \(m_1+1\) Clifford generators.
	Set \(l=m_1+m_2+1\), so that \(n=2l-1\).
	
	The spaces of Clifford equations form rank-\((m_1+1)\) bundles
	\[
	\overline{\mathcal C}^{\,h}\longrightarrow\mathbb RP_y^{2l-1},
	\qquad
	\overline{\mathcal C}^{\,v}\longrightarrow\mathbb RP_x^{2l-1},
	\]
	satisfying
	\begin{equation}\label{equ:g4-package-equation-bundles}
		w(\overline{\mathcal C}^{\,h})=w(\overline{\mathcal C}^{\,v})=1.
	\end{equation}
	If \(m_1\geq2\), then \(l\) is a power of two, and Spin structures may be chosen on these bundles with vanishing \(KO\)-Euler classes.
	In this case,
	\begin{equation}\label{equ:g4-package-negative-ring}
		H^*(\overline M_-;\mathbb Z_2)
		\cong
		\frac{\mathbb Z_2[s,t,U]}{\bigl(t^{2l},U^2,(s+t)^l\bigr)},
		\qquad |s|=|t|=1,\quad |U|=m_1.
	\end{equation}
	In this presentation, \(s,t\) are pulled back from the standard generators of the two projective factors.
\end{proposition}

\begin{proof}
	Let \(\mathscr P\) be the polynomial from \Cref{lem:general-bi-CM}, and put \(u=\mathscr P|_{\mathbb S^n\times\mathbb S^n}\).
	We begin by constructing the equation bundles with the common focal labels and comparing their characteristic classes.
	The associated sphere bundles give two descriptions of \(\overline M_-\).
	We determine the common cohomology relation by Clifford theory and Steenrod operations.
	We conclude with the eigenspace and normal-bundle identities needed below.
	
	\medskip
	\noindent
	\emph{Step 1. Equation bundles and Stiefel--Whitney classes.}
	For \(y\in\mathbb S^{2l-1}\), the slice polynomial \(P_y=\mathscr P(\,\cdot\,,y)\) has the form
	\[
	P_y(z)=\lVert z\rVert^4-2\sum_{\alpha=0}^{m_1}\langle P_{\alpha,y}z,z\rangle^2
	\]
	for a symmetric Clifford system \(P_{0,y},\ldots,P_{m_1,y}\).
	Let \(\mathcal C_y^h\) be their real span in \(\operatorname{Sym}(\mathbb R^{2l})\).
	Write \(F_-\) for the negative focal submanifold of \(P_y\).
	For a unit \(Q\in\mathcal C_y^h\) and \(z\in S(E_+(Q))\subset F_-\), let \(A_\nu\) be the shape operator in the normal direction \(\nu\).
	Since \(m_1<m_2\), \cite[Theorem~4.6]{Ferus-Karcher-Munzner-1981} gives
	\[
	E_+(Q)=\mathbb Rz\oplus
	\operatorname{span}_{0\neq\nu\in\mathcal N_zF_-}\ker A_\nu.
	\]
	Thus \(F_-\) determines \(E_+(Q)\), and hence \(Q=2\Pi_{E_+(Q)}-I\).
	As \(z\) varies, this recovers the Clifford sphere and its span \(\mathcal C_y^h\).
	The orthogonal stabilizer of \(P_y\) therefore preserves this span by conjugation.
	
	For fixed ordered multiplicities, there are only finitely many compact orthogonal orbits of OT--FKM polynomials.
	Smoothness of \(y\mapsto P_y\) and connectedness of the sphere place the family in one orbit.
	The local congruence frames of \Cref{prop:orbit-bundle-principle} equip \(\mathcal C^h\) with a smooth Euclidean bundle structure.
	Since \(P_{-y}=P_y\), we have \(\mathcal C_{-y}^h=\mathcal C_y^h\), and the bundle descends to \(\overline{\mathcal C}^{\,h}\to\mathbb RP_y^{2l-1}\).
	Interchanging the factors gives \(\overline{\mathcal C}^{\,v}\to\mathbb RP_x^{2l-1}\).
	
	Let \(\bar\pi_1,\bar\pi_2\) be the projections of \(\overline M_+\) onto the projective factors.
	At \(p=(x,y)\in M_+\), the maps \(Q\mapsto Qx\) and \(R\mapsto Ry\) identify \(\mathcal C_y^h,\mathcal C_x^v\) isometrically with \(\mathcal N_p^h,\mathcal N_p^v\).
	The defining quadratic forms have gradients \(2Qx\) and \(2Ry\).
	The identifications are compatible with the antipodal differentials. Hence \Cref{cor:general-focal-Hessian} gives
	\begin{equation}\label{equ:g4-package-positive-incidence}
		\bar\pi_1^*\overline{\mathcal C}^{\,v}
		\cong\bar\pi_2^*\overline{\mathcal C}^{\,h}
		\qquad\text{over }\overline M_+.
	\end{equation}
	
	The sphere bundle \(\mathbb S^{m_2}\to F_+\to\mathbb S^{l-1}\) gives \(H^q(F_+;\mathbb Z_2)=0\) for \(0<q<m_2\).
	The fibration \(F_+\to M_+\to\mathbb S^{2l-1}\) gives the same vanishing for \(M_+\).
	The Cartan--Leray spectral sequence for the free \((\mathbb Z_2)^2\)-action therefore yields
	\begin{equation}\label{equ:g4-package-low-cohomology}
		H^j(\overline M_+;\mathbb Z_2)\cong\mathbb Z_2[s,t]_j
		\qquad(j<m_2),
	\end{equation}
	where \(s,t\) come from the two projective factors.
	Write
	\[
	w_j(\overline{\mathcal C}^{\,h})=c_j^h t^j,
	\qquad
	w_j(\overline{\mathcal C}^{\,v})=c_j^v s^j.
	\]
	For \(1\leq j\leq m_1<m_2\), \eqref{equ:g4-package-positive-incidence} gives \(c_j^v s^j=c_j^h t^j\).
	By the independence of the pure powers in \eqref{equ:g4-package-low-cohomology}, both coefficients vanish.
	
	For the top class, choose unit representatives and define the evaluation section on the projective product by
	\[
	\sigma_h([x],[y])(Q)=\langle Qx,x\rangle,
	\qquad Q\in\overline{\mathcal C}_{[y]}^{\,h}.
	\]
	This section of \(\operatorname{pr}_2^*(\overline{\mathcal C}^{\,h})^*\) vanishes precisely on \(\overline M_+\).
	There its horizontal normal derivative is
	\[
	D\sigma_h(\xi)(Q)=2\langle Qx,\xi\rangle.
	\]
	This derivative is an isomorphism under the evaluation identification.
	The vertical section has the same transverse zero set, so
	\[
	\operatorname{pr}_2^*w_{m_1+1}(\overline{\mathcal C}^{\,h})
	=\operatorname{PD}_{\mathbb Z_2}[\overline M_+]
	=\operatorname{pr}_1^*w_{m_1+1}(\overline{\mathcal C}^{\,v}).
	\]
	Since \(s^{m_1+1}\) and \(t^{m_1+1}\) are independent in the ambient product, both top classes vanish.
	This proves \eqref{equ:g4-package-equation-bundles}.
	
	\medskip
	\noindent
	\emph{Step 2. \(KO\)-Euler classes and injective pullbacks.}
	From now on, assume \(m_1\geq2\) and put \(r=m_1+1\), \(B_h=\mathbb RP_y^{2l-1}\), and \(B_v=\mathbb RP_x^{2l-1}\).
	Let
	\[
	p_\alpha:\mathcal S_\alpha=S(\overline{\mathcal C}^{\,\alpha})
	\longrightarrow B_\alpha,\qquad \alpha\in\{h,v\}.
	\]
	Write \(Q_\alpha\) for the tautological unit Clifford operator and
	\(E_\alpha^\pm=\ker(Q_\alpha\mp I)\).
	By \eqref{equ:g4-package-equation-bundles}, the equation bundles satisfy \(w_1=w_2=0\), and therefore admit Spin structures.
	
	Along \(\overline M_+\), the evaluation derivatives identify both bundles with its ambient normal bundle.
	By connectedness, we can choose their orientations so that the induced normal orientations agree.
	By \eqref{equ:g4-package-low-cohomology}, the induced Spin structures differ by a class in \(H^1(\overline M_+;\mathbb Z_2)=\langle s,t\rangle\).
	Twisting by the corresponding base classes makes the two Spin structures agree.
		For a rank-\(r\) Spin bundle \(E\to B\), we use the Thom class in \(KO^r(D(E),S(E))\).
		To obtain it, apply \cite[Theorem~12.3(i)]{Atiyah-Bott-Shapiro-1964} to \(E\oplus\varepsilon^{8k-r}\), with \(8k\geq r\), and use desuspension and Bott periodicity.
	The Spin zero-locus formula then gives
	\[
	\operatorname{pr}_2^*e_{KO}(\overline{\mathcal C}^{\,h})
	=\operatorname{pr}_1^*e_{KO}(\overline{\mathcal C}^{\,v}).
	\]
	On \(\{[x_0]\}\times B_h\), the vertical bundle has positive rank and is pulled back from a point, so its Euler class vanishes.
	Hence \(e_{KO}(\overline{\mathcal C}^{\,h})=0\).
	Restriction to \(B_v\times\{[y_0]\}\) gives the same vanishing for the vertical bundle.
	
	The Spin Gysin sequence \cite{Atiyah-Bott-Shapiro-1964,Lawson-Michelsohn-1989} now gives injectivity in \(KO\)-theory.
	The mod-\(2\) Gysin sequence also gives cohomological injectivity, since \(w_r=0\).
	Thus both maps
	\begin{equation}\label{equ:g4-package-Gysin-injections}
		\begin{aligned}
			p_\alpha^*&:KO^0(B_\alpha)\longrightarrow KO^0(\mathcal S_\alpha),\\
			p_\alpha^*&:H^*(B_\alpha;\mathbb Z_2)\longrightarrow H^*(\mathcal S_\alpha;\mathbb Z_2)
		\end{aligned}
	\end{equation}
	are injective for \(\alpha\in\{h,v\}\).
	
	\medskip
	\noindent
	\emph{Step 3. A common cohomology presentation.}
	We first establish the natural diffeomorphism
	\begin{equation}\label{equ:g4-package-negative-flag}
		\overline M_-\cong P(E_h^+).
	\end{equation}
	Indeed, choose a local orthonormal Clifford frame \(P_0,\ldots,P_{m_1}\) and, for a unit negative focal vector \(x\), put
	\[
	c(x)=\bigl(\langle P_0x,x\rangle,\ldots,\langle P_{m_1}x,x\rangle\bigr),
	\qquad P(c)=\sum_{\alpha=0}^{m_1}c_\alpha P_\alpha.
	\]
	The focal equation gives \(\lVert c(x)\rVert=1\) and \(P(c(x))x=x\).
	Conversely, if \(P(c)x=x\) with \(\lVert c\rVert=\lVert x\rVert=1\), orthonormality of the vectors \(P_\alpha x\) gives
	\[
	1=\langle P(c)x,x\rangle=c\cdot c(x)\leq\lVert c(x)\rVert\leq1.
	\]
	Equality gives \(c(x)=c\) and the negative focal equation.
	These constructions are smooth inverses. They are independent of the frame and compatible with both antipodal maps.
	This proves the asserted diffeomorphism. The vertical description follows by symmetry.
	
	Since \(w_r(\overline{\mathcal C}^{\,h})=0\), the Gysin sequence gives a class \(U_h\) whose restriction generates the cohomology in top degree of each \(\mathbb S^{m_1}\)-fiber.
	By Leray--Hirsch,
	\[
	H^*(\mathcal S_h;\mathbb Z_2)
	=H^*(B_h;\mathbb Z_2)\oplus U_hH^{*-m_1}(B_h;\mathbb Z_2).
	\]
	By the Thom identity and \(w(\overline{\mathcal C}^{\,h})=1\), each positive Steenrod square of \(U_h\) comes from the base.
	Thus \(U_h^2\) is either zero or \(t^{2m_1}\).
	In the second case, replace \(U_h\) by \(U_h+t^{m_1}\).
	We obtain
	\[
	H^*(\mathcal S_h;\mathbb Z_2)
	\cong\frac{\mathbb Z_2[t,U_h]}{(t^{2l},U_h^2)}.
	\]
	The projective bundle theorem applied to \eqref{equ:g4-package-negative-flag} gives a monic relation
	\[
	F_h(s,t,U_h)=R_h(s,t)+U_hK_h(s,t)=0,
	\qquad \deg R_h=l,\quad \deg K_h=l-m_1.
	\]
	The same argument for the vertical description gives \(U_v\) with \(U_v^2=0\) and a relation \(F_v=0\).
	
	Before passage to the antipodal quotients, either projection of \(M_-\) has fiber \(F_-\), where
	\(\mathbb S^{l-1}\to F_-\to\mathbb S^{m_1}\).
	Since \(m_1<l-1\), both fiber classes pull back to the same nonzero class in
	\(H^{m_1}(M_-;\mathbb Z_2)\cong\mathbb Z_2\).
	In the horizontal projective presentation, it follows that \(U_v=U_h+Q(s,t)\), where \(\deg Q=m_1\).
	Both classes square to zero, so \(Q^2=0\).
	Since \(2m_1<l\), no projective or ambient relation occurs in this degree.
	The Frobenius map on \(\mathbb Z_2[s,t]\) is injective, and hence \(Q=0\).
	Write \(U_h=U_v=U\).
	
	Modulo \(U^2\), the degree-\(l\) relations form \(\mathbb Z_2F_h\), as \(t^{2l}\) has higher degree.
	The nonzero relation \(F_v\) must therefore equal \(F_h\).
	Comparison of the coefficients of \(1\) and \(U\) gives
	\begin{equation}\label{equ:g4-package-common-preliminary-ring}
		H^*(\overline M_-;\mathbb Z_2)
		\cong
		\frac{\mathbb Z_2[s,t,U]}{\bigl(t^{2l},U^2,R(s,t)+UK(s,t)\bigr)}.
	\end{equation}
	For \(0<i<m_1\), the two Thom calculations give
	\[
	\operatorname{Sq}^iU=c_i t^{m_1+i}=c_i' s^{m_1+i}.
	\]
	Since \(m_1+i<2m_1<l\), these powers are independent and the squares vanish.
	Combining this with \(U^2=0\) and instability, we obtain
	\begin{equation}\label{equ:g4-package-Sq-U}
		\operatorname{Sq}^iU=0\qquad(i>0).
	\end{equation}
	
	\medskip
	\noindent
	\emph{Step 4. Determination of the projective relation.}
	Put \(h=2^{\nu_2(m_1)}\).
	From the Clifford table
	\[
	\delta(1),\ldots,\delta(8)=1,2,4,4,8,8,8,8,
	\qquad \delta(a+8)=16\delta(a)
	\]
	we obtain \(h\mid\delta(m_1)\) when \(8\nmid m_1\).
	When \(m_1=8(q+1)\), use
	\[
	\nu_2(\delta(m_1))=4q+3
	\geq3+\nu_2(q+1)=\nu_2(m_1).
	\]
	Since \(l=k\delta(m_1)\) for an integer \(k\geq1\), it follows that \(h\mid l\).
	
	We first show that \(R\) and \(K\) are \(h\)-th powers.
	On \(\mathbb Z_2[s,t]\),
	\[
	\operatorname{Sq}^1=s^2\frac{\partial}{\partial s}
	+t^2\frac{\partial}{\partial t}.
	\]
	For homogeneous \(f\) of even degree, \(\operatorname{Sq}^1f=0\) precisely when \(f\) is a square.
	Indeed, the monomials with odd exponents give distinct terms, while those with even exponents give zero.
	
	Start with \(f_0=R\) and \(g_0=K\), and suppose inductively that \(R=f_j^{2^j}\), \(K=g_j^{2^j}\), and \(2^j<h\).
	Applying \(\operatorname{Sq}^{2^j}\) to the common relation and using \eqref{equ:g4-package-Sq-U} gives
	\[
	(\operatorname{Sq}^1f_j)^{2^j}
	+U(\operatorname{Sq}^1g_j)^{2^j}=0.
	\]
	Since its degree is \(l+2^j<2l\), no ambient truncation occurs.
	Modulo \(U^2\), it is therefore a degree-\(2^j\) multiple of the projective relation.
	This multiplier has no \(U\)-term, since \(2^j<m_1\).
	Comparing pure parts gives
	\[
	(\operatorname{Sq}^1f_j)^{2^j}=A_jf_j^{2^j},
	\qquad \deg A_j=2^j.
	\]
	Unique factorization gives \(f_j\mid\operatorname{Sq}^1f_j\), with a linear quotient whose \(2^j\)-th power is \(A_j\).
	The two monic flag relations give \(R(s,0)=s^l\) and \(R(0,t)=t^l\).
	Since \(2^{j+1}\mid h\mid l\), this quotient vanishes on both axes and hence identically.
	The \(U\)-coefficient then gives \(\operatorname{Sq}^1g_j=0\).
	The two degrees are even, so the square criterion supplies the next roots.
	After \(\nu_2(m_1)\) repetitions,
	\begin{equation}\label{equ:g4-package-Frobenius-root}
		R+UK=\psi^h+U\theta^h,
		\qquad
		\psi(s,0)=s^{l/h},\quad\psi(0,t)=t^{l/h},
	\end{equation}
	where \(\deg\psi=l/h\) and \(\deg\theta=(l-m_1)/h\).
	For \(1\leq q<l/h\), the Cartan formula and \eqref{equ:g4-package-Sq-U} give
	\[
	(\operatorname{Sq}^q\psi)^h
	+U(\operatorname{Sq}^q\theta)^h=0.
	\]
	The degree is \(l+qh<2l\).
	Comparing pure parts with the projective relation therefore gives \(\psi\mid\operatorname{Sq}^q\psi\).
	
	To determine \(\psi\), we use the following elementary observation.
	If a homogeneous \(f\in\mathbb Z_2[s,t]\) of degree \(d\) satisfies
	\[
	f(s,0)=s^d,\qquad f(0,t)=t^d,\qquad
	f\mid\operatorname{Sq}^qf\quad(0<q<d),
	\]
	then \(f=(s+t)^d\).
	We prove this by induction; the cases \(d=0,1\) are immediate.
	For \(d\geq2\), the axis restrictions determine the linear quotient: \(\operatorname{Sq}^1f=\epsilon(s+t)f\), where \(\epsilon\equiv d\pmod2\).
	If \(d\) is even, the square criterion gives \(f=A^2\).
	If \(d\) is odd, write \(f=sA^2+tB^2\); then \(st(A^2+B^2)=0\), so \(A=B\).
	In either case \(f=(s+t)^\epsilon A^2\), and the Cartan formula gives
	\[
	\operatorname{Sq}^{2q}f=(s+t)^\epsilon(\operatorname{Sq}^qA)^2.
	\]
	Thus \(A\mid\operatorname{Sq}^qA\) for \(0<q<\deg A\).
	The axis normalizations also hold for \(A\), so the induction applies.
	Applied to \(\psi\), this gives
	\begin{equation}\label{equ:g4-package-psi}
		\psi=(s+t)^{l/h}.
	\end{equation}
	
	To determine \(l\), we use the ambient relation \(s^{2l}=0\) and write
	\[
	s^{2l}+et^{2l}
	=(\psi^h+U\theta^h)(A+UB)+U^2C,
	\]
	for homogeneous polynomials \(A,B,C\) and \(e\in\mathbb Z_2\).
	Put \(\chi=\gcd(\theta,\psi)\).
	Comparing the pure and \(U\)-parts yields
	\[
	\left(\frac{\psi^2}{\chi}\right)^h\mid s^{2l}+et^{2l}.
	\]
	If \(e=0\), the nonconstant polynomial \(\psi^2/\chi\) would be a power of \(s\), contradicting its nonzero restriction to the \(t\)-axis.
	Hence \(e=1\), and taking \(h\)-th Frobenius roots gives
	\begin{equation}\label{equ:g4-package-truncation-divisibility}
		\frac{\psi^2}{\chi}\mid s^{2l/h}+t^{2l/h}.
	\end{equation}
	By \eqref{equ:g4-package-psi}, \(\chi=(s+t)^d\), where \(0\leq d\leq l/h\).
	Thus \(s+t\) has multiplicity at least \(l/h\) in the divisor.
	Write \(l/h=2^\mu q_0\) with \(q_0\) odd.
	Since \(s+t\) occurs once in \(s^{q_0}+t^{q_0}\), its multiplicity in \(s^{2l/h}+t^{2l/h}\) is \(2^{\mu+1}\).
	Consequently \(l/h\leq2^{\mu+1}\), so \(q_0\leq2\).
	As \(q_0\) is odd, \(q_0=1\).
	Thus \(l/h\), \(l\), and \(k=l/\delta(m_1)\) are powers of two.
	
	We next prove \(\theta=0\).
	Over a fixed Clifford sphere \(\mathbb S^{m_1}\), the positive eigenspace bundle has degree-\(m_1\) class \(k\varepsilon U\).
	Here \(\varepsilon\in\mathbb Z_2\) is the contribution of an irreducible summand.
	When two inequivalent summands occur, changing the sign of one generator exchanges them.
	Their eigenspace bundles are therefore related by a reflection of \(\mathbb S^{m_1}\), whose action on mod-\(2\) cohomology is trivial.
	For an irreducible eigenspace bundle \(\xi\) of rank \(\delta(m_1)\), with mod-\(2\) Thom class \(\tau\), a nonzero \(\varepsilon\) gives
	\[
	\operatorname{Sq}^{m_1}\tau=w_{m_1}(\xi)\smile\tau\neq0.
	\]
	The reduced Thom space has cells in dimensions \(\delta(m_1)\) and \(\delta(m_1)+m_1\).
	Thus \cite[Theorem~1.1.1\textup{(d)}]{Adams-Hopf-1960} forces \(m_1\in\{1,2,4,8\}\).
	If \(k\geq2\), then \(k\) is even and \(k\varepsilon=0\).
	If \(k=1\) and \(\varepsilon\neq0\), then \(m_1\in\{2,4,8\}\) and \(\delta(m_1)=m_1\).
	This would give \(m_2=l-m_1-1=-1\), a contradiction.
	Thus \(k\varepsilon=0\) in all cases.
	Restriction of the two projective relations to the Clifford-sphere fibers gives \(K(s,0)=K(0,t)=0\).
	Hence \(\theta\) vanishes on both axes.
	
	Since \(l/h\) is a power of two, \(\operatorname{Sq}^q\psi=0\) for \(0<q<l/h\).
	After applying \(\operatorname{Sq}^{qh}\), the resulting relation has zero pure part.
	Comparing \(U\)-parts gives
	\[
	(s+t)^{l/h}\mid\operatorname{Sq}^q\theta
	\qquad(0<q<l/h).
	\]
	Suppose \(\theta\neq0\), and write \(L^ds^e\) for its term of least \(L\)-adic order in the coordinates \(s,L=s+t\).
	If \(e=0\), homogeneity gives \(\theta=L^d\), contrary to the axis vanishing.
	Thus \(0<e<l/h\), since \(\deg\theta<l/h\).
	The \(L\)-adic order does not decrease under Steenrod operations.
	Thus \(\operatorname{Sq}^e\theta\) has the unique lowest-order term \(L^ds^{2e}\).
	As \(d<l/h\), this contradicts the divisibility above.
	Hence \(\theta=0\) and \(R+UK=(s+t)^l\), proving \eqref{equ:g4-package-negative-ring}.
	
	Since \(l\) is a power of two, the relation becomes \(s^l+t^l=0\).
	Comparison with the monic projective-bundle relation
	\[
	s^l+w_1(E_h^+)s^{l-1}+\cdots+w_l(E_h^+)=0
	\]
	gives \(w_i(E_h^+)=0\) for \(0<i<l\) and \(w_l(E_h^+)=t^l\).
	By symmetry,
	\begin{equation}\label{equ:g4-package-eigenspace-classes}
		w(E_h^+)=1+t^l,\qquad w(E_v^+)=1+s^l.
	\end{equation}
	
	\medskip
	\noindent
	\emph{Step 5. The negative focal normal bundles.}
	On \(\overline M_-\cong P(E_h^+)\cong P(E_v^+)\), let \(\lambda_x,\lambda_y\) be the tautological real line bundles and suppress pullback notation.
	At a horizontal flag \((Q_h,[x])\), choose \(x\) unit and put
	\[
	Q_h^\perp=\{P\in\overline{\mathcal C}^{\,h}\mid\langle P,Q_h\rangle=0\}.
	\]
	For \(P,R\in Q_h^\perp\), the Clifford relations give \(\langle Px,Rx\rangle=\langle P,R\rangle\) and \(Px\in E_h^-\).
	Hence \(P\mapsto Px\) is an isometric embedding whose image is obtained by varying the Clifford operator.
	The orthogonal complement of this image in \(E_h^-\) is the spherical normal space of the negative focal submanifold.
	Evaluation changes sign under \(x\mapsto-x\). Projectivizing therefore gives the horizontal identity below, and symmetry gives the vertical identity:
	\begin{equation}\label{equ:g4-package-negative-normal-splittings}
		\nu_h^-\oplus Q_h^\perp\cong\lambda_x\otimes E_h^-,
		\qquad
		\nu_v^-\oplus Q_v^\perp\cong\lambda_y\otimes E_v^-.
	\end{equation}
	Finally, the projective mixed-Hessian isomorphism of \Cref{cor:general-focal-Hessian}, applied to \(-u\), gives
	\begin{equation}\label{equ:g4-package-negative-normal-comparison}
		\nu_h^-\cong\nu_v^-
		\qquad\text{over }\overline M_-.
	\end{equation}
\end{proof}

We next apply the equation-bundle identities when \(m_1=1\); in this case the rank-two bundles are trivial.
The eigenspace bundles give two projective descriptions of the positive focal quotient.
Comparison of these descriptions in cohomology and \(K\)-theory restricts \(m_2\).

\begin{proposition}\label[proposition]{prop:g4-OTFKM-m1-one}
	In the setting of \Cref{lem:SnSn-CPC-Twin}, assume \(g=4\) and both slice families are of OT--FKM type with common ordered multiplicities \((1,m_2)\).
	For \(m_2>1\), suppose that the two normalized slice polynomials admit Clifford presentations with parameter one, using the common focal labels.
	Then \(m_2=2\) and \(n=7\).
\end{proposition}

\begin{proof}
	We first extend the equation-bundle construction to \(m_2=1\) and check that the focal labels are compatible.
	For \(m_2=1\), the two spherical OT--FKM focal submanifolds are \(\operatorname{SO}(3)\) and an \(\mathbb S^2\)-bundle over \(\mathbb S^1\).
	Their fundamental groups are \(\mathbb Z_2\) and \(\mathbb Z\), respectively.
	For the two fibrations over \(\mathbb S^5\) in \Cref{lem:projection-fibrations-focal}, the homotopy exact sequences identify \(\pi_1(M_+)\) with the fundamental group of each focal fiber.
	After interchanging the common focal labels if necessary, we may therefore assume that both fibers are positive OT--FKM focal submanifolds.
	
	Now put \(l=m_2+2\), so that \(n=2l-1\).
	When \(m_2>1\), \Cref{prop:g4-OTFKM-incidence-package} gives rank-two equation bundles \(\overline{\mathcal C}^{\,h}\) and \(\overline{\mathcal C}^{\,v}\) over \(\mathbb RP^{2l-1}\) with trivial total Stiefel--Whitney classes.
	When \(m_2=1\), Theorem~4.6 of \cite{Ferus-Karcher-Munzner-1981} still gives intrinsic rank-two equation spaces.
	We can therefore repeat the preceding construction.
	Connectedness of \(M_+\) makes \(s,t\) independent in degree one, and the two transverse evaluation sections compare the top classes in degree two.
	Thus \(w(\overline{\mathcal C}^{\,h})=w(\overline{\mathcal C}^{\,v})=1\) also in this case.
	To prove triviality, recall that the integral Euler class classifies oriented real two-plane bundles, since \(B\operatorname{SO}(2)\simeq\mathbb CP^\infty\).
	Moreover, \(H^2(\mathbb RP^{2l-1};\mathbb Z)\cong\mathbb Z_2\), and reduction modulo two is injective in degree two.
	The reductions of the Euler classes are the second Stiefel--Whitney classes. Hence the Euler classes vanish.
	Both equation bundles are therefore trivial.
	
	Choose a global oriented orthonormal frame \(P_0,P_1\) of \(\overline{\mathcal C}^{\,h}\), and let
	\[
	E:=\ker(P_0-I)\longrightarrow\mathbb RP_y^{2l-1}.
	\]
	The anticommutation relation implies that \(P_1\) identifies \(E\) isometrically with its orthogonal complement.
	Triviality of the ambient bundle then gives
	\begin{equation}\label{equ:g4-m1-eigenbundle-double-new}
		E\oplus E\cong\varepsilon^{2l}.
	\end{equation}
	Writing \(t\) for the generator of \(H^1(\mathbb RP^{2l-1};\mathbb Z_2)\), equation \eqref{equ:g4-m1-eigenbundle-double-new} gives \(w(E)^2=1\).
	If \(w(E)=1+\sum_{i=1}^l\varepsilon_i t^i\), then \(w(E)^2=1+\sum_{i=1}^l\varepsilon_i t^{2i}\).
	Since \(t^{2i}\neq0\) for \(i<l\), it follows that
	\begin{equation}\label{equ:g4-m1-top-w-new}
		w(E)=1+\varepsilon t^l
	\end{equation}
	for some \(\varepsilon\in\mathbb Z_2\).
	
	We now compare the projective description of \(\overline M_+\) obtained from \(E\) with the corresponding vertical description.
	For \([y]\in\mathbb RP_y^{2l-1}\), decompose a unit representative \(x\) as \(x=x_++x_-\) according to the two eigenspaces of \(P_0\).
	The positive focal equations are \(\langle P_0x,x\rangle=\langle P_1x,x\rangle=0\).
	The first gives \(\lVert x_+\rVert=\lVert x_-\rVert=1/\sqrt2\), and the second gives \(\langle x_+,P_1x_-\rangle=0\).
	Thus \(\sqrt2x_+\) and \(\sqrt2P_1x_-\) form an ordered orthonormal two-frame in \(E_{[y]}\).
	Conversely, an ordered orthonormal frame \((v_1,v_2)\) determines the positive focal point \(x=(v_1+P_1v_2)/\sqrt2\).
	Taking the quotient by the simultaneous change of sign gives a diffeomorphism
	\[
	\overline M_+\cong PV_2(E):=V_2(E)/\bigl((v_1,v_2)\sim(-v_1,-v_2)\bigr).
	\]
	
	Let \(P(E)\) be the projectivization of \(E\), let \(\lambda\to P(E)\) be the tautological line, and put \(s=w_1(\lambda)\).
	Under the displayed diffeomorphism, projection onto \(E\) identifies the line spanned by \(x\) with the line spanned by \(v_1\).
	Thus the pullback of \(s\) to \(\overline M_+\) is induced by the \(x\)-projective factor.
	The vertical description has the analogous property.
	The projective bundle theorem and \eqref{equ:g4-m1-top-w-new} give
	\begin{equation}\label{equ:g4-m1-projective-ring-new}
		H^*(P(E);\mathbb Z_2)
		\cong
		\frac{\mathbb Z_2[s,t]}{\bigl(t^{2l},s^l+\varepsilon t^l\bigr)}.
	\end{equation}
	The projection \(PV_2(E)\to P(E)\) is the unit sphere bundle of \(\operatorname{Hom}(\lambda,\lambda^\perp)\cong\lambda\otimes\lambda^\perp\), whose rank is \(l-1\).
	Its mod-\(2\) Euler class is
	\begin{equation}\label{equ:g4-m1-PV2-Euler-new}
		e=l s^{l-1}.
	\end{equation}
	Indeed, on a splitting space, write \(x_1=s,x_2,\ldots,x_l\) for the Stiefel--Whitney roots of \(E\).
	The top class is \(\prod_{j=2}^l(s+x_j)\).
	It is the derivative of \(\prod_{j=1}^l(z+x_j)=z^l+\varepsilon t^l\), evaluated at \(z=s\).
	
	Suppose first that \(l\) is odd.
	Then \(e=s^{l-1}\) by \eqref{equ:g4-m1-PV2-Euler-new}.
	The Gysin sequence gives
	\[
	\ker\bigl(H^{l-1}(P(E);\mathbb Z_2)\longrightarrow H^{l-1}(\overline M_+;\mathbb Z_2)\bigr)
	=\mathbb Z_2\langle s^{l-1}\rangle.
	\]
	The vertical description also makes \(t^{l-1}\) vanish on \(\overline M_+\).
	On the other hand, the defining ideal in \eqref{equ:g4-m1-projective-ring-new} has no nonzero elements of degree less than \(l\).
	Thus \(s^{l-1}\) and \(t^{l-1}\) are linearly independent in the horizontal base ring.
	We have a contradiction for every odd \(l\), including \(l=3\), which corresponds to \((m_1,m_2)=(1,1)\).
	
	Assume henceforth that \(l\) is even.
	Both Euler classes in \eqref{equ:g4-m1-PV2-Euler-new} vanish.
	The two Gysin sequences therefore give injective pullbacks from the cohomology of both projective bases to \(H^*(\overline M_+;\mathbb Z_2)\).
	Let \(\varepsilon_h\) and \(\varepsilon_v\) denote the two coefficients in \eqref{equ:g4-m1-top-w-new}.
	In degree \(l\), consider the kernel of \(\mathbb Z_2[s,t]_l\to H^l(\overline M_+;\mathbb Z_2)\).
	The horizontal description gives the generator \(s^l+\varepsilon_h t^l\), and the vertical description gives \(t^l+\varepsilon_v s^l\).
	They generate the same one-dimensional kernel and are monic, so they agree.
	It follows that \(\varepsilon_h=\varepsilon_v=1\), and therefore
	\begin{equation}\label{equ:g4-m1-wE-new}
		w(E)=1+t^l.
	\end{equation}
	
	We use \eqref{equ:g4-m1-wE-new} to obtain a further restriction on \(l\).
	For \(1\leq j<l\), the vector-bundle Wu formula gives \(\operatorname{Sq}^j w_l(E)=0\).
	Indeed, all \(w_i(E)\) with \(0<i<l\) vanish, while \(w_{l+i}(E)=0\) for \(i>0\) by the rank bound.
	On the other hand, \eqref{equ:g4-m1-wE-new} gives \(\operatorname{Sq}^j(t^l)=\binom ljt^{l+j}\).
	Since \(l+j\leq2l-1\), the class \(t^{l+j}\) is nonzero.
	It follows that every intermediate binomial coefficient \(\binom lj\) is even.
	Lucas' theorem implies that \(l\) is a power of two.
	
	Real \(K\)-theory gives a bound on this power of two.
	Let \(\gamma\) be the tautological real line over \(\mathbb RP^{2l-1}\), and put \(\zeta=[\gamma]-1\) and \(\alpha=[E]-l\).
	When \(l\) is a power of two, the classical calculation gives
	\begin{equation}\label{equ:g4-m1-KO-new}
		\widetilde{KO}(\mathbb RP^{2l-1})\cong\mathbb Z_{2^{l-1}}\langle\zeta\rangle;
	\end{equation}
	see \cite[Theorem~7.4]{Adams-1962}.
	Equation \eqref{equ:g4-m1-eigenbundle-double-new} gives \(2\alpha=0\), while \eqref{equ:g4-m1-wE-new} gives \(\alpha\neq0\).
	Thus \(\alpha=2^{l-2}\zeta\), the unique nonzero element of order two in \eqref{equ:g4-m1-KO-new}.
	Taking total Stiefel--Whitney classes gives
	\begin{equation}\label{equ:g4-m1-KO-w-new}
		1+t^l=w(E)=w(2^{l-2}\zeta)=(1+t)^{2^{l-2}}=1+t^{2^{l-2}}.
	\end{equation}
	If \(l\geq8\), then \(2^{l-2}>2l-1\), so the last term in \eqref{equ:g4-m1-KO-w-new} vanishes, contrary to \(t^l\neq0\).
	Hence \(l<8\).
	Since \(l\geq4\) and \(l\) is a power of two, \(l=4\).
	Hence \(m_2=l-2=2\) and \(n=2l-1=7\).
\end{proof}

By \Cref{prop:g4-OTFKM-m1-one}, \(m_1=1\) forces \(m_2=2\).
Under the hypotheses of \Cref{prop:g4-OTFKM-incidence-package}, we shall exclude \(2\leq m_1<m_2\).
Comparing the negative focal-normal bundles on a projective fiber in \(K\)-theory leaves three possible pairs.
We exclude these pairs by calculations with the spinor bundles.

\begin{proposition}\label[proposition]{prop:g4-OTFKM-m1-gt1-exclusion}
	In the setting of \Cref{prop:g4-OTFKM-incidence-package}, one has \(m_1=1\).
\end{proposition}

\begin{proof}
	Suppose \(m_1\geq2\), and put \(l=m_1+m_2+1\) and \(r=m_1+1\).
	By \Cref{prop:g4-OTFKM-incidence-package}, \(l\geq8\) is a power of two, \(l>2m_1+1\), and \(r\leq l/2\).
	
	\medskip
	\noindent
	\emph{Step 1. A \(K\)-theory identity on a projective fiber.}
	Fix \([y_0]\in\mathbb RP_y^{2l-1}\) and a unit horizontal Clifford operator \(Q_h\).
	Let \(F_0:=P(E_{h,Q_h}^+)\cong\mathbb RP^{l-1}\), with tautological real line bundle \(\lambda\).
	Consider the restrictions of the two negative focal-normal bundles to \(F_0\).
	The horizontal identity in \eqref{equ:g4-package-negative-normal-splittings} gives \([\nu_h^-]=l[\lambda]-m_1\) in \(KO^0(F_0)\).
	Write \(\mathcal C\) for the restricted vertical equation bundle.
	A fixed unit representative \(y_0\) determines a unit section \(Q_v\) satisfying \(Q_vy_0=y_0\).
	Let \(E^\pm\) be its eigenspace bundles.
	Thus \(\mathcal C\cong\varepsilon^1\oplus Q_v^\perp\).
	The vertical tautological line is trivial on \(F_0\), so \([\nu_v^-]=[E^-]-([\mathcal C]-1)\).
	Combining \eqref{equ:g4-package-negative-normal-comparison} with \(E^+\oplus E^-\cong\varepsilon^{2l}\) yields
	\begin{equation}\label{equ:g4-high-fixed-real}
		([E^+]-l)+([\mathcal C]-r)=-l([\lambda]-1).
	\end{equation}
	
	We next prove that \(\mathcal C_{\mathbb C}\) is stably trivial.
	Let \(\mu_x\) be the complexified tautological line over \(\mathbb RP_x^{2l-1}\).
	Put \(\eta_x=[\mu_x]-1\) and \(\eta=\eta_x|_{F_0}\).
	The classical calculation \cite{Atiyah-1967} gives \(K^0(\mathbb RP_x^{2l-1})\cong\mathbb Z\oplus(\mathbb Z_{2^{l-1}})\eta_x\) with \(\eta_x^2=-2\eta_x\).
	Write \([\overline{\mathcal C}^{\,v}_{\mathbb C}]=r+a\eta_x\), choosing \(0\leq a<2^{l-1}\).
	By \eqref{equ:g4-package-equation-bundles}, \(c(\overline{\mathcal C}^{\,v}_{\mathbb C})\bmod2=1\).
	Since \(c(\mu_x)\bmod2=1+s^2\), we obtain \((1+s^2)^a=1\) modulo \(s^{2l}\).
	For \(a>0\), the exponent of its first nonconstant term is \(2^{\nu_2(a)+1}\).
	Since \(l\) is a power of two, \(l\mid a\); the same divisibility holds for \(a=0\).
	
	By the rank bound, \(\lambda^{r+1}(\overline{\mathcal C}^{\,v}_{\mathbb C})=0\).
	From \(\eta_x^2=-2\eta_x\), the \(\eta_x\)-coefficient is \((-1)^r2^r\binom{a}{r+1}\), so
	\[
	2^r\binom{a}{r+1}\equiv0\pmod{2^{l-1}}.
	\]
	For \(a>0\), divisibility by \(l\) gives \(\nu_2(a-i)=\nu_2(i)\) for \(0<i<l\).
	Since \(r+1<l\),
	\[
	\nu_2\binom{a}{r+1}
	=
	\nu_2(a)-\nu_2(r+1).
	\]
	It follows that \(\nu_2(a)\geq l-1-r+\nu_2(r+1)\geq l/2-1\).
	Since the class \(\eta\) has order \(2^{l/2-1}\), we have \(a\eta=0\), including when \(a=0\).
	Thus \([\mathcal C_{\mathbb C}]=r\), and complexification of \eqref{equ:g4-high-fixed-real} gives
	\begin{equation}\label{equ:g4-high-fixed-eigenspaces}
		[E^+_{\mathbb C}]-l=-l\eta,
		\qquad
		[E^-_{\mathbb C}]-l=l\eta.
	\end{equation}
	
	\medskip
	\noindent
	\emph{Step 2. Reduction to three cases.}
	When \(m_1\) is odd, the orientation of \(\mathcal C\) gives an invertible Clifford volume element anticommuting with \(Q_v\).
	It identifies \(E^+_{\mathbb C}\) with \(E^-_{\mathbb C}\), so \eqref{equ:g4-high-fixed-eigenspaces} gives \(2l\eta=0\).
	
	For even \(m_1\), the Spin structure on \(\mathcal C\) defines two irreducible complex Clifford-module bundles \(\Delta_\pm\), distinguished by the normalized central volume element.
	Define \(\mathcal M_\pm=\operatorname{Hom}_{\operatorname{Cl}(\mathcal C)_{\mathbb C}}(\Delta_\pm,\varepsilon_{\mathbb C}^{2l})\).
	In local Spin frames, these Hom spaces have constant rank.
	Evaluation, which is Clifford-equivariant, therefore gives a global decomposition of the module bundle.
	Let \(S^\pm\) be the half-spinor bundles of the oriented even-rank bundle \(Q_v^\perp\).
	With compatible signs, the \(Q_v\)-eigenspaces are given by
	\[
	\begin{aligned}
		E^+_{\mathbb C}&\cong(S^+\otimes\mathcal M_+)\oplus(S^-\otimes\mathcal M_-),\\
		E^-_{\mathbb C}&\cong(S^-\otimes\mathcal M_+)\oplus(S^+\otimes\mathcal M_-).
	\end{aligned}
	\]
	Hence \(-2l\eta=([S^+]-[S^-])([\mathcal M_+]-[\mathcal M_-])\).
	For \(m_1\equiv2\pmod4\), one has \(S^-\cong(S^+)^*\).
	Dualization acts trivially on \(K^0(F_0)\), which is generated by the self-dual class \([\mu_x]|_{F_0}\).
	Thus \([S^+]=[S^-]\), giving \(2l\eta=0\) whenever \(m_1\not\equiv0\pmod4\).
	The order \(2^{l/2-1}\) of \(\eta\) excludes \(l\geq16\), since
	\[
	\nu_2(2l)=1+\log_2l<l/2-1.
	\]
	Consequently \(l=8\), and \(l>2m_1+1\) leaves \(m_1=2,3\).
	
	When \(m_1\equiv0\pmod4\), we retain the multiplicity bundles \(\mathcal M_\pm\).
	In formal torus weights \(x_1,\ldots,x_{m_1/2}\), the half-spin difference has character \(\prod_j(e^{x_j/2}-e^{-x_j/2})\).
	Its square is \((-1)^{m_1/2}\prod_j(1-e^{x_j})(1-e^{-x_j})\).
	Passing to the associated bundles gives
	\[
	4l^2\eta^2=(-1)^{m_1/2}\lambda_{-1}\bigl((Q_v^\perp)_{\mathbb C}\bigr)
	([\mathcal M_+]-[\mathcal M_-])^2
	\]
	in integral \(K\)-theory.
	Since \(\mathcal C_{\mathbb C}\cong\varepsilon_{\mathbb C}\oplus(Q_v^\perp)_{\mathbb C}\) is stably trivial on \(F_0\), we have \([(Q_v^\perp)_{\mathbb C}]=m_1\).
	Hence \(\lambda_{-1}((Q_v^\perp)_{\mathbb C})=(1-1)^{m_1}=0\), so \(4l^2\eta^2=0\).
	Using \(\eta^2=-2\eta\), we obtain \(8l^2\eta=0\).
	This excludes \(l\geq32\), since \(\nu_2(8l^2)=3+2\log_2l<l/2-1\).
	On the other hand, \(m_1\geq4\) and \(l>2m_1+1\) give \(l\geq16\).
	Thus \(l=16\) and \(m_1=4\), leaving only
	\begin{equation}\label{equ:g4-high-boundary-list}
		(m_1,l)=(2,8),\qquad(3,8),\qquad(4,16).
	\end{equation}
	
	\medskip
	\noindent
	\emph{Step 3. Exclusion of the remaining cases.}
	Let \(\overline{\mathcal C}\to\mathbb RP^{2l-1}\) be either equation bundle and \(p:S(\overline{\mathcal C})\to\mathbb RP^{2l-1}\) its unit sphere bundle.
	Write \(t\) for the generator of \(H^1(\mathbb RP^{2l-1};\mathbb Z_2)\).
	The two pullback maps in \eqref{equ:g4-package-Gysin-injections} are injective.
	In the following computations, we omit the notation for cohomological pullbacks.
	
	For \((m_1,l)=(3,8)\), the equation bundle has rank four over \(\mathbb RP^{15}\).
	Its Clifford volume element splits the ambient bundle as \(W_+\oplus W_-\cong\varepsilon^{16}\), with \(\operatorname{rank}W_\pm=8\).
	The tautological Clifford operator interchanges \(p^*W_+\) and \(p^*W_-\) isometrically.
	The positive eigenspace is the graph of this isometry, and hence \(E^+\cong p^*W_+\cong p^*W_-\).
	Injectivity in \(KO\)-theory gives \([W_+]=[W_-]\), hence \(2([W_+]-8)=0\).
	By \eqref{equ:g4-package-eigenspace-classes}, \(p^*w(W_+)=w(E^+)=1+t^8\); cohomological injectivity gives \(w(W_+)=1+t^8\).
	But \(\widetilde{KO}(\mathbb RP^{15})\cong\mathbb Z_{128}\langle\zeta\rangle\), where \(\zeta=[\gamma]-1\) and \(\gamma\) is the tautological real line.
	Thus \([W_+]-8\) is \(0\) or \(64\zeta\).
	But \((1+t)^{64}=1\) on \(\mathbb RP^{15}\), so both classes have total Stiefel--Whitney class \(1\), a contradiction.
	
	For \((m_1,l)=(2,8)\), the rank-three Spin equation bundle has a complex rank-two \(\operatorname{SU}(2)\)-spinor bundle \(S\).
	The Clifford volume element defines a complex structure \(J\) on the ambient \(\varepsilon^{16}\).
	Morita decomposition gives a complex rank-four multiplicity bundle \(M\) with
	\begin{equation}\label{equ:g4-high-m2-Morita}
		V_J\cong S\otimes M,
		\qquad
		(V_J)_{\mathbb R}\cong\varepsilon^{16}.
	\end{equation}
	Write \([S]=2+\beta\eta\) and \([M]=4+\chi\eta\) in \(K^0(\mathbb RP^{15})\), where \(\eta=[\mu]-1\) and \(\mu\) is the complexified tautological line.
	Since \(\Lambda^2S\cong\varepsilon_{\mathbb C}\) and \(\eta^2=-2\eta\), we have \(\beta(2-\beta)\equiv0\pmod{128}\).
	Thus \(\beta\equiv0\) or \(2\pmod{64}\).
	A change of Spin structure tensors both \(S\) and \(M\) by \(\mu\).
	This replaces \(\beta\) by \(2-\beta\) and preserves \eqref{equ:g4-high-m2-Morita}.
	We may therefore take \(64\mid\beta\).
	
	This normalization gives \(c(S)\equiv1\pmod2\).
	The \(\operatorname{Spin}(3)\)-equivariant identification \(\mathbb S^2\cong\mathbb CP^1\) induces \(S(\overline{\mathcal C})\cong P(S)\).
	Its mod-\(2\) projective relation is \(z^2=0\), where \(z=c_1(L)\bmod2\) and \(L\subset p^*S\) is the tautological complex line.
	Let \(v_\alpha\) be the mod-\(2\) Chern roots of \(M\).
	Since \(E^+\cong(L\otimes p^*M)_{\mathbb R}\), the complex splitting principle gives \(w(E^+)=\prod_{\alpha=1}^4(1+z+v_\alpha)\).
	The relation \(z^2=0\) allows evaluation at \(z=0\), defining a ring map to the cohomology of the base.
	Applying this map to \eqref{equ:g4-package-eigenspace-classes}, we obtain \(c(M)\bmod2=1+t^8\).
	As \([M]=4+\chi\eta\), this becomes \((1+t^2)^\chi=1+t^8=(1+t^2)^4\) modulo \(t^{16}\).
	Lucas' theorem yields
	\begin{equation}\label{equ:g4-high-m2-chi}
		\chi\equiv4\pmod8.
	\end{equation}
	On the other hand, \([S\otimes M]=8+\bigl(2\chi+4\beta-2\beta\chi\bigr)\eta\).
	Real triviality in \eqref{equ:g4-high-m2-Morita} gives \(V_J\oplus\overline{V_J}\cong\varepsilon_{\mathbb C}^{16}\).
	Since complex conjugation fixes \(\eta\),
	\[
	2\bigl(2\chi+4\beta-2\beta\chi\bigr)\equiv0\pmod{128}.
	\]
	The terms involving \(\beta\) are zero modulo \(128\), since \(64\mid\beta\).
	Thus \(4\chi\equiv0\pmod{128}\), or \(32\mid\chi\), contradicting \eqref{equ:g4-high-m2-chi}.
	
	Finally, consider \((m_1,l)=(4,16)\).
	The rank-five Spin equation bundle has a complex rank-four symplectic spinor bundle \(S\).
	The Clifford commutant gives a complex rank-eight symplectic multiplicity bundle \(M\) satisfying
	\begin{equation}\label{equ:g4-high-m4-Morita}
		\varepsilon_{\mathbb C}^{32}\cong S\otimes M.
	\end{equation}
	Now let \(\mu\) be the complexified tautological line over \(\mathbb RP^{31}\), and put \(\eta=[\mu]-1\).
	Write \([S]=4+\beta\eta\) and \([M]=8+\chi\eta\) in \(K^0(\mathbb RP^{31})\).
	To determine \(\beta\), use \(\Lambda^2S\cong\varepsilon_{\mathbb C}\oplus\overline{\mathcal C}_{\mathbb C}\) and \(\Lambda^3S\cong S\).
	Writing \([\overline{\mathcal C}_{\mathbb C}]=5+d\eta\), the argument of Step~1 and \eqref{equ:g4-package-equation-bundles} give \(16\mid d\).
	The exterior-square identity then gives \(16\mid\beta(4-\beta)\), while the exterior-cube identity gives
	\[
	\frac{2\beta(\beta-2)(\beta-4)}{3}
	\equiv
	0
	\pmod{2^{15}}.
	\]
	From the first divisibility, we can write \(\beta=4q\).
	The \(2\)-adic valuation of the numerator in this congruence is \(6+\nu_2(q(q-1))\). Hence \(\beta\equiv0\) or \(4\pmod{2^{11}}\).
	Tensoring \(S,M\) with \(\mu\) changes the Spin structure, replacing \(\beta\) by \(4-\beta\).
	This preserves \eqref{equ:g4-high-m4-Morita}, so we may assume
	\begin{equation}\label{equ:g4-high-m4-beta}
		2^{11}\mid\beta.
	\end{equation}
	
	Using the \(\operatorname{Spin}(5)\)-equivariant identification \(\mathbb S^4\cong\mathbb HP^1\), we obtain \(S(\overline{\mathcal C})\cong\mathbb HP(S)\).
	Denote by \(\mathcal U\subset p^*S\) the tautological quaternionic line and by \(\mathcal M_\pm\) the multiplicity subbundles corresponding to the two Clifford volume signs.
	Then
	\[
	E^+
	\cong
	\operatorname{Hom}_{\mathbb H}(\mathcal M_+,\mathcal U)_{\mathbb R}
	\oplus
	\operatorname{Hom}_{\mathbb H}(\mathcal M_-,\mathcal U^\perp)_{\mathbb R}.
	\]
	Put \(q_i(M)=c_{2i}(M)\bmod2\), a class of degree \(4i\).
	By \eqref{equ:g4-high-m4-beta}, \(c(S)\equiv1\pmod2\), so \(q_1(S)=q_2(S)=0\).
	Thus the mod-\(2\) projective relation is \(z^2=0\), where \(z=q_1(\mathcal U)=q_1(\mathcal U^\perp)\).
	By the symplectic splitting principle, write \(v_1,\ldots,v_4\) for the degree-four roots of \(M=\mathcal M_+\oplus\mathcal M_-\).
	The real Hom bundle from a quaternionic line with root \(v_\alpha\) into \(\mathcal U\) or \(\mathcal U^\perp\) has total Stiefel--Whitney class \(1+z+v_\alpha\).
	Hence \(w(E^+)=\prod_{\alpha=1}^4(1+z+v_\alpha)\).
	As before, the relation \(z^2=0\) makes evaluation at \(z=0\) a ring map to the cohomology of the base.
	Equation \eqref{equ:g4-package-eigenspace-classes} then gives \(q(M)=1+t^{16}\).
	Since \(M\) is symplectic, \(c_1(M)=0\).
	The class \(c_1(\mu)\) generates \(H^2(\mathbb RP^{31};\mathbb Z)\cong\mathbb Z_2\), so \(\chi\) is even and \(q(M)=(1+t^2)^\chi=(1+t^4)^{\chi/2}\).
	Thus \((1+t^4)^{\chi/2} = 1+t^{16} = (1+t^4)^4\) modulo \(t^{32}\), and Lucas' theorem yields
	\begin{equation}\label{equ:g4-high-m4-chi}
		\chi\equiv8\pmod{16}.
	\end{equation}
	
	Finally, \eqref{equ:g4-high-m4-Morita} and \(\eta^2=-2\eta\) give
	\begin{equation}\label{equ:g4-high-m4-final}
		4\chi+8\beta-2\beta\chi\equiv0\pmod{2^{15}}.
	\end{equation}
	By \eqref{equ:g4-high-m4-chi}, \(\nu_2(4\chi)=5\).
	Combining this with \eqref{equ:g4-high-m4-beta} gives \(\nu_2(8\beta)\geq14\) and \(\nu_2(2\beta\chi)\geq15\).
	The left-hand side therefore has \(2\)-adic valuation exactly \(5\), a contradiction to the congruence.
	All three cases in \eqref{equ:g4-high-boundary-list} are excluded, proving \(m_1=1\).
\end{proof}

When both normalized slice polynomials admit Clifford presentations with the smaller multiplicity as parameter, the preceding arguments leave only \((1,2)\).
They also exclude \((1,1)\).
We turn to presentations whose Clifford parameter is the larger multiplicity.

For a Clifford parameter \(p>l-p-1>0\), the dimension table in \cite[\S3.5 and~\S4.3]{Ferus-Karcher-Munzner-1981} gives only
\[
(p,l-p-1)=(2,1),\ (4,3),\ (5,2),\ (6,1),\ (8,7),\ (9,6).
\]
The pairs \((4,3)\) and \((8,7)\) each give two families; every other pair gives one.
We denote the definite and indefinite \((4,3)\) families by \((4,3)_{\mathrm{def}}\) and \((4,3)_{\mathrm{indef}}\), respectively.
By \cite[\S6.5]{Ferus-Karcher-Munzner-1981}, the following pairs of families are congruent, with their focal labels exchanged:
\[
\begin{aligned}
	(2,1)&\longleftrightarrow(1,2),
	&\qquad (6,1)&\longleftrightarrow(1,6),\\
	(5,2)&\longleftrightarrow(2,5),
	&\qquad (4,3)_{\mathrm{indef}}&\longleftrightarrow(3,4).
\end{aligned}
\]
Hence each of these four families admits a Clifford presentation with the smaller multiplicity as parameter.

The remaining four families are the definite \((4,3)\), the \((9,6)\), and the two \((8,7)\) families \cite[\S6.6--\S6.7]{Ferus-Karcher-Munzner-1981}.
We exclude these families in the next proposition, using their original Clifford systems.
After these exclusions, both slice families admit presentations with the smaller parameter and the common focal labels.
The preceding results then leave only \((1,2)\) for \(g=4\), up to interchanging these labels.

\begin{proposition}\label[proposition]{prop:g4-OTFKM-reverse-exclusion}
	In the setting of \Cref{lem:SnSn-CPC-Twin}, assume \(g=4\).
	Neither slice family is congruent to an OT--FKM family of type \((4,3)_{\mathrm{def}}\), \((9,6)\), or \((8,7)\).
\end{proposition}

\begin{proof}
	Suppose that one slice family is congruent to one of the listed models.
	Choose the common focal labels from its original Clifford system.
	Write \((a,b)=(4,3),(8,7)\), or \((9,6)\), and put \(l=a+b+1\), so \(n=2l-1\).
	We first prove that the other slice family belongs to the same list.
	We then use bundle identities, characteristic classes, and \(K\)-theory to exclude each case.
	
	Take \(\mathscr P,u\) as in \Cref{lem:general-bi-CM}, with \(M_\pm=u^{-1}(\pm1)\), and keep the notation \(\overline M_\pm,\nu_h^\pm,\nu_v^\pm\).
	For the tautological lines on the projective factors, put \(s=w_1(\lambda_x)\), \(t=w_1(\lambda_y)\).
	By \Cref{cor:general-focal-Hessian}, the mixed Hessian gives \(\nu_h^\pm\cong\nu_v^\pm\).
	
	\medskip
	\noindent
	\emph{Step 1. Comparison of the focal fibers.}
	The positive focal fibers \(F_h,F_v\) are simply connected and have dimension \(d=n-a-1<n-1\).
	Since \(d<n\), the other projection \(F_h\to\mathbb S^n\) is null-homotopic.
	By homotopy lifting, \(F_h\hookrightarrow M_+\) factors through \(F_h\to F_v\), up to homotopy.
	By the Serre spectral sequences, both fiber inclusions induce integral homology isomorphisms below degree \(n-1\).
	Therefore \(F_h\to F_v\) is a homology equivalence. Since both spaces are simply connected, it is a homotopy equivalence.
	
	For the presentations \((3,4),(7,8),(6,9)\), the chosen labels give the standard negative focal submanifolds.
	Their diffeomorphism types are \(\mathbb S^3\times\mathbb S^7\), \(\mathbb S^7\times\mathbb S^{15}\), and \(\mathbb S^6\times\mathbb S^{15}\), respectively \cite[Theorem~2.1\textup{(i)}]{Qian-Tang-Yan-2023}.
	The positive focal submanifolds of the listed models are not homotopy equivalent to these products \cite[Theorems~2.3--2.4]{Qian-Tang-Yan-2023}.
	Consequently, the other slice family occurs in the same list and has the same \((a,b)\).
	
	\medskip
	\noindent
	\emph{Step 2. Bundle identities and projective relations.}
	The coefficient maps of the slices are even in the parameter.
	By \Cref{prop:orbit-bundle-principle}, they give congruence-frame bundles over \(\mathbb RP^{2l-1}\) with trivial real ambient bundles.
	The focal fibers and base spheres are simply connected, hence so are \(M_\pm\).
	Thus \(s,t\) are independent in \(H^1(\overline M_\pm;\mathbb Z_2)\).
	
	We first assume that the structure groups preserve the original Clifford spaces.
	In Steps 3--5, we verify this assumption before applying the identities obtained below.
	Let \(\overline{\mathcal C}^{\,h},\overline{\mathcal C}^{\,v}\) be the rank-\((a+1)\) equation bundles.
	On \(\mathbb RP_x^{2l-1}\times\mathbb RP_y^{2l-1}\), identify their pullbacks with their metric duals.
	The evaluation sections \(Q\mapsto\langle Qx,x\rangle\), \(R\mapsto\langle Ry,y\rangle\) vanish precisely on \(\overline M_+\).
	There, the Clifford identity \(\langle Qx,Rx\rangle=\langle Q,R\rangle\) and its vertical counterpart imply transversality.
	Thus both restricted equation bundles are identified with the normal bundle of \(\overline M_+\).
	
	The positive focal fiber is an \(\mathbb S^b\)-bundle over \(\mathbb S^{l-1}\), so \(M_+\) is \((b-1)\)-connected.
	The Cartan--Leray spectral sequence preserves polynomial classes in \(s,t\) through degree \(b\), so normal-bundle comparison gives
	\begin{equation}\label{equ:g4-reverse-equation-classes}
		\begin{aligned}
			w_j(\overline{\mathcal C}^{\,h})=w_j(\overline{\mathcal C}^{\,v})=0
			\quad (1\leq j\leq b),\qquad
			w_{a+1}(\overline{\mathcal C}^{\,h})=w_{a+1}(\overline{\mathcal C}^{\,v})=0.
		\end{aligned}
	\end{equation}
	The independence of \(s^j,t^j\) gives the vanishing of the lower classes.
	Both top classes represent the ambient mod-\(2\) Poincar\'e dual of \(\overline M_+\).
	As multiples of the independent classes \(t^{a+1},s^{a+1}\), they also vanish.
	
	For \(\alpha=h,v\), put \(\mathcal S_\alpha=S(\overline{\mathcal C}^{\,\alpha})\).
	Its tautological unit Clifford operator \(Q_\alpha\) has eigenspaces \(E_\alpha^\pm=\ker(Q_\alpha\mp I)\).
	Equality in the focal equation gives \(\overline M_-\cong P(E_h^+)\cong P(E_v^+)\).
	The embedding \(P\mapsto Px\) of \(Q_h^\perp\) into \(E_h^-\) has horizontal focal normal space as orthogonal complement.
	Since the embedding changes sign under \(x\mapsto-x\), the tautological line appears after projectivization.
	The vertical analogue and \Cref{cor:general-focal-Hessian} for \(-u\) give
	\begin{equation}\label{equ:g4-reverse-normal-comparison}
		\begin{aligned}
			\nu_h^-\oplus Q_h^\perp\cong\lambda_x\otimes E_h^-,\qquad
			\nu_v^-\oplus Q_v^\perp\cong\lambda_y\otimes E_v^-,
			\qquad \nu_h^-\cong\nu_v^-.
		\end{aligned}
	\end{equation}
	The pointwise calculations in \Cref{prop:g4-OTFKM-incidence-package} remain valid without the assumption \(a<b\).
	Write \(\overline{\mathcal C},Q,E^\pm\) for either side and \(p:S(\overline{\mathcal C})\to\mathbb RP^{2l-1}\) for its sphere-bundle projection.
	
	By \eqref{equ:g4-reverse-equation-classes}, the Gysin sequence shows that \(p^*\) is injective in mod-\(2\) cohomology.
	The projective-bundle theorem also gives injectivity of the composite pullback to \(\overline M_-\), where \(t^l\neq0\).
	If \(w(E_h^+)=w(E_v^+)=1\), the projective relations give the contradiction \(s^l=t^l=0\).
	This argument excludes \((4,3)_{\mathrm{def}}\) and both \((8,7)\) models below; for \((9,6)\), we restrict \eqref{equ:g4-reverse-normal-comparison} to a projective fiber.
	
	Let \(\lambda\) be the tautological real line on a projective parameter space and \(\mu=\lambda\otimes_{\mathbb R}\mathbb C\).
	Put \(\zeta=[\lambda]-1\) and \(\eta=[\mu]-1\).
	We use
	\[
	\widetilde K^0(\mathbb RP^{15})=\mathbb Z_{128}\langle\eta\rangle,\qquad
	\widetilde K^0(\mathbb RP^{31})=\mathbb Z_{32768}\langle\eta\rangle,\qquad
	\widetilde{KO}(\mathbb RP^{31})=\mathbb Z_{32768}\langle\zeta\rangle;
	\]
	see \cite{Atiyah-1967,Atiyah-Bott-Shapiro-1964}.
	Here \(\eta^2=-2\eta\), \(\zeta^2=-2\zeta\); complexification sends \(\zeta\) to \(\eta\), and realification sends \(\eta\) to \(2\zeta\).
	We carry out the characteristic-class calculations with the horizontal generator \(t\); the vertical calculations use \(s\).
	
	\medskip
	\noindent
	\emph{Step 3. The definite \((4,3)\) family.}
	On \(\operatorname{Mat}_2(\mathbb H)\), the positive focal submanifold is \(2^{-1/2}\operatorname{Sp}(2)\), and the negative one consists of unit rank-one matrices.
	The induced metric on \(\operatorname{Sp}(2)\) is bi-invariant; its isometries are
	\(Z\mapsto LZR^{-1}\) and \(Z\mapsto LZ^*R^{-1}\), with \(L,R\in\operatorname{Sp}(2)\).
	See \cite[Theorem~2.5(e) and Remark~2.7]{Dolcetti-Pertici-2023}.
	Moreover, \(\operatorname{Sp}(2)\) spans the real matrix space.
	Indeed, a matrix orthogonal to this group has zero pairing with its unitary polar factor. Its singular values therefore sum to zero, and the matrix vanishes.
	Thus an ambient linear map is determined by its restriction to the positive focal submanifold, and the full orthogonal stabilizer is
	\[
	H=G\rtimes\langle\tau\rangle,\qquad
	G=(\operatorname{Sp}(2)\times\operatorname{Sp}(2))/\langle(-I,-I)\rangle,\qquad
	\tau(Z)=Z^*.
	\]
	Since \(\tau\) has a ten-dimensional negative eigenspace, \(H\subset\operatorname{SO}(16)\).
	
	To reduce the structure group to \(G\) and thereby prevent factor interchange, we consider the associated double cover.
	A generator of \(\pi_1(G)\) lifts to \((e^{\mathrm i\theta}I,e^{\mathrm i\theta}I)\), \(0\leq\theta\leq\pi\).
	Entrywise conjugation by \(e^{\mathrm i\theta}\) gives four full rotations and hence represents zero in \(\pi_1(\operatorname{SO}(16))\).
	The inverse image of \(G\) in \(\operatorname{Spin}(16)\) thus has two components, with \(-1\) outside the identity component.
	Since a lift \(\widetilde\tau\) satisfies \(\widetilde\tau^2=(-1)^5=-1\), the inverse image of \(H\) has component group \(\mathbb Z_4\).
	Hence \(\pi_1(\operatorname{SO}(16)/H)\cong\mathbb Z_4\), whose order-two subgroup corresponds to \(\operatorname{SO}(16)/G\to\operatorname{SO}(16)/H\).
	Every homomorphism \(\mathbb Z_2\to\mathbb Z_4\) lands in this subgroup, so both parameter maps from \(\mathbb RP^{15}\) lift.
	
	The rank-five Clifford space transforms through the first \(\operatorname{Sp}(2)\) factor and is therefore \(G\)-invariant.
	Equation \eqref{equ:g4-reverse-equation-classes} gives \(w_2(\overline{\mathcal C})=0\).
	The pullback of \(\operatorname{Spin}(5)\to\operatorname{SO}(5)\) along \(G\to\operatorname{SO}(5)\) is \(\operatorname{Sp}(2)\times\operatorname{Sp}(2)\).
	Each parameter bundle lifts to this product and thus defines quaternionic rank-two bundles \(A,B\).
	They have complex rank four, and \(A\otimes_{\mathbb C}B\) is the trivial complexified ambient bundle.
	
	Put \(a_2=c_2(A)\bmod2\), \(b_2=c_2(B)\bmod2\), and write the complex torus roots as \(\pm x_1,\pm x_2\), \(\pm y_1,\pm y_2\).
	For the real ambient weights \(x_i+y_j,x_i-y_j\) we obtain
	\[
	w=\prod_{i,j=1}^{2}(1+x_i^2+y_j^2),
	\]
	whose degree-eight term is \(a_2^2+a_2b_2+b_2^2\).
	Since \(a_2,b_2\) are \(0\) or \(t^4\) on \(\mathbb RP^{15}\), ambient triviality and \(t^8\neq0\) force \(a_2=b_2=0\).
	The vector weights \(x_1+x_2,x_1-x_2\) give \(w_4(\overline{\mathcal C})=a_2\).
	Combining this with \eqref{equ:g4-reverse-equation-classes}, we obtain \(w(\overline{\mathcal C})=1\).
	
	Write \([A]-4=\alpha\eta\) and \([B]-4=\beta\eta\).
	Since \(c(A)\bmod2=(1+t^2)^\alpha\) and similarly for \(B\), the identities \(c_1(A)=c_1(B)=0\) and \(a_2=b_2=0\) imply \(4\mid\alpha,\beta\).
	Put \(\alpha=4k_A\), \(\beta=4k_B\).
	Since \(A\otimes B\) is trivial, we obtain
	\[
	0=4(\alpha+\beta)-2\alpha\beta
	=16(k_A+k_B-2k_Ak_B)\pmod{128}.
	\]
	Thus \(k_A+k_B\) is even, so \(c_4(A)\bmod2=k_At^8\) and \(c_4(B)\bmod2=k_Bt^8\) sum to zero.
	
	Over \(S(\overline{\mathcal C})\), the spinor bundle splits as \(A=H_+\oplus H_-\) into quaternionic lines.
	Writing \(h_\pm=c_2(H_\pm)\bmod2\), we have \(h_++h_-=a_2=0\), \(h_+h_-=c_4(A)\bmod2\), and hence \(h_+^2=c_4(A)\bmod2\).
	Since \(E^+\cong\operatorname{Hom}_{\mathbb H}(B,H_+)_{\mathbb R}\), the splitting principle gives
	\[
	w(E^+)=(1+h_++y_1^2)(1+h_++y_2^2).
	\]
	Consequently \(w_4(E^+)=b_2=0\) and \(w_8(E^+)=h_+^2+h_+b_2+c_4(B)=0\).
	The rank-eight bound, together with the generators of \(H^*(B\operatorname{Sp}(1)\times B\operatorname{Sp}(2);\mathbb Z_2)\) in degrees four and eight, excludes all other classes.
	Thus \(w(E^+)=1\) on both sides, contradicting Step 2.
	
	\medskip
	\noindent
	\emph{Step 4. The two \((8,7)\) families.}
	We shall recover the Clifford space from the positive focal cone. Its invariance under the full stabilizer then follows.
	Choose an irreducible symmetric Clifford system \(P_0,\ldots,P_8\) on \(S=\mathbb R^{16}\), with \(P_0\cdots P_8=I\).
	On \(S\oplus S\), set \(Q_i=\operatorname{diag}(P_i,\delta P_i)\).
	Here \(\delta=1,-1\) give the definite and indefinite models, respectively \cite[Sections~3.5 and~6.6]{Ferus-Karcher-Munzner-1981}.
	Put \(P(p)=\sum_i p_iP_i\) and \(h(u)=(\langle P_i u,u\rangle)_{i=0}^8\).
	In standard coordinates \(u=(u_1,u_2)\), the components are \(\lVert u_1\rVert^2-\lVert u_2\rVert^2\) and \(2\langle u_1,E_j u_2\rangle\), \(0\leq j\leq7\).
	For \(u_2\neq0\), the orthonormal basis \(E_j u_2/\lVert u_2\rVert\) gives \(\lVert h(u)\rVert^2=\lVert u\rVert^4\).
	The identity also holds at \(u_2=0\).
	For unit \(p\), therefore, \(h(u)=\lVert u\rVert^2p\) if and only if \(P(p)u=u\).
	The nonzero positive focal cone thus consists of equal-length pairs \((u,v)\) with
	\(u\in E_+(P(p))\) and \(v\in E_{-\delta}(P(p))\).
	
	Let \(I_2(F_+)\) be the symmetric matrices defining quadrics vanishing on this cone.
	For \(T=\left(\begin{smallmatrix}U&B\\B^{\mathsf T}&W\end{smallmatrix}\right)\in I_2(F_+)\), replacing \(v\) by \(-v\) gives \(\Pi_+(p)B\Pi_{-\delta}(p)=0\).
	Varying the unit vectors independently shows that the compressions of \(U,W\) are opposite scalars.
	The \(256\) Clifford monomials \(P_I\), \(|I|\leq4\), form an orthogonal basis of \(\operatorname{End}(S)\).
	Indeed, any nonempty product of fewer than nine generators has trace zero: conjugation by a suitable generator reverses its sign.
	Only degrees zero, one, and four are symmetric.
	Scalar compression to both \(P_i\)-eigenspaces gives \((U+P_iUP_i)/2\in\operatorname{span}\{I,P_i\}\).
	Each degree-four monomial commutes with an omitted generator \(P_i\), forcing its coefficient to vanish.
	Comparing the diagonal compressions now gives \(U=cI+P(z)\), \(W=-cI+\delta P(z)\).
	For \(\delta=1\), the equations at \(p,-p\) make \(B\) commute with every \(P_i\), hence scalar.
	For \(\delta=-1\), \(B\) anticommutes with every \(P_i\), hence with their odd product \(I\), so \(B=0\).
	
	Set \(\mathcal C=\operatorname{span}\{Q_0,\ldots,Q_8\}\), \(D_0=\operatorname{diag}(I,-I)\), and \(S_0=\left(\begin{smallmatrix}0&I\\I&0\end{smallmatrix}\right)\).
	Then
	\[
	I_2(F_+)=
	\begin{cases}
		\mathcal C\oplus\operatorname{span}\{D_0,S_0\},&\delta=1,\\
		\mathcal C\oplus\mathbb RD_0,&\delta=-1.
	\end{cases}
	\]
	The reverse inclusions follow from the eigenspace description of the cone.
	The summands commute, are trace-orthogonal, and have scalar squares.
	For \(T=Q+R\) with \(T^2=I\), subtracting the scalar part determined by the trace gives \(QR=0\).
	Nonzero summands are invertible, so \(Q=0\) or \(R=0\).
	The involutions form \(\mathbb S^8\sqcup\mathbb S^1\) or \(\mathbb S^8\sqcup\mathbb S^0\), with the Clifford sphere as their unique eight-dimensional component.
	The span of this component is therefore invariant under the full stabilizer and defines both rank-nine equation bundles.
	
	Equation \eqref{equ:g4-reverse-equation-classes} gives \(w_1=\cdots=w_7=0\), hence a Spin structure with real rank-sixteen spinor bundle \(S_9\).
	Each simple Clifford algebra factor is an endomorphism bundle of \(S_9\).
	Clifford-equivariant evaluation gives decompositions of the actual module bundles.
	The multiplicity bundle has real rank two in the definite case and splits into two real lines in the indefinite case.
	For any rank-sixteen real bundle \(A\) over \(\mathbb RP^{31}\), \(\zeta^2=-2\zeta\) gives
	\[
	[A]+[A\otimes\lambda]-32=16\zeta\neq0.
	\]
	Also, triviality of \(2A\) makes \([A]-16\) equal to \(0\) or \(16384\zeta\), hence \(w(A)=1\).
	
	In the indefinite case, the Clifford volume eigenspaces are \(S_9\otimes L_+\) and \(S_9\otimes L_-\).
	They cannot be interchanged, since the equation bundle is oriented.
	If \(L_+\not\cong L_-\), the summands differ by tensoring with \(\lambda\), contradicting the displayed identity and ambient triviality.
	Thus \(L_+\cong L_-\cong L\), with \(A=S_9\otimes L\) satisfying \(2A\cong\varepsilon^{32}\).
	Over \(S(\overline{\mathcal C})\), split \(S_9=D_+\oplus D_-\) into real rank-eight half-spinor bundles.
	The opposite Clifford signs give \(E^+=(D_+\otimes L)\oplus(D_-\otimes L)\cong p^*A\), so \(w(E^+)=1\).
	
	In the definite case, write the ambient module as \(S_9\otimes\Gamma\).
	Rank-two bundles are classified by \(w_1\) and the corresponding twisted Euler class.
	If \(w_1(\Gamma)=t\), then \(H^2(\mathbb RP^{31};\mathbb Z_t)=0\) forces \(\Gamma\cong\varepsilon\oplus\lambda\), contradicting the \(KO\)-identity.
	Otherwise \(H^2(\mathbb RP^{31};\mathbb Z)=\mathbb Z_2\) gives \(\Gamma\cong2L\), with \(L=\varepsilon\) or \(\lambda\).
	As before, \(A=S_9\otimes L\) satisfies \(2A\cong\varepsilon^{32}\) and \(w(A)=1\).
	By triality, the vector and two half-spinor representations of \(\operatorname{Spin}(8)\) have equal Stiefel--Whitney classes below degree eight \cite[\S4]{Mimura-Nishimoto-2007}.
	Since \(w_1=\cdots=w_7=0\) for \(Q^\perp\) and \((1+t)^8=1+t^8\),
	\(w(D_+\otimes L)=1+d_8\) and \(w(D_-\otimes L)=1+d'_8\).
	Taking their sum \(p^*A\) gives \(d_8=d'_8\) and \(d_8d'_8=0\).
	Since \(E^+=(D_+\otimes L)\oplus(D_+\otimes L)\), we have \(w(E^+)=(1+d_8)^2=1\).
	Thus \(w(E^+)=1\) in both the definite and indefinite cases on either side. This contradicts Step 2.
	
	\medskip
	\noindent
	\emph{Step 5. The \((9,6)\) family.}
	The homogeneous model for \(E_6/(\operatorname{Spin}(10)\cdot\operatorname{U}(1))\) lies in \(\Delta^+\cong\mathbb C^{16}\).
	Its positive focal submanifold is the unit pure-spinor orbit.
	We first reduce the structure group to \(\operatorname{Spin}(10)\) and then compare the normal bundles on a projective fiber.
	For an irreducible symmetric Clifford system \(P_0,\ldots,P_8\) on \(\mathbb R^{16}\), with product \(I\), set
	\[
	Q_i=\operatorname{diag}(P_i,-P_i)\quad(0\leq i\leq8),\qquad
	Q_9=\begin{pmatrix}0&I\\I&0\end{pmatrix}.
	\]
	Then \(J=Q_0\cdots Q_9=\left(\begin{smallmatrix}0&I\\-I&0\end{smallmatrix}\right)\) satisfies \(J^2=-I\), \(J^{\mathsf T}=-J\), and \(JQ_i=-Q_iJ\).
	The connected stabilizer is
	\[
	G=(\operatorname{Spin}(10)\times\operatorname{U}(1))/\langle(\omega,-\mathrm i)\rangle,
	\]
	where the central element \(\omega\) acts as \(\mathrm iI\) on \(\Delta^+\) \cite[Theorem~3.1]{Dominguez-Vazquez-2016}.
	The full orthogonal stabilizer normalizes \(G\), whose central Lie algebra is \(\mathbb RJ\), so it sends \(J\) to \(J\) or \(-J\).
	A complex-linear element normalizes \(\operatorname{Spin}(10)\) but cannot induce the diagram automorphism exchanging half-spin modules.
	Schur's lemma implies that it lies in \(G\).
	Exterior-spinor conjugation preserves the cone and norm, and its coset modulo \(G\) consists of all complex-antilinear elements.
	
	The punctured pure-spinor cone is smooth of complex codimension five, since the half-spin chart
	\[
	z\exp(\alpha)=z(1+\alpha+\alpha\wedge\alpha/2),
	\qquad z\neq0,\quad\alpha\in\Lambda^2\mathbb C^5,
	\]
	has complex dimension eleven.
	Antilinear stabilizers reverse its real normal orientation, whereas the connected group and antipodal map preserve it.
	For parameter-bundle component classes \(\delta_h t,\delta_v s\), with \(\delta_h,\delta_v\in\mathbb Z_2\), we obtain \(w_1(\nu_h^+)=\delta_h t\), \(w_1(\nu_v^+)=\delta_v s\).
	The mixed Hessian identifies these classes.
	By the independence of \(s,t\), we have \(\delta_h=\delta_v=0\), so both bundles reduce to \(G\).
	
	Let \(\mathcal V\) be either associated complex rank-sixteen ambient bundle, whose realification is trivial.
	The character \((g,\xi)\mapsto\xi^4\), with kernel \(\operatorname{Spin}(10)\), defines a line bundle \(\mathcal L\).
	This further reduction is therefore equivalent to the triviality of the line bundle.
	The intermediate quotient \(\widehat M_+=M_+/(x\mapsto-x)\) projects onto \(\mathbb RP_x^{31}\) with the unquotiented positive focal fiber.
	This \(\mathbb S^6\)-bundle over \(\mathbb S^{15}\) is five-connected, so pullback induces mod-\(2\) cohomology isomorphisms in degrees two and four.
	The horizontal parameter lies in \(\mathbb S_y^{31}\), where \(H^2(\mathbb S^{31};\mathbb Z)=0\).
	Its character line is therefore trivial, so the horizontal structure group reduces to \(\operatorname{Spin}(10)=[G,G]\).
		To identify its equation bundle, put \(\mathcal C=\operatorname{span}\{Q_0,\ldots,Q_9\}\). For \(i\ne j\), the Clifford relations give
		\[
		[Q_iQ_j,Q_k]=2(\delta_{jk}Q_i-\delta_{ik}Q_j).
		\]
		Thus the bivectors generate the standard rotations of \(\mathcal C\).
		The quartic depends on the sum of squares of the Clifford equations and is therefore preserved by their exponentials.
		Their Lie algebra is a copy of \(\mathfrak{so}(10)\) in \([\mathfrak g,\mathfrak g]\); both have dimension \(45\), so they coincide.
		The reduced group therefore preserves \(\mathcal C\), giving the rank-ten equation bundle \(\mathcal C^h\) over \(\mathbb S_y^{31}\).
	The transverse Clifford quadrics identify \(\nu_h^+\) with its pullback to \(\widehat M_+\); \(\operatorname{rank}\mathcal C^h=10<31\) gives \(w(\nu_h^+)=1\).
	For the vertical complex rank-five normal bundle \(\mathcal N\), the mixed Hessian gives \(\mathcal N_{\mathbb R}\cong\nu_h^+\), hence \(c(\mathcal N)\bmod2=1\).
	Real triviality also gives \(c(\mathcal V)\bmod2=1\).
	
	On a cover of the unit pure-spinor stabilizer, let \(W\) be the complex five-dimensional isotropic representation, with \(\delta^2=\det W\).
	The half-spin module is \(\delta\otimes(\Lambda^0W^*\oplus\Lambda^2W^*\oplus\Lambda^4W^*)\) \cite{Lawson-Michelsohn-1989}.
	Fixing the unit spinor imposes \(\xi\delta=1\).
	Then \(\widetilde W=\xi^2W\) descends through the central quotient, with
	\(\det\widetilde W=\xi^{10}\det W=\xi^8=\mathcal L^2\).
	The normal summand is
	\[
	\mathcal N=\Lambda^4W^*
	=\Lambda^4\widetilde W^*\otimes\mathcal L^2
	\cong\widetilde W.
	\]
	Thus
	\begin{equation}\label{equ:g4-reverse-pure-spinor-decomposition}
		\mathcal V|_{\widehat M_+}
		\cong
		\varepsilon_{\mathbb C}\oplus\mathcal N
		\oplus(\Lambda^2\mathcal N^*\otimes\mathcal L).
	\end{equation}
	Put \(\ell=c_1(\mathcal L)\bmod2\).
	Since the mod-\(2\) Chern classes of \(\mathcal N\) vanish, those of \(\Lambda^2\mathcal N^*\) also vanish.
	Its rank-ten twist by \(\mathcal L\) has total class \((1+\ell)^{10}\).
	Taking the second Chern class in \eqref{equ:g4-reverse-pure-spinor-decomposition} gives \(0=\binom{10}{2}\ell^2=\ell^2\).
	If \(\mathcal L\) were nontrivial on \(\mathbb RP^{31}\), then \(\ell^2=s^4\neq0\), and this class would remain nonzero after pullback to \(\widehat M_+\).
	By symmetry, \(\mathcal L\) is trivial on both sides.
	
	The rank-ten equation bundles are now defined, and \eqref{equ:g4-reverse-equation-classes} gives \(w_1=\cdots=w_6=w_{10}=0\).
	By the Wu formula, \(w_7=\operatorname{Sq}^1w_6=0\) and \(w_9=\operatorname{Sq}^1w_8=0\), since \(\operatorname{Sq}^1(t^8)=0\).
	To prove the vanishing of \(w_8\), regard \(E^+\) over \(S(\overline{\mathcal C})\) as the real rank-sixteen spinor bundle of \(Q^\perp\).
	For a rank-nine Spin bundle \(C\), \(w_8(S_9(C))=w_8(C)+w_4(C)^2\) \cite[(4.1)]{Mimura-Nishimoto-2007}.
	Hence \(w_8(E^+)=p^*w_8(\overline{\mathcal C})\).
	Since \(J\) anticommutes with \(Q\), we have \(E^-\cong E^+\), \(2E^+\cong\varepsilon^{32}\), and \(p^*(w_8(\overline{\mathcal C})^2)=0\).
	Gysin injectivity and \(t^{16}\neq0\) force \(w_8(\overline{\mathcal C})=0\), hence \(w(\overline{\mathcal C})=1\).
	
	Fix \(y_0\), choose a unit horizontal Clifford operator \(Q_0\), and put \(F_0=P(E_+(Q_0))\cong\mathbb RP^{15}\subset\mathbb RP_x^{31}\).
	Write \([\overline{\mathcal C}^{\,v}]-10=c_{\mathcal C}\zeta\) on \(\mathbb RP_x^{31}\).
	The identity \((1+s)^{c_{\mathcal C}}=w(\overline{\mathcal C}^{\,v})=1\) gives \(32\mid c_{\mathcal C}\).
	On \(F_0\), \(Q_h^\perp\) is constant and the vertical tautological line is trivial.
	Equation \eqref{equ:g4-reverse-normal-comparison} therefore gives
	\[
	[\nu_h^-]-7=16\zeta,\qquad
	[\nu_v^-]-7=([E_v^-]-16)-([\overline{\mathcal C}^{\,v}]-10).
	\]
	Write \([\mathcal V_v]-16=d_V\eta\) on \(\mathbb RP_x^{31}\).
	Real triviality gives \(2d_V\zeta=0\), hence \(d_V\equiv0\) or \(16384\pmod{32768}\).
	Both classes restrict to zero in \(\widetilde K^0(F_0)\).
	The map \(v+\mathrm i w\mapsto v+Jw\) identifies \((E_v^-)_{\mathbb C}\) with \(\mathcal V_v|_{F_0}\).
	Thus \([(E_v^-)_{\mathbb C}]-16=0\) on \(F_0\), and complexifying the normal identities with \(\nu_h^-\cong\nu_v^-\) gives
	\(16\eta=-c_{\mathcal C}\eta\) in \(\mathbb Z_{128}\langle\eta\rangle\).
	Thus \(c_{\mathcal C}\equiv-16\pmod{128}\), contrary to \(32\mid c_{\mathcal C}\).
	All the listed families have now been excluded.
\end{proof}

\subsection{Admissible multiplicities for \(g=3,4,6\)}

For \(g=3\), Cartan's classification, together with \Cref{prop:equal-angle-model-bundle-obstruction}, leaves the pairs \((2,2),(4,4),(8,8)\).
For \(g=4\), \Crefrange{prop:equal-angle-model-bundle-obstruction}{prop:g4-OTFKM-reverse-exclusion} leave only \((1,2)\), up to interchanging the common focal labels.
When \(g=6\), \Cref{prop:equal-angle-model-bundle-obstruction} and spherical isoparametric theory leave only \((1,1)\).
In the next proposition, we exclude the cubic pairs \((4,4)\) and \((8,8)\) and collect the three remaining cases.
The cases are realized by the octonion-type construction in \Cref{ex:octonion-type}, and their rigidity is proved in \Cref{sec:rigidity-C=0}.

\begin{proposition}\label[proposition]{prop:equal-angle-g346-multiplicity-reduction}
	In the setting of \Cref{lem:SnSn-CPC-Twin}, assume \(g\in\{3,4,6\}\).
	Then \(n=7\) and, up to interchanging the common focal labels,
	\[
		(g;m_1,m_2)\in\bigl\{(3;2,2),(4;1,2),(6;1,1)\bigr\}.
	\]
\end{proposition}

\begin{proof}
	\emph{(1) The case \(g=3\).}
	Cartan's classification gives
	\begin{equation}\label{equ:g3-multiplicity-list-new}
		m_1=m_2=\mu\in\{1,2,4,8\},\qquad n=3\mu+1;
	\end{equation}
	see \cite{Tkachev-2010}.
	The case \(\mu=1\) is excluded by \Cref{prop:equal-angle-model-bundle-obstruction}.
	
	Suppose \(\mu=4\), so \(n=13\).
	We shall obtain a contradiction by constructing two orthogonal unit tangent fields on \(\mathbb S^{13}\).
	The connected stabilizer of the quaternionic Cartan cubic is \(\operatorname{PSp}(3)\).
	By \Cref{prop:orbit-bundle-principle} and \(H^2(\mathbb S^{13};\mathbb Z_2)=0\), the model bundle lifts to a principal \(\operatorname{Sp}(3)\)-bundle \(\widetilde{\mathcal P}\).
	The fibration \(\operatorname{Sp}(2)\to\operatorname{Sp}(3)\to\mathbb S^{11}\) gives
	\[
	\pi_{12}(\operatorname{Sp}(2))
	\longrightarrow
	\pi_{12}(\operatorname{Sp}(3))
	\longrightarrow
	\pi_{12}(\mathbb S^{11})
	\overset{\partial}{\longrightarrow}
	\pi_{11}(\operatorname{Sp}(2))
	\longrightarrow
	\pi_{11}(\operatorname{Sp}(3)).
	\]
	Here \(\pi_{12}(\mathbb S^{11})\cong\mathbb Z_2\) \cite{Toda-1962} and \(\pi_{11}(\operatorname{Sp}(2))\cong\mathbb Z_2\) \cite[Table~4]{Maruyama-Oshima-2007}.
	For \(k\geq3\), \(\pi_{11}(\mathbb S^{4k+3})=\pi_{12}(\mathbb S^{4k+3})=0\).
	Hence the fibrations \(\operatorname{Sp}(k)\to\operatorname{Sp}(k+1)\to\mathbb S^{4k+3}\) induce isomorphisms on \(\pi_{11}\).
	Bott periodicity gives \(\pi_{11}(\operatorname{Sp}(3))\cong\pi_{11}(\operatorname{Sp})\cong\mathbb Z\) \cite{Atiyah-1967}.
	Since the last map is zero, \(\partial\) is an isomorphism.
	By exactness, \(\pi_{12}(\operatorname{Sp}(2))\to\pi_{12}(\operatorname{Sp}(3))\) is surjective.
	The clutching class of \(\widetilde{\mathcal P}\) therefore permits a reduction of the structure group to \(\operatorname{Sp}(2)\).
	
	Realize the ambient action as \(X\mapsto AXA^*\) on \(\operatorname{Herm}_0(3,\mathbb H)\), and choose
	\[
	X_0=\frac1{\sqrt6}
	\begin{pmatrix}
		-I_2&0\\
		0&2
	\end{pmatrix}.
	\]
	Then \(\operatorname{Sp}(2)\) fixes \(X_0\), whose focal orbit is \(\mathbb HP^2\).
	The reduced model bundle consequently defines a section of the corresponding focal fibration over \(\mathbb S^{13}\).
	The orthogonal decomposition
	\[
	\operatorname{Herm}_0(3,\mathbb H)
	=\mathbb RX_0\oplus\operatorname{Herm}_0(2,\mathbb H)\oplus\mathbb H^2
	\]
	identifies the last two summands with the spherical focal-normal representation and the tangent representation, respectively.
	The corresponding reduced bundles therefore satisfy
	\[
	\varepsilon^{14}\cong\varepsilon^1\oplus E\oplus F,\qquad
	\operatorname{rank}E=5,\qquad \operatorname{rank}F=8.
	\]
	The pullback of the mixed-Hessian isomorphism in \Cref{cor:general-focal-Hessian} along this section gives an isometric embedding of \(E\) in \(T\mathbb S^{13}\).
	Let \(K\) be its rank-eight orthogonal complement.
	Every rank-eight real bundle over \(\mathbb S^{13}\) admits a unit section.
	The only obstruction belongs to \(H^{13}(\mathbb S^{13};\pi_{12}(\mathbb S^7))\), and this group vanishes since \(\pi_{12}(\mathbb S^7)\cong\pi_5^S=0\) \cite{Toda-1962}.
	Choose unit sections of \(F\) and \(K\).
	The \(\operatorname{Sp}(2)\)-equivariant Hopf map
	\[
	\mathfrak h:\mathbb H^2\longrightarrow\operatorname{Herm}_0(2,\mathbb H),
	\qquad
	\mathfrak h(z)=\frac1{\sqrt2}\left(2zz^*-\lVert z\rVert^2I_2\right)
	\]
	satisfies \(\lVert\mathfrak h(z)\rVert^2=\lVert z\rVert^4\).
	Applying this map fiberwise to the section of \(F\) gives a unit section of \(E\).
	The image of this section under the mixed Hessian and the section of \(K\) are orthogonal unit tangent fields. This contradicts \(\operatorname{span}(\mathbb S^{13})=1\).
	
	Suppose \(\mu=8\), so \(n=25\).
	For \(\mathscr P\) from \Cref{lem:general-bi-CM}, put \(Q_x(y)=\mathscr P(x,y)\), \(x\in\mathbb S^{25}\).
	Each \(Q_x\) is a normalized octonionic Cartan cubic on \(\mathbb R^{26}\), with full orthogonal stabilizer \(F_4\) \cite[Proposition~5.9.4 and Theorem~7.2.1]{Springer-Veldkamp-2000}.
	Continuity and connectedness place them in a single \(\operatorname{SO}(26)\)-orbit \(\mathcal C\cong\operatorname{SO}(26)/F_4\).
	The coefficient map \(\mathcal Q:\mathbb S^{25}\to\mathcal C\), \(x\mapsto Q_x\), satisfies
	\begin{equation}\label{equ:g3-m8-antipodal-new}
		\mathcal Q(-x)=-\mathcal Q(x),
	\end{equation}
	since \(\mathscr P\) is cubic in \(x\).
	
	The central element \(-I\in\operatorname{SO}(26)\) acts freely by \(q\mapsto-q\).
	Put \(\mathcal B=\mathcal C/(q\sim-q)\cong\operatorname{PSO}(26)/F_4\).
	We claim that the class \(\alpha\in H^1(\mathcal B;\mathbb Z_2)\) of the double covering \(\mathcal C\to\mathcal B\) satisfies \(\alpha^2=0\).
	Since \(26\equiv2\pmod4\), the center of \(\operatorname{Spin}(26)\) is \(\mathbb Z_4\).
	Since it is simply connected and center-free, \(F_4\) lifts injectively to \(\widetilde F_4\subset\operatorname{Spin}(26)\), with trivial intersection with the center.
	Hence \(\operatorname{Spin}(26)/\widetilde F_4\to\mathcal B\) is the universal covering and has deck group \(\mathbb Z_4\).
	The intermediate cover corresponds to the order-two subgroup; hence \(\alpha\) lifts to \(H^1(\mathcal B;\mathbb Z_4)\).
	The Bockstein of \(0\to\mathbb Z_2\to\mathbb Z_4\to\mathbb Z_2\to0\) is \(\operatorname{Sq}^1\).
	Since it annihilates \(\alpha\), we have \(\alpha^2=\operatorname{Sq}^1\alpha=0\).
	By \eqref{equ:g3-m8-antipodal-new}, \(\mathcal Q\) descends to \(\overline{\mathcal Q}:\mathbb RP^{25}\to\mathcal B\).
	By antipodal equivariance, the square of double coverings is a pullback. Thus \(\overline{\mathcal Q}^{\,*}\alpha=a\), the generator of \(H^1(\mathbb RP^{25};\mathbb Z_2)\).
	It follows that \(a^2=0\), contradicting \(H^*(\mathbb RP^{25};\mathbb Z_2)=\mathbb Z_2[a]/(a^{26})\).
	This excludes \(\mu=8\), leaving \(\mu=2\) and \(n=7\).
	
	\medskip
	\noindent
	\emph{(2) The case \(g=4\).}
	The exceptional homogeneous pairs \((2,2),(4,5)\) are excluded by \Cref{prop:equal-angle-model-bundle-obstruction,prop:g4-exclude-exceptional-45}.
	Spherical classification leaves only OT--FKM families.
	Write \(l=a+b+1=k\delta(a)\), with Clifford parameter \(a\) and other multiplicity \(b\).
	If \(a=b\), then \(l=2a+1\) is odd, whereas \(\delta(a)\) is even for \(a\geq2\); thus only \((1,1)\) occurs.
	If \(a>b>0\), then \(a+2\leq l\leq2a\).
	The dimension table and \(\delta(a+8)=16\delta(a)\) give the six pairs listed before \Cref{prop:g4-OTFKM-reverse-exclusion}.
	The four focal reversals listed there give presentations with the smaller multiplicity as Clifford parameter \cite[\S\S6.5--6.7]{Ferus-Karcher-Munzner-1981}.
	The other four families, namely the definite \((4,3)\), the \((9,6)\), and the two \((8,7)\), are excluded by \Cref{prop:g4-OTFKM-reverse-exclusion}.
	
	Interchange the common focal labels, if necessary, so that \(m_1\leq m_2\).
	When \(m_1<m_2\), the positive focal codimension \(m_1+1\) fixes the sign of each normalized slice polynomial.
	Hence both polynomials admit symmetric Clifford presentations with parameter \(m_1\) and the common focal labels.
	By \Cref{prop:g4-OTFKM-m1-one}, \((1,1)\) is excluded and \(m_1=1\) forces \(m_2=2\).
	\Cref{prop:g4-OTFKM-m1-gt1-exclusion} excludes \(2\leq m_1<m_2\).
	Thus \((m_1,m_2)=(1,2)\) and \(n=7\).
	
	\medskip
	\noindent
	\emph{(3) The case \(g=6\).}
	Spherical isoparametric theory gives \(m_1=m_2=\mu\in\{1,2\}\) and \(n=6\mu+1\) \cite{Munzner-1980-1981,Abresch-1983}.
	\Cref{prop:equal-angle-model-bundle-obstruction} excludes \(\mu=2\), leaving \(\mu=1\) and \(n=7\).
\end{proof}

\Cref{tab:SnSm-multiplicity-cases} collects the exclusions and the models which realize the remaining cases.
The rigidity results cited there are proved in \Cref{sec:rigidity-C=0}.

\begin{table}[!htbp]
	\centering
	\caption{Multiplicity restrictions for \(g=3,4,6\).}
	\label{tab:SnSm-multiplicity-cases}
	\begingroup \footnotesize
	\renewcommand{\arraystretch}{1.32}
	\setlength{\tabcolsep}{5pt}
	\renewcommand{\tabularxcolumn}[1]{m{#1}}
	\hypersetup{linkcolor=black}
	\begin{tabularx}{\textwidth}{>{\raggedright\arraybackslash}m{0.32\textwidth}>{\centering\arraybackslash}m{0.20\textwidth}>{\raggedright\arraybackslash}X}
		\toprule
		\textbf{Slice data} & \textbf{Conclusion} & \textbf{Reference} \\
		\midrule
		\multicolumn{3}{l}{\textbf{\(g=3\)}} \\
		\addlinespace[1pt]
		\((1,1)\) & \(\times\) Excluded & \SnSmRef{Prop.}{prop:equal-angle-model-bundle-obstruction} \\
		\((2,2)\) & \(\checkmark\) \(M_{3,t}^{\mathbb O}\) & \SnSmRef{Prop.}{prop:rigidity-C0} \\
		\((4,4)\) & \(\times\) Excluded & Proof of \SnSmRef{Prop.}{prop:equal-angle-g346-multiplicity-reduction} \\
		\((8,8)\) & \(\times\) Excluded & Proof of \SnSmRef{Prop.}{prop:equal-angle-g346-multiplicity-reduction} \\
		\midrule
		\multicolumn{3}{l}{\textbf{\(g=4\)}} \\
		\addlinespace[1pt]
		Exceptional \((2,2)\) & \(\times\) Excluded & \SnSmRef{Prop.}{prop:equal-angle-model-bundle-obstruction} \\
		Exceptional \((4,5)\) & \(\times\) Excluded & \SnSmRef{Prop.}{prop:g4-exclude-exceptional-45} \\
		OT--FKM \((1,1)\) & \(\times\) Excluded & \SnSmRef{Prop.}{prop:g4-OTFKM-m1-one} \\
		OT--FKM \((1,2)\) & \(\checkmark\) \(M_{4,t}^{\mathbb O}\) & \SnSmRef{Prop.}{prop:g4-OTFKM-m1-one} and \SnSmRef{Prop.}{prop:rigidity-C0} \\
		OT--FKM \((1,m_2)\), \(m_2>2\) & \(\times\) Excluded & \SnSmRef{Prop.}{prop:g4-OTFKM-m1-one} \\
		OT--FKM \(2\leq m_1<m_2\) & \(\times\) Excluded & \SnSmRef{Prop.}{prop:g4-OTFKM-m1-gt1-exclusion} \\
		\midrule
		\multicolumn{3}{l}{\textbf{\(g=6\)}} \\
		\addlinespace[1pt]
		\((1,1)\) & \(\checkmark\) \(M_{6,t}^{\mathbb O}\) & \SnSmRef{Prop.}{prop:rigidity-C0} \\
		\((2,2)\) & \(\times\) Excluded & \SnSmRef{Prop.}{prop:equal-angle-model-bundle-obstruction} \\
		\bottomrule
	\end{tabularx}

	\medskip
	\noindent
	\begin{minipage}{\textwidth}
		\footnotesize For \(g=4\), the table uses the focal-label choices in the proof of \SnSmRef{Prop.}{prop:equal-angle-g346-multiplicity-reduction}.
		The \((3,4),(6,9),(7,8)\) presentations satisfy the hypotheses of \SnSmRef{Prop.}{prop:g4-OTFKM-incidence-package} and are excluded by \SnSmRef{Prop.}{prop:g4-OTFKM-m1-gt1-exclusion}.
		The four remaining reverse presentations are excluded by \SnSmRef{Prop.}{prop:g4-OTFKM-reverse-exclusion}.
	\end{minipage}
	\endgroup
\end{table}

\section{Rigidity for \(g=3,4,6\)}\label{sec:rigidity-C=0}

We prove \Cref{prop:rigidity-C0} in the three cases of \Cref{prop:equal-angle-g346-multiplicity-reduction}, thereby completing the global classification for \(C=0\) and \(g\in\{3,4,6\}\).

\begin{proposition}\label[proposition]{prop:rigidity-C0}\label[proposition]{prop:g3-22-rigidity}\label[proposition]{prop:SnSm-class-g6-6611-rigidity}\label[proposition]{prop:g4-OTFKM-12-rigidity}
	In the setting of \Cref{lem:SnSn-CPC-Twin}, assume \(g\in\{3,4,6\}\).
	Then \(n=7\), and \(\Sigma\) is ambiently congruent to an octonion-type hypersurface \(M_{g,t}^{\mathbb O}\), \(t\in(-1,1)\), from \Cref{ex:octonion-type}.
\end{proposition}

For \(g=3,6\), \Cref{subsec:rigidity-g3-g6} shows how the gradient spans of complex slices at null parameters recover octonionic multiplication.
For \(g=4\), \Cref{subsec:rigidity-g4} gives two global Clifford equations, whose compatibility reduces to orthogonal multiplication.
In either case, we determine the entire defining polynomial.
It then follows from \Cref{lem:general-bi-CM} and the connectedness proved in \Cref{ex:octonion-type} that \(\Sigma\) is an entire regular level.

In view of \Cref{prop:equal-angle-g346-multiplicity-reduction}, we work throughout on \(\mathbb S^7\times\mathbb S^7\).
Put \(a=\lVert x\rVert^2\) and \(b=\lVert y\rVert^2\), and let \(\mathscr P\) and \(u\) be given by \Cref{lem:general-bi-CM}.

\subsection{The cases \(g=3,6\)}\label{subsec:rigidity-g3-g6}

We complexify \(\mathbb R_x^8\) and \(\mathbb R_y^8\) to \(\mathbb C_x^8\) and \(\mathbb C_y^8\), respectively, and extend the inner products complex bilinearly.
Squared norms will denote the resulting quadratic forms.
For \(g=3,6\), the polynomial \(\mathscr P\) satisfies
\begin{equation}\label{eq:g36-defining-identities}
	\mathscr P\in\mathcal H_g(\mathbb R_x^8)\otimes\mathcal H_g(\mathbb R_y^8),\qquad
	\lVert \nabla_x\mathscr P\rVert^2=g^2a^{g-1}b^g,\qquad
	\lVert \nabla_y\mathscr P\rVert^2=g^2a^gb^{g-1}.
\end{equation}
Let \(\mathcal Q_x=\{a=0\}\subset\mathbb P(\mathbb C_x^8)\), \(\mathcal Q_y=\{b=0\}\subset\mathbb P(\mathbb C_y^8)\), and write \(\mathscr P_y=\mathscr P(\,\cdot\,,y)\) and \(\mathscr P_x=\mathscr P(x,\,\cdot\,)\).
For a nonzero null parameter put \(\mathcal K_y=\operatorname{span}_{\mathbb C}\{\nabla_x\mathscr P(x,y)\mid x\in \mathbb C_x^8\}\).

We first extend the congruence of slices to complex parameters and estimate their vanishing orders; see \Cref{lem:complex-slice-congruence,lem:null-slice-data}.
By \Cref{lem:g3-isotropic-null-support,lem:g6-isotropic-null-support}, \(\mathcal K_y\) is then a maximal isotropic four-plane for a general null parameter.
For the cubic case, we use an integral Cartan model. For the sextic case, \Cref{lem:g6-cubic-substitution} controls the degeneration of the Clifford--Hopf representation.
Finally, \Cref{lem:null-support-reconstruction} reconstructs \(\mathscr P\) from these four-planes and gives its octonion-type normal form.

\begin{lemma}\label[lemma]{lem:complex-slice-congruence}
	Let \(\mathscr P\) be a real bihomogeneous polynomial on \(\mathbb R_x^8\times\mathbb R_y^8\) such that the slices \(\mathscr P(\,\cdot\,,y)\), \(y\in\mathbb S^7\), represent only finitely many orthogonal congruence classes.
	Then, for every \(y\in \mathbb C_y^8\) with \(\langle y,y\rangle=1\), the slice is orthogonally congruent over \(\mathbb C\) to one of the real slices.
	The congruence transformations may be chosen holomorphically on local neighborhoods in this complex quadric.
\end{lemma}

\begin{proof}
	Equip the coefficient space with the Hermitian extension of an \(\operatorname{O}(8)\)-invariant real inner product.
	The moment map vanishes at every real polynomial, since the infinitesimal \(\operatorname{SO}(8)\)-action is real and skew-adjoint.
	By the Kempf--Ness criterion \cite{Kempf-Ness-1979}, its \(\operatorname{SO}(8,\mathbb C)\)-orbit is closed, and its \(\operatorname{O}(8,\mathbb C)\)-orbit is a finite union of such closed orbits.
	The coefficient map \(y\mapsto\mathscr P(\,\cdot\,,y)\) sends the real sphere into this finite union.
	Since the real sphere is Zariski dense in \(\{\langle y,y\rangle=1\}\), the coefficient map sends the complex quadric into the same union.
	Each orbit is open in the union, and its projection is a holomorphic submersion.
	The desired congruences are given by local holomorphic sections.
\end{proof}

\begin{lemma}\label[lemma]{lem:null-slice-data}\label[lemma]{lem:g6-null-slice-data}
	Every nonnull complex slice is a nonzero scalar multiple of an orthogonal translate of \(\Phi_g\). Its restriction to the opposite null quadric vanishes to order at most two for \(g=3\) and at most four for \(g=6\).
	At a general null parameter, one has \(\dim\mathcal K_y\geq4\).
	When \(g=6\), the generic null slice is irreducible over \(\operatorname{Frac}(\mathbb C[y]/(b))\) and geometrically squarefree.
	For the standard sextic slice, the loci where the order is at least three and at least four are, respectively, \(\mathbb P^3\times\mathbb P^1\) and \(\mathbb P^1\times\mathbb P^1\), with the embeddings specified below.
\end{lemma}

\begin{proof}
	The real classifications \cite{Tkachev-2010,Siffert-2015} and \Cref{lem:complex-slice-congruence}, together with homogeneity, give the stated normal forms for every nonnull complex parameter in either variable.
	
	First consider \(g=3\).
	On \(\mathfrak{sl}_3(\mathbb C)\), write \(E_{ij}\) for the matrix units and put \(q_0(X)=\operatorname{tr}(X^2)\) and \(\Phi(X)=\sqrt6\operatorname{tr}(X^3)\).
	On \(q_0=0\), Cayley--Hamilton shows that a zero of \(\Phi\) is nilpotent.
	At a regular nilpotent matrix, \(q_0\) and \(\Phi\) have independent differentials because \(X\) and \(X^2\) are independent.
	Hence the restriction vanishes to order one.
	A rank-one nilpotent matrix is conjugate to \(E_{13}\), where the differential of \(\Phi\) vanishes.
	The curve \(E_{13}+s(E_{21}+E_{32})\) lies on \(q_0=0\) and has \(\Phi=3\sqrt6\,s^2\).
	This proves the bound of two for the cubic contact order.
	
	Next consider \(g=6\).
	The standard complex module is \(\operatorname{Sym}^3\mathbb C^2\otimes\mathbb C^2\); write its elements as pairs of binary cubics \((f_1,f_2)\).
	If \(\omega\) is the invariant alternating form on \(\operatorname{Sym}^3\mathbb C^2\), the invariant quadratic form is \(q(f_1,f_2)=\omega(f_1,f_2)\).
	Let \(Q=\{q=0\}\subset\mathbb P(\operatorname{Sym}^3\mathbb C^2\otimes\mathbb C^2)\).
	Chevalley restriction for the symmetric pair \((G_2,\operatorname{SO}(4))\) gives the invariant ring \(\mathbb C[q,\Phi_6]\) for the connected semisimple group \(G_0=(\operatorname{SL}_2\times \operatorname{SL}_2)/\{(I,I),(-I,-I)\}\) \cite{Kostant-Rallis-1971}.
	The resultant is a degree-six invariant and is not a multiple of \(q^3\): the pair \((z^3+z,1-3z^2)\) has \(q=0\) and no common root.
	Consequently \(\Phi_6\bmod q\) is a nonzero scalar multiple of \(\operatorname{Res}(f_1,f_2)\).
	At a pair satisfying \(\deg\gcd(f_1,f_2)=1\), the resultant hypersurface is smooth. Moreover, the differential of the resultant is not proportional to \(dq\).
	Indeed, under \(\omega\), both components of this differential lie in the root's evaluation line.
	Otherwise both cubics would belong to the same pure-cube line.
	The restriction therefore vanishes to order one.
	For \(f_1=hu\), \(f_2=hv\), where \(h\) is quadratic and \(u,v\) are independent linear forms, expansion of the alternating pairing gives \(\omega(hu,hv)=c\operatorname{disc}(h)(u\wedge v)\), with \(c\neq0\).
	Consequently, a pair with exactly two common roots, counted with multiplicity, can lie on \(q=0\) only if \(h\) is a square.
	Such a pair is equivalent to \((z^3,z^2)\). Its Sylvester matrix has corank two, so the differential of the resultant vanishes.
		The curve \((z^3+s,z^2)\) lies on \(q=0\) and has resultant \(s^2\) up to sign. Thus the order on \(Q\) is exactly two.
	
	The remaining pairs are proportional and form \(B=\mathbb P^3\times\mathbb P^1\), with \(\mathcal O_Q(1)|_B=\mathcal O_B(1,1)\).
	Send such a pair to \((h,0)\), and normalize the root type of \(h\) to \(z^3+z\), \(z^3+z^2\), or \(z^3\).
	For \(f_1=a_0z^3+a_1z^2+a_2z+a_3\) and \(f_2=b_0z^3+b_1z^2+b_2z+b_3\), the equation \(q=0\) on \(a_0\neq0\) is \(b_3=(a_1b_2-a_2b_1+3a_3b_0)/(3a_0)\).
	Substitute into the Sylvester determinant, with three shifted rows of \((a_0,a_1,a_2,a_3)\) followed by three of \((b_0,b_1,b_2,b_3)\).
	Let \(\alpha_i,\beta_i\) be the increments of \(a_i,b_i\) at \((h,0)\), eliminating \(b_3\) as above.
	Up to nonzero constants, the initial terms are
	\begin{equation}\label{eq:g6-contact-initial-terms}
		\begin{array}{c|c|l}
			h&\text{order on }Q&\text{initial term}\\ \hline
			z^3+z&3&-\beta_1(9\beta_0^2+16\beta_1^2-18\beta_0\beta_2+9\beta_2^2)\\
			z^3+z^2&3&-\beta_2^2(3\beta_0-3\beta_1+2\beta_2)\\
			z^3&4&-\alpha_3\beta_2^3.
		\end{array}
	\end{equation}
	Since these are all possible root types, the maximum vanishing order is four.
	The locus of order at least three is \(B\), and the order-four locus is \(T=\{[s\ell^3,t\ell^3]\}\cong\mathbb P^1\times\mathbb P^1\).
	Equation \eqref{eq:g6-contact-initial-terms} also shows that the transverse cubic is squarefree at a general point of \(B\).
	
	We next show that the generic null slice is irreducible for \(g=6\).
	The affine quadric cone ring \(R_X=\mathbb C[y]/(b)\) is factorial: its divisor class group is \(\operatorname{Pic}(\mathcal Q_y)/\mathbb Z[\mathcal O_{\mathcal Q_y}(1)]=0\).
	The invariant-ring description above gives \(\mathbb C[y]^{G_0}=\mathbb C[b,\Phi_6]\).
	Exactness of invariants yields \(R_X^{G_0}=\mathbb C[\overline\Phi_6]\).
	Connectedness implies that any proper prime factor of \(\overline\Phi_6\) would generate an invariant principal ideal.
	Since the units are constant and \(G_0\) has no nontrivial characters, the factor itself would be invariant.
	This is impossible, because every nonconstant invariant has degree at least six.
	The standard sextic is also irreducible, since homogeneous proper factors would remain proper modulo the norm; harmonicity prevents any factor from vanishing there.
	
	Put \(p=\mathscr P\bmod b\).
	Since \(R_X[x]\) is factorial and \(p\) is bihomogeneous, a proper factorization can be chosen bihomogeneous.
	Two factors with positive \(y\)-degree would contradict the irreducibility of \(\mathscr P_x\bmod b\) for a general nonnull \(x\).
	A nonconstant factor of \(y\)-degree zero has its zero set contained in \(a=0\), since \(\mathscr P_x\bmod b\neq0\) for every nonnull \(x\).
	It is therefore a positive power of \(a\), up to scalar, contradicting the harmonicity in \eqref{eq:g36-defining-identities} and the Fischer intersection \((\mathcal H_6(\mathbb C_x^8)\otimes R_X)\cap aR_X[x]_4=0\).
	Thus \(p\) is irreducible in \(R_X[x]\), hence primitive and irreducible over \(\operatorname{Frac}(R_X)\) by Gauss' lemma.
	The asserted geometric squarefreeness follows in characteristic zero.
	
	Finally, observe that both contact bounds are strictly smaller than \(g\).
	Suppose the generic span has dimension \(r\leq3\), and choose a local holomorphic frame \(e_1(y),\ldots,e_r(y)\) on a constant-rank open set.
	Vanishing of derivatives in \(\mathcal K_y^\perp\) gives \(\mathscr P(x,y)=p_y(\langle x,e_1(y)\rangle,\ldots,\langle x,e_r(y)\rangle)\), with \(p_y\) homogeneous of degree \(g\) and holomorphic in \(y\).
	Fix a parameter \(y_0\). The annihilator has dimension at least five and therefore contains \(x_0\) with \(a(x_0)\neq0\).
	All arguments of \(p_y\) vanish at \(y_0\).
	Thus \(\mathscr P(x_0,\,\cdot\,)|_{\mathcal Q_y}\) has order at least \(g\), contrary to the contact bounds.
\end{proof}

We now show that \(\mathcal K_y\) is a maximal isotropic four-plane at a general null parameter. We treat \(g=3\) first, and then \(g=6\).

\begin{lemma}\label[lemma]{lem:g3-isotropic-null-support}
	If \(g=3\), the generic null slice is geometrically irreducible, and the span of its gradients is a maximal isotropic four-plane.
\end{lemma}

\begin{proof}
	We use the Cartan cubic \(\Phi\), the trace form \(q_0\), and the matrix units \(E_{ij}\) from the proof of \Cref{lem:null-slice-data}.
	Fix a general null \(y_0\), choose a null \(y_-\) with \(2\langle y_0,y_-\rangle=1\), and put \(R=\mathbb C[[t]]\), \(K=\mathbb C((t))\), and \(p_t(x)=\mathscr P(x,y_0+ty_-)\).
	We take adjoints with respect to the source bilinear form and the trace pairing on \(\mathfrak{sl}_3(K)\).
	Since \(b(y_0+ty_-)=t\), \Cref{lem:complex-slice-congruence} and homogeneity provide a point over \(\overline K\) satisfying \(p_t=\Phi\circ A\) and \(A^*A=tI\).
	
	We first show that this isomorphism can be defined over \(K\).
	The simultaneous stabilizer of \(q_0\) and \(\Phi\) is \(\operatorname{PGL}_3\rtimes\langle\tau\rangle\), where \(\tau(X)=X^{\mathsf T}\).
	Indeed, polarization recovers the trace-free Jordan product \(X*Y=(XY+YX)/2-\operatorname{tr}(XY)I/3\).
	Extending a stabilizer to fix \(I\) gives an automorphism of the full \(3\times3\) matrix Jordan algebra \(M_3^+\), with product \(X\circ Y=(XY+YX)/2\).
	The images of the three diagonal matrix units are rank-one Jordan-orthogonal idempotents with sum \(I\).
	Their associative products also vanish.
	Indeed, multiplying \(PQ+QP=0\) on either side by \(P\) gives \(PQ=QP=0\).
	After conjugation, the automorphism therefore fixes the three diagonal units.
	Each off-diagonal Peirce space is \(\operatorname{span}\{E_{ij},E_{ji}\}\), whose square-zero vectors lie on the two coordinate lines.
	The identity \(2E_{12}\circ E_{23}=E_{13}\) forces the permutations to be compatible. Thus at most one transposition and scalars with \(c_{13}=c_{12}c_{23}\) remain.
	The scalars on opposite units are reciprocal, and the remaining action is therefore diagonal conjugation.
	Conjugations have determinant one, while transposition has a three-dimensional negative eigenspace and determinant \(-1\).
	
	The scheme of Cartan isomorphisms is a torsor under this stabilizer.
	In fixed constant bases, \((\det A)^2=t^8d_0\) with \(d_0\in\mathbb C^*\), so both determinant values \(\pm\sqrt{d_0}\,t^4\) lie in \(K\).
	For either fixed value, we obtain a geometrically nonempty \(\operatorname{PGL}_3\)-torsor over \(K\).
	Here \(\operatorname{Br}(K)=0\).
	Every finite extension is \(\mathbb C((s))\), with \(t=s^d\) after changing the uniformizer.
	Its norm map is surjective: \(N(s)=(-1)^{d-1}t\), and every unit of \(\mathbb C[[t]]\) has a \(d\)-th root.
	The cyclic description of the relative Brauer group and the classification of \(\operatorname{PGL}_3\)-torsors by central simple algebras therefore give a \(K\)-point.
	See \cite[Theorem~2.4.3 and Corollaries~4.7.4--4.7.6]{Gille-Szamuely-2017}.
	Thus there is a \(K\)-linear isomorphism \(A:K_x^8\to\mathfrak{sl}_3(K)\) with
	\begin{equation}\label{equ:g3-22-rigidity-Cartan-model}
		p_t(x)=\Phi(Ax),\qquad A^*A=tI.
	\end{equation}
	Only general null \(y_0\) will be needed in this construction.
	
	Let \(L=A(R^8)\), let \(B(X,Z)=\operatorname{tr}(XZ)\), and let \(\mathscr C\) be the symmetric polarization with normalization \(\mathscr C(X,X,X)=\operatorname{tr}(X^3)\).
	Write \(L^\#=\{Z\in\mathfrak{sl}_3(K)\mid B(Z,L)\subset R\}\) for the trace-dual lattice.
	Equation \eqref{equ:g3-22-rigidity-Cartan-model} gives \(L^\#=t^{-1}L\) and \(\mathscr C(L,L,L)\subset R\).
	Put \(\mathcal O=tL\) and let \(*\) denote the trace-free Jordan product on \(\mathfrak{sl}_3(K)\), characterized by \(B(X*Y,Z)=\mathscr C(X,Y,Z)\).
	Then \(B(\mathcal O,\mathcal O)\subset t^3R\), \(\mathscr C(\mathcal O,\mathcal O,\mathcal O)\subset t^3R\), and \(\mathcal O*\mathcal O\subset\mathcal O\).
	The unital Jordan order \(RI\oplus\mathcal O\) generates a finite associative \(R\)-algebra \(\mathcal A\subset \operatorname{Mat}_3(K)\).
	Indeed, \(uv=-vu+2(u\circ v)\) and \(u^2=u\circ u\) express words in an \(R\)-basis as \(R\)-linear combinations of squarefree ordered words.
	The full finite torsion-free \(R\)-module \(E_0:=\mathcal A R^3\) is free of rank three.
	Choosing an \(R\)-basis of \(E_0\) gives \(\mathcal A\subset\operatorname{End}_R(E_0)\), and hence \(\mathcal O\subset\mathfrak{sl}(E_0)\cong\mathfrak{sl}_3(R)\).
	
	Set \(N=(\mathcal O+t\mathfrak{sl}_3(R))/t\mathfrak{sl}_3(R)\subset\mathfrak{sl}_3(\mathbb C)\).
	By the trace estimates and Jordan closure, \(N\) is closed under \(*\), is totally isotropic for \(B\), and satisfies \(\operatorname{tr}(X^3)=0\) for every \(X\in N\).
	Since \(\operatorname{tr}(X)=\operatorname{tr}(X^2)=0\), the Cayley--Hamilton identity gives \(X^3=0\), so every element of \(N\) is nilpotent.
	Recall that \(X*Y=(XY+YX)/2-\operatorname{tr}(XY)I/3\).
	For \(J_0=E_{12}+E_{23}\) and any trace-free matrix \(X=(x_{ij})\), this formula gives
	\[
	B(J_0*X,J_0*X)=\frac{x_{21}^2-x_{21}x_{32}+x_{32}^2}{6}+\frac{x_{31}x_{22}}2.
	\]
	
	If \(N\) contains a rank-two element, conjugation puts it in the form \(J_0\), and Jordan closure gives \(J_0^2=E_{13}\in N\).
	For \(X\in N\), total isotropy gives \(x_{21}+x_{32}=B(J_0,X)=0\) and \(x_{31}=B(J_0^2,X)=0\).
	Since \(J_0*X\in N\), the preceding identity then yields \(0=B(J_0*X,J_0*X)=x_{21}^2/2\).
	Thus \(x_{21}=x_{32}=x_{31}=0\), and nilpotence forces the diagonal entries to vanish.
	Consequently, \(N\subset\langle E_{12},E_{23},E_{13}\rangle\), with \(\langle J_0,J_0^2\rangle\subset N\).
	If every nonzero element of \(N\) has rank one, the sum of two rank-one tensors has rank two whenever both their image lines and their kernel hyperplanes are distinct.
	Hence either all image lines coincide, or two distinct image lines have the same kernel hyperplane.
	In the latter case, comparison with these two elements forces every other element to share their kernel.
	Transposition interchanges the alternatives.
	For common image \(\mathbb Cv\), nilpotence gives \(N\subset v\otimes\{\lambda\in(\mathbb C^3)^*\mid \lambda(v)=0\}\), a two-dimensional space.
	It follows that, up to conjugation and transposition, the possibilities for \(N\) are
	\[
	0,\quad
	\langle E_{13}\rangle,\quad
	\langle E_{12},E_{13}\rangle,\quad
	\langle J_0,J_0^2\rangle,\quad
	\langle E_{12},E_{23},E_{13}\rangle.
	\]
	These operations preserve \(\Phi\), \(B\), \(\mathscr C\), and \(*\).
	We compose \(A\) accordingly and retain the notation.
	
	For an integer triple \(r=(r_1,r_2,r_3)\), put \(E_r=\bigoplus_{i=1}^3t^{r_i}Re_i\).
	The inclusion \(\mathcal O\subset t\mathfrak{sl}(E_r)\) is equivalent to \(\operatorname{ord}_t(x_{ij})+r_j-r_i\geq1\) for every \(X=(x_{ij})\in\mathcal O\) and every \(i,j\).
	When \(N=0\), this condition holds with \(r=(0,0,0)\).
	
	Suppose first that \(N\) contains \(J_0\), and choose \(D\in\mathcal O\) with \(D\bmod t=J_0\).
	The vectors \(D^2e_3,De_3,e_3\) form an \(R\)-basis whose change-of-basis matrix is congruent to \(I\) modulo \(t\).
	The change of basis preserves \(N\), as well as the trace and Jordan identities.
	Compose \(A\) with the induced conjugation.
	Put \(\alpha=\operatorname{tr}(D^2)/2\in t^3R\) and \(\beta=\operatorname{tr}(D^3)/3\in t^3R\).
	Cayley--Hamilton gives \(D^3=\alpha D+\beta I\), hence \(D=J_0+\alpha E_{21}+\beta E_{31}\) in this basis.
	For every \(X=(x_{ij})\in\mathcal O\), multiplication gives
	\[
	\begin{aligned}
		B(D,X)=x_{21}+x_{32}+\alpha x_{12}+\beta x_{13},\quad
		B(D*D,X)=x_{31}+\alpha(x_{11}+x_{22})+\beta(x_{12}+x_{23}).
	\end{aligned}
	\]
	Since both pairings lie in \(t^3R\), we obtain \(x_{21}+x_{32}\in t^3R\) and \(x_{31}\in t^3R\).
	Since \(D\equiv J_0\pmod{t^3}\), the identity for \(B(J_0*X,J_0*X)\) now gives \(B(D*X,D*X)\equiv x_{21}^2/2\pmod{t^3}\).
	As \(D*X\in\mathcal O\), the left side lies in \(t^3R\), so \(x_{21}^2\in t^3R\) and \(x_{21}\in t^2R\).
	We have therefore shown that \(x_{32}\in t^2R\) and \(x_{31}\in t^3R\).
	Together with the strictly upper-triangular reduction of \(\mathcal O\), these estimates show that \(r=(0,1,2)\) works in both cases containing \(J_0\).
	
	Next suppose that \(N=\langle E_{12},E_{13}\rangle\), and choose \(D=(d_{ij}),H=(h_{ij})\in\mathcal O\) reducing to \(E_{12},E_{13}\), respectively.
	Write \(D=E_{12}+tD_1\bmod t^2\) and \(H=E_{13}+tH_1\bmod t^2\).
	Comparing the coefficients of \(t\) in \(B(D,D),B(D,H),B(H,H)\in t^3R\) gives \((D_1)_{21}=(H_1)_{31}=0\) and \((D_1)_{31}=-(H_1)_{21}=:\kappa\).
	Since \(E_{12}*E_{13}=0\), one has \(D*H=tS\bmod t^2\), where \(S=E_{12}*H_1+D_1*E_{13}\).
	By the preceding relations, \(S_{21}=S_{31}=S_{32}=0\), and the diagonal entries are \((0,-\kappa/2,\kappa/2)\).
	Thus \(B(D*H,D*H)\equiv\kappa^2t^2/2\pmod{t^3}\), and Jordan closure and the trace estimate imply \(\kappa=0\).
	Hence \(d_{21},d_{31},h_{21},h_{31}\in t^2R\).
	For \(X\in\mathcal O\), subtract constant multiples of \(D\) and \(H\) to obtain \(Y\in\mathcal O\cap t\mathfrak{sl}_3(R)\).
	The congruences \(B(D,Y)\equiv y_{21}\pmod{t^2}\) and \(B(H,Y)\equiv y_{31}\pmod{t^2}\) and the trace estimate give \(y_{21},y_{31}\in t^2R\).
	Adding back the chosen lifts gives \(x_{21},x_{31}\in t^2R\) for every \(X\in\mathcal O\). Thus \(r=(0,1,1)\) satisfies the required entrywise condition.
	
	Finally suppose that \(N=\langle E_{13}\rangle\), and choose \(D=(d_{ij})\in\mathcal O\) with \(D\bmod t=E_{13}\).
	The coefficient of \(t\) in \(B(D,D)\in t^3R\) gives \(d_{31}\in t^2R\).
	For \(X\in\mathcal O\), subtract a constant multiple of \(D\) to obtain \(Y\in\mathcal O\cap t\mathfrak{sl}_3(R)\).
	Then \(B(D,Y)\equiv y_{31}\pmod{t^2}\) yields \(x_{31}\in t^2R\).
	Put \(c=x_{13}\bmod t\), \(d=t^{-1}x_{21}\bmod t\), and \(h=t^{-1}x_{32}\bmod t\), and let \(\mathcal S\subset\mathbb C^3\) be the linear image of \(\mathcal O\) under \(X\mapsto(c,d,h)\).
	Using \(\operatorname{tr}(X^3)=3\det X\) and \(x_{31}\in t^2R\), expansion of the determinant gives \(\operatorname{tr}(X^3)\equiv3cdh\,t^2\pmod{t^3}\).
	Thus \(cdh\) vanishes identically on \(\mathcal S\), whereas \(c|_{\mathcal S}\neq0\) because \(D\bmod t=E_{13}\).
	Since \(\mathbb C[\mathcal S]\) is an integral domain, either \(d\) or \(h\) vanishes identically on \(\mathcal S\).
	Consequently, either \(x_{21}\in t^2R\) for every \(X\in\mathcal O\), or \(x_{32}\in t^2R\) for every such \(X\).
	We may accordingly take \(r=(0,1,1)\) or \(r=(0,0,1)\).
	
	With the appropriate triple \(r\), set \(\Lambda=\mathfrak{sl}(E_r)\).
	The trace pairing on \(\operatorname{End}_R(E_r)\) is perfect.
	The orthogonal decomposition \(\operatorname{End}_R(E_r)=RI\oplus\Lambda\), with \(B(I,I)=3\in R^\times\), gives \(\Lambda^\#=\Lambda\).
	The preceding estimates yield \(\mathcal O\subset t\Lambda\), hence \(L\subset\Lambda\).
	Taking trace duals gives \(\Lambda\subset L^\#=t^{-1}L\), so
	\[
	t\Lambda\subset L\subset\Lambda.
	\]
	
	The trace pairing induces a perfect pairing between \(\Lambda/L\) and \(L^\#/\Lambda\).
	Since \(L^\#=t^{-1}L\), the module \(L^\#/L\) has length eight, and hence \(\operatorname{length}(\Lambda/L)=4\).
	The exact sequence \(0\to L/t\Lambda\to\Lambda/t\Lambda\to\Lambda/L\to0\) therefore gives \(\dim_{\mathbb C}(L/t\Lambda)=4\).
	Since \(L^\#=t^{-1}L\), we have \(B(L,L)\subset tR\).
	Hence \(L/t\Lambda\) is an isotropic four-plane in the nondegenerate eight-dimensional space \(\Lambda/t\Lambda\), and is therefore maximal isotropic.
	Relative to the self-dual lattices \(R^8\) and \(\Lambda\), the inclusions \(t\Lambda\subset L\subset\Lambda\) force the Smith exponents of \(A\) to be zero or one.
	The determinant of \(A^*A=tI\) then shows that four exponents are zero and the other four are one.
	Thus the reduction \(A_0:\mathbb C_x^8\to\Lambda/t\Lambda\) has rank four.
	By self-duality, \(A^*\) is also integral, and its reduction is the adjoint \(A_0^*\) of \(A_0\).
	Invertibility of \(A\) over \(K\) turns \(A^*A=tI\) into \(AA^*=tI\).
	Reducing gives \(A_0^*A_0=A_0A_0^*=0\).
	Both \(A_0\) and \(A_0^*\) have rank four, so \(\operatorname{im}A_0=\ker A_0^*\) and \(\operatorname{im}A_0^*=\ker A_0\).
	It follows from the two reduced identities that \(\operatorname{im}A_0\) and \(\ker A_0\) are maximal isotropic four-planes.
	The matrix lattice \(\Lambda\) makes \(\Phi\) integral on \(\Lambda\), reducing to the split Cartan cubic on \(\Lambda/t\Lambda\cong\mathfrak{sl}_3(\mathbb C)\).
	Reducing \(p_t=\Phi\circ A\) modulo \(t\) gives \(\mathscr P_{y_0}(x)=\Phi(A_0x)\).
	The chain rule then gives \(\nabla_x\mathscr P_{y_0}(x)=A_0^*\nabla\Phi(A_0x)\).
	
	Fix a primitive cube root of unity \(\omega\) and use the split Okubo product \(X\star Y=\omega XY-\omega^2YX-(\omega-\omega^2)\operatorname{tr}(XY)I/3\).
	The symmetric composition structure and pure-spinor correspondence identify every maximal isotropic four-plane with the image of right multiplication by a nonzero null \(Y\), or of left multiplication for the other component; see \cite[Secs.~3--4]{Elduque-2021} and \cite[Ch.~5]{Adams-1996}.
	The restriction of \(\Phi\) to \(\operatorname{im}A_0\) is therefore given by these multiplications, up to an invertible change of the four quotient variables.
	The three projective \(\operatorname{PGL}_3\)-orbits of null \(Y\) are represented by \(\operatorname{diag}(1,\omega,\omega^2)\), \(J_0\), and \(E_{13}\).
	Transposition interchanges the two multiplications, preserves \(\Phi\), and preserves these orbit types.
	After substitution, linear changes of variables and rescalings give
	\begin{equation}\label{equ:g3-22-rigidity-null-normal-forms}
		p_{\mathrm{ss}}=z_0z_1z_2+z_3^3,\qquad
		p_{\mathrm{reg}}=z_0^3+z_0z_1z_2+z_1^2z_3,\qquad
		p_{\mathrm{min}}=z_0^3.
	\end{equation}
	The last case of \eqref{equ:g3-22-rigidity-null-normal-forms} is excluded by its one-dimensional gradient span and \Cref{lem:null-slice-data}.
	The first two cubics are irreducible: they are primitive and linear in \(z_0\) and \(z_3\), respectively, with coprime coefficients \((z_1z_2,z_3^3)\) and \((z_1^2,z_0(z_0^2+z_1z_2))\).
	Hence the generic null slice is geometrically irreducible, and \(\mathcal K_y=\operatorname{im}A_0^*\) is a maximal isotropic four-plane.
\end{proof}

For the sextic case, we must allow the five quadrics in the Clifford--Hopf representation to degenerate at a null parameter.
The integrality and reduction statements needed for \Cref{lem:g6-isotropic-null-support} are collected in the following lemma.

\begin{lemma}\label[lemma]{lem:g6-cubic-substitution}\label[lemma]{lem:g6-radical-invariance}\label[lemma]{prop:g6-degenerate-substitution}
	Let \(k\) be algebraically closed of characteristic zero, \(R=k[[t]]\), and \(K=k((t))\).
	Let \(X\) be a finite tuple of source variables and \(z=(z_1,\ldots,z_5)\) the target variables; subscripts on polynomial rings denote homogeneous degree.
	We use bars for reduction modulo \(t\), and a subscript \(K\) for scalar extension from \(R\) to \(K\).
	\begin{enumerate}[label=\textup{(\roman*)},ref=\roman*]
		\item\label{item:g6-substitution-harmonic} Let \(H\) be a symmetric \(5\times5\) matrix over \(R\), invertible over \(K\), and suppose \(q=(q_1,\ldots,q_5)^{\mathsf T}\), with \(q_i\in R[X]_2\), satisfies \(q^{\mathsf T}H^{-1}q=\rho^2\) for some \(\rho\in R[X]_2\).
		Choose \(m\geq0\) so that \(D=t^mz^{\mathsf T}H^{-1}z\) is primitive, and choose a free complement \(V_0\) of \(DR[z]_1\) in \(R[z]_3\).
		Every cubic \(T\in K[z]_3\) with \(\Delta_HT=0\), where \(\Delta_H=\operatorname{tr}(H\operatorname{Hess})\), has a unique decomposition
		\begin{equation}\label{eq:g6-saturated-cubic-form}
			T=A+t^{-m}DL,\qquad
			L=-\frac1{14}\Delta_HA,\qquad
			T(q)=A(q)+\rho^2L(q),
		\end{equation}
		with \(A\in(V_0)_K\) and \(L\in K[z]_1\).
		If \((\nabla T)^{\mathsf T}H\nabla T\in(D)K[z]\), then
		\begin{equation}\label{eq:g6-target-harmonic-projection}
			(\nabla A)^{\mathsf T}H\nabla A-\frac67A\Delta_HA\equiv0\pmod D.
		\end{equation}
		Suppose further that the \(q_i\) are algebraically independent over \(K\), their reduced relation ideal is \((\overline D)\), and the five forms \(\overline\rho^{\,2}\overline q_i\) are independent modulo the reduced cubic substitutions.
		Then \(T(q)\in R[X]\) implies \(A\in V_0\) and \(L\in R[z]_1\).
		If also \(\overline H=0\), then \(\overline{T(q)}=\overline A(\overline q)\).
		\item\label{item:g6-substitution-radical} Let \(D\in k[z]\) be an irreducible quadratic form and \(E\subset\operatorname{rad}D\) a subspace of dimension one or two.
		For \(\psi\in k[z]\) and a nondegenerate symmetric matrix \(Q=(Q_{ij})\) in a basis \(v_i\) of \(E\), put \(Q(d_E\psi)=\sum Q_{ij}(\partial_{v_i}\psi)(\partial_{v_j}\psi)\) and \(\Delta_Q\psi=\sum Q_{ij}\partial_{v_i}\partial_{v_j}\psi\).
		If \(\psi\) satisfies \(Q(d_E\psi)-\frac67\psi\Delta_Q\psi\in(D)\), then \(\partial_v\psi\in(D)\) for some nonzero \(v\in E\).
		\item\label{item:g6-substitution-degenerate} Let \(q_1,\ldots,q_5\in R[X]_2\) have linearly independent reductions.
		Suppose that the reduced joint image has dimension at most three and that the reduced forms depend on at most four linear source variables.
		Let \(H\) be symmetric over \(R\), invertible over \(K\), with \(\overline H=0\), and suppose that \(q^{\mathsf T}H^{-1}q=\rho^2\) for some \(\rho\in R[X]_2\).
		If \(T\in K[z_1,\ldots,z_5]_3\) satisfies
		\[
			\Delta_HT=0,\qquad
			(\nabla T)^{\mathsf T}H\nabla T\in(z^{\mathsf T}H^{-1}z)K[z],\qquad
			T(q)\in R[X],
		\]
		then \(\overline{T(q)}\) depends on at most three linear source variables.
	\end{enumerate}
\end{lemma}

\begin{proof}
	\emph{Part \textup{(\ref{item:g6-substitution-harmonic})}.}
	Since \(D\) is primitive, multiplication \(R[z]_1\to R[z]_3\) remains injective after reduction.
	Hence its image is a direct summand.
	Write \(T=A+DB\), with \(A\in(V_0)_K\) and \(B\in K[z]_1\).
	Since \(\nabla D=2t^mH^{-1}z\) and \(\Delta_HD=10t^m\), Euler's identity gives \(\Delta_H(DB)=14t^mB\).
	Thus \(L=t^mB=-\Delta_HA/14\), and substitution of \(D(q)=t^m\rho^2\) gives \eqref{eq:g6-saturated-cubic-form}.
	Moreover, \((\nabla D)^{\mathsf T}H\nabla D=4t^mD\) and \(2B(\nabla A)^{\mathsf T}H\nabla D=12t^mAB\).
	Reducing the gradient square modulo \(D\) and substituting \(14t^mB=-\Delta_HA\) therefore gives \eqref{eq:g6-target-harmonic-projection}.
	
	Under the additional assumptions, the space of reduced cubic substitutions has dimension \(35-5=30\), and any basis of \(V_0\) induces a basis of this space.
	Adjoining \(\rho^2q_i\) gives thirty-five independent reductions, whose integral span is a direct summand of the source sextics.
	They span all generic cubic substitutions, since \(\rho^2q_i=(z^{\mathsf T}H^{-1}z)z_i|_{z=q}\).
	It follows that if \(T(q)\) is integral, then so are \(A,L\).
	If \(\overline H=0\), the identity \(L=-\Delta_HA/14\) gives \(\overline L=0\), proving the last assertion.
	
	\emph{Part \textup{(\ref{item:g6-substitution-radical})}.}
	We may assume \(\psi\notin(D)\).
	Since \(D\) is independent of the coordinates along \(E\), the quotient \(k[z]/(D)\) is a polynomial ring in these coordinates over a domain.
	We may pass to the fraction field of this domain.
	In dimension one, the equation is \(\psi_u^2-\frac67\psi\psi_{uu}=0\).
	Positive degree \(d\) in \(u\) would give nonzero leading coefficient \(d(d+6)/7\), so \(\psi_u=0\).
	In dimension two choose split coordinates \(u,w\) over \(k\), so the equation is \(\psi_u\psi_w-\frac67\psi\psi_{uw}=0\).
	Factor \(\psi\) over an algebraic closure of the coefficient field.
	An irreducible factor \(f\) of multiplicity \(d\), depending on both variables, gives a nonzero multiple of \(d(d+6)f_uf_w/7\) at lowest factor-adic order, a contradiction.
	Thus \(\psi=F(u)G(w)\), and substitution gives \(FF_uGG_w/7=0\), so \(\psi_u=0\) or \(\psi_w=0\).
	Both coordinate directions are defined over \(k\).
	The inclusion into the polynomial ring over the fraction field then gives the required divisibility in \(k[z]\).
	
	\emph{Part \textup{(\ref{item:g6-substitution-degenerate})}.}
	Regard the five reduced quadrics as forms on a four-dimensional source, adjoining an unused variable if needed.
	Their generic Jacobian rank \(r\) is the dimension of their joint image, hence at most three.
	Theorem~2.1 of \cite{de-Bondt-Sun-2018} bounds their linear span by \(r(r+1)/2\), so \(r=3\).
	The same theorem gives linear changes of source and target leaving either at most four nonzero Jacobian rows or at most three nonzero columns.
	The first alternative contradicts the independence of the five homogeneous components.
	The second alternative gives a common radical line.
	A common radical of dimension at least two would leave at most three independent quadrics.
	The reduced forms therefore span a hyperplane in the space of ternary quadrics.
	
	Use \(D=t^mz^{\mathsf T}H^{-1}z\) and \(V_0\) from \textup{(\ref{item:g6-substitution-harmonic})}, and put \(D_0=\overline D\).
	Since \(\overline H=0\), one has \(m\geq1\).
	The identity \(D(q)=t^m\rho^2\) gives \(D_0(\overline q)=0\).
	Every nonzero quadratic relation has rank at least three. Otherwise its linear factors would contradict independence in the source domain.
	The rank of the annihilating symmetric tensor gives three normal forms:
	\begin{equation}\label{eq:g6-projected-Veronese-models}
		\begin{aligned}
			(x^2,xy,xz,y^2,yz),\quad
			(x^2,y^2,z^2,xy,yz),\quad
			(x^2-z^2,y^2-z^2,xy,xz,yz).
		\end{aligned}
	\end{equation}
	In the first model of \eqref{eq:g6-projected-Veronese-models}, the quadratic relations have basis the three \(2\times2\) minors of
	\[
	\begin{pmatrix}z_1&z_2&z_3\\z_2&z_4&z_5\end{pmatrix}.
	\]
	In the second model, a basis is \(z_4^2-z_1z_2\) and \(z_5^2-z_2z_3\).
	Both statements follow by substituting the forms and comparing quartic coefficients.
	In the third model, comparison first in the monomials with an odd exponent, then in the even monomials, makes all fifteen products independent.
	This contradicts \(D_0(\overline q)=0\).
	
	We next show that the cubic \(A\) has no poles. For this, we use \eqref{eq:g6-saturated-cubic-form} and \eqref{eq:g6-target-harmonic-projection}.
	An integral change of coordinates diagonalizes \(H\) as \(\operatorname{diag}(u_it^{a_i})\), with \(u_i\in R^\times\) and \(a_i\geq1\).
	Then \(m=\max a_i\), and the indices with \(a_i=m\) support \(D_0\).
	In the first model, a change of columns takes any nonzero combination of the minors to a minor, since every two-form on \(k^3\) is decomposable.
	Its rank is at most four.
	In the second model, every quadratic relation involves only \(z_2,z_4,z_5\) and one combination of \(z_1,z_3\), again giving rank at most four.
	Combining this with the preceding lower bound, we obtain \(\operatorname{rank}D_0=3\) or \(4\).
	Thus \(\min_i a_i<m\); let \(E\) be the coordinate subspace for the minimal \(a_i\), and let \(Q\) have diagonal entries \(\overline u_i\) on \(E\).
	Then \(Q\) is nondegenerate and \(E\subset\operatorname{rad}D_0\) has dimension one or two.
	Suppose that \(A=t^{-n}(\psi+O(t))\), with \(n>0\) and \(0\neq \psi\in\overline V_0\).
	The identity for \(L\) gives \(L\in t^{\min_i a_i-n}R[z]_1\), so \(\rho^2L(q)\) has valuation greater than \(-n\).
	Integrality of \(T(q)\) forces \(\psi(\overline q)=0\).
	Multiply \eqref{eq:g6-target-harmonic-projection} by \(t^{2n-\min_i a_i}\) and reduce modulo \(t\).
	The left-hand side is integral.
	Since \(D\) is primitive, Gauss' lemma descends its divisibility from \(K[z]\) to \(R[z]\).
	The resulting equation is \(Q(d_E\psi)-\frac67\psi\Delta_Q\psi\equiv0\pmod{D_0}\).
	By \textup{(\ref{item:g6-substitution-radical})}, \(\partial_v\psi\in(D_0)\) for some nonzero \(v\in E\).
	Since this derivative is quadratic, \(\psi\) has a representative modulo \(D_0k[z]_1\) that is independent of \(v\) and still vanishes on the reduced image.
	
	In either model, differentiation shows that the common radical of the quadratic relations is zero.
	Consequently, projection along \(v\) has generic rank three on the image.
	Otherwise \(v\) would be generically tangent to it, so the directional derivatives of the relations would vanish there.
	These linear forms vanish identically because the image spans \(k^5\), placing \(v\) in the common radical, a contradiction.
	Since \(D_0\) is irreducible and independent of \(v\), the projected image is dense in the three-dimensional quadric it defines on the quotient.
	The descended representative vanishes on this quadric, so it is divisible by the descended \(D_0\).
	Thus \(\psi\in D_0k[z]_1\), contrary to \(\psi\in\overline V_0\setminus\{0\}\).
	Therefore \(A\) is integral.
	Since \(\overline H=0\), \eqref{eq:g6-saturated-cubic-form} gives \(L\in tR[z]_1\) and \(\overline{T(q)}=\overline A(\overline q)\).
	The reduced quadrics depend on three linear source variables, which proves \textup{(\ref{item:g6-substitution-degenerate})}.
\end{proof}

\begin{lemma}\label[lemma]{lem:g6-isotropic-null-support}
	If \(g=6\), the gradient span of a general null slice is a maximal isotropic four-plane.
\end{lemma}

\begin{proof}
	In view of \Cref{lem:null-slice-data}, we need only prove that the gradient span is isotropic and has dimension at most four.
	We work at the generic point of the affine divisor \(b=0\), whose residue field is \(K_0=\operatorname{Frac}(\mathbb C[y]/(b))\).
	The completion of \(\mathbb C[y]_{(b)}\) is noncanonically \(K_0[[t]]\).
	By the nonnull-slice assertion of \Cref{lem:null-slice-data}, a finite extension of its fraction field identifies the generic sextic with \(\pm b^3\Phi_6\) after an orthogonal change of variables.
	Normalize at a prime above \((b)\) and complete.
	After this completion, extend the coefficient field to an algebraic closure \(k\).
	The resulting ring is \(R=k[[t]]\), its fraction field is \(K=k((t))\), and the pullback \(\tau\) of \(b\) lies in \(tR\setminus\{0\}\).
	Bars here denote reduction modulo \(t\).
	The coefficient-field extension is faithfully flat, though not necessarily finite.
	In particular, nonvanishing and geometric squarefreeness of the special fiber are preserved.
	
	Choose an \(R\)-basis of the resulting unimodular source lattice, write its form as \(\beta\) on \(R^8\), and put \(\rho(x)=\beta(x,x)\).
	The standard sextic is a Cartan cubic composed with the five quadrics of the quaternionic Hopf map \cite[Proposition~2.1]{Miyaoka-1993}.
	We retain this particular eight-dimensional Clifford--Hopf module after scalar extension.
	It is not an irreducible eight-dimensional module for \(\operatorname{Cl}_5(\mathbb C)\).
	Conjugating the five generators by the generic orthogonal transformation gives a Clifford map \(c:K^5\to\operatorname{End}_K(K^8)\).
	Put \(N=\{v\in K^5\mid c(v)R^8\subset R^8\}\).
	This rank-five free lattice has saturated image in the space \(\operatorname{Sym}_\beta(R^8)\) of \(\beta\)-self-adjoint endomorphisms of \(R^8\).
	Its Clifford metric \(h\) is integral, since \(c(v)c(w)+c(w)c(v)=2h(v,w)I\).
	Choose a basis \(e_0,\ldots,e_4\) of \(N\), let \(H=(h(e_i,e_j))\), and put \(q=(q_0,\ldots,q_4)^{\mathsf T}\), where \(q_i(x)=\beta(c(e_i)x,x)\).
	The generic Cartan cubic \(T\in K[z_1,\ldots,z_5]_3\) gives \(F=T(q_0,\ldots,q_4)\), the image of \(\mathscr P\) over \(R\).
	Thus \(F\in R[x]_6\); write \(p=\overline F\neq0\) for its special fiber.
	The Clifford--Hopf identities and the two target identities are
	\begin{equation}\label{eq:g6-integral-Hopf-Cartan}
		\begin{aligned}
			q^{\mathsf T}H^{-1}q&=\rho^2,&
			\Delta_HT&=0,&
			(\nabla T)^{\mathsf T}H\nabla T&=\kappa\tau^6(z^{\mathsf T}H^{-1}z)^2,
		\end{aligned}
	\end{equation}
	where \(\kappa\neq0\) and \(\Delta_H=\operatorname{tr}(H\operatorname{Hess})\).
	The gradients of \(q_i\) have Gram matrix \(4\rho H\).
	Hence the five generic quadrics are algebraically independent, and the space of their cubic substitutions has dimension \(35\).
	The source eikonal equation gives \(\overline\beta(\nabla p,\nabla p)=0\).
	We consider the possible ranks of \(\overline h\).
	
	\emph{The reduced Clifford spaces.}
	The primitive map induces an injective trace-free map \(\overline c:k^5\to\operatorname{Sym}_{\overline\beta}(k^8)\).
	Suppose that \(\operatorname{rank}\overline h\geq2\), and choose two orthonormal target directions.
	Their self-adjoint Clifford generators give an orthogonal decomposition \(k^8=E\oplus E\), with \(\dim E=4\), and have matrices \(\operatorname{diag}(I,-I)\) and \(\left(\begin{smallmatrix}0&I\\I&0\end{smallmatrix}\right)\).
	The orthogonal complement of these target directions gives a three-dimensional space of operators \(\left(\begin{smallmatrix}0&B\\-B&0\end{smallmatrix}\right)\), where \(B\in\mathfrak{so}(E)\) has scalar square.
	Write the quadratic four-space as a tensor product of symplectic planes, so \(B=X\otimes I+I\otimes Y\), with \(X,Y\in\mathfrak{sl}_2\), and
	\[
	B^2=-(\det X+\det Y)I+2X\otimes Y.
	\]
	For the square to be scalar, we must have \(X=0\) or \(Y=0\). Thus the linear space lies in one summand.
	Since its dimension is three, it is the whole summand. The determinant form on that summand is nondegenerate, giving \(\operatorname{rank}\overline h=5\).
	Therefore the only possible ranks are zero, one, and five.
	The same identity shows that a linear space of square-zero operators in \(\mathfrak{so}_4\) has dimension at most one, since the nondegenerate determinant form on \(\mathfrak{sl}_2\) has no isotropic plane.
	
	For ranks zero and one, we also need the form of the reduced operator spaces.
	A self-adjoint square-zero operator of rank four has equal image and kernel, a maximal isotropic four-plane \(U\).
	Choose dual Witt bases in \(k^8=U\oplus U^*\) and normalize such an operator to \(A_0=\left(\begin{smallmatrix}0&I\\0&0\end{smallmatrix}\right)\).
	The bilinear form \(I_4\) on \(U\) identifies \(U^*\) with \(U\); in the following Witt blocks, \(^*\) denotes its adjoint.
	Every self-adjoint square-zero operator anticommuting with \(A_0\) has the form
	\begin{equation}\label{eq:g6-low-rank-operator-form}
		A(P,Q)=\begin{pmatrix}P&Q\\0&-P\end{pmatrix},\qquad
		P^*=-P,\quad Q^*=Q,\quad P^2=0,\quad[P,Q]=0.
	\end{equation}
	By the preceding \(\mathfrak{so}_4\) argument, the space of \(P\)-blocks has dimension at most one.
	For later use, a nonzero such \(P\) has the form \(n\otimes I\), with \(n\in\mathfrak{sl}_2\) nilpotent.
	Since the symmetric endomorphisms are \(kI\oplus(\mathfrak{sl}_2\otimes\mathfrak{sl}_2)\), its symmetric centralizer is \(\mathcal Z_P=kI\oplus(n\otimes\mathfrak{sl}_2)\), of dimension four.
	If \(J^*=-J\), \(J^2=I\), and \(JP+PJ=0\), the tensor decomposition forces \(J=H_0\otimes I\), with \(H_0^2=I\) and \(H_0n+nH_0=0\).
	Then \([H_0,n]\neq0\), so only scalar operators in \(\mathcal Z_P\) commute with \(J\).
	
	In rank one, choose the nondegenerate generator with square \(I\).
	Trace-freeness gives orthogonal four-dimensional eigenspaces, and every radical generator has blocks \(\left(\begin{smallmatrix}0&B^*\\B&0\end{smallmatrix}\right)\), with \(B^*B=BB^*=0\).
	Here \(B^*\) is the adjoint between these two nondegenerate eigenspaces.
	The four-dimensional space of \(B\)'s contains a rank-two matrix.
	Otherwise it has a common image line or kernel hyperplane.
	Its dimension four would then contradict one of \(B^*B=BB^*=0\) on a nondegenerate four-space.
	Thus the radical contains a rank-four operator and \eqref{eq:g6-low-rank-operator-form} applies.
	The nondegenerate generator preserves \(U\) and, after changing the opposite isotropic plane, has blocks \(\operatorname{diag}(J,-J)\), with \(J^*=-J\), \(J^2=I\).
	Anticommutation gives \(JP+PJ=0\) and \([J,Q]=0\).
	A nonzero \(P\) would give a three-dimensional kernel for the \(P\)-projection, consisting of symmetric operators commuting with \(J\) and \(P\).
	This is impossible, since the centralizer above is one-dimensional.
	Consequently, every radical generator has only an upper-right block.
	
	In rank zero, first suppose that every operator has rank at most three.
		For \(A\ne0\) of rank \(d\), choose Witt blocks adapted to \(\operatorname{im}A\subset\ker A\), with \(A_{13}=I_d\) the only nonzero block.
		For any other operator \(B\), the relation \(AB+BA=0\) gives
		\[
		B_{31}=B_{32}=B_{21}=0,\qquad B_{33}=-B_{11}.
		\]
		Self-adjointness gives \(B_{33}=B_{11}^{\mathsf T}\), and \(B^2=0\) gives \(B_{11}^2=0\).
		Thus \(B_{11}\) has even rank and totally isotropic image in \(k^d\).
		Since \(d\leq3\), it vanishes.
		The third block row of \(B\) is zero, so \(AB=0\).
	The sum of the images is then isotropic and annihilated by every operator, so it extends to a common maximal isotropic plane.
	Otherwise choose a rank-four \(A_0\) and use \eqref{eq:g6-low-rank-operator-form}.
	If every \(P\) vanishes, the same common compression occurs.
	If the \(P\)-image is a line, anticommutation gives \([P,Q]=0\) for each \(Q\)-block in the kernel of the \(P\)-projection.
	The kernel identifies with a subspace of \(\mathcal Z_P\).
	Both have dimension four, so they coincide.
	Subtracting the \(Q\)-part of a lift gives the sole additional possibility
	\begin{equation}\label{eq:g6-exceptional-Clifford-space}
		\overline c(k^5)
		=k\begin{pmatrix}P&0\\0&-P\end{pmatrix}
		\oplus\left\{\begin{pmatrix}0&Q\\0&0\end{pmatrix}\ \Bigg|\  Q\in\mathcal Z_P\right\},
		\qquad P^2=0,\quad\operatorname{rank}P=2.
	\end{equation}
	This accounts for all possibilities.
	
	\emph{Integral cubic substitution and the degenerate cases.}
	Use the primitive target norm \(D=t^mz^{\mathsf T}H^{-1}z\) from \Cref{lem:g6-cubic-substitution}\textup{(\ref{item:g6-substitution-harmonic})}, and put \(D_0=\overline D\).
	When the reduced relation ideal is generated by one irreducible quadric, we apply \Cref{lem:g6-cubic-substitution}\textup{(\ref{item:g6-substitution-harmonic})}.
	To do so, we must verify that the five forms \(\overline\rho^{\,2}\overline q_i\) are independent modulo the reduced cubic substitutions.
	The conclusion is the integral decomposition \eqref{eq:g6-saturated-cubic-form}; in rank zero, \(\overline H=0\) also gives \(\overline L=0\).
	We shall check this independence in each case.
	In the rank-zero and rank-one cases write the source as \(U\oplus U^*\), with coordinates \((u,v)\).
	Brackets denote duality, using \(U^*\cong U\) when a rank-four generator is chosen; common compression requires only dual Witt bases.
	In rank one, write \(v=v^++v^-\) in the two eigenspaces of \(J\), with coordinates \(v_i^\pm\), \(1\leq i\leq2\).
	The reduced quadrics are \(s=\langle u,Jv\rangle\) and \(z_{ij}=v_i^+v_j^-\), \(1\leq i,j\leq2\), where \(J\) is the skew-adjoint involution above.
	Their relation ideal is \((z_{11}z_{22}-z_{12}z_{21})\): the \(z\)-image is the rank-one cone, while \(s\) varies independently for general \(v\).
	The source norm is a nonzero multiple of \(r=\langle u,v\rangle\).
	For general \(v\), the forms \(r,s\) in \(u\) are independent.
	No nonzero combination of \(\overline\rho^{\,2}\overline q_i\) is therefore a reduced cubic substitution.
	Hence \Cref{lem:g6-cubic-substitution}\textup{(\ref{item:g6-substitution-harmonic})} makes \(A,L\) integral.
	Reducing \eqref{eq:g6-target-harmonic-projection} gives \(\psi_s^2-\frac67\psi\psi_{ss}\equiv0\pmod{D_0}\), where \(\psi=\overline A\) and \(D_0\) is independent of \(s\).
	By \Cref{lem:g6-cubic-substitution}\textup{(\ref{item:g6-substitution-radical})}, \(\psi_s\in(D_0)\); homogeneity then gives \(\psi_{ss}=0\).
	Since \(\overline H\) is supported in the \(s\)-direction, \(\overline L=-\Delta_{\overline H}\psi/14=0\).
	Subtracting a scalar multiple of \(sD_0\) from \(\psi\) removes its \(s\)-dependence without changing \(p=\psi(\overline q)\).
	The special fiber depends only on \(v\), so its raised gradient lies in \(U\).
	
	We now treat the exceptional rank-zero space \eqref{eq:g6-exceptional-Clifford-space}.
	Identify \(U\) isometrically with the tensor product \(k^2\otimes B_0\) of symplectic planes, and let \(\omega_{B_0}\) be the form on \(B_0\).
	In a symplectic basis \(e_+,e_-\) of \(k^2\), normalize \(P=n\otimes I\) by \(n(e_-)=e_+\) and \(n(e_+)=0\).
	For \(v=e_+\otimes x+e_-\otimes y\), its five reduced quadrics are \(s=\langle u,Pv\rangle\), \(z_0=2\omega_{B_0}(x,y)\), and the coordinates \(z_1,z_2,z_3\) of \(y\otimes y\in\operatorname{Sym}^2B_0\).
	The only relation among them is the nondegenerate ternary quadratic \(D_0(z_1,z_2,z_3)=0\).
	Indeed, the last three entries parametrize the Veronese conic, while \(s,z_0\) vary independently for general \(y\).
	Again \(r=\langle u,v\rangle\) and \(s\) are independent in \(u\), so the saturation hypothesis holds.
	Since \(\overline H=0\), \Cref{lem:g6-cubic-substitution}\textup{(\ref{item:g6-substitution-harmonic})} gives \(p=\psi(s,z_0,z_1,z_2,z_3)\), with \(\psi=\overline A\).
	
	We obtain the remaining restriction from \eqref{eq:g6-target-harmonic-projection}.
	Diagonalize the integral metric after a finite ramified extension.
	Let \(E\) be spanned by the coordinate directions of least valuation in this diagonalization, and let \(Q\) be the diagonal form given by their leading metric coefficients.
	Since \(D_0\) has rank three, \(E\subset\operatorname{rad}D_0\) has dimension one or two.
	Dividing by the least power of \(t\) occurring in the metric and reducing modulo \(t\) gives \(Q(d_E\psi)-\frac67\psi\Delta_Q\psi\equiv0\pmod{D_0}\).
	By \Cref{lem:g6-cubic-substitution}\textup{(\ref{item:g6-substitution-radical})}, the class of \(\psi\) is independent of a nonzero radical direction.
	The directional derivative is a scalar multiple of \(D_0\).
	Subtracting that scalar times the radical coordinate times \(D_0\) removes the dependence on this direction.
	Consequently \(p\) depends only on one combination \(c_0s+c_1z_0\), with \((c_0,c_1)\neq(0,0)\), and on \(z_1,z_2,z_3\).
	Writing \(u=e_+\otimes u_++e_-\otimes u_-\), the combination is \(\omega_{B_0}(-c_0u_-+2c_1x,y)\).
	Hence \(p\) factors through the four-dimensional linear quotient \((u,v)\mapsto(-c_0u_-+2c_1x,y)\), whose kernel is maximal isotropic.
	Its raised gradients lie in that kernel.
	
	In the common-compression case of rank zero, the five independent reduced quadrics depend only on \(v\in U^*\).
	Their image has dimension at most four and satisfies the nonzero relation \(\overline D=0\).
	This relation has rank at least three, since otherwise its linear factors would contradict the independence of the five quadrics in the source domain.
	If the image has dimension four, it is the hypersurface defined by this irreducible quadric.
	Since \(r=\langle u,v\rangle\) varies independently of the quadratic coordinates for general \(v\), the saturation hypothesis holds.
	As \(\overline H=0\), \Cref{lem:g6-cubic-substitution}\textup{(\ref{item:g6-substitution-harmonic})} gives \(p=\overline A(\overline q(v))\), so its gradient span is contained in \(U\).
	
	If the common-compression image has dimension at most three, \Cref{lem:g6-cubic-substitution}\textup{(\ref{item:g6-substitution-degenerate})} applies.
	The reduced quadrics are independent by saturation of the Clifford lattice and depend on the four coordinates of the isotropic quotient.
	The norm identity, harmonicity, target gradient divisibility, and integrality are precisely \eqref{eq:g6-integral-Hopf-Cartan}.
	The reduced sextic then depends on at most three linear forms, contrary to the gradient-span bound in \Cref{lem:null-slice-data}.
	The cases of rank zero and rank one are now complete.
	
	\emph{The nondegenerate target and its quadratic pencil.}
	Suppose that \(\overline h\) has rank five, and choose orthonormal coordinates on the reduced target.
	The reduced Hopf map has rank-five differential at a general source point. Its five coordinates are therefore algebraically independent.
	The reductions of its thirty-five cubic monomials are linearly independent. Hence the substitution lattice is saturated.
	Thus \(p=\psi(\overline q)\) for a nonzero target cubic \(\psi\), and the source null-eikonal equation implies \(\overline h(\nabla \psi,\nabla \psi)=0\).
	
	We claim that any cubic satisfying this equation on a nondegenerate five-space is binary on an isotropic two-space.
	Let \(G\) be the span of its raised gradients and \(r=\dim G\).
	If the metric vanishes on \(G\), then \(r\leq2\), and the assertion follows by factoring a binary cubic.
	Otherwise the null-gradient equation gives a nontrivial relation among the \(r\) effective derivatives, and the Hessian determinant must vanish.
	For \(r\leq4\), the valid low-dimensional Hesse theorem forces a cone, contrary to the choice of effective variables; see \cite[the discussion preceding Theorem~4.2]{Gondim-Russo-2015}.
	For \(r=5\), if \(\psi\) were irreducible, \cite[Theorem~4.2]{Gondim-Russo-2015} would put it in the Perazzo form \(z_1z_4^2+2z_2z_4z_5+z_3z_5^2\).
	The derivatives are \(z_4^2,2z_4z_5,z_5^2,2(z_1z_4+z_2z_5),2(z_2z_4+z_3z_5)\).
	Comparison by degree in \(z_1,z_2,z_3\) removes both final derivatives from every quadratic relation.
	The sole remaining relation is \((\partial_{z_2}\psi)^2-4(\partial_{z_1}\psi)(\partial_{z_3}\psi)=0\), up to scalar.
	Its rank is three, whereas the required relation is nondegenerate of rank five.
	Thus \(\psi\) is reducible.
	Write \(\psi=\ell Q\), with \(\ell\) linear and \(Q(z)=\overline h(Bz,z)/2\), where \(B\) is self-adjoint.
	If \(\ell\nmid Q\), reducing the null-gradient equation modulo \(\ell\) gives \(\overline h(\nabla\ell,\nabla\ell)=0\).
	Dividing by \(\ell\) gives \(B\nabla\ell=\lambda\nabla\ell\) and \(B^2=-\lambda B\).
	Applying the latter to \(\nabla\ell\) yields \(2\lambda^2\nabla\ell=0\), so \(\lambda=0\).
	The space spanned by \(\nabla\ell\) and \(\operatorname{im}B\) is isotropic, hence has dimension at most two, and \(Q\) factors within that space.
	If \(\ell\mid Q\), write \(\psi=\ell^2\ell_1\) and divide the null-gradient equation by \(\ell^2\).
	When \(\ell,\ell_1\) are independent, comparison of the coefficients of \(\ell_1^2,\ell\ell_1,\ell^2\) shows that their gradients span an isotropic space.
	For a cube, the same equation gives \(\overline h(\nabla\ell,\nabla\ell)=0\).
	
	The geometric special fiber is consequently the product of three quadrics from one isotropic target two-plane.
	A nonzero null Clifford vector has a square-zero operator of rank four, so its quadratic form is irreducible.
	Geometric squarefreeness from \Cref{lem:null-slice-data} makes the three quadrics distinct.
	To exclude this pencil, we compare the incidence of its common zeros with the contact loci of the other slice family.
	
	On a chart \(y_i\neq0\), write \(p=y_i^6p_i\), with \(p_i\in\mathbb C(\mathcal Q_y)[x]\).
	The cone field adjoins the transcendental coordinate \(y_i\), so the geometric factor lines of \(p\) are obtained from \(p_i\) by extension of scalars.
	Their two-dimensional span is Galois invariant and therefore descends to \(\mathbb C(\mathcal Q_y)\).
	Choose a rational frame \(U_y,V_y\) of this pencil.
	After scalar extension, \(p_i\) lies in the span of their four cubic monomials.
	The existence of a solution descends to \(\mathbb C(\mathcal Q_y)\).
	After shrinking the chart, the frame and the cubic coefficients are regular.
	At a common zero \(U_y(x)=V_y(x)=0\), the resulting cubic expression vanishes to order at least three in \(y\).
	For nonnull \(x\), the common zeros consequently belong to the contact locus \(B_x\) of \(\mathscr P_x|_{\mathcal Q_y}\).
	By \Cref{lem:null-slice-data}, \(B_x\) is an irreducible Segre fourfold.
	
	We next describe the geometric generic fiber of this incidence.
	Work in the reduced Clifford module over \(k\), and let \(A,B\) correspond to a basis of the isotropic target two-plane.
	Since \(A\) has rank four, \eqref{eq:g6-low-rank-operator-form} gives dual Witt coordinates with
	\[
	A=\begin{pmatrix}0&I\\0&0\end{pmatrix},
	\qquad B=A(P,Q).
	\]
	The nondegenerate target form supplies a Clifford operator \(T\) with \(AT+TA=0\) and \(BT+TB=I\).
	Hence \(A=(AB)T-T(AB)\), so \(AB\neq0\) and \(P\neq0\).
	Since \(P\) is skew-symmetric and \(P^2=0\), it has rank two.
	Thus \(L=\ker P=\operatorname{im}P\) is an isotropic plane.
	In the coordinates \(x=(u,v)\), the common-zero equations are
	\[
	v^{\mathsf T}v=0,\qquad 2u^{\mathsf T}Pv=v^{\mathsf T}Qv.
	\]
	If \(v\in L\), then \([P,Q]=0\) gives \(Qv\in L=L^\perp\).
	Both equations vanish, yielding a projective \(5\)-plane.
	For null \(v\notin L\), the second equation is an affine hyperplane in \(u\).
	This gives an affine three-bundle over the irreducible three-dimensional null cone minus \(L\).
	Its closure is an irreducible six-dimensional cone, with five-dimensional projectivization.
	It is nonlinear: its projected closure in \([v]\) is a smooth quadric in \(\mathbb P^3\), not a linear subspace.
	These two strata give the entire common zero set.
	Their closures are distinct and equidimensional, and hence are precisely the irreducible components.
	
	Each component meets \(a(x)\neq0\), where \(a(x)=2u^{\mathsf T}v\).
	For \(0\neq v\in L\), choose \(u\) with \(u^{\mathsf T}v\neq0\).
	For null \(v\notin L\), the vectors \(v,Pv\) are independent because \(P^2=0\).
	It is therefore possible to satisfy the second common-zero equation while keeping \(u^{\mathsf T}v\neq0\).
	
	Linearity distinguishes the two geometric components; consequently each descends to \(\mathbb C(\mathcal Q_y)\).
	Let \(\mathcal Z_1,\mathcal Z_2\) be their closures in \(\mathbb P(\mathbb C_x^8)\times\mathcal Q_y\).
	They are irreducible of dimension \(6+5=11\), and both meet the nonnull \(x\)-locus.
	Closedness of two-jet vanishing for \(\mathscr P_x|_{\mathcal Q_y}\) places every fiber over a nonnull \(x\) in \(B_x\).
	The fiber-dimension theorem gives image dimension at least \(11-4=7\), so both closures dominate \(\mathbb P(\mathbb C_x^8)\).
	Over a common dense open subset of its nonnull locus, their fibers have dimension four.
	Each is a closed subset of the irreducible fourfold \(B_x\), so both equal \(B_x\) as closed sets.
	Thus \(\mathcal Z_1\) and \(\mathcal Z_2\) agree over this open set, and hence everywhere.
	This contradicts the fact that their geometric generic fibers over \(\mathcal Q_y\) are distinct. Thus target rank five is excluded.
	
	In every remaining case, the special-fiber gradient span is isotropic of dimension at most four after coefficient-field extension.
	The rank and pairing conditions descend to \(K_0\) and therefore hold at a general complex null parameter.
	Together with the lower bound in \Cref{lem:null-slice-data}, this shows that the span is a maximal isotropic four-plane.
\end{proof}

We have shown in both cases that \(\mathcal K_y\) is a maximal isotropic four-plane at a general null parameter.
We next prove that the induced map to the orthogonal Grassmannian is generically conformal and nondegenerate.
This will recover Clifford multiplication and determine the entire polynomial \(\mathscr P\).

\begin{lemma}\label[lemma]{lem:null-support-reconstruction}\label[lemma]{lem:null-support-conformality}\label[lemma]{lem:g6-conformal-null-support}\label[lemma]{lem:triality-factorization}\label[lemma]{lem:joint-gradient-involution}
	In the setting of this subsection, with \(g\in\{3,6\}\), one can identify the two factors orthogonally with \(\mathbb O\), and interchange them if necessary, so that
	\[
	\mathscr P(x,y)=\Phi_0(xy).
	\]
	Here \(\Phi_0\in\mathcal H_g(\mathbb O)\) can be chosen to be any orthogonally congruent representative of a real unit slice \(\mathscr P(\,\cdot\,,y_0)\).
\end{lemma}

\begin{proof}
	By \Cref{lem:g3-isotropic-null-support,lem:g6-isotropic-null-support}, \(\mathcal K_y\) is a maximal isotropic four-plane for general null \(y\).
	For \(g=3\), the generic null slice is also geometrically irreducible.
	Thus
	\[
	\ell:\mathcal Q_y\dashrightarrow\operatorname{OGr}^{\varepsilon}(4,\mathbb C_x^8),
	\qquad [y]\longmapsto\mathcal K_y,
	\]
	is a rational map into one component of the orthogonal Grassmannian.
	We first prove conformality and nondegeneracy, and then use Clifford multiplication to reconstruct \(\mathscr P\).
	
	\emph{Step 1. Conformality.}
	At a general parameter, choose a local representative \(y\).
	Put \(U=\mathcal K_y\), and identify a complementary maximal isotropic space with \(U^*\) using the ambient pairing.
	For \(x=(\zeta,z)\in U\oplus U^*\), the support condition gives \(\mathscr P(x,y)=p(z)\).
	Here we regard \(\nabla p(z)\in U\) as the differential of \(p\) on \(U^*\).
	
	Choose a parameter-space Witt decomposition with \(\langle y,y_-\rangle=1\).
	Its middle space identifies with \(T=T_{[y]}\mathcal Q_y\); denote the restricted form by \(q_T\).
	Differentiating the graph of the moving isotropic plane gives
	\[
	h_w:=\partial_w\mathscr P
	=h_w^0(z)+\langle\zeta,C_w\nabla p(z)\rangle,
	\qquad C_w=d\ell_y(w)\in\Lambda^2U^*,
	\]
	where \(h_w^0=h_w|_{\zeta=0}\).
	Let \(h\) be the polynomial-valued covector \(w\mapsto h_w\), and put \(h_-=\partial_{y_-}\mathscr P\).
	Euler's identity and the vertical eikonal equation yield
	\[
	2gph_-+q_T^{-1}(h,h)=0.
	\]
	Set \(H=d\ell\,q_T^{-1}(d\ell)^*\), viewed as a symmetric form on \(\Lambda^2U\).
	Here and below, the star denotes the dual map.
	In particular, \((d\ell)^*\) is the corresponding dual map.
	For \(\xi\in U\), define \(T_\xi(B)=B\xi\), for \(B\in\Lambda^2U^*\), and put \(A_H(\xi)=T_\xi H T_\xi^{\mathsf T}\).
	We claim that
	\begin{equation}\label{eq:common-support-conformal}
		d\ell\,q_T^{-1}(d\ell)^*=\lambda J_\wedge,
	\end{equation}
	where \(J_\wedge\) pairs the wedge product with a fixed local volume form on \(U\).
	The part quadratic in \(\zeta\) gives
	\begin{equation}\label{eq:common-support-divisibility}
		A_H(\nabla p)\equiv0\pmod p.
	\end{equation}
	The matrix \(A_H\) is symmetric and quadratic, with \(A_H(\xi)\xi=0\).
	If \(A_H=0\), then \(H\) vanishes on every decomposable bivector.
	The Pl\"ucker relation therefore gives \(H\in\mathbb CJ_\wedge\).
	
	For irreducible slices, we shall use the following elementary fact about matrices.
	Let \(M(\xi)\) be symmetric and quadratic, with \(M(\xi)\xi=0\).
	If \(M\) vanishes on a nondegenerate irreducible curve in \(\mathbb P^3\), then \(M=0\).
	Indeed, if at most one independent quadric contains the curve, write \(M=0\) or \(M=qS\).
	In the latter case, the identity forces \(S=0\).
	Otherwise, two independent quadrics containing the curve have no common surface component, by nondegeneracy.
	B\'ezout's theorem leaves a twisted cubic or a complete intersection of two quadrics.
	For a complete intersection, the quadrics have no linear syzygy, so every row of \(M(\xi)\xi=0\) has zero coefficients.
	For the twisted cubic, use
	\[
	q_0=\xi_0\xi_2-\xi_1^2,\qquad
	q_1=\xi_0\xi_3-\xi_1\xi_2,\qquad
	q_2=\xi_1\xi_3-\xi_2^2.
	\]
	Their linear syzygies are \((\xi_2,-\xi_1,\xi_0)\) and \((\xi_3,-\xi_2,\xi_1)\).
	Write \(M=\sum q_iS_i\).
	Each row of \((S_0\xi,S_1\xi,S_2\xi)\) is a constant combination of these syzygies, with coefficients \(a_r,b_r\).
	Symmetry of \(S_0\) gives \(a_0=b_0=a_1=b_1=0\) and \(b_2=a_3\).
	Symmetry of \(S_1\) then gives \(a_2=a_3=b_2=b_3=0\), proving the claim.
	
	Suppose \(p\) is geometrically irreducible.
	Its Gauss image spans \(\mathbb P^3\).
	Indeed, a containing hyperplane would imply \(p\mid\partial_vp\), and hence \(\partial_vp=0\), contradicting the four essential variables of \(p\).
	A surface Gauss image lies in no quadric, since biduality would otherwise make \(p=0\) a quadric or a lower-dimensional variety.
	If the Gauss image is a curve, the matrix observation above applies.
	In either case, \eqref{eq:common-support-divisibility} gives \(A_H=0\).
	This proves \eqref{eq:common-support-conformal} for \(g=3\).
	
	For \(g=6\), geometrically reducible slices require three more observations about the zero set of \(A_H\).
	First, suppose \(A_H\) vanishes on a hyperplane \(K\subset U\), and write \(U=K\oplus\mathbb Ce_3\).
	For \(\xi\in K\),
	\[
	A_H(\xi)(v,w)=H(\xi\wedge v,\xi\wedge w)=0.
	\]
	Both diagonal blocks of \(H\) in \(\Lambda^2U=\Lambda^2K\oplus(K\wedge e_3)\) therefore vanish.
	Use the induced volume form to identify \(\Lambda^2K\cong K^*\).
	The mixed block represents an endomorphism \(B\) of \(K\), with \(\xi\wedge B\xi=0\) for every \(\xi\in K\).
	Thus \(B\) is scalar and \(H\in\mathbb CJ_\wedge\).
	
	Second, suppose the zero set contains the conic \(\{\xi_3=0,\xi_0\xi_2-\xi_1^2=0\}\).
	On \(\xi_3=0\), each matrix entry is a multiple of the conic equation.
	The identity \(A_H(\xi)\xi=0\) leaves only the bottom-right coefficient.
	Subtract the appropriate multiple of
	\begin{equation}\label{eq:g6-conic-matrix}
		A_0(\xi)=
		\begin{pmatrix}
			0&0&-\xi_3^2&\xi_2\xi_3\\
			0&2\xi_3^2&0&-2\xi_1\xi_3\\
			-\xi_3^2&0&0&\xi_0\xi_3\\
			\xi_2\xi_3&-2\xi_1\xi_3&\xi_0\xi_3&2(\xi_1^2-\xi_0\xi_2)
		\end{pmatrix}.
	\end{equation}
	Writing \(e_{ij}=e_i\wedge e_j\), this matrix comes from
	\[
	H_0(e_{03},e_{23})=-1,\qquad H_0(e_{13},e_{13})=2,
	\]
	with all other independent pairings zero.
	The remainder vanishes on the hyperplane, so the preceding argument makes it a wedge multiple.
	The full zero set of \(A_0\) is the conic itself.
	Hence two distinct conics force \(H\in\mathbb CJ_\wedge\).
	
	Third, suppose \(A_H\) vanishes at six distinct points spanning \(\mathbb P(U)\).
	Choose four as coordinate points.
	In the basis \(e_{01},e_{02},e_{03},e_{23},e_{31},e_{12}\), their vanishing leaves only the three complementary pairings of \(H\).
	Modulo the wedge line, write these as \(\alpha,\beta,0\).
	The remaining equations are
	\begin{equation}\label{eq:g6-six-point-nullity}
		\beta\xi_2\xi_3=\alpha\xi_1\xi_3=(\alpha-\beta)\xi_1\xi_2
		=(\alpha-\beta)\xi_0\xi_3=\alpha\xi_0\xi_2=\beta\xi_0\xi_1=0.
	\end{equation}
	If \(\alpha\beta(\alpha-\beta)\neq0\), only the four coordinate points satisfy these equations.
	Otherwise, a nonzero \((\alpha,\beta)\) gives exactly two skew coordinate lines.
	Hence six spanning points force the wedge line unless they lie on two skew lines.
	
	We now apply these observations to the geometric factors of \(p\). These factors are distinct by \Cref{lem:null-slice-data}.
	At a general point of one factor \(f=0\),
	\[
	\nabla p=\Bigl(\prod_{f_1\neq f}f_1\Bigr)\nabla f.
	\]
	Equation \eqref{eq:common-support-divisibility} therefore gives \(A_H(\nabla f)=0\) there.
	If \(\deg f\geq3\) and \(f\) has four essential variables, the Gauss-image argument gives \(A_H=0\).
	If it has three essential variables, biduality makes its Gauss image a plane curve that is neither a line nor a conic.
	Every quadratic matrix entry then vanishes on that plane, and the hyperplane argument applies.
	A rank-four quadratic factor has a smooth quadric surface as Gauss image.
	Writing \(A_H=qS\) and using \(A_H(\xi)\xi=0\) again gives \(S=0\).
	Two distinct rank-three quadratic factors have distinct dual conics and are covered by \eqref{eq:g6-conic-matrix}.
	
	Work over the function field of \(\mathcal Q_y\), using a rational representative of \([y]\) on an affine chart.
		By \Cref{lem:null-slice-data}, the geometric factors form one Galois orbit, so their common degree divides six.
		It remains to consider six distinct linear factors.
		Their coefficient points span \(\mathbb P(U)\), since \(\dim\mathcal K_y=4\).
		If \(H\) is not a wedge multiple, \eqref{eq:g6-six-point-nullity} shows that the projective zero set of \(A_H\) consists of two skew lines over the algebraic closure.
		The zero set is defined over the function field, so Galois permutes its two components.
		Both contain factor points, since the six points span \(\mathbb P(U)\).
		By transitivity, the two lines are interchanged and each contains three points.
	After shrinking the parameter set, label them \(\ell_1,\ell_2,\ell_3\) and \(\widetilde\ell_1,\widetilde\ell_2,\widetilde\ell_3\) on a finite \'{e}tale cover.
	The common annihilator of the first coefficient line and \(\widetilde\ell_1\) has dimension five.
	It defines a \(\mathbb P^4\)-bundle over the six-dimensional parameter cover, of total dimension ten.
	Its nonnull \(x\)-locus is nonempty, since a five-space cannot be totally isotropic.
	Four local factors vanish at each incidence pair.
	Since the cover is locally biholomorphic, \(\mathscr P_x|_{\mathcal Q_y}\) has order at least four there.
	Its order-four locus \(T_x\) is a surface by \Cref{lem:null-slice-data}.
	Yet the incidence projects to \(\mathbb P_x^7\) with general fiber dimension at least three.
	On forgetting the factor labels, we obtain a quasi-finite map from this fiber to \(T_x\). The fiber therefore has dimension at most two, a contradiction.
	Thus \eqref{eq:common-support-conformal} holds also for \(g=6\).
	
	\emph{Step 2. Nondegeneracy.}
	It remains to show that \(\lambda\) does not vanish identically.
	We begin by deriving a joint gradient identity from the eikonal equations.
	Put \(F=\nabla_x\mathscr P/g\) and \(G=\nabla_y\mathscr P/g\).
	On the unit product, Euler's identity gives
	\[
	\lVert\nabla u\rVert^2=2g^2(1-u^2).
	\]
	On the regular set write \(u=\cos\theta\), and let \(\nu_x,\nu_y\) be the unit normals along the partial spherical gradients.
	For
	\[
	\gamma(s)=(\cos s\,x+\sin s\,\nu_x,\ \cos s\,y+\sin s\,\nu_y),
	\]
	transnormality yields \(u(\gamma(s))=\cos(\theta-2gs)\) locally. Analyticity extends this identity to all \(s\).
	Euler's identity also gives \((F,G)=\gamma(\theta)\).
	Put \(v=\theta-2gs\).
		Along \(\gamma\), we have
		\(\langle\nabla u,\gamma'\rangle=2g\sin v\), \(\|\nabla u\|^2=2g^2\sin^2v\), and \(\|\gamma'\|^2=2\).
		Thus \(\nabla u=g\sin v\,\gamma'\).
		Adding the radial component gives
		\(F(\gamma(s))=\cos v\,\gamma_x(s)+\sin v\,\gamma_x'(s)\), and similarly for \(G\).
		At \(s=\theta\), the angle \(s+v\) equals \(-(2g-2)\theta\).
		Substituting \(\sin\theta\,\nu_x=F-ux\) gives
	\[
	\begin{aligned}
		\mathscr P(F,G)&=T_{2g-1}(u),\\
		F(F,G)&=(T_{2g-2}(u)+uU_{2g-3}(u))x-U_{2g-3}(u)F,
	\end{aligned}
	\]
	with the analogous formula for \(G(F,G)\).
	Here \(T_j,U_j\) are the Chebyshev polynomials of the first and second kind.
	After bihomogenization, the lower terms in the first two expressions contain \(ab\).
	The coefficients of \(F\) and \(G\) contain \(a\) and \(b\), respectively.
	The leading terms therefore give
	\begin{equation}\label{eq:triality-null-involution}
		\begin{aligned}
			\mathscr P(F,G)&=2^{2g-2}\mathscr P^{2g-1},\\
			F(F,G)&=2^{2g-2}\mathscr P^{2g-2}x,\qquad
			G(F,G)=2^{2g-2}\mathscr P^{2g-2}y
		\end{aligned}
	\end{equation}
	on the product of the complex null cones.
	
	By the partial eikonal equations, \(F,G\) are null there.
	Fischer decomposition gives \(\mathscr P|_{\mathcal Q_x\times\mathcal Q_y}\neq0\).
	Thus \eqref{eq:triality-null-involution} makes
	\[
	\Gamma([x],[y])=([F(x,y)],[G(x,y)])
	\]
	a birational involution of \(\mathcal Q_x\times\mathcal Q_y\).
	Composing with the first projection, we find that \([F]\) is dominant and has geometrically integral generic fiber.
	Its image lies in the union of the moving \(\mathbb P(\mathcal K_y)\), of dimension at most \(\operatorname{rank}d\ell+3\).
	Hence \(\operatorname{rank}d\ell\geq3\).
	
	Suppose \(\lambda=0\).
	Equation \eqref{eq:common-support-conformal} makes the image of \(q_T^{-1}(d\ell)^*\) isotropic, so \(\operatorname{rank}d\ell\leq3\).
	Thus the rank is three, and \(\ker d\ell\) is an integrable maximal isotropic distribution.
	Put \(D=\ker d\ell\) and choose a flat metric in a conformal Witt chart.
	For local sections \(X,Y,Z\) of \(D\), isotropy and integrability make every term in the Koszul formula vanish, so \(\langle\nabla_XY,Z\rangle=0\).
	Since \(D=D^\perp\), the leaves are totally geodesic.
	They are therefore open subsets of affine maximal isotropic three-planes.
	On each such plane, the quadratic coordinate of the conformal compactification is affine linear. The projective closure of such a plane is therefore a maximal \(\mathbb P^3\) in \(\mathcal Q_y\).
	
	The leaf four-planes vary rationally, as inverse images of \(\ker d\ell_y\) in \(y^\perp\).
	Let \(h_y:\mathcal Q_y\dashrightarrow Y\) assign to a general point the four-plane of its leaf, with \(Y\) the closure of the image in the spinor quadric.
	The fiber over a general \(E\in Y\) lies in \(\mathbb P(E)\) and contains an open subset of the corresponding leaf.
	The fiber has dimension three, and hence \(Y\) is an irreducible threefold.
	Consider the incidence variety
	\[
	I_Y=\{(p,E)\in\mathcal Q_y\times Y\mid p\in\mathbb P(E)\}.
	\]
	As a \(\mathbb P^3\)-bundle over \(Y\), it is irreducible of dimension six.
	It contains the graph closure of \(h_y\), also of dimension six.
	Hence \(I_Y\) is the graph closure, and its projection to \(\mathcal Q_y\) is birational.
	Put \(K=\mathbb C(Y)\). Since \(I_Y\) is the projectivization of the restricted tautological bundle,
		\(\mathbb C(\mathcal Q_y)=K(t_1,t_2,t_3)\).
		The general fiber is tangent to \(\ker d\ell\), so each affine coordinate of \(\ell\) is killed by all three \(\partial_{t_i}\).
		In characteristic zero, their common field of constants is \(K\).
		Thus \(\ell\) factors rationally as
	\[
	\ell=\phi\circ h_y,\qquad Z=\overline{\ell(\mathcal Q_y)}.
	\]
	The map \(\phi:Y\dashrightarrow Z\) is generically finite.
	We now determine the map and the two threefolds.
	
	Over the domain of \(\phi\), consider the \(\mathbb P^3\)-bundle with fiber \(\mathbb P(\phi(E))\) at \(E\in Y\).
	The map \(([x],[y])\mapsto([F(x,y)],h_y([y]))\) takes values in this six-dimensional bundle.
	Its evaluation is the dominant map \([F]\), so it dominates the bundle, whose evaluation onto \(\mathcal Q_x\) is generically finite.
	The geometrically integral generic fiber of \([F]\) makes \(\mathbb C(\mathcal Q_x)\) relatively algebraically closed in \(\mathbb C(\mathcal Q_x\times\mathcal Q_y)\), via the inclusion induced by \([F]\).
	Since the function field of the bundle is an intermediate finite extension, it must equal \(\mathbb C(\mathcal Q_x)\).
	Therefore the evaluation map has degree one.
	Factor this evaluation through
	\[
	I_Z=\{([v],K)\mid K\in Z,\ [v]\in\mathbb P(K)\}.
	\]
	It follows that \(\phi\) is birational and \(I_Z\to\mathcal Q_x\) also has degree one.
	
	The bidegree of a threefold in a smooth six-quadric records its middle homology class in the two families of maximal \(\mathbb P^3\)'s \cite[Proposition~2.1]{Borisov-Viaclovsky-2009}.
	Under triality, the two incidence evaluations show that one bidegree component of each of \(Y,Z\) equals one.
	Both threefolds are real subvarieties of spinor quadrics whose real forms are positive definite.
	By \cite[Theorem~2.7]{Borisov-Viaclovsky-2009}, their projective spans are proper.
	A nonzero real vector orthogonal to either span has positive norm.
	Each threefold therefore lies in a smooth hyperplane section of its spinor quadric.
	Lemma~3.3 of the same paper gives bidegree \((1,1)\).
	Theorem~2.7 identifies each threefold with a quadric in its projective four-dimensional span.
	Since the spans are real and the forms are positive definite, \(Y,Z\) are smooth three-dimensional quadrics.
	
	We use the \(\operatorname{Spin}(5)\times\operatorname{Spin}(3)\) restriction of triality \cite[Chapter~3]{Springer-Veldkamp-2000}.
	Choose symplectic four-spaces \(S_y,S_x\) and symplectic two-spaces \(B,A\) such that
	\[
	\mathbb C_y^8=S_y\otimes B,\qquad
	\mathbb C_x^8=S_x\otimes A.
	\]
	A pair of columns is null if and only if the two columns are symplectically orthogonal.
	In these coordinates, \(Y=\operatorname{LG}(2,S_y)\) and \(Z=\operatorname{LG}(2,S_x)\).
	Let \(\mathcal E_x\) be the tautological bundle over \(Z\).
	For independent columns,
	\[
	h_y([y_1,y_2])=\operatorname{span}\{y_1,y_2\},
	\]
	and the corresponding four-planes are \(E\otimes B\) and \(\mathcal E_{x,\phi(E)}\otimes A\).
	Let \(B_y\subset\mathcal Q_y\) be the Segre variety of proportional columns.
	At a general point, choose the basis of \(B\) so that \([y_0]=[v,0]\).
	Its projective normal directions \(\mathbb P(v^\perp/\mathbb Cv)\) identify with the line \(L\subset Y\) of Lagrangian planes containing \(v\).
	Conversely, every line of \(Y\) arises in this way.
	
	We claim that \(\phi\) is linear.
	The indeterminacy locus has dimension at most one.
	Lines meeting a curve form a locus of dimension at most two in the three-dimensional family of lines on \(Y\).
	Thus a general line \(L\) avoids this locus.
	Split
	\[
	(\phi|_L)^*\mathcal E_x
	=\mathcal O_L(-a_1)\oplus\mathcal O_L(-a_2),
	\qquad a_i\geq0.
	\]
	These inequalities follow from the inclusion of this bundle in a trivial bundle.
	If one \(a_i=0\), a constant section gives a common vector in all planes \(\phi(z)\).
	The curve \(\phi(L)\), being nonconstant, must then be a line.
	
	Suppose both \(a_i\geq1\).
	Raise the \(x\)-indices of \(\mathscr P\bmod b\), and let \(k\) be its generic normal vanishing order along \(B_y\).
	Choose \([y_0]\) general, with nonzero degree-\(k\) normal Taylor term.
	For \(\eta\in v^\perp\setminus\mathbb Cv\), the curve \((v,\varepsilon\eta)\) is null.
	For \(\varepsilon\neq0\), its leaf plane is constantly \(\operatorname{span}\{v,\eta\}\).
	The degree-\(k\) normal Taylor term defines a holomorphic section of \(\operatorname{Sym}^g(\mathbb C_x^8)\otimes\mathcal O_L(k)\).
	Divide by \(\varepsilon^k\) and pass to the limit.
	The support condition and holomorphicity of \(\phi|_L\) place this nonzero section in
	\begin{equation}\label{eq:common-exceptional-degree}
		\operatorname{Sym}^g\bigl((\mathcal O_L(-a_1)\oplus\mathcal O_L(-a_2))\otimes A\bigr)\otimes\mathcal O_L(k).
	\end{equation}
	If \(k<g\), every summand has degree \(k-ja_1-(g-j)a_2<0\), which is impossible.
	Thus \(k\geq g\).
	Evaluating at a general nonnull \(x\) would then give contact order at least \(g\), contradicting \Cref{lem:null-slice-data}.
	Consequently, \(\phi\) takes general lines to lines.
	Represent it by a linear system in \(\mathcal O_Y(d)\) without fixed divisor.
	A general line is base-point-free, and birationality gives mapping degree one, so \(d=1\).
	Since the image spans \(Z\subset\mathbb P^4\), \(\phi\) is a linear quadric isomorphism.
	
	Absorb this isomorphism using \(\operatorname{Spin}(5,\mathbb C)=\operatorname{Sp}(4,\mathbb C)\).
	We may write \(S_x=S_y=S\), \(Y=Z=\operatorname{LG}(2,S)\), and \(\phi=\mathrm{id}\).
	Let \(\omega\) be the symplectic form on \(S\), and let \(\mathcal E\) be the tautological bundle.
	For \(E\in Y\), restrict \(\mathscr P\) to \(y\in E\otimes B\) and raise its \(x\)-indices.
	The support condition places the result in \(\operatorname{Sym}^g(E\otimes A)\) for general \(E,y\).
	Projecting to the quotient bundle and applying holomorphic continuation, we obtain this containment everywhere.
	Polarization in \(y\) therefore defines a holomorphic bundle map
	\[
	\sigma:\operatorname{Sym}^g(\mathcal E\otimes B)
	\longrightarrow\operatorname{Sym}^g(\mathcal E\otimes A).
	\]
	
	Equip \(Y=\operatorname{Sp}(2)/\operatorname{U}(2)\) and \(\mathcal E\) with invariant Hermitian metrics.
	By irreducibility of the isotropy action, the Chern mean curvature of \(\mathcal E\) is \(cI\).
	Both symmetric-power bundles have mean curvature \(gcI\), so their Hom bundle has zero mean curvature.
	The integrated Bochner identity gives \(\int_Y\lVert\nabla\sigma\rVert^2=0\), so \(\sigma\) is parallel.
	The Chern connection on \(\mathcal E\) is induced by the canonical connection on the principal \(\operatorname{U}(2)\)-bundle \(\operatorname{Sp}(2)\to Y\) \cite[Chapter~IV, \S6, p.~111 of the electronic edition]{Kobayashi-1987}.
	The canonical connection has holonomy \(\operatorname{U}(2)\): its curvature spans \([\mathfrak m,\mathfrak m]=\mathfrak u(2)\) in the symmetric decomposition of \(\mathfrak{sp}(2)\).
	Consequently, \(\sigma\) is \(\operatorname{Sp}(2)\)-equivariant, and holomorphicity gives \(\operatorname{Sp}(4,\mathbb C)\)-equivariance.
	
	We now use equivariance to contradict the contact-order bound.
	Write \(x=(x_1,x_2)\), \(y=(y_1,y_2)\), and \(w_{ij}=\omega(x_i,y_j)\).
		At a fixed ordered Lagrangian frame, the support condition expresses the slice in these four linear forms.
		By transitivity on these frames, there is a homogeneous polynomial \(R\) of degree \(g\) such that
		\[
		\mathscr P(x,y)\equiv R(w_{11},w_{12},w_{21},w_{22})\pmod b.
		\]

		To justify this assertion, write \(x=(x_1,x_2)\), \(y=(y_1,y_2)\), and \(w(x,y)=(w_{11},w_{12},w_{21},w_{22})\), where \(w_{ij}=\omega(x_i,y_j)\).
		Fix an ordered Lagrangian frame \(e=(e_1,e_2)\) in \(S\).
		The support condition gives \(\mathscr P(x,e)=R(w(x,e))\) for a homogeneous polynomial \(R\) of degree \(g\).
		Uniqueness follows because the four entries of \(w(x,e)\) are independent linear forms in \(x\).
		Every ordered Lagrangian frame \(y\) has the form \(he\) for some \(h\in\operatorname{Sp}(4,\mathbb C)\), since both frames extend to symplectic bases of \(S\).
		Equivariance of \(\sigma\) and the identity \(\omega(h^{-1}x_i,e_j)=\omega(x_i,he_j)\) give
		\[
		\mathscr P(x,y)=\mathscr P(h^{-1}x,e)=R(w(h^{-1}x,e))=R(w(x,y)).
		\]
		Since these frames are dense in the quadric \(b=0\) and \(b\) is irreducible, we obtain
		\[
		\mathscr P(x,y)\equiv R(w_{11},w_{12},w_{21},w_{22})\pmod b.
		\]
	For null \(x\), all pairings of the gradients of the four \(y\)-linear forms vanish.
	The chain rule for the Laplacian therefore shows that \(R(w(x,y))\) is harmonic in \(y\).
	Fischer decomposition therefore gives
	\[
	\mathscr P(x,y)=R(w(x,y))\qquad\text{for every \(x\) with \(a(x)=0\) and every \(y\in\mathbb C_y^8\)}.
	\]
	Fix a nonnull \(y\).
	The four forms \(w_{ij}(\,\cdot\,,y)\) have a common kernel of dimension at least four, containing a nonzero null vector.
	At the corresponding projective point, this degree-\(g\) expression vanishes to order at least \(g\) on \(\mathcal Q_x\).
	This contradicts \Cref{lem:null-slice-data}.
	Therefore \(\lambda\neq0\) generically, and \eqref{eq:common-support-conformal} gives an invertible conformal differential.
	
	\emph{Step 3. Triality and polynomial descent.}
	Identify the target of \(\ell\) with the null quadric in a real half-spin module \(S^+\) of \(\mathbb R_x^8\).
	Near a general point, \(\ell\) is a conformal biholomorphism of complex six-quadrics, preserving the null tangent directions to their lines.
	Both quadrics are Fano of Picard number one.
	Their varieties of minimal rational tangents are smooth four-quadrics with injective Gauss maps.
	Thus \cite[Theorem~1.2]{Hwang-Mok-2001} extends \(\ell\) to a quadric isomorphism.
	The extension preserves the hyperplane class and is therefore projective orthogonal.
	Since the maps agree on an open set, they agree as rational maps.
	
	For a matrix representative \(A\), reality gives \(\overline A=cA\), with \(c\overline c=1\).
	Rescale \(A\) to make it real.
	Positive definiteness then gives an orthogonal identification \(\mathbb R_y^8=S^+\).
	Let \(S^-\) be the other real half-spin module, and let
	\[
	\mu:\mathbb R_x^8\times S^+\longrightarrow S^-
	\]
	be Clifford multiplication.
	Write \(\mu_y(x)=\mu(x,y)\), also for the complex bilinear extension.
	The pure-spinor correspondence gives \(\mathcal K_y=\ker\mu_y\) for general null \(y\).
	Polynomial continuation yields \(\mu_y(\nabla_x\mathscr P)=0\) whenever \(b=0\).
	
	We now reconstruct the polynomial by descent along the triality incidence variety.
	Let \(\mathcal Q_-\subset\mathbb P(S^-_{\mathbb C})\) be the null quadric and set \(L_y=\operatorname{im}\mu_y\) for nonzero null \(y\).
	The polarized similarity identities make both \(\ker\mu_y\) and \(L_y\) maximal isotropic four-planes.
	Let \(\mu_y^*\) denote the adjoint of \(\mu_y\) with respect to the complex bilinear extensions of the Euclidean inner products.
		With this notation, polarization gives \(\ker\mu_y=\operatorname{im}\mu_y^*\) and \(\mu_y^*\mu_y=\mu_y\mu_y^*=0\).
	Consider
	\[
	I=\{([y],[z])\in\mathcal Q_y\times\mathcal Q_-\mid z\in L_y\},
	\qquad q:I\longrightarrow\mathcal Q_-,\quad q([y],[z])=[z].
	\]
	Since \(L_y=L_y^\perp\), the incidence condition is equivalent to \(\mu_y^*z=0\).
	The same identities apply to the transpose multiplication \(y\mapsto\mu_y^*z\), whose kernel is a maximal isotropic four-plane for fixed nonzero null \(z\).
	It follows that both projections of \(I\) are \(\mathbb P^3\)-bundles.
	
	The support identity and maximal isotropy of \(\ker\mu_y\) imply that \(\mathscr P_y\) is constant on the affine fibers of \(\mu_y\).
	It descends to a degree-\(g\) polynomial \(r_y\) on \(L_y\), characterized by
	\[
	r_y(\mu_yx)=\mathscr P(x,y).
	\]
	Bihomogeneity gives \(r_{cy}=r_y\) for \(c\neq0\), by replacing \(x\) with \(c^{-1}x\).
	Local holomorphic right inverses of \(\mu_y:\mathbb C_x^8\to L_y\) show that the \(r_y\) define a holomorphic section of \(q^*\mathcal O_{\mathcal Q_-}(g)\).
	In a trivialization of \(\mathcal O_{\mathcal Q_-}(g)\), the section is constant on every compact connected fiber of \(q\).
	It therefore descends to a section of \(\mathcal O_{\mathcal Q_-}(g)\).
	Restriction to the smooth quadric and Fischer decomposition give
	\[
	H^0(\mathcal Q_-,\mathcal O_{\mathcal Q_-}(g))
	\cong \mathbb C[S^-]_g/\bigl(\langle z,z\rangle\mathbb C[S^-]_{g-2}\bigr)
	\cong\mathcal H_g(S^-_{\mathbb C}),
	\]
	where \(\mathbb C[S^-]_j\) denotes homogeneous polynomials of degree \(j\).
	Let \(\Phi_0\) be the resulting harmonic representative.
	Then \(\mathscr P=\Phi_0\circ\mu\) whenever \(b=0\).
	The partial similarity identities make \(\Phi_0\circ\mu\) harmonic in \(y\).
	The difference is harmonic in \(y\) and divisible by \(b\). It therefore vanishes by Fischer decomposition.
	By uniqueness and the reality of \(\mathscr P\) and \(\mu\), the polynomial \(\Phi_0\) is real.
	
	Compact triality identifies \(\mu\) with octonionic multiplication \cite[Chapter~3]{Springer-Veldkamp-2000}.
	An orientation-preserving orthogonal change in the output is absorbed into the two inputs.
	For the other component of \(\operatorname{O}(8)\), write the change as \(Q_0\kappa\), with \(Q_0\in\operatorname{SO}(8)\) and \(\kappa(z)=\overline z\).
	Then use \(\overline{xy}=\overline y\,\overline x\), allowing interchange of the factors.
	Finally, \(\mu_y\) is orthogonal for real unit \(y\).
	Hence \(\Phi_0\) is congruent to each real unit slice, and any orthogonally congruent representative may be used.
\end{proof}

\begin{proof}[Proof of \Cref{prop:rigidity-C0} for \(g=3,6\)]
	By \Cref{lem:null-support-reconstruction}, an ambient isometry gives \(\mathscr P(x,y)=\Phi_0(xy)\).
	Here \(\Phi_0\) may be chosen from the orthogonal congruence class of a real unit slice.
	The spherical classifications \cite{Tkachev-2010,Siffert-2015} then give \(u=\varepsilon f_g\), with \(\varepsilon\in\{1,-1\}\).
	By \Cref{lem:general-bi-CM}, \(\Sigma\) is a connected component of \(u^{-1}(c)\), for some \(c\in(-1,1)\).
	The regular levels of \(f_g\) are connected by \Cref{ex:octonion-type}.
	The same isometry therefore sends \(\Sigma\) onto \(M_{g,\varepsilon c}^{\mathbb O}\).
\end{proof}

\subsection{The case \(g=4\)}\label{subsec:rigidity-g4}

We have proved \Cref{prop:rigidity-C0} for \(g=3,6\).
In the remaining case \(g=4\), the slice multiplicities are \((1,2)\), up to interchange, by \Cref{prop:equal-angle-g346-multiplicity-reduction}.
We first extend the two Clifford equations of each OT--FKM slice to global polynomials of bidegree \((2,2)\).
We may then apply the quadratic classification in \Cref{prop-SnSm-class-g=2}.
The compatibility of the resulting normal forms yields an orthogonal multiplication of type \([8,8,8]\).
Hurwitz's theorem and triality identify this with the octonionic model.

\begin{proof}[Proof of \Cref{prop:rigidity-C0} for \(g=4\)]
	\emph{Step 1. Global Clifford equations.}
	Replace \(\mathscr P\) by \(-\mathscr P\), if necessary, so that the ordered slice multiplicities are \((1,2)\).
	Set \(\mathscr Q=(a^2b^2-\mathscr P)/2\).
	The partial Cartan--M\"unzner equations in \Cref{lem:general-bi-CM} and Euler's identities give
	\begin{equation}\label{equ:g4-12-rigidity-Q-system}
		\begin{aligned}
			\lVert \nabla_x\mathscr Q\rVert^2&=16ab^2\mathscr Q,
			&\Delta_x\mathscr Q&=16ab^2,\\
			\lVert \nabla_y\mathscr Q\rVert^2&=16ba^2\mathscr Q,
			&\Delta_y\mathscr Q&=16ba^2.
		\end{aligned}
	\end{equation}
	For real unit \(y\), the horizontal OT--FKM presentation writes \(\mathscr Q(\,\cdot\,,y)\) as the sum of the squares of an oriented orthonormal frame of Clifford equations.
	We shall show that these equations can be chosen as two global real polynomials.
	
	Put \(\mathcal U_y=\mathbb P(\mathbb C_y^8)\setminus\{b=0\}\), and write \(\mathscr Q_y=\mathscr Q(\,\cdot\,,y)\).
	For real unit \(y\), diagonalize one Clifford involution and use the other to identify its eigenspaces. This shows that all \(\mathscr Q_y\) are orthogonally congruent.
	By \Cref{lem:complex-slice-congruence} and homogeneity, every nonnull complex slice has the same form, scaled by \(b(y)^2\).
	The standard representative factors as the product of
	\[
	\sum_{j=1}^4(x_j+\mathrm i x_{j+4})^2
	\quad\text{and}\quad
	\sum_{j=1}^4(x_j-\mathrm i x_{j+4})^2.
	\]
	Hence the two factors of \(\mathscr Q_y\) are distinct irreducible quadrics of rank four. They are unique up to order and nonzero scalar multiples.
	Choose local representatives with \(b=1\).
	The holomorphic congruences of \Cref{lem:complex-slice-congruence} allow either ordering to continue, giving a two-sheeted cover \(\widetilde{\mathcal U}_y\to\mathcal U_y\).
	
	To prove that this cover splits, consider \(\widehat{\mathcal U}_y=\{\zeta\in\mathbb C_y^8\mid b(\zeta)=1\}\).
	Writing \(\zeta=\xi+\mathrm i\eta\) gives
	\[
	\lVert\xi\rVert^2-\lVert\eta\rVert^2=1,\qquad
	\langle\xi,\eta\rangle=0.
	\]
	The map \(\zeta\mapsto(\xi/\lVert\xi\rVert,\eta)\) identifies \(\widehat{\mathcal U}_y\) with \(T\mathbb S^7\), taking \(\zeta\mapsto-\zeta\) to \((p,v)\mapsto(-p,-v)\).
	Thus \(\mathcal U_y\cong T\mathbb RP^7\), with real locus the zero section, and \(\mathbb RP^7\) is a deformation retract of \(\mathcal U_y\).
	
	For real nonzero \(y\), a local sum \(\mathscr Q_y=q_{0,y}^2+q_{1,y}^2\) gives the factor lines
	\[
	\mathbb C(q_{0,y}+\mathrm iq_{1,y}),\qquad
	\mathbb C(q_{0,y}-\mathrm iq_{1,y}).
	\]
	An ordering of these lines is an orientation of the real equation space \(\overline{\mathcal C}^{\,h}_{[y]}\).
	Thus the restriction to \(\mathbb RP^7\) is its orientation double cover, trivial by \eqref{equ:g4-package-equation-bundles}.
	The deformation retraction then gives \(\widetilde{\mathcal U}_y\cong\mathcal U_y\sqcup\mathcal U_y\).
	
	We obtain polynomial factors by considering the reduced ordered-factor incidence of the projective multiplication map over \(\mathcal U_y\).
	The projection is proper and has two-point fibers, so it is finite. Local holomorphic continuation shows that the cover is smooth.
	Algebraic and analytic connected components agree for smooth complex algebraic varieties.
	Thus the cover has two algebraic components, each finite of degree one over \(\mathcal U_y\).
	The base is smooth and hence normal; both projections are therefore isomorphisms.
	Thus each factor line depends algebraically on \([y]\).
	On \(y_8=1\), normalize one nonzero coefficient to obtain a factorization over \(\mathbb C(y_1/y_8,\ldots,y_7/y_8)[x]\).
	Restoring the homogeneous factor \(y_8^4\) gives a factorization over \(\mathbb C(y_1,\ldots,y_8)[x]\).
	
	To apply Gauss' lemma, it remains to verify primitivity in \(\mathbb C[y][x]\).
	The content of \(\mathscr Q\) divides \(b^2\), since \(\Delta_x\mathscr Q=16ab^2\).
	If \(b\mid\mathscr Q\), write \(\mathscr Q=bH\), with \(H\) of \(y\)-degree two.
	Euler's identity and the vertical gradient equation give
	\[
	12bH^2+b^2\lVert\nabla_yH\rVert^2=16b^2a^2H.
	\]
	Division by \(b\) and reduction modulo \(b\) give \(12H^2\equiv0\pmod b\).
	Since \(\mathbb C[y]/(b)\) is a domain, \(b\mid H\).
	Homogeneity gives \(\mathscr Q=b^2K(x)\).
	Substitution yields \(K^2=a^2K\), hence \(K=a^2\), as \(\mathscr Q\neq0\).
	This contradicts \(\Delta_x\mathscr Q=16ab^2\), because \(\Delta_x(a^2b^2)=40ab^2\).
	
	Gauss' lemma now gives \(\mathscr Q=ZW\) in \(\mathbb C[x,y]\), with \(Z,W\) irreducible and quadratic in \(x\).
	By connectedness, the \(y\)-scaling torus preserves each factor line. Both factors are therefore homogeneous in \(y\).
	For real nonzero \(y\), conjugation exchanges the two factor lines and hence the global factors.
	It follows that their common \(y\)-degree is two.
	Write \(W=c\overline Z\).
	The constant \(c\) is positive, since \(\mathscr Q\) is real, nonnegative on real pairs, and nonzero.
	Rescaling \((Z,W)\) to \((\sqrt c\,Z,c^{-1/2}W)\) preserves the product and gives \(W=\overline Z\).
	Thus \(Z=q_0+\mathrm iq_1\), with real \(q_0,q_1\) of bidegree \((2,2)\), and
	\begin{equation}\label{equ:g4-12-rigidity-global-squares}
		\mathscr Q=q_0^2+q_1^2.
	\end{equation}
	
	\medskip
	\noindent
	\emph{Step 2. Compatibility of the quadratic models.}
	Write \(q_\alpha(x,y)=\langle A_\alpha(y)x,x\rangle\), where \(A_\alpha(y)\) is a symmetric quadratic matrix polynomial, for \(\alpha=0,1\).
	For real unit \(y\), by uniqueness of the complex factors, \((q_0,q_1)\) is a normalized local Clifford frame up to \(\operatorname{O}(2)\).
	By homogeneity and polynomial continuation,
	\[
	\begin{gathered}
		A_0(y)^2=A_1(y)^2=b^2I,\qquad
		A_0(y)A_1(y)+A_1(y)A_0(y)=0,\\
		\operatorname{tr}A_0(y)=\operatorname{tr}A_1(y)=0.
	\end{gathered}
	\]
	Interchanging the variables gives the same identities.
	Hence \(\lVert\nabla_xq_\alpha\rVert^2=4ab^2\) and \(\Delta_xq_\alpha=0\), with the analogous vertical equations.
	
	On the unit product, Euler's identities yield
	\[
	\lVert\nabla q_\alpha\rVert^2=8(1-q_\alpha^2),
	\qquad \Delta q_\alpha=-32q_\alpha.
	\]
	It follows from these equations that every connected regular level is globally isoparametric.
	The partial gradient norms are equal, and hence \(C=0\).
	For unit \(y\), the trace-free involution \(A_\alpha(y)\) has two four-dimensional eigenspaces.
	The spherical slices in both variables therefore have multiplicities \((3,3)\).
	Proposition~\ref{prop-SnSm-class-g=2} gives the Clifford normal form with \(p=4\); the double Hopf case requires \(n=15\).
	Pulling these normal forms back to our coordinates gives orthogonal maps \(E_\alpha,\widehat E_\alpha:\mathbb R_x^8\to\mathbb R_y^8\) such that
	\[
	\begin{aligned}
		q_0(x,y)&=2\sum_{\alpha=0}^3\langle E_\alpha x,y\rangle^2-ab,\\
		q_1(x,y)&=2\sum_{\alpha=0}^3\langle\widehat E_\alpha x,y\rangle^2-ab,
	\end{aligned}
	\]
	and
	\[
	E_\alpha E_\beta^{\mathsf T}+E_\beta E_\alpha^{\mathsf T}
	=
	\widehat E_\alpha\widehat E_\beta^{\mathsf T}+\widehat E_\beta\widehat E_\alpha^{\mathsf T}
	=2\delta_{\alpha\beta}I.
	\]
	Absorb the possible signs into \(q_0,q_1\), preserving \eqref{equ:g4-12-rigidity-global-squares} and the Clifford relations.
	Bihomogeneity extends these identities from the unit product to all real pairs.
	
	To compare the two Clifford systems, put
	\[
	U_y=(E_0^{\mathsf T}y,\ldots,E_3^{\mathsf T}y),\qquad
	\widehat U_y=(\widehat E_0^{\mathsf T}y,\ldots,\widehat E_3^{\mathsf T}y),\qquad
	G(y)=U_y^{\mathsf T}\widehat U_y.
	\]
	The Clifford relations give \(U_y^{\mathsf T}U_y=\widehat U_y^{\mathsf T}\widehat U_y=bI_4\).
	For \(y\neq0\), let \(\Pi_y=b^{-1}U_yU_y^{\mathsf T}\) and \(\widehat\Pi_y=b^{-1}\widehat U_y\widehat U_y^{\mathsf T}\).
	Then \(A_0=b(2\Pi_y-I)\) and \(A_1=b(2\widehat\Pi_y-I)\).
	Their anticommutation implies
	\[
	\Pi_y\widehat\Pi_y\Pi_y=\frac12\Pi_y,\qquad
	\widehat\Pi_y\Pi_y\widehat\Pi_y=\frac12\widehat\Pi_y.
	\]
	Multiplying by the corresponding frame matrices, we obtain
	\begin{equation}\label{equ:g4-12-rigidity-G}
		G(y)G(y)^{\mathsf T}=G(y)^{\mathsf T}G(y)=\frac{b^2}{2}I_4.
	\end{equation}
	
	We shall use the following fact about quadratic sphere maps.
	Let \(H:\mathbb R^N\to\mathbb R^r\) be homogeneous quadratic, with \(\lVert H(z)\rVert^2=\lVert z\rVert^4\) and \(N>2r-2\).
	Then \(H(z)=\lVert z\rVert^2c\) for a fixed unit vector \(c\).
	Write \(H_i(z)=\langle B_i z,z\rangle\), with \(B_i\) symmetric.
	Differentiating the norm identity gives
	\[
	\sum_i H_i(z)B_i z=\lVert z\rVert^2z.
	\]
	For unit \(x\), put \(c=H(x)\), \(B(c)=\sum_i c_iB_i\), and \(E_c=\ker(B(c)-I)\).
	The fiber containing \(x\) is precisely the unit sphere of \(E_c\).
	Indeed, \(H(z)=c\) implies \(B(c)z=z\).
	Conversely, a unit vector \(z\in E_c\) satisfies \(\langle c,H(z)\rangle=1\).
	Differentiating the displayed identity gives
	\[
	\ker d(H|_{\mathbb S^{N-1}})_x=E_c\cap x^\perp.
	\]
	The reverse inclusion follows as well from constancy on the unit sphere of \(E_c\).
	Rank--nullity yields \(\dim E_c\geq N-r+1\).
	For distinct values \(c,c'\), the intersection of \(E_c,E_{c'}\) is zero.
	This forces \(N\geq2(N-r+1)\), a contradiction.
	
	We apply this observation to each row of \(\sqrt2G\), taking \((N,r)=(8,4)\).
	Equation \eqref{equ:g4-12-rigidity-G} gives
	\[
	G(y)=bG_*,
	\qquad G_*G_*^{\mathsf T}=G_*^{\mathsf T}G_*=\frac12I_4,
	\]
	for a constant matrix \(G_*\).
	Polarization yields
	\[
	E_\alpha\widehat E_\beta^{\mathsf T}
	+\widehat E_\beta E_\alpha^{\mathsf T}
	=2(G_*)_{\alpha\beta}I.
	\]
	An orthogonal change among the \(\widehat E_\beta\) makes \(G_*=I_4/\sqrt2\).
	Now set \(M_\alpha=E_\alpha\) and \(M_{4+\alpha}=\sqrt2\,\widehat E_\alpha-E_\alpha\), for \(0\leq\alpha\leq3\).
	The mixed block of their relations is
	\[
	\sqrt2(E_\alpha\widehat E_\beta^{\mathsf T}
	+\widehat E_\beta E_\alpha^{\mathsf T})
	-(E_\alpha E_\beta^{\mathsf T}+E_\beta E_\alpha^{\mathsf T})=0.
	\]
	The block with both indices at least four is
	\(4\delta_{\alpha\beta}I-4\delta_{\alpha\beta}I+2\delta_{\alpha\beta}I\).
	Thus
	\[
	M_iM_j^{\mathsf T}+M_jM_i^{\mathsf T}=2\delta_{ij}I,
	\qquad 0\leq i,j\leq7.
	\]
	It follows that
	\[
	\mu(\xi,y)=\left(\sum_{i=0}^7\xi_iM_i\right)^{\mathsf T}y
	\]
	is an orthogonal multiplication of type \([8,8,8]\).
	
	\medskip
	\noindent
	\emph{Step 3. Identification of the octonion model.}
	Choose unit vectors \(\xi_*,y_*\), and define the orthogonal isomorphisms
	\[
	\mathcal R_{y_*}(\xi)=\mu(\xi,y_*),\qquad
	\mathcal L_{\xi_*}(y)=\mu(\xi_*,y).
	\]
	Put \(e=\mu(\xi_*,y_*)\).
	The product \(v*w=\mu(\mathcal R_{y_*}^{-1}v,\mathcal L_{\xi_*}^{-1}w)\) has identity element \(e\), and its Euclidean norm is multiplicative.
	Hurwitz's theorem identifies this composition algebra isometrically with \(\mathbb O\) \cite{Adams-1996}.
	Hence there are orthogonal maps \(\alpha,\beta,\gamma:\mathbb R^8\to\mathbb O\) such that
	\[
	\gamma\mu(\xi,y)=\alpha(\xi)\beta(y).
	\]
	
	Let \(\iota:\mathbb R^4\oplus\mathbb R^4\to\mathbb O=\mathbb H\oplus\mathbb H\) be the standard orthogonal identification.
	Then
	\[
	\langle M_i x,y\rangle
	=\langle\gamma(x),\alpha(e_i)\beta(y)\rangle
	=\langle\gamma(x)\overline{\beta(y)},\alpha(e_i)\rangle.
	\]
	Put \(D=\iota\alpha^{-1}\).
	By triality, \(D\) on the product can be absorbed into orthogonal changes of the two factors.
	If \(\det D=-1\), conjugation and interchange of the factors reduce to the orientation-preserving case.
	After this ambient isometry, write \(w=x'y'=(u_0,v_0)\in\mathbb H\oplus\mathbb H\).
	The coefficient identity becomes \(\langle M_i x,y\rangle=\langle w,\iota(e_i)\rangle\).
	The first four basis vectors span \(\mathbb H\oplus0\), while \((e_\alpha+e_{4+\alpha})/\sqrt2\) span the diagonal quaternionic four-plane.
	Consequently,
	\[
	q_0=\lVert u_0\rVert^2-\lVert v_0\rVert^2,\qquad
	q_1=2\langle u_0,v_0\rangle.
	\]
	Since \(\lVert w\rVert^2=ab\), \eqref{equ:g4-12-rigidity-global-squares} gives
	\[
	\mathscr P
	=(\lVert u_0\rVert^2+\lVert v_0\rVert^2)^2
	-2\bigl((\lVert u_0\rVert^2-\lVert v_0\rVert^2)^2+4\langle u_0,v_0\rangle^2\bigr)
	=\Phi_4(w).
	\]
	Thus an ambient isometry \(\Upsilon\) satisfies \(u\circ\Upsilon^{-1}(x,y)=\Phi_4(xy)=f_4(x,y)\).
	By \Cref{lem:general-bi-CM}, \(\Sigma\) is a connected component of \(u^{-1}(t)\), for some \(t\in(-1,1)\).
	The level \(f_4^{-1}(t)\) is connected by \Cref{ex:octonion-type}.
	Hence \(\Upsilon(\Sigma)=M_{4,t}^{\mathbb O}\), completing the proof.
\end{proof}

\section{The case \(g_1\neq g_2\) and completion of the classification}\label{subsec:SnSmC!=0}

In \Cref{sec:classification-C=0} and~\ref{sec:rigidity-C=0}, we classified the non-product hypersurfaces for which the two slice families have the same number of distinct principal curvatures.
We now rule out unequal numbers \(g_1,g_2\geq2\). Thus the unequal case consists only of the Hopf-type models in \Cref{prop:g1-classification}.
The two fibrations of a common focal submanifold give two Wang sequences for its integral cohomology.
Their comparison rules out most cases and requires a primitive transgression in the last \((3,6)\) case.
For the remaining \((2,4)\) cases, we use characteristic classes and the focal normal bundle identity.
We then complete the global and local classifications.

\subsection{The Wang-sequence obstruction}

Assume the setting of \Cref{lem:general-bi-CM}, with \(C\neq0\).
By \Cref{prop-SnSm-class-step1-moreover}, the two slice families have different numbers of distinct principal curvatures.
Interchanging the factors, we may assume \(g_1<g_2\).
The case \(g_1=1\) is settled by \Cref{prop:g1-classification}.
For \(g_1\geq2\), M\"unzner's theorem \cite{Munzner-1980-1981} leaves
\[
(g_1,g_2)\in\{(2,3),(2,4),(2,6),(3,4),(3,6),(4,6)\}.
\]
Let \((m_1,m_2)\) be the common ordered multiplicity pair.
Except for \((g_1,g_2)=(2,4)\), it has the form \((\mu,\mu)\).
The spherical classification gives \(\mu\in\{1,2,4,8\}\) for \((2,3)\), and \(\mu\in\{1,2\}\) for the other four pairs.
When \((2,4)\) occurs, the common multiplicities are those of the quartic slice family.

We first record the consequences of the Wang sequence that will be used below.

\begin{lemma}[Wang-sequence criteria]\label[lemma]{lem:primitive-transgression-criterion}
	Let \(F\to E\to\mathbb S^r\) be a fibration with \(r\geq2\) and path-connected fiber.
	The generalized Wang homomorphism
	\(\Delta:H^q(F;\mathbb Z)\to H^{q-r+1}(F;\mathbb Z)\) appears in the exact sequence
	\[
	H^{k-r}(F;\mathbb Z)\longrightarrow H^k(E;\mathbb Z)
	\longrightarrow H^k(F;\mathbb Z)
	\overset{\Delta}{\longrightarrow}H^{k-r+1}(F;\mathbb Z).
	\]
	Thus \(H^k(E;\mathbb Z)=0\) if \(H^{k-r}(F;\mathbb Z)=H^k(F;\mathbb Z)=0\).
	If \(\ker\Delta\subset H^k(F;\mathbb Z)\) contains a nonzero class, then \(H^k(E;\mathbb Z)\neq0\).
	For homogeneous classes, \(\Delta\) satisfies
	\[
	\Delta(\alpha\beta)
	=\Delta(\alpha)\beta+(-1)^{(r-1)|\alpha|}\alpha\Delta(\beta).
	\]
	If \(H^{r-1}(F;\mathbb Z)=\mathbb Z\langle\beta\rangle\) and
	\(H^{r-1}(E;\mathbb Z)=H^r(E;\mathbb Z)=0\), then
	\[
	d_r(\beta)=\pm u,
	\]
	where \(u\) generates \(H^r(\mathbb S^r;\mathbb Z)\) and \(d_r\) is the integral Serre differential.
\end{lemma}

\begin{proof}
	Since the base is simply connected, the local coefficient systems are trivial.
	The Serre spectral sequence has nonzero terms only in columns \(0\) and \(r\), giving the Wang sequence and the first two assertions.
	Write \(d_r(\alpha)=u\otimes\Delta(\alpha)\).
	The Leibniz rule follows from the multiplicative structure.
	To prove the last assertion, note that the only possible differential between the relevant terms is
	\[
	d_r:E_r^{0,r-1}=\mathbb Z\langle\beta\rangle
	\longrightarrow E_r^{r,0}=\mathbb Z\langle u\rangle.
	\]
	Its kernel and cokernel are \(E_\infty^{0,r-1}\) and \(E_\infty^{r,0}\), respectively.
	Both vanish by \(H^{r-1}(E;\mathbb Z)=H^r(E;\mathbb Z)=0\), so \(d_r\) is an isomorphism.
\end{proof}

We apply this lemma to the two focal fibrations to exclude the following slice data.

\begin{proposition}\label[proposition]{prop:four-incidence-exclusions}
	In the setting of \Cref{lem:general-bi-CM}, the following slice data are impossible:
	\begin{enumerate}[label=\textup{(\roman*)}]
		\item \((g_1,g_2)\in\{(2,3),(2,6),(3,4),(4,6)\}\); \label{item:incidence-four-pairs}
		\item \((g_1,g_2;m_1,m_2)=(3,6;2,2)\); \label{item:incidence-36-2}
		\item \((g_1,g_2;m_1,m_2)=(2,4;2,2)\). \label{item:incidence-24-22}
	\end{enumerate}
\end{proposition}

\begin{proof}
	Choose matching focal labels, and write \(M_+\) for the common focal submanifold.
	By \Cref{lem:projection-fibrations-focal}, it admits fiber bundles
	\[
	F_h\longrightarrow M_+\longrightarrow\mathbb S^m,
	\qquad
	F_v\longrightarrow M_+\longrightarrow\mathbb S^n.
	\]
	The spherical classification gives the following focal submanifolds; see
	\cite{Tkachev-2010,Ferus-Karcher-Munzner-1981,Takagi-Takahashi-1972,Tang-Xie-Yan-2012,Miyaoka-1993,Miyaoka-2009,Miyaoka-2011-G2,Siffert-2015,Qian-Tang-2026}.
	\[
	\renewcommand{\arraystretch}{1.2}
	\begin{array}{c|c|c|c}
		(g_1,g_2;\text{multiplicity})
		&
		(F_h,m)
		&
		(F_v,n)
		&
		(k,\zeta)
		\\ \hline
		(2,3;1,1)
		&
		(\mathbb S^1,4)
		&
		(\mathbb RP^2,3)
		&
		(2,\tau)
		\\
		(2,3;\mu,\mu),\ \mu=2,4,8
		&
		(\mathbb S^\mu,3\mu+1)
		&
		(\mathbb F P^2,2\mu+1)
		&
		(2\mu,\alpha^2)
		\\
		(2,6;1,1)
		&
		(\mathbb S^1,7)
		&
		(\mathbb RP^2\times\mathbb S^3,3)
		&
		(2,\tau)
		\\
		(2,6;2,2)
		&
		(\mathbb S^2,13)
		&
		(Q^5\ \text{or}\ Z_{G_2},5)
		&
		(4,h^2)
		\\
		(3,4;2,2)
		&
		(\mathbb CP^2,9)
		&
		(\mathbb CP^3\ \text{or}\ Q^3,7)
		&
		(6,h^3)
		\\
		(4,6;2,2)
		&
		(\mathbb CP^3\ \text{or}\ Q^3,13)
		&
		(Q^5\ \text{or}\ Z_{G_2},9)
		&
		(8,h^4)
		\\
		(3,6;2,2)
		&
		(\mathbb CP^2,13)
		&
		(Q^5\ \text{or}\ Z_{G_2},7)
		&
		(6,h^3)
		\\
		(2,4;2,2)
		&
		(\mathbb S^2,9)
		&
		(\mathbb CP^3\ \text{or}\ Q^3,5)
		&
		(4,h^2)
	\end{array}
	\]
	
	Here \(\mathbb F=\mathbb C,\mathbb H,\mathbb O\) according as \(\mu=2,4,8\).
	The class \(\alpha\) generates \(H^\mu(\mathbb FP^2;\mathbb Z)\).
	The class \(\tau\) is the nonzero element of \(H^2(\mathbb RP^2;\mathbb Z)=\mathbb Z_2\), pulled back when a product occurs.
	Here \(Q^3\cong\widetilde{\operatorname{Gr}}_2(\mathbb R^5)\) denotes the complex quadric, viewed as the oriented Grassmannian; see \cite{Qian-Tang-Yan-2023}.
	For \(\mathbb CP^3\) and \(Q^3\), let \(h\) be the standard generator in degree two.
	For \(Q^5\) and \(Z_{G_2}\), choose \(h\in H^2(F_v;\mathbb Z)\) with \(h^5\neq0\); see \cite{Kotschick-Thung-2020,Barcenas-Calles-2024}.
	
	In each row, \(k<m\) and \(H^k(F_h;\mathbb Z)=0\), so the first Wang sequence gives \(H^k(M_+;\mathbb Z)=0\).
	The class \(\zeta\) in the last column is nonzero.
	Since the image of \(\tau\) under \(\Delta\) lies in \(H^0(F_v;\mathbb Z)=\mathbb Z\), it is zero: the class \(\tau\) is torsion.
	In the other rows, \(\Delta(\alpha)=0\) or \(\Delta(h)=0\) for degree reasons.
	The Leibniz rule gives \(\Delta(\zeta)=0\).
	The second Wang sequence now gives \(H^k(M_+;\mathbb Z)\neq0\), contradicting the first.
	
	It remains to treat \((g_1,g_2;\mu,\mu)=(3,4;1,1)\) and \((4,6;1,1)\).
	A focal submanifold of the spherical \(g=4\), \((1,1)\) family is either \(\mathbb RP^3\) or an \(\mathbb S^2\)-bundle over \(\mathbb S^1\); see \cite{Ferus-Karcher-Munzner-1981,Tang-Xie-Yan-2012}.
	The first integral cohomology of the latter is \(\mathbb Z\).
	
	For \((3,4;1,1)\), the two bundles are
	\[
	\mathbb RP^2\longrightarrow M_+\longrightarrow\mathbb S^5,
	\qquad F_v\longrightarrow M_+\longrightarrow\mathbb S^4.
	\]
	The first gives \(H^1(M_+;\mathbb Z)=0\) and \(H^5(M_+;\mathbb Z)=\mathbb Z\).
	If \(F_v\) is an \(\mathbb S^2\)-bundle over \(\mathbb S^1\), the second gives \(H^1(M_+;\mathbb Z)=\mathbb Z\).
	If \(F_v=\mathbb RP^3\), it gives \(H^5(M_+;\mathbb Z)=0\).
	Each alternative contradicts the first fibration.
	
	For \((4,6;1,1)\), the bundles are
	\[
	F_h\longrightarrow M_+\longrightarrow\mathbb S^7,
	\qquad \mathbb RP^2\times\mathbb S^3\longrightarrow M_+\longrightarrow\mathbb S^5.
	\]
	If \(F_h\) is an \(\mathbb S^2\)-bundle over \(\mathbb S^1\), the two fibrations give different first cohomology groups.
	If \(F_h=\mathbb RP^3\), the first gives \(H^5(M_+;\mathbb Z)=0\).
	For the second, \(H^4(\mathbb RP^2\times\mathbb S^3;\mathbb Z)=0\) gives an injection
	\[
	\mathbb Z=H^0(\mathbb RP^2\times\mathbb S^3;\mathbb Z)
	\longrightarrow H^5(M_+;\mathbb Z).
	\]
	This is again a contradiction.
\end{proof}

\subsection{Remaining exclusions for \((g_1,g_2)=(2,4)\)}

For \((g_1,g_2)=(2,4)\), the spherical quartic family is either OT--FKM or one of the exceptional homogeneous families.
We have already excluded \((2,2)\).
A comparison of fourth Stiefel--Whitney classes rules out \((4,5)\), in either order.

\begin{proposition}\label[proposition]{prop:exclude-2-4-exceptional-45}
	In the setting of \Cref{lem:general-bi-CM}, if \((g_1,g_2)=(2,4)\), the common multiplicities cannot be \((4,5)\), in either order.
\end{proposition}

\begin{proof}
	The replacement of \(\mathscr P\) by \(-\mathscr P\) interchanges both focal labels and leaves \(\Sigma\) unchanged.
	We may therefore assume \((m_1,m_2)=(4,5)\).
	The dimension formulas give \((n,m)=(10,19)\).
	By \Cref{lem:quadratic-side}, the horizontal negative focal spheres form the bundle
	\[
	\mathbb S^4\longrightarrow M_-=S(E_-)
	\overset{\pi_2}{\longrightarrow}\mathbb S^{19},
	\qquad \operatorname{rank}E_-=5.
	\]
	Its tangent bundle satisfies
	\[
	TM_-\oplus\underline{\mathbb R}
	\cong\pi_2^*(T\mathbb S^{19}\oplus E_-).
	\]
	Stable triviality of \(T\mathbb S^{19}\) and \(H^j(\mathbb S^{19};\mathbb Z_2)=0\) for \(1\leq j\leq4\) give \(w_4(TM_-)=0\).
	
	The vertical fiber is
	\(F_-=\operatorname{U}(5)/(\operatorname{SU}(2)\times\operatorname{U}(3))\); see \cite{Takagi-Takahashi-1972,Tang-Xie-Yan-2012}.
	By \Cref{lem:projection-fibrations-focal},
	\[
	F_-\longrightarrow M_-\overset{\pi_1}{\longrightarrow}\mathbb S^{10}
	\]
	is a fiber bundle.
	The normal bundle of a fiber inclusion \(i:F_-\hookrightarrow M_-\) is trivial. Hence
	\[
	i^*TM_-\cong TF_-\oplus\underline{\mathbb R}^{10},
	\qquad w_4(TF_-)=0.
	\]
	But \(F_-\) is the unit decomposable two-vector manifold \(M_{\mathrm{dec}}\), so this contradicts \eqref{eq:decomposable-focal-w4}.
\end{proof}

We are left with the OT--FKM quartic slice families.
The normal bundle identity leaves eight multiplicity pairs. We exclude them by an Euler-class obstruction from the associated sphere bundles.

\begin{proposition}\label[proposition]{prop:exclude-2-4-OTFKM-eight}
	In the setting of \Cref{lem:general-bi-CM}, if \((g_1,g_2)=(2,4)\), the vertical slices cannot be of OT--FKM type.
\end{proposition}

\begin{proof}
	\emph{Step 1. Reduction to four representatives.}
	Choose the common focal labels according to the standard OT--FKM polynomial of the vertical family.
	Put \(l=m_1+m_2+1\); then \((n,m)=(l,2l-1)\) by \Cref{prop-SnSm-class-step1-moreover}.
	By \Cref{lem:quadratic-side},
	\[
	M_-=S(E_-),\qquad
	\operatorname{rank}E_-=m_1+1,\qquad
	\operatorname{rank}E_+=m_2+1.
	\]
	Fix \(x_0\in\mathbb S^l\), and let \(i:F_-\hookrightarrow\mathbb S^{2l-1}\) be the vertical negative focal inclusion.
	Equation~\eqref{equ:quadratic-side-normal-bundles} gives
	\(\mathcal NF_-\cong i^*E_+\).
	
	In standard OT--FKM coordinates, \(j(z)=(z,0)\) parametrizes a fiber \(\mathbb S^{l-1}\) of \(F_-\to\mathbb S^{m_1}\).
	Let \(E_1,\ldots,E_{m_1-1}\) be the corresponding skew-symmetric Clifford endomorphisms.
	Define \(\eta\to\mathbb S^{l-1}\) by
	\[
	\eta_z=\{Y\in\mathbb R^l\mid
	Y\perp z,E_1z,\ldots,E_{m_1-1}z\}.
	\]
	The normal-space formula in \cite[Section~4.5(iii)]{Ferus-Karcher-Munzner-1981} gives
	\(\mathcal N_{j(z)}F_-=\{0\}\oplus\eta_z\).
	Hence
	\[
	\eta\cong j^*\mathcal NF_-\cong(i\circ j)^*E_+.
	\]
	The map \(i\circ j:\mathbb S^{l-1}\to\mathbb S^{2l-1}\) is null-homotopic, so \(\eta\) is trivial.
	Theorem~2.2 of \cite{Qian-Tang-Yan-2023} now yields
	\[
	(m_1,m_2)\in
	\{(1,2),(2,1),(1,6),(6,1),(2,5),(5,2),(3,4),(4,3)_{\mathrm{indef}}\}.
	\]
	These families occur in four congruent pairs, with the standard focal labels reversed \cite[Section~6.5]{Ferus-Karcher-Munzner-1981}.
	Replacing \(\mathscr P\) by \(-\mathscr P\) when necessary, we may use the representatives
	\[
	(1,2),\qquad(1,6),\qquad(2,5),\qquad(4,3)_{\mathrm{indef}}.
	\]
	With the corresponding notation \(u,M_\pm,E_\pm\), \Cref{lem:quadratic-side,lem:projection-fibrations-focal} give
	\[
	\mathbb S^{m_1}\longrightarrow M_-\longrightarrow\mathbb S^{2l-1},
	\qquad
	F_-\longrightarrow M_-\longrightarrow\mathbb S^l.
	\]
	Since \(m_1<l<2l-1\), the first Wang sequence gives \(H^l(M_-;\mathbb Z)=0\).
	
	\emph{Step 2. The real and complex matrix models.}
	For the first three representatives, take
	\[
	(\mathbb F,q)=(\mathbb R,4),\quad(\mathbb R,8),\quad(\mathbb C,4),
	\qquad l=q\dim_{\mathbb R}\mathbb F.
	\]
	Equip \(\operatorname{Hom}_{\mathbb F}(\mathbb F^2,\mathbb F^q)\) with the Hilbert--Schmidt norm. The standard polynomial is
	\[
	\Phi(A)=-\lVert A\rVert^4+8\det(A^*A).
	\]
	The space \(F_-\) therefore consists of the unit rank-one maps.
	The identity component of the polynomial stabilizer is the image of
	\[
	\operatorname{SO}(q)\times\operatorname{SO}(2)
	\quad\text{or}\quad
	\operatorname{U}(q)\times\operatorname{SU}(2),
	\]
	acting by \(A\mapsto UAV^{-1}\); see \cite[Theorems~3.3--3.5]{Dominguez-Vazquez-2016}.
	In both cases, the kernel is \(\{(I,I),(-I,-I)\}\).
	We apply \Cref{prop:orbit-bundle-principle} to \(-u\) and \(-\Phi\).
	The vanishing \(H^2(\mathbb S^l;\mathbb Z_2)=0\) ensures that the resulting principal bundle lifts to this product group.
	The associated bundles \(E,Q\to\mathbb S^l\), of \(\mathbb F\)-ranks \(2,q\), satisfy
	\begin{equation}\label{eq:2-4-matrix-ambient-trivial}
		\operatorname{Hom}_{\mathbb F}(E,Q)_{\mathbb R}
		\cong\underline{\mathbb R}^{\,2l}.
	\end{equation}
	They are oriented in the real case and Hermitian in the complex case.
	Here the subscript \(\mathbb R\) indicates the underlying real bundle.
	The bundle of unit rank-one maps is precisely the common focal submanifold \(M_-\).
	
	Let \(\pi:B=\mathbb FP(E)\to\mathbb S^l\), with tautological line bundle \(\mathcal L\subset\pi^*E\).
	To a unit rank-one map \(A\), associate \(\ell=(\ker A)^\perp\) and its restriction \(A|_\ell\).
	The inverse construction extends a unit map on \(\ell\) by zero on \(\ell^\perp\).
	Both constructions are smooth, since \(A^*A\) is the orthogonal projection onto \(\ell\).
	Equivariance gives
	\[
	M_-\cong S(\mathcal V),\qquad
	\mathcal V=\operatorname{Hom}_{\mathbb F}(\mathcal L,\pi^*Q)_{\mathbb R}.
	\]
	The rank-\(l\) bundle is oriented by its complex structure in the complex case. In the real case, the evenness of \(l\) and the orientation of \(Q\) give an orientation.
	The Gysin sequence and \(H^l(M_-;\mathbb Z)=0\) imply that \(e(\mathcal V)\) generates \(H^l(B;\mathbb Z)\).
	As we verify below, \(\pi^*\) is an isomorphism in degree \(l\). Thus
	\begin{equation}\label{eq:2-4-gysin-generator}
		H^l(B;\mathbb Z)=\mathbb Z\langle e(\mathcal V)\rangle\cong\mathbb Z.
	\end{equation}
	
	For \(\mathbb F=\mathbb R\), one has \(l=4\) or \(8\).
	The oriented two-plane bundle \(E\) is trivial because \(H^2(\mathbb S^l;\mathbb Z)=0\).
	Thus \(B\cong\mathbb S^l\times\mathbb RP^1\), and \(\pi^*\) is an isomorphism in degree \(l\).
	Equation~\eqref{eq:2-4-matrix-ambient-trivial} becomes
	\(Q\oplus Q\cong\underline{\mathbb R}^{\,2l}\).
	Since \(\widetilde{KO}(\mathbb S^l)\cong\mathbb Z\) for \(l=4,8\), \(Q\) is stably trivial \cite{Atiyah-1967}.
	Hence \(e(Q)\bmod2=w_l(Q)=0\), and \(e(Q)\) is divisible by two \cite{Milnor-Stasheff-1974}.
	A constant unit vector of \(E\) defines a section \(\sigma:\mathbb S^l\to B\) with \(\sigma^*\mathcal V\cong Q\).
	The map \(\sigma^*\), being inverse to \(\pi^*\) in degree \(l\), sends the generator \(e(\mathcal V)\) to \(e(Q)\). This contradicts divisibility by two.
	
	For \(\mathbb F=\mathbb C\), one has \(l=8\).
	All positive Chern classes of \(E\), as well as \(c_1(Q),c_2(Q),c_3(Q)\), vanish on \(\mathbb S^8\).
	The splitting principle gives \(c_4(E^*\otimes Q)=2c_4(Q)\), with all lower Chern classes zero.
	By \eqref{eq:2-4-matrix-ambient-trivial},
	\[
	0=p_2\bigl((E^*\otimes Q)_{\mathbb R}\bigr)
	=2c_4(E^*\otimes Q)=4c_4(Q).
	\]
	Thus \(c_4(Q)=0\).
	On \(B=\mathbb CP(E)\), the projective bundle formula gives \(c_1(\mathcal L^*)^2=0\) and makes \(\pi^*\) an isomorphism in degree eight.
	Consequently,
	\[
	e(\mathcal V)=c_4(\mathcal L^*\otimes\pi^*Q)
	=\pi^*c_4(Q)=0,
	\]
	contrary to \eqref{eq:2-4-gysin-generator}.
	
	\emph{Step 3. The indefinite \((4,3)\) model.}
	Here \(l=8\).
	Identify \(\mathbb R^5\) with the trace-free quaternionic Hermitian endomorphisms of \(\mathbb H^2\), with norm \(\lVert T\rVert^2=\frac12\operatorname{tr}(T^2)\).
	Then \(T^2=\lVert T\rVert^2I\).
	An orthonormal basis determines a symmetric Clifford system on \(\mathbb H^2\oplus\mathbb H^2\) through
	\[
	P_T(v_+,v_-)=(Tv_+,-Tv_-).
	\]
	The opposite blocks of the Clifford volume element identify this as the indefinite \((4,3)\) system \cite{Ferus-Karcher-Munzner-1981,Qian-Tang-Yan-2023}.
	
	The group \(\widetilde G=\operatorname{Sp}(2)\times\operatorname{Sp}(1)_+\times\operatorname{Sp}(1)_-\) acts by
	\[
	(g,h_+,h_-)\cdot(v_+,v_-)
	=(gv_+h_+^{-1},gv_-h_-^{-1}).
	\]
	Under conjugation, \(P_T\) becomes \(P_{gTg^{-1}}\). The action therefore preserves the polynomial.
	Its kernel is \(\{(I,1,1),(-I,-1,-1)\}\), and its image has dimension \(16\).
	The congruent \((3,4)\) family has connected stabilizer of dimension
	\(\dim\operatorname{Spin}(4)+\dim\operatorname{Sp}(2)=16\), by \cite[Theorems~3.3--3.5]{Dominguez-Vazquez-2016}.
	A polynomial and its negative have the same stabilizer.
	It follows that the image of \(\widetilde G\) is the full connected stabilizer.
	
	Apply \Cref{prop:orbit-bundle-principle} to \(-u\).
	The obstruction to lifting vanishes in \(H^2(\mathbb S^8;\mathbb Z_2)\), giving a principal \(\widetilde G\)-bundle.
	Let \(S,L_+,L_-\to\mathbb S^8\) be the associated quaternionic bundles of ranks \(2,1,1\).
	The ambient associated bundle is trivial:
	\begin{equation}\label{eq:2-4-indefinite-ambient-trivial}
		\operatorname{Hom}_{\mathbb H}(L_+,S)_{\mathbb R}
		\oplus\operatorname{Hom}_{\mathbb H}(L_-,S)_{\mathbb R}
		\cong\underline{\mathbb R}^{\,16}.
	\end{equation}
	
	Let \(\pi:B=\mathbb HP(S)\to\mathbb S^8\), with tautological line bundle \(\mathcal U\subset\pi^*S\).
	A unit \(T\) is determined by its positive eigenline \(\ell\), through \(T=2\operatorname{pr}_\ell-I\).
	The positive eigenspace of \(P_T\) is then \(\ell\oplus\ell^\perp\).
	The sphere-bundle description of \(F_-\) in \cite[Theorem~4.2(i)]{Ferus-Karcher-Munzner-1981} is \(\widetilde G\)-equivariant.
	Passing to associated bundles yields
	\begin{equation}\label{eq:2-4-indefinite-focal-bundle}
		\begin{aligned}
			M_-&\cong S(\mathcal V),\\
			\mathcal V&=
			\operatorname{Hom}_{\mathbb H}(\pi^*L_+,\mathcal U)_{\mathbb R}
			\oplus
			\operatorname{Hom}_{\mathbb H}(\pi^*L_-,\mathcal U^\perp)_{\mathbb R}.
		\end{aligned}
	\end{equation}
	Both summands are oriented, since the left-right action of \(\operatorname{Sp}(1)\times\operatorname{Sp}(1)\) on \(\mathbb H\) preserves orientation.
	
	We compute Chern classes by regarding the quaternionic bundles as complex symplectic bundles.
	One has \(c_2(S)=c_2(L_\pm)=0\), since \(H^4(\mathbb S^8;\mathbb Z)=0\).
	The complexification of each real Hom bundle in \eqref{eq:2-4-indefinite-ambient-trivial} is \(S\otimes_{\mathbb C}L_\pm^*\).
	The splitting principle gives
	\[
	p_2\bigl(\operatorname{Hom}_{\mathbb H}(L_\pm,S)_{\mathbb R}\bigr)
	=c_4(S\otimes_{\mathbb C}L_\pm^*)=2c_4(S).
	\]
	The first Pontryagin classes vanish.
	The Whitney formula therefore gives \(4c_4(S)=0\), and hence \(c_4(S)=0\).
	By the quaternionic projective bundle formula, \(\pi^*\) is an isomorphism in degree eight.
	The Gysin argument consequently gives \eqref{eq:2-4-gysin-generator} again.
	
	For quaternionic lines with complex roots \(\pm x,\pm y\), the real Hom bundle has Euler class \(\pm(x+y)(x-y)\).
	Up to sign, this is the difference of the second Chern classes.
	Using \(c_2(L_\pm)=0\) and \(\pi^*S=\mathcal U\oplus\mathcal U^\perp\), we obtain
	\[
	e(\mathcal V)=\pm c_2(\mathcal U)c_2(\mathcal U^\perp)
	=\pm\pi^*c_4(S)=0.
	\]
	This contradicts \eqref{eq:2-4-gysin-generator} and excludes the last representative.
\end{proof}

\subsection{Exclusion of \((g_1,g_2;m_1,m_2)=(3,6;1,1)\)}

For \((g_1,g_2)=(3,6)\), \Cref{prop:four-incidence-exclusions}\ref{item:incidence-36-2} excludes the common multiplicities \((2,2)\), leaving only \((1,1)\).
The horizontal fibration requires a primitive transgression in the vertical one.
We obtain a contradiction by showing that the isotropy representation of the vertical model makes its coefficient even.

\begin{proposition}\label[proposition]{prop:exclude-3611}
	In the setting of \Cref{lem:general-bi-CM}, the slice data \((g_1,g_2;m_1,m_2)=(3,6;1,1)\) are impossible.
\end{proposition}

\begin{proof}
	The dimension formulas give \((n,m)=(4,7)\).
	Fix matching focal labels.
	By \Cref{lem:projection-fibrations-focal} and the spherical classification \cite{Miyaoka-1993,Miyaoka-2009,Miyaoka-2015,Siffert-2015}, the common focal submanifold is the total space of the following two fiber bundles
	\[
	\mathbb RP^2\longrightarrow M_+\longrightarrow\mathbb S^7,
	\qquad
	\mathbb RP^2\times\mathbb S^3\longrightarrow M_+\longrightarrow\mathbb S^4.
	\]
	The Wang sequence of the first bundle gives \(H^3(M_+;\mathbb Z)=H^4(M_+;\mathbb Z)=0\).
	Applying \Cref{lem:primitive-transgression-criterion} to the second bundle, we obtain
	\[
	d_4(\beta)=\pm u,
	\]
	where \(\beta\) generates \(H^3(\mathbb RP^2\times\mathbb S^3;\mathbb Z)\) and \(u\) generates \(H^4(\mathbb S^4;\mathbb Z)\).
	
	To compute the same transgression, consider the vertical congruence-frame bundle.
	Let \(P_0\) be a normalized Cartan--M\"unzner polynomial for the homogeneous family from \(G_2/\operatorname{SO}(4)\).
		The nonempty level sets of \(P_0|_{\mathbb S^7}\) are precisely the orbits of the effective isotropy group \(K\cong\operatorname{SO}(4)\subset\operatorname{SO}(8)\).
	For this irreducible rank-two symmetric space, the maximality property gives
	\[
	\operatorname{Stab}_{\operatorname{O}(8)}(P_0)^0=K;
	\]
	see \cite[Section~3.1]{Dominguez-Vazquez-2016}.
	By \Cref{prop:orbit-bundle-principle}, the vertical polynomials define a principal \(K\)-bundle \(\mathcal P\to\mathbb S^4\), with
	\[
	\mathcal P\times_K\mathbb R^8\cong\mathbb S^4\times\mathbb R^8,
	\qquad M_+\cong\mathcal P\times_KF_0^+.
	\]
	Here \(F_0^+\cong\mathbb RP^2\times\mathbb S^3\) is the chosen focal orbit.
	
	Since \(H^2(\mathbb S^4;\mathbb Z_2)=0\), \(\mathcal P\) lifts to a principal
	\(\widetilde K=\operatorname{Spin}(4)=\operatorname{SU}(2)_+\times\operatorname{SU}(2)_-\)-bundle \(\widetilde{\mathcal P}\).
	Let \(E_\pm\) be the standard associated complex rank-two bundles, with
	\(c_2(E_+)=au\) and \(c_2(E_-)=bu\).
	Up to interchanging the two factors, the complexified isotropy representation is
	\(\operatorname{Sym}^3\mathbb C^2\boxtimes\mathbb C^2\).
	Thus \(\operatorname{Sym}^3(E_+)\otimes E_-\) is trivial.
	If \(E_\pm\) have formal roots \(\pm x,\pm y\), its roots are \(\pm3x\pm y\) and \(\pm x\pm y\).
	The roots sum to zero, while the sum of their squares is \(40x^2+8y^2\).
	Consequently,
	\[
	0=c_2\bigl(\operatorname{Sym}^3(E_+)\otimes E_-\bigr)
	=20c_2(E_+)+4c_2(E_-)=(20a+4b)u,
	\]
	so \(b=-5a\).
	
	Fix \(v_0\in F_0^+\).
	Let \(J\subset K\) be its stabilizer and \(\widetilde J\subset\widetilde K\) its inverse image.
	Since \(\dim K=6\) and \(\dim F_0^+=5\), the identity component \(L=\widetilde J^0\) is a circle.
	Choose \(z\in H^2(BL;\mathbb Z)\) so that the two standard representations have roots \(\pm pz,\pm qz\).
	The circle \(L\) is embedded, so \(p,q\) are relatively prime.
	It fixes \(v_0\); hence one of the weights \(\pm3p\pm q\) or \(\pm p\pm q\) must vanish.
	Hence \((|p|,|q|)=(1,1)\) or \((1,3)\).
	In particular, both integers are odd.
	
	To finish, consider the universal associated bundle
	\[
	F_0^+\longrightarrow B\widetilde J\longrightarrow B\widetilde K.
	\]
	The base is \(3\)-connected, so \(\beta\) survives to \(d_4\).
	The pullback of its transgression vanishes on \(B\widetilde J\), and hence on \(BL\).
	The universal second Chern classes \(c_2^\pm\) restrict to \(-p^2z^2,-q^2z^2\).
	Thus
	\[
	\ker\bigl(H^4(B\widetilde K;\mathbb Z)\longrightarrow H^4(BL;\mathbb Z)\bigr)
	=\mathbb Z\bigl(q^2c_2^+-p^2c_2^-\bigr).
	\]
	Naturality shows that the transgression over \(\mathbb S^4\) is an integral multiple of
	\[
	(q^2a-p^2b)u=(q^2+5p^2)a\,u.
	\]
	This coefficient is even, contradicting \(d_4(\beta)=\pm u\).
\end{proof}

\subsection{Completion of the global and local classifications}\label{subsec:completion-of-classifications}

We can now complete the proofs of the main results.
The non-product global models have been determined above; the circle-factor classification and the local extension theorem give the remaining assertions.

\begin{proof}[Proof of \Cref{thm-class-isop-SnSm-SnHm}]
	Let \(\Sigma\subset\mathbb S^n\times\mathbb S^m\) be globally isoparametric.
	If one factor is a circle, \Cref{cor:global-S1Sm} gives the products in \ref{item:class-product}.
	For \(n=m=1\), it also gives the non-product closed geodesics in \ref{item:class-circle-type}.
	After reflections and interchange of the factors, their relatively prime parameters satisfy \(p\geq q\geq1\).
	
	Assume \(n,m\geq2\).
	Then \(\Sigma\) is compact and has constant angle by \Cref{prop-Isop->CA}.
	If \(|C|=1\), the product case of \Cref{prop:local-continuation} identifies it with an open subset of a connected complete product model.
	This subset is also closed by compactness. Thus \(\Sigma\) is the product model in \ref{item:class-product}.
	
	For \(|C|<1\), interchange the factors so that \(g_1\leq g_2\).
	If \(g_1=1\), \Cref{prop:g1-classification} gives the inner-product model in \ref{item:class-xy=t} when \(g_2=1\), and the Hopf-type model in \ref{item:class-Hopf-type} when \(g_2=2\).
	It also excludes \(g_2>2\).
	If \(g_1=g_2=2\), \Cref{prop-SnSm-class-g=2} gives the Clifford-type or double Hopf-type model in \ref{item:class-Clifford-type} or \ref{item:class-double-Hopf-type}.
	In the Clifford-type case, the level \(u=s\) in \eqref{equ:SnSn-g2-normal-form} corresponds to \(t=(1+s)/2\) in the theorem.
	If \(g_1=g_2\in\{3,4,6\}\), \Cref{prop:equal-angle-g346-multiplicity-reduction,prop:rigidity-C0} give the octonion-type model in \ref{item:class-octonion-type}.
	All remaining pairs \(2\leq g_1<g_2\) are excluded by \Cref{prop:four-incidence-exclusions,prop:exclude-2-4-exceptional-45,prop:exclude-2-4-OTFKM-eight,prop:exclude-3611}.
	
	Conversely, pulling back spherical defining functions shows that the product models are globally isoparametric.
	The closed-geodesic models are verified in \Cref{cor:global-S1Sm}.
	For the remaining models, the defining functions are verified in \Cref{subsec:model-geometry}.
\end{proof}

\begin{proof}[Proof of \Cref{thm:local-class-SnSm}]
	Let \(\iota:\Sigma\to\mathbb S^n\times\mathbb S^m\) be a connected locally isoparametric immersion.
	Suppose \(\max\{n,m\}\geq2\).
	If one factor is a circle, \Cref{prop:local-S1Sm}\ref{item:local-circle-factor} gives the extension in \ref{item:local-global-model}.
	Otherwise, apply \Cref{prop:local-continuation}.
	The resulting global model is identified by \Cref{thm-class-isop-SnSm-SnHm} in either case.
	
	For \(n=m=1\), \Cref{prop:local-S1Sm} gives a lift \(\widetilde\iota:\widetilde\Sigma\to\mathbb R^2\) into an affine line or Euclidean circle.
	By \Cref{cor:global-S1Sm}, the global models are precisely the closed geodesics.
	The projection of a line is a closed geodesic if and only if the line is parallel to a nonzero vector of the covering lattice, equivalently, if its slope is rational or the line is vertical.
	In this case, \(\iota\) is a local isometric parametrization of an open subset of that geodesic.
	Conversely, a connected lift of an immersion into a closed geodesic lies in one component of its preimage, and therefore in a line of this kind.
	
	An irrational-slope line projects, up to translation, to the image of
	\[
	t\longmapsto(e^{\mathrm i t},e^{\mathrm i\alpha t}),
	\qquad\alpha\in\mathbb R\setminus\mathbb Q.
	\]
	Together with the circular case, this gives \ref{item:local-torus}.
	A lift of either type cannot lie in a line whose projection is a closed geodesic.
	
	Conversely, every local isometric parametrization in \ref{item:local-global-model} is locally isoparametric.
	The proof of \Cref{prop:local-S1Sm} gives the same conclusion for curves whose lifts lie in lines or circles.
	The preimage of the indicated irrational geodesic image is a countable union of parallel lines.
	Consider a connected lift of an immersion into this image.
	Its orthogonal projection onto a normal line is both connected and countable, and is therefore a point.
	The lift consequently lies in a single affine line.
\end{proof}

\section{Model geometry and homogeneous hypersurfaces}\label{sec:ex}

\subsection{Geometry of the models}\label{subsec:model-geometry}

We now describe the non-product models in items \ref{item:class-xy=t}--\ref{item:class-octonion-type} of \Cref{thm-class-isop-SnSm-SnHm}, beginning with their defining isoparametric equations.

For \(M_t\) in \ref{item:class-xy=t}, put \(w(x,y)=\langle x,y\rangle\).
The restriction to either sphere factor is a height function. Hence
\[
\lVert\nabla w\rVert^2=2(1-w^2),\qquad \Delta w=-2nw.
\]
The levels \(M_t\), \(-1<t<1\), are regular.
Projection onto the second sphere gives a bundle with fiber \(\mathbb S^{n-1}\), so each level is connected.
In orthogonal coordinates \(u=(x+y)/\sqrt2\), \(v=(x-y)/\sqrt2\), the function \(w\) is half the restriction of the spherical \(g=2\) polynomial \(\lVert u\rVert^2-\lVert v\rVert^2\) on \(\mathbb S^{2n+1}(\sqrt2)\).
For \(0<|t|<1\), the level \(w^2=t^2\) has two components \(M_t\cup M_{-t}\), exchanged by \((x,y)\mapsto(x,-y)\); \(w^2=0\) is critical.
With the unit normal in the direction of \(\nabla w\), the positive slice focal distance is \(\theta=\arccos t\).
By \Cref{lem:SnSn-CPC-Twin}, the principal curvatures of \(M_t\) are
\[
0,\qquad \sqrt{\frac{1+t}{2(1-t)}},\qquad -\sqrt{\frac{1-t}{2(1+t)}},
\]
of multiplicities \(1,n-1,n-1\), respectively.

For \(M_t^{\mathrm{Cl}}\) in \ref{item:class-Clifford-type}, let \(f\) be as in \eqref{equ:SnSn-g2-normal-form}.
The Clifford relations show that the restriction of \(f\) to either sphere factor is the squared norm of an orthogonal projection onto a \(p\)-plane.
On \(\mathbb S^n\), it has squared gradient norm \(4f(1-f)\) and Laplacian \(2p-2(n+1)f\).
Thus
\[
\lVert\nabla f\rVert^2=8f(1-f),\qquad \Delta f=4p-4(n+1)f.
\]
Hence \(M_t^{\mathrm{Cl}}=f^{-1}(t)\), \(0<t<1\), is globally isoparametric.
Connectedness follows from the sphere-product bundle constructed in the proof of \Cref{prop-SnSm-class-g=2}.
Since \(2\leq p\leq n-1\), its slices have two distinct principal curvatures, and \Cref{lem:SnSn-CPC-Twin} gives five on \(M_t^{\mathrm{Cl}}\).

\begin{example}\label[example]{ex:FF}
	Fix an integer \(n\geq1\). Let \(\mathbb F\in\{\mathbb R,\mathbb C,\mathbb H\}\), put \(d=\dim_{\mathbb R}\mathbb F\), and consider
	\[
	M_t^{\mathbb F}
	=
	\left\{
	(x,y)\in\mathbb S^{(n+1)d-1}\times\mathbb S^{(n+1)d-1}
	\;\middle|\;
	|\langle x,y\rangle_{\mathbb F}|^2=t
	\right\},
	\qquad
	0<t<1.
	\]
	We use the standard \(\mathbb F\)-Hermitian product, conjugate-linear in the first variable and linear in the second.
	Set \(F_{\mathbb F}(x,y)=|\langle x,y\rangle_{\mathbb F}|^2\).
	Differentiating on the two sphere factors, we obtain
	\[
	\begin{aligned}
		\nabla F_{\mathbb F}
		=2\bigl(y\langle y,x\rangle_{\mathbb F}-F_{\mathbb F}x,\,
		x\langle x,y\rangle_{\mathbb F}-F_{\mathbb F}y\bigr),\quad
		\lVert\nabla F_{\mathbb F}\rVert^2
		=8F_{\mathbb F}(1-F_{\mathbb F}).
	\end{aligned}
	\]
	For fixed \(y\), the function \(x\mapsto F_{\mathbb F}(x,y)\) on \(\mathbb S^{(n+1)d-1}\) is the squared norm of a rank-\(d\) orthogonal projection.
	Hence \(\Delta_h F_{\mathbb F}=2d-2(n+1)dF_{\mathbb F}\).
	Interchanging the two factors gives
	\[
	\Delta F_{\mathbb F}
	=
	4d\bigl(1-(n+1)F_{\mathbb F}\bigr).
	\]
	It follows that \(F_{\mathbb F}\) is isoparametric. Each connected component of \(M_t^{\mathbb F}\) is therefore an isoparametric hypersurface.
	
	Put \(r=\sqrt t\) and \(s=\sqrt{1-t}\).
	Projection onto the second factor is a fiber bundle with fiber \(\mathbb S^{d-1}(r)\times\mathbb S^{nd-1}(s)\).
	Thus \(M_t^{\mathbb F}\) is connected for \(\mathbb F=\mathbb C,\mathbb H\).
	For \(\mathbb F=\mathbb R\) and \(n\geq2\), its two connected components are \(\{\langle x,y\rangle_{\mathbb F}=r\}\) and \(\{\langle x,y\rangle_{\mathbb F}=-r\}\).
	For \(\mathbb F=\mathbb R\) and \(n=1\), one sees in angular coordinates that there are four connected components, all closed geodesics in \(\mathbb S^1\times\mathbb S^1\).
	Choose the unit normal \(N=\nabla F_{\mathbb F}/\lVert\nabla F_{\mathbb F}\rVert\).
	Both partial gradients have squared norm \(4t(1-t)\). Thus \(C=0\).
	Hence \(V=PN\) is a unit tangent field and \(AV=0\) by \Cref{prop-AXiXj-AYiYj}.
	For fixed \(y\), the orthogonal splitting \(\mathbb F^{n+1}=y\mathbb F\oplus(y\mathbb F)^\perp\) identifies the slice with \(\mathbb S^{d-1}(r)\times\mathbb S^{nd-1}(s)\).
	With respect to the unit normal \(\sqrt2N^h\), its principal curvatures are \(r/s\) and \(-s/r\), with multiplicities \(nd-1\) and \(d-1\), respectively.
	The latter is absent when \(d=1\).
	Compactness of each connected component allows us to apply \Cref{lem:SnSn-CPC-Twin}, except in the geodesic case \(n=d=1\).
	By \eqref{paired} and \(\cot(\theta/2)-\tan(\theta/2)=2\cot\theta\), a slice principal curvature \(\kappa=\cot\theta\) gives the roots of \(\lambda^2-\sqrt2\kappa\lambda-\frac12=0\).
	The multiplicity of each root is that of \(\kappa\).
	Thus the two quadratic factors are \(\lambda^2-\sqrt2(r/s)\lambda-\frac12\) and \(\lambda^2+\sqrt2(s/r)\lambda-\frac12\).
	Their roots are
	\[
	\begin{aligned}
		\lambda_{1,+}
		&=
		\frac{1+r}{\sqrt2\,s}
		=
		\frac1{\sqrt2}\sqrt{\frac{1+r}{1-r}},
		&
		\lambda_{1,-}
		&=
		-\frac{1-r}{\sqrt2\,s}
		=
		-\frac1{\sqrt2}\sqrt{\frac{1-r}{1+r}},\\
		\lambda_{2,+}
		&=
		\frac{1-s}{\sqrt2\,r}
		=
		\frac{r}{\sqrt2(1+s)},
		&
		\lambda_{2,-}
		&=
		-\frac{1+s}{\sqrt2\,r},
	\end{aligned}
	\]
	with multiplicities \(nd-1,nd-1,d-1,d-1\), respectively, together with the simple principal curvature \(0\).
	When \(d=1\), the second pair has multiplicity zero and is absent.

	Put \(m=nd-1\) and \(k=d-1\).
	The sums of the two principal-curvature pairs are \(\sqrt2\,\frac{r}{s}\) and \(-\sqrt2\,\frac{s}{r}\), respectively, and the product in either pair is \(-\frac{1}{2}\).
	Setting \(H=\operatorname{tr}A\), we obtain from these identities
	\[
	\begin{aligned}
		H&=(nd-1)\sqrt{\frac{2t}{1-t}}-(d-1)\sqrt{\frac{2(1-t)}{t}},\\
		\lVert A\rVert^2&=m\left(1+2\frac{r^2}{s^2}\right)+k\left(1+2\frac{s^2}{r^2}\right).
	\end{aligned}
	\]
	Writing \(\overline g\) for the product metric, the ambient curvatures satisfy \(\overline{\operatorname{Ric}}=((n+1)d-2)\overline g\) and \(\overline{\operatorname{Scal}}=2((n+1)d-1)((n+1)d-2)\).
	Together with \(r^2+s^2=1\), the scalar Gauss equation gives
	\[
	\begin{aligned}
		\operatorname{Scal}_{M_t^{\mathbb F}}
		&=2(m+k)^2+H^2-\lVert A\rVert^2\\
		&=\frac{2(nd-1)(nd-2)}{1-t}+\frac{2(d-1)(d-2)}{t}+(n+1)d-2.
	\end{aligned}
	\]
	
	For a unit principal vector \(X\perp V\) with \(AX=\lambda X\), orthogonality to \(N\) and \(PN=V\) gives \(\langle X^h,N^h\rangle=\langle X^v,N^v\rangle=0\).
	Since \(\lVert N^h\rVert^2=\lVert N^v\rVert^2=\frac{1}{2}\), the product curvature formula gives \(\overline R(X,N,N,X)=\frac{1}{2}\) and \(\overline R(V,N,N,V)=0\).
	Applying the Ricci Gauss equation, we obtain
	\[
	\operatorname{Ric}(X,X)=(n+1)d-\frac52+H\lambda-\lambda^2,
	\qquad
	\operatorname{Ric}(V,V)=(n+1)d-2.
	\]
	Suppose \(m>0\).
	If the metric were Einstein, comparison with the \(V\)-direction would imply that \(\lambda_{1,+}\) and \(\lambda_{1,-}\) are roots of \(\lambda^2-H\lambda+\frac12=0\).
	Their product would then be \(\frac{1}{2}\), contradicting \(\lambda_{1,+}\lambda_{1,-}=-\frac{1}{2}\).
	If \(m=0\), then \((\mathbb F,n)=(\mathbb R,1)\), and each connected component is one-dimensional with zero Ricci curvature.
	Therefore \(M_t^{\mathbb F}\) is Einstein if and only if \((\mathbb F,n)=(\mathbb R,1)\).
	\hfill\(\Box\)
\end{example}

\begin{example}\label[example]{ex:Hopf-type}
	Next consider the Hopf-type hypersurfaces in \Cref{thm-class-isop-SnSm-SnHm}\ref{item:class-Hopf-type}.
	Let \(\mathbb F\in\{\mathbb C,\mathbb H,\mathbb O\}\) and \(d=\dim_{\mathbb R}\mathbb F\in\{2,4,8\}\).
	The Hopf map \(\eta_{\mathbb F}:\mathbb S^{2d-1}\to\mathbb S^d\) is \(\eta_{\mathbb F}(u,v)=(2u\overline v,\lVert u\rVert^2-\lVert v\rVert^2)\), with \((u,v)\in\mathbb S^{2d-1}\subset\mathbb F^2\) and \(\mathbb S^d\subset\mathbb F\oplus\mathbb R\).
	For each \(t\in(-1,1)\), put
	\[
	M_{t}^{\mathrm{Hopf}}
	=
	\left\{
	(x,y)\in\mathbb S^d\times\mathbb S^{2d-1}\mid
	\langle x,\eta_{\mathbb F}(y)\rangle=t
	\right\}.
	\]
	Thus \(M_{t}^{\mathrm{Hopf}}\) is the regular level \(F^{-1}(t)\) of \(F:\mathbb S^d\times\mathbb S^{2d-1}\to\mathbb R\), \(F(x,y)=\langle x,\eta_{\mathbb F}(y)\rangle\).
	For the Hopf map with unit target sphere, the horizontal dilation is \(2\), and the fibers are totally geodesic great spheres.
	Hence
	\[
	\operatorname{id}\times(\eta_{\mathbb F}/2):
	\mathbb S^d(1)\times\mathbb S^{2d-1}(1)
	\longrightarrow \mathbb S^d(1)\times\mathbb S^d(1/2)
	\]
	is a Riemannian submersion with minimal fibers.
	The hypersurface \(M_t^{\mathrm{Hopf}}\) is the inverse image of \(\langle x,z\rangle=t/2\) under this submersion; see also \Cref{lem-Ge-Tang-2013-prop2.9}.
	With unit target spheres, the two horizontal dilations are \(1\) and \(2\). Thus the product map is not homothetic.
	
	For the gradient calculation of \(F\), put \(z=\eta_{\mathbb F}(y)\).
	For \(X=x-Fz\in T_z\mathbb S^d\), let \(X^L\in T_y\mathbb S^{2d-1}\) be the horizontal lift with \(d\eta_{\mathbb F}(X^L)=2X\).
	Then
	\[
	\nabla F=(z-Fx,2X^L),\qquad
	\lVert\nabla F\rVert^2
	=
	\lVert z-Fx\rVert^2+4\lVert x-Fz\rVert^2
	=
	5(1-F^2).
	\]
	Since the fibers are minimal and the horizontal dilation is \(2\), the spherical height-function equation gives
	\[
	\Delta F=-dF-4dF=-5dF.
	\]
	Thus \(F\) is isoparametric on \(\mathbb S^d\times\mathbb S^{2d-1}\).
	For \(-1<t<1\), projection onto the second sphere makes \(M_t^{\mathrm{Hopf}}\) a bundle with connected fiber \(\mathbb S^{d-1}\).
	Each regular level is consequently a connected globally isoparametric hypersurface.
	
	Put \(s=\sqrt{1-t^2}\).
	On \(M_{t}^{\mathrm{Hopf}}\), the unit normal pointing in the direction of \(\nabla F\) is
	\[
	N
	=
	\frac{1}{\sqrt5\,s}
	\left(
	z-tx,\,
	2(x-tz)^L
	\right).
	\]
	In particular, \(\lVert N^h\rVert^2=1/5\) and \(\lVert N^v\rVert^2=4/5\), so the angle function is constant:
	\[
	C=\lVert N^h\rVert^2-\lVert N^v\rVert^2=-\frac35.
	\]
	
	By the homogeneity proved in \Cref{sec:homogeneous}, it suffices to compute the principal curvatures at one point.
	Put \(a=\sqrt{(1+t)/2}\) and \(b=\sqrt{(1-t)/2}\).
	We compute at \(p=(x,y)\), where \(x=(0,1)\) and \(y=(a,b)\).
	The identities \(a^2+b^2=1\), \(a^2-b^2=t\), and \(2ab=s\) give \(\eta_{\mathbb F}(y)=(s,t)\) and \(F(x,y)=t\).
	Choose an orthonormal basis \(e_0=1,e_1,\ldots,e_{d-1}\) of \(\mathbb F\), with \(e_1,\ldots,e_{d-1}\in\operatorname{Im}\mathbb F\).
	For \(i=1,\ldots,d-1\), put \(X_i=(e_i,0)\), \(\hat Y_i=(be_i,-ae_i)\), and \(\check Y_i=(ae_i,be_i)\).
	The gradient formula gives \(N=\frac1{\sqrt5}((1,0),2(b,-a))\) at \(p\), so \(V=PN-CN\) also has real components.
	Since \(e_i\perp1\) and \(a^2+b^2=1\), the vectors \(V/\lVert V\rVert\), \((X_i,0)\), \((0,\hat Y_i)\), and \((0,\check Y_i)\), for \(i=1,\ldots,d-1\), form an orthonormal basis of \(T_pM_t^{\mathrm{Hopf}}\).
	From \(d\eta_{\mathbb F}(\hat Y_i)=2X_i\) and \(d\eta_{\mathbb F}(\check Y_i)=0\), we see that \(\hat Y_i\) is horizontal and \(\check Y_i\) is vertical for the Hopf map.
	
	For \(X,X'\in T_x\mathbb S^d\) and \(\xi=(\xi_1,\xi_2),\zeta=(\zeta_1,\zeta_2)\in T_y\mathbb S^{2d-1}\), the product connection and the identity \(F(x,(u,v))=\lVert u\rVert^2-\lVert v\rVert^2\) give
	\[
	\begin{aligned}
		\operatorname{Hess}F((X,0),(X',0))&=-t\langle X,X'\rangle,\\
		\operatorname{Hess}F((X,0),(0,\xi))&=\langle X,d\eta_{\mathbb F}(\xi)\rangle,\\
		\operatorname{Hess}F((0,\xi),(0,\zeta))&=2\bigl(\langle\xi_1,\zeta_1\rangle-\langle\xi_2,\zeta_2\rangle-t\langle\xi,\zeta\rangle\bigr).
	\end{aligned}
	\]
	Since \(C\) is constant, \(AV=0\).
	Using \(A=-\operatorname{Hess}F/(\sqrt5\,s)\), these identities show that \(E_i=\operatorname{span}\{(X_i,0),(0,\hat Y_i),(0,\check Y_i)\}\) is \(A\)-invariant.
	Thus \(A=0\oplus A_1\oplus\cdots\oplus A_{d-1}\), with zero block on \(\mathbb RV\).
	In the ordered basis of \(E_i\),
	\[
	A_i=\frac1{\sqrt5}
	\begin{pmatrix}
		t/s&-2/s&0\\
		-2/s&4t/s&-2\\
		0&-2&0
	\end{pmatrix}.
	\]
	Using \(s^2=1-t^2\), its characteristic polynomial is
	\[
	\begin{aligned}
		\det(\lambda I-A_i)
		&=\lambda^3-\frac{\sqrt5\,t}{s}\lambda^2-\frac85\lambda+\frac{4t}{5\sqrt5\,s}.
	\end{aligned}
	\]
	The nonzero off-diagonal entries determine each eigenvector from its first component.
	Symmetry of the matrix then implies that the roots \(\lambda_1>\lambda_2>\lambda_3\) are real and distinct.
	For \(t\ne0\), none is zero, so each has multiplicity \(d-1\) as a principal curvature, while the zero principal curvature has multiplicity one.
	
	Put \(\mu_j=\sqrt5\,s\lambda_j-t\), for \(j=1,2,3\).
	The first and third eigenvalue equations give the coordinate vector \((\sqrt5\,\lambda_j,-\frac{\sqrt5}{2}\lambda_j\mu_j,\mu_j)\).
	The middle equation follows from the characteristic equation.
	For \((t,\lambda_j)\ne(0,0)\), normalization yields the unit principal vectors
	\[
	Z_i^{(j)}
	=\frac{\sqrt5\,\lambda_j(X_i,0)-\frac{\sqrt5}{2}\lambda_j\mu_j(0,\hat Y_i)+\mu_j(0,\check Y_i)}
	{\sqrt{5\lambda_j^2+\mu_j^2\left(1+\frac54\lambda_j^2\right)}},
	\qquad i=1,\ldots,d-1.
	\]
	The denominator is zero only for \(\lambda_j=\mu_j=0\), or equivalently \(t=\lambda_j=0\).
	
	When \(t=0\), one has \(s=1\), \(\lambda_1=2\sqrt2/\sqrt5\), \(\lambda_2=0\), and \(\lambda_3=-2\sqrt2/\sqrt5\).
	With suitable choices of signs, the unit principal vectors are
	\[
	\begin{aligned}
		Z_i^{(1)}&=\frac12\bigl((X_i,0)-\sqrt2(0,\hat Y_i)+(0,\check Y_i)\bigr),\\
		Z_i^{(2)}&=\frac1{\sqrt2}\bigl((X_i,0)-(0,\check Y_i)\bigr),\\
		Z_i^{(3)}&=\frac12\bigl((X_i,0)+\sqrt2(0,\hat Y_i)+(0,\check Y_i)\bigr).
	\end{aligned}
	\]
	The zero principal curvature has multiplicity \(d\), with eigenspace spanned by \(V\) and the \(Z_i^{(2)}\).
	Each nonzero principal curvature has multiplicity \(d-1\).
	Together with \(V/\lVert V\rVert\), these \(Z_i^{(j)}\) form an orthonormal principal basis at \(p\).
	By homogeneity, these principal curvatures and multiplicities hold throughout \(M_t^{\mathrm{Hopf}}\).
	
	For general \(t\), the mean curvature of \(M_{t}^{\mathrm{Hopf}}\) is
	\[
	H = (d-1)\operatorname{tr}(A_i) = \sqrt{5}(d-1)\frac{t}{\sqrt{1-t^2}}.
	\]
	In particular, the member with \(t=0\) is minimal.
	Moreover,
	\[
	\lVert A\rVert^2
	=
	(d-1)\operatorname{tr}(A_i^2)
	=
	\frac{(d-1)(9t^2+16)}{5(1-t^2)},\quad
	\operatorname{Scal}_{M_t^{\mathrm{Hopf}}}
	=\frac{(d-1)(25d-44-6t^2)}{5(1-t^2)}.
	\]
	For tangent vectors \(X,Y\), \(\langle X^h,N^h\rangle=-\langle X^v,N^v\rangle=\frac12\langle X,V\rangle\).
	The product curvature formula and the Gauss equation therefore give
	\[
	\begin{aligned}
		\operatorname{Ric}(X,Y)
		&=\left(d-\frac65\right)\langle X^h,Y^h\rangle+\left(2d-\frac{14}5\right)\langle X^v,Y^v\rangle\\
		&\quad+\frac12\langle X,V\rangle\langle Y,V\rangle+H\langle AX,Y\rangle-\langle AX,AY\rangle.
	\end{aligned}
	\]
	At \(p\), since \((A_i)_{13}=0\) and \((A_i^2)_{13}=\frac{4}{5s}\), this yields \(\operatorname{Ric}((X_i,0),(0,\check Y_i))=-\frac{4}{5s}\ne0\).
	These tangent vectors are orthogonal. Hence none of the Hopf-type hypersurfaces \(M_t^{\mathrm{Hopf}}\) is Einstein.
	\hfill\(\Box\)
\end{example}

\begin{example}\label[example]{ex:double-Hopf-type}
	We turn to the double Hopf-type hypersurface \(M_t^{\mathrm{DHopf}}\) in \Cref{thm-class-isop-SnSm-SnHm}\ref{item:class-double-Hopf-type}.
	Let \(\eta_{\mathbb O}:\mathbb S^{15}\to\mathbb S^8\) be the octonionic Hopf map of \Cref{ex:Hopf-type}, extended quadratically to \(\mathbb R^{16}\).
	For \((w,c)\in\mathbb O\oplus\mathbb R\), the form \(\langle(w,c),\eta_{\mathbb O}(u,v)\rangle\) is represented by the self-adjoint map \((u,v)\mapsto(cu+wv,\overline w u-cv)\).
	Its square is \((\lVert w\rVert^2+c^2)I\).
	By polarization, we obtain symmetric Clifford matrices \(P_0,\ldots,P_8\) satisfying \(\eta_{\mathbb O}(z)_i=\langle P_i z,z\rangle\).
	Write \(P(v)=\sum_{i=0}^8v_iP_i\), for \(v\in\mathbb R^9\).
	Then \(P(v)^2=\lVert v\rVert^2I\) and \(\lVert \eta_{\mathbb O}(z)\rVert^2=\lVert z\rVert^4\).
	The relation \(P_jP_iP_j=-P_i\) for \(i\ne j\) gives \(\operatorname{tr}P(v)=0\).
	Define \(U(x,y)=\langle\eta_{\mathbb O}(x),\eta_{\mathbb O}(y)\rangle\) and \(M_t^{\mathrm{DHopf}}=U^{-1}(t)\subset\mathbb S^{15}\times\mathbb S^{15}\), for \(-1<t<1\).
	
	For unit \(y\), put \(R_y=P(\eta_{\mathbb O}(y))\).
	The proof of \Cref{prop-SnSm-class-g=2} shows that the partial gradients of \(U\) have equal norm. Moreover,
	\begin{equation}\label{eq:double-Hopf-identities}
		\lVert\nabla U\rVert^2=8(1-U^2),\qquad \Delta U=-64U.
	\end{equation}
	Thus each \(M_t^{\mathrm{DHopf}}\) is a closed embedded isoparametric hypersurface with \(C=0\).
	The eigenspaces \(E_\pm(y)=\ker(R_y\mp I)\) form smooth orthogonal rank-eight bundles over \(\mathbb S_y^{15}\).
	Put \(\alpha=\sqrt{(1+t)/2}\) and \(\beta=\sqrt{(1-t)/2}\).
	The map \((y,u,v)\mapsto(\alpha u+\beta v,y)\) identifies \(S(E_+)\times_{\mathbb S^{15}}S(E_-)\) with \(M_t^{\mathrm{DHopf}}\).
	Thus \(M_t^{\mathrm{DHopf}}\) is connected, of dimension \(29\).
	Both slice families are congruent to \(\mathbb S^7(\alpha)\times\mathbb S^7(\beta)\), with data \((g_1,g_2;m_1,m_2)=(2,2;7,7)\).
	The critical levels \(U^{-1}(\pm1)=S(E_\pm)\) are connected focal submanifolds, each of dimension \(22\) and codimension eight in the ambient product.
	
	Put \(s=\sqrt{1-t^2}\).
	By \eqref{eq:double-Hopf-identities}, the unit normal \(N=\nabla U/(2\sqrt2\,s)\) defines the shape operator \(A=-\overline\nabla N\).
	Since \(C=0\), the field \(V=PN\) is unit and tangent, and \(AV=0\) by \Cref{prop-AXiXj-AYiYj}.
	Write \(t=\cos(2\theta)\), where \(0<\theta<\frac{\pi}{2}\).
	The slice principal curvatures, with the induced normal, are \(\cot\theta\) and \(-\tan\theta\), both of multiplicity seven.
	Applying \Cref{lem:SnSn-CPC-Twin}, we obtain the following five distinct constant principal curvatures and multiplicities:
	\begin{equation}\label{eq:double-Hopf-principal-curvatures}
		\begin{array}{c|cc}
			\text{principal curvature}&0&\dfrac1{\sqrt2}\cot\left(\dfrac\theta2+\dfrac{k\pi}4\right),\quad k=0,1,2,3\\
			\text{multiplicity}&1&7
		\end{array}.
	\end{equation}
	From \eqref{eq:double-Hopf-principal-curvatures}, we compute the curvature sums using \(\sum_{k=0}^3\cot(\frac{\theta}{2}+k\frac{\pi}{4})=4\cot(2\theta)\) and its derivative, obtaining \(H\) and \(\lVert A\rVert^2\).
	Since \(\overline{\operatorname{Scal}}=420\) and \(\overline{\operatorname{Ric}}(N,N)=14\), the Gauss equation then yields
	\begin{equation}\label{eq:double-Hopf-curvatures}
		H(t)=\frac{14\sqrt2\,t}{s},\qquad
		\lVert A\rVert^2=\frac{14(3+t^2)}{1-t^2},\qquad
		\operatorname{Scal}_{M_t^{\mathrm{DHopf}}}=\frac{14(25-t^2)}{1-t^2}.
	\end{equation}
	By \eqref{eq:double-Hopf-curvatures}, the unique minimal member is \(M_0^{\mathrm{DHopf}}\), with \(\lVert A\rVert^2=42\) and scalar curvature \(350\).
	\hfill\(\Box\)
\end{example}

\begin{example}\label[example]{ex:octonion-type}
	Identify \(\mathbb R^8\) orthogonally with the octonion algebra \(\mathbb O\).
	We construct the octonion-type families in \Cref{thm-class-isop-SnSm-SnHm}\ref{item:class-octonion-type} from normalized spherical Cartan--M\"unzner polynomials \(\Phi_g\), with
	\[
	(g_1,g_2;m_1,m_2)\in\{(3,3;2,2),(4,4;1,2),(6,6;1,1)\}.
	\]
	For \(g=3\), take \(\Phi_3(z)=3\sqrt6\det X(z)\).
	Here \(X\) is a fixed orthogonal identification with the trace-free Hermitian \(3\times3\) matrices, equipped with \(\langle X,Y\rangle=\operatorname{tr}(XY)\); see \cite{Tkachev-2010}.
	For \(g=4\), write \(z=(u,v)\in\mathbb R^4\oplus\mathbb R^4\) and take the OT--FKM polynomial
	\begin{equation}\label{eq:oct-example-Phi4}
		\Phi_4(u,v)=(\lVert u\rVert^2+\lVert v\rVert^2)^2-2\bigl((\lVert u\rVert^2-\lVert v\rVert^2)^2+4\langle u,v\rangle^2\bigr),
	\end{equation}
	associated with \(P_0(u,v)=(u,-v)\) and \(P_1(u,v)=(v,u)\); see \cite{Ferus-Karcher-Munzner-1981}.
	For \(g=6\), take the normalized Cartan--M\"unzner polynomial of the isotropy representation of \(G_2/\operatorname{SO}(4)\) on \(\mathfrak p\cong\mathbb R^8\); see \cite{Miyaoka-1993,Siffert-2015}.
	We assign the multiplicity \(m_1\) to the positive focal level, whose spherical codimension is \(m_1+1\).
	In particular, the choice in \eqref{eq:oct-example-Phi4} gives the ordered pair \((1,2)\), rather than \((2,1)\).
	
	Each \(\Phi_g|_{\mathbb S^7}\) has range \([-1,1]\) and connected regular levels.
	Its focal levels \(M_\pm^{(g)}=\Phi_g|_{\mathbb S^7}^{-1}(\pm1)\) have codimensions \(m_1+1\) and \(m_2+1\), respectively.
	Define \(f_g:\mathbb S^7\times\mathbb S^7\to\mathbb R\) by \(f_g(x,y)=\Phi_g(xy)\).
	By multiplicativity of the octonionic norm, the maps \(R_y(z)=zy\) and \(L_x(z)=xz\) are orthogonal when \(x,y\) are unit.
	Then
	\begin{equation}\label{eq:oct-example-product-identities}
		\lVert\nabla f_g\rVert^2=2g^2(1-f_g^2),\qquad
		\Delta f_g=g^2(m_2-m_1)-2g(g+6)f_g.
	\end{equation}
	Hence \(f_g\) is isoparametric, with regular levels \(M_{g,t}^{\mathbb O}=f_g^{-1}(t)\) for \(-1<t<1\) and critical values \(\pm1\).
	The horizontal and vertical slices are congruent to \(M_t^{(g)}=\Phi_g|_{\mathbb S^7}^{-1}(t)\).
	
	The diffeomorphism \((x,y)\mapsto(xy,y)\), with inverse \((z,y)\mapsto(R_y^{\mathsf T}z,y)\), gives
	\[
	M_{g,t}^{\mathbb O}\cong M_t^{(g)}\times\mathbb S^7,
	\qquad
	f_g^{-1}(\pm1)\cong M_\pm^{(g)}\times\mathbb S^7.
	\]
	Each regular level is a connected compact embedded hypersurface of dimension \(13\); in particular, it is complete.
	The two critical levels have dimensions \(13-m_1\) and \(13-m_2\): these are \((11,11)\), \((12,11)\), and \((12,12)\) for \(g=3,4,6\), respectively.
	
	Fix a regular value \(t\), put \(s=\sqrt{1-t^2}\), and choose \(N=\nabla f_g/(\sqrt2\,gs)\) and \(A=-\overline\nabla N\).
	The partial gradients have equal norm \(gs\), so \(C=0\) and \(V=PN\) is a unit tangent field.
	The spherical Cartan--M\"unzner parametrization and \Cref{lem:SnSn-CPC-Twin} give \(\ker A=\mathbb RV\) and the nonzero principal curvatures
	\begin{equation}\label{eq:oct-example-full-principal-curvatures}
		\lambda_j=\frac1{\sqrt2}\cot\frac{\arccos t+(j-1)\pi}{2g},
		\qquad
		\widetilde\lambda_j=-\frac1{2\lambda_j},
		\qquad j=1,\ldots,g.
	\end{equation}
	Here \(\arccos t\in(0,\pi)\).
	The two values in the \(j\)-th pair in \eqref{eq:oct-example-full-principal-curvatures} both have multiplicity \(m_1\) when \(j\) is odd, and \(m_2\) when \(j\) is even.
	Thus \(M_{g,t}^{\mathbb O}\) has \(2g+1\) distinct constant principal curvatures, including a simple zero eigenvalue.
	
	Write \(H_g(t)=\operatorname{tr}A\).
	By \eqref{eq:oct-example-product-identities}, \(\operatorname{Hess}f_g(N,N)=-2g^2t\).
	Taking the tangential trace of \(\operatorname{Hess}f_g\), we obtain \(H_g(t)=(12t-g(m_2-m_1))/(\sqrt2\,s)\).
	The integral curves of \(N\) are geodesics by transnormality.
	The traced Riccati equation, with \(\overline{\operatorname{Ric}}(N,N)=6\), gives \(\lVert A\rVert^2=\sqrt2\,gsH_g'(t)-6=(12g-g^2(m_2-m_1) t)/(1-t^2)-6\).
	Since \(\overline{\operatorname{Scal}}=84\), the Gauss equation gives \(\operatorname{Scal}_{M_{g,t}^{\mathbb O}}=72+H_g(t)^2-\lVert A\rVert^2\).
	Substitution yields
	\[
	\renewcommand{\arraystretch}{1.7}
	\begin{array}{c|c|c|c}
		g=g_1=g_2&H_g(t)&\lVert A\rVert^2&\operatorname{Scal}_{M_{g,t}^{\mathbb O}}\\ \hline
		3&\dfrac{6\sqrt2\,t}{s}&\dfrac{6(5+t^2)}{1-t^2}&\dfrac{6(7-t^2)}{1-t^2}\\
		4&\dfrac{2\sqrt2(3t-1)}{s}&\dfrac{2(3t^2-8t+21)}{1-t^2}&\dfrac{2(3t+19)}{1+t}\\
		6&\dfrac{6\sqrt2\,t}{s}&\dfrac{6(11+t^2)}{1-t^2}&6
	\end{array}
	\]
	The minimal levels are precisely \(t=0\) for \(g=3,6\) and \(t=\frac{1}{3}\) for \(g=4\).
	In particular, the regular levels in the \(g=6\) family all have scalar curvature \(6\), while their mean curvature varies with \(t\).
	\hfill\(\Box\)
\end{example}

For \(\mathbb A=\mathbb O\) or \(\mathbb H\), applying the same construction in degrees one and two gives only the inner-product and Clifford-type families.
Indeed, \(\langle a,xy\rangle=\langle\overline{x}a,y\rangle\), and for unit \(a\), the map \(x\mapsto\overline{x}a\) is orthogonal.
In degree two, an affine change of the level parameter gives
\[
\sum_{\alpha=0}^{p-1}\langle T_\alpha x,y\rangle^2,
\qquad T_\alpha x=\overline{x}a_\alpha,
\]
where the \(a_\alpha\) form an orthonormal basis of one eigenspace of the spherical quadratic form.
Both eigenspaces have dimension at least two when the slices have two distinct principal curvatures.
Norm multiplicativity gives \(T_\alpha^*T_\beta+T_\beta^*T_\alpha=2\delta_{\alpha\beta}I\).
Writing \(y=T_0y'\) gives the Clifford-type equation with \(E_\alpha=T_0^*T_\alpha\) for \(\alpha\geq1\).
Since all spherical isoparametric families on \(\mathbb S^3\) have degree one or two, the quaternionic construction yields no further model.

\subsection{Classification of homogeneous hypersurfaces}\label{sec:homogeneous}

We determine the codimension-one orbits by applying the classification of reducible linear representations of cohomogeneity three.
This proof does not use \Cref{thm-class-isop-SnSm-SnHm}.

\begin{proof}[Proof of \Cref{coro-class-homo-SnSm-SnHm}]
	Let \(\Sigma\) be an orbit of codimension one for a closed connected subgroup \(G\) of the ambient isometry group.
	Since \(G\) is connected, it preserves both factors.
	
	A compact orbit of full dimension would be the whole connected product.
	The action on \(\mathbb S^n\times\mathbb S^m\) must therefore have cohomogeneity one.
	Introducing the two radial parameters gives an induced representation on \(\mathbb R^{n+1}\oplus\mathbb R^{m+1}\) of cohomogeneity three.
	Enlarge \(G\) to a maximal compact connected linear group of the same cohomogeneity.
	By dimension and compactness, the principal orbits of the two groups coincide. Continuity gives the same conclusion for all orbits.
	The enlarged group thus preserves the two norms, and consequently the original summands.
	The classification of Hsiang--Lawson \cite[Theorem~6]{Hsiang-Lawson-1971}, corrected by Uchida \cite[Theorem, p.~571]{Uchida-1980}, therefore applies.
	We use the case numbers in Uchida's list.
	Cases \textup{(i)} and \textup{(ii)} give, up to interchange, the products \(K_1\times\mathbb S^m\) in \Cref{thm-class-isop-SnSm-SnHm}\ref{item:class-product}, with \(K_1\subset\mathbb S^n\) homogeneous.
	Product actions give the homogeneity of these models.
	Pulling back a spherical isoparametric function defining \(K_1\) shows that they are globally isoparametric.
	For a point \(K_1\) in \(\mathbb S^1\), use a height function with a regular zero there.
	
	We shall use the fact that, for a compact connected action of cohomogeneity one, each component of a regular level of an invariant smooth function \(f\) is an orbit.
	For an invariant metric, the local flow of \(\nabla f/\|\nabla f\|^2\) identifies nearby regular level patches equivariantly and preserves their stabilizers.
		The flow of a patch over a short time interval is open, so it contains a principal point.
		The flow line through that point meets the given component at another principal point.
		Connectedness of the group places its orbit in this component.
		The orbit is open by dimension and closed by compactness, and hence equals the component.
	
	\medskip
	\noindent
	\textbf{Equal factor dimensions (\(n=m\)).}
	In the non-product cases below, the listed representation splits into two irreducible summands.
	Match the original summands with the listed ones according to their irreducible types, and choose orthogonal intertwiners on the two pairs.
	This gives an equivalence preserving the sphere factors up to interchange.
	Cases \textup{(iii)}, \textup{(v)}, \textup{(iv)}, and \textup{(ix)} give the following non-product actions with equal-dimensional summands.
	\begin{enumerate}[label=\textup{(\roman*)}]
		\item \(\operatorname{SO}(k)\), \(k\geq3\), acts diagonally on \(\mathbb R^k\oplus\mathbb R^k\).
		\item \(\operatorname{SU}(k)\times \operatorname{U}(1)\times \operatorname{U}(1)\), \(k\geq2\), acts on \(\mathbb C^k\oplus\mathbb C^k\) by the standard representation with independent scalar actions.
		\item \(\operatorname{Sp}(k)\times \operatorname{Sp}(1)\times \operatorname{Sp}(1)\), \(k\geq2\), acts on \(\mathbb H^k\oplus\mathbb H^k\) by the standard representation with independent right scalar actions.
		\item A circle acts on \(\mathbb R^2\oplus\mathbb R^2\cong\mathbb C\oplus\mathbb C\).
	\end{enumerate}
	The first three actions preserve \(\langle x,y\rangle\) in the real case and \(F_{\mathbb F}(x,y)=|\langle x,y\rangle_{\mathbb F}|^2\) in the complex and quaternionic cases.
	The levels are regular for \(-1<t<1\) in the real case and \(0<t<1\) otherwise.
	Projection onto the second sphere is a fiber bundle with fibers \(\mathbb S^{k-2}\) and \(\mathbb S^{d-1}\times\mathbb S^{d(k-1)-1}\), respectively, where \(d=\dim_{\mathbb R}\mathbb F\).
	The base and fibers are connected, so each level is connected.
	By the preceding observation, it is a single orbit of codimension one.
	The real levels are \(M_t\) in \Cref{thm-class-isop-SnSm-SnHm}\ref{item:class-xy=t}, whose defining function was verified in \Cref{subsec:model-geometry}.
	For \(\mathbb F=\mathbb C,\mathbb H\), an orthonormal basis \(e_1,\ldots,e_{d-1}\) of \(\operatorname{Im}\mathbb F\) gives \(E_\alpha x=xe_\alpha\); see \cite{Ge-Tang-Yan-2015}.
	These satisfy the Clifford relations, and
	\[
	|\langle x,y\rangle_{\mathbb F}|^2
	=\langle x,y\rangle^2+\sum_{\alpha=1}^{d-1}\langle E_\alpha x,y\rangle^2.
	\]
	Thus the Hermitian levels \(M_t^{\mathbb F}\) of \Cref{ex:FF} are the Clifford-type models \(M_t^{\mathrm{Cl}}\) in \Cref{thm-class-isop-SnSm-SnHm}\ref{item:class-Clifford-type}, with \(p=d\).
	Their defining functions are globally isoparametric by \Cref{ex:FF}.
	The endpoint levels have codimension \(k-1\) in the real case and \(d\) or \(d(k-1)\) in the other two cases.
	Each of these codimensions is at least two. Thus the endpoint levels are not hypersurfaces.
	
	For the circle action, division by its finite kernel gives \(e^{\mathrm i t}\cdot(z,w)=(e^{\mathrm i qt}z,e^{-\mathrm i pt}w)\), where \(p,q\in\mathbb Z\) are relatively prime and not both zero.
	By translation, we may take the orbit through \((1,1)\).
	B\'ezout's identity identifies this orbit with \(\{(z,w)\in\mathbb S^1\times\mathbb S^1\mid z^pw^q=1\}\).
	If one of \(p,q\) vanishes, this is a product circle.
	Otherwise, reflections and interchange of the unit spherical factors give \(p\geq q\geq1\), yielding the non-product closed geodesics \(\Gamma_{p,q}\) in \Cref{thm-class-isop-SnSm-SnHm}\ref{item:class-circle-type}.
	The construction in \Cref{cor:global-S1Sm} shows directly that these geodesics are globally isoparametric.
	When \(p=q\), relative primeness gives \(p=q=1\), and \((z,w)\mapsto(z,\overline w)\) takes \(\Gamma_{1,1}\) to the diagonal.
	Otherwise \(p>q\geq1\).
	
	\medskip
	\noindent
	\textbf{Unequal factor dimensions (\(n\ne m\)).}
	The remaining non-product cases \textup{(viii)}, \textup{(vii)}, and \textup{(vi)} give the following actions.
	\begin{enumerate}[label=\textup{(\roman*)}]
		\item \(\operatorname{U}(2)\) acts on \(\mathbb R^3\oplus\mathbb C^2\) by conjugation on trace-free Hermitian matrices and the standard action.
		\item \(\operatorname{Sp}(2)\times \operatorname{Sp}(1)\) acts on \(\mathbb R^5\oplus\mathbb H^2\) by conjugation on trace-free quaternionic Hermitian matrices and \(y\mapsto Ayq^{-1}\), for \((A,q)\in \operatorname{Sp}(2)\times \operatorname{Sp}(1)\).
		\item \(\operatorname{Spin}(9)\) acts on \(\mathbb R^9\oplus\mathbb R^{16}\) through its vector and spin representations.
	\end{enumerate}
	We claim that the corresponding Hopf maps \(\eta_{\mathbb F}\), with \(\mathbb F=\mathbb C,\mathbb H,\mathbb O\), are equivariant.
	For \(\mathbb F=\mathbb C,\mathbb H\), identify \((w,c)\) with \(\left(\begin{smallmatrix}c&w\\\overline w&-c\end{smallmatrix}\right)\).
	Equivariance follows from \(\eta_{\mathbb F}(y)=2yy^*-I\); the right \(\operatorname{Sp}(1)\)-action fixes \(yy^*\).
	For \(\mathbb F=\mathbb O\), the self-adjoint maps \(P_{(w,c)}(u,v)=(cu+wv,\overline w u-cv)\) satisfy the Clifford relations and \(\langle P_{(w,c)}y,y\rangle=\langle(w,c),\eta_{\mathbb O}(y)\rangle\).
	Under Spin conjugation, \((w,c)\) transforms by the vector action. This proves equivariance.
	Thus \(F(x,y)=\langle x,\eta_{\mathbb F}(y)\rangle\) is invariant.
	For \(-1<t<1\), the level \(M_t^{\mathrm{Hopf}}\) is regular.
	Projection onto the second sphere is a sphere bundle with connected fiber \(\mathbb S^{d-1}\), where \(d=2,4,8\), respectively.
	Since the base is connected, every level is connected and therefore consists of one orbit.
	These are the models \(M_t^{\mathrm{Hopf}}\) in \Cref{thm-class-isop-SnSm-SnHm}\ref{item:class-Hopf-type}.
	The equations for \(F\) were verified in \Cref{ex:Hopf-type}.
	For \(t=\pm1\), the level is the graph \(x=\pm\eta_{\mathbb F}(y)\), of codimension \(d\geq2\).
		This completes the classification of non-product homogeneous hypersurfaces with unequal factor dimensions.
\end{proof}

\subsection{Nonhomogeneity and constant principal curvatures}\label{subsec:nonhomogeneity-and-cpc}

If a double Hopf-type model \(M_t^{\mathrm{DHopf}}\) in \Cref{ex:double-Hopf-type} were homogeneous, we would obtain a contradiction as follows.
Since \(g_1=g_2=2\), \Cref{coro-class-homo-SnSm-SnHm} would make it ambiently congruent to a Clifford-type hypersurface.
This contradicts \Cref{prop-SnSm-class-g=2}, so every \(M_t^{\mathrm{DHopf}}\) is nonhomogeneous.

Comparison of the spherical slices in \Cref{coro-class-homo-SnSm-SnHm} also excludes homogeneity of the octonionic examples.

\begin{proposition}\label[proposition]{prop:octonionic-nonhomogeneity}
	Every \(M_{g,t}^{\mathbb O}\), with \(g=3,4,6\) and \(-1<t<1\), is nonhomogeneous.
\end{proposition}

\begin{proof}
	Suppose that \(M_{g,t}^{\mathbb O}\) is homogeneous.
	Since \(C=0\) and both factors are \(\mathbb S^7\), \Cref{coro-class-homo-SnSm-SnHm} leaves two possibilities up to ambient congruence: real inner-product levels in \ref{item:class-xy=t}, and complex or quaternionic Hermitian levels in \Cref{ex:FF}.
	Their slices are hyperspheres or products of two spheres, respectively, with \(g_1=g_2\in\{1,2\}\).
	Since ambient isometries preserve the factors up to interchange, this contradicts \(g_1=g_2=g\in\{3,4,6\}\).
\end{proof}

	For the non-product families in \Cref{thm-class-isop-SnSm-SnHm}, we list in \Cref{tab:SnSm-non-product-leaf-types} the diffeomorphism types of a regular leaf \(\Sigma\) and, when present, the focal leaves \(M_\pm\).
	In the homogeneous cases of \Cref{coro-class-homo-SnSm-SnHm}, the last column gives the corresponding ambient orbits.

\begin{table}[H]
	\centering
	\caption{Leaves of the non-product families in Theorem~\ref{thm-class-isop-SnSm-SnHm}.}
	\label{tab:SnSm-non-product-leaf-types}
	\begingroup
	\small
	\setlength{\tabcolsep}{4pt}
	\setlength{\jot}{0pt}
	\renewcommand{\arraystretch}{1.06}
	\begin{tabularx}{\linewidth}{@{}
			>{\raggedright\arraybackslash}p{0.19\linewidth}
			c
			>{\raggedright\arraybackslash}X
			>{\raggedright\arraybackslash}p{0.415\linewidth}
			@{}}
		\toprule
		\textbf{Family} & \textbf{Leaf}
		& \textbf{Diffeomorphism type} & \textbf{Ambient orbit model} \\
		\midrule
		\textup{(ii)} Torus geodesics
		& \(M_+\) & No focal leaf & \textemdash \\
		& \(\Sigma\) & \(\mathbb S^1\) & \(\mathbb S^1/\{1\}\) \\
		& \(M_-\) & No focal leaf & \textemdash \\
		\addlinespace[0.45em]
		\textup{(iii)} Inner products
		& \(M_+\) & \(\mathbb S^n\)
		& \(\operatorname{SO}(n+1)/\operatorname{SO}(n)\) \\
		& \(\Sigma\) & \(S(T\mathbb S^n)\cong V_2(\mathbb R^{n+1})\)
		& \(\operatorname{SO}(n+1)/\operatorname{SO}(n-1)\) \\
		& \(M_-\) & \(\mathbb S^n\)
		& \(\operatorname{SO}(n+1)/\operatorname{SO}(n)\) \\
		\addlinespace[0.45em]
		\textup{(iv)} Clifford type
		& \(M_+\) & \(\mathbb S^n\times\mathbb S^{p-1}\)
		& \(G/H_+,\quad H_+=\operatorname{diag}(1,A(k-1))\times\{1\}\) \\
		& \(\Sigma\) & \(\mathbb S^{p-1}\times V_2(E)\)
		& \(G/H_0,\quad H_0=\operatorname{diag}(1,1,A(k-2))\times\{1\}\) \\
		& \(M_-\) & \(V_2(E)\)
		& \(\begin{aligned}[t]
			G/H_-,\quad H_-
			&=\bigl\{(\operatorname{diag}(1,q,B),q)\\
			&\quad\bigm| q\in A(1),\ B\in A(k-2)\bigr\}
		\end{aligned}\) \\
		\addlinespace[0.45em]
		\textup{(v)} Hopf type
		& \(M_+\)
		& \(\begin{aligned}[t]
			\mathbb C&:\ \mathbb S^3\\
			\mathbb H&:\ \mathbb S^7\\
			\mathbb O&:\ \mathbb S^{15}
		\end{aligned}\)
		& \(\begin{aligned}[t]
			\mathbb C&:\ \operatorname{U}(2)/\operatorname{U}(1)\\
			\mathbb H&:\ \operatorname{Sp}(2)/\operatorname{Sp}(1)\\
			\mathbb O&:\ \operatorname{Spin}(9)/\operatorname{Spin}(7)
		\end{aligned}\) \\
		\addlinespace[0.15em]
		& \(\Sigma\)
		& \(\begin{aligned}[t]
			\mathbb C&:\ \mathbb S^3\times\mathbb S^1\\
			\mathbb H&:\ \operatorname{Sp}(2)\\
			\mathbb O&:\ \operatorname{Spin}(9)/G_2
		\end{aligned}\)
		& \(\begin{aligned}[t]
			\mathbb C&:\ \operatorname{U}(2)/\{1\}\\
			\mathbb H&:\ \operatorname{Sp}(2)/\{1\}\\
			\mathbb O&:\ \operatorname{Spin}(9)/G_2
		\end{aligned}\) \\
		\addlinespace[0.15em]
		& \(M_-\)
		& \(\begin{aligned}[t]
			\mathbb C&:\ \mathbb S^3\\
			\mathbb H&:\ \mathbb S^7\\
			\mathbb O&:\ \mathbb S^{15}
		\end{aligned}\)
		& \(\begin{aligned}[t]
			\mathbb C&:\ \operatorname{U}(2)/\operatorname{U}(1)\\
			\mathbb H&:\ \operatorname{Sp}(2)/\operatorname{Sp}(1)\\
			\mathbb O&:\ \operatorname{Spin}(9)/\operatorname{Spin}(7)
		\end{aligned}\) \\
		\addlinespace[0.45em]
		\textup{(vi)} Double Hopf
		& \(M_+\)
		& \(\begin{aligned}[t]
			&\mathbb S^{15}\times_{\mathbb S^8}\mathbb S^{15}\\
			&{}\cong \operatorname{Spin}(9)\times_{\operatorname{Spin}(7)}
			S(\mathbb R\oplus\mathbb R^7)
		\end{aligned}\)
		& \textemdash \\
		& \(\Sigma\)
		& \(\begin{aligned}[t]
			&M_+\times_{\mathbb S_y^{15}}M_-\\
			&{}\cong \operatorname{Spin}(9)\times_{G_2}S(\mathbb O)
		\end{aligned}\)
		& \textemdash \\
		& \(M_-\)
		& \(\begin{aligned}[t]
			&\operatorname{Spin}(9)/G_2\\
			&{}\cong \operatorname{Spin}(9)\times_{\operatorname{Spin}(7)}
			S(\Delta_7^{\mathbb R})
		\end{aligned}\)
		& \textemdash \\
		\addlinespace[0.45em]
		\textup{(vii)} Octonion type
		& \(M_+\)
		& \(\begin{aligned}[t]
			g=3&:\ \mathbb CP^2\times\mathbb S^7\\
			g=4&:\ \mathbb S^3\times\mathbb S^2\times\mathbb S^7\\
			g=6&:\ \mathbb S^3\times\mathbb RP^2\times\mathbb S^7
		\end{aligned}\)
		& \textemdash \\
		\addlinespace[0.15em]
		& \(\Sigma\)
		& \(\begin{aligned}[t]
			g=3&:\ (\operatorname{SU}(3)/T^2)\times\mathbb S^7\\
			g=4&:\ \mathbb S^3\times\mathbb S^2\times\mathbb S^1\times\mathbb S^7\\
			g=6&:\ \mathbb S^3\times(\mathbb S^3/Q_8)\times\mathbb S^7
		\end{aligned}\)
		& \textemdash \\
		\addlinespace[0.15em]
		& \(M_-\)
		& \(\begin{aligned}[t]
			g=3&:\ \mathbb CP^2\times\mathbb S^7\\
			g=4&:\ \mathbb S^3\times\mathbb S^1\times\mathbb S^7\\
			g=6&:\ \mathbb S^3\times\mathbb RP^2\times\mathbb S^7
		\end{aligned}\)
		& \textemdash \\
		\bottomrule
	\end{tabularx}
	\par\smallskip
	\begin{minipage}{\linewidth}
		\footnotesize\raggedright
		In \textup{(iv)}, set \(E=\{E_1,\ldots,E_{p-1}\}\).
		The Clifford--Stiefel manifold \(V_2(E)\) consists of the frames
		\((x,y)\in V_2(\mathbb R^{n+1})\) satisfying
		\(\langle E_\alpha x,y\rangle=0\) for \(1\leq\alpha\leq p-1\).
		The orbit models in \textup{(iv)} apply only to the
		\hyperref[ex:FF]{Hermitian families \(M_t^{\mathbb F}\)}.
		For these families \(V_2(E)\cong V_2(\mathbb F^k)\), \(n+1=kp\), and
		\(G=A(k)\times A(1)\), with \((\mathbb F,p,A)=(\mathbb C,2,\mathrm U)\)
		or \((\mathbb H,4,\mathrm{Sp})\).
	\end{minipage}
	\endgroup
\end{table}

\begin{proof}[Proof of \Cref{cor:local-cpc}]
	For \Cref{thm:local-class-SnSm}\ref{item:local-global-model}, the principal curvatures of the immersion are those of \(\widehat\Sigma\).
	For the products in \ref{item:class-product} of \Cref{thm-class-isop-SnSm-SnHm}, these consist of the constant spherical principal curvatures and zeros from the other factor.
	The closed geodesics in \ref{item:class-circle-type} have zero geodesic curvature.
	The equal-dimensional non-product models in \ref{item:class-xy=t}, \ref{item:class-Clifford-type}, \ref{item:class-double-Hopf-type}, and \ref{item:class-octonion-type} have \(C=0\) by \Cref{prop-SnSm-class-step1-moreover}.
	Hence \Cref{lem:SnSn-CPC-Twin} gives constant principal curvatures.
	For the Hopf-type models in \ref{item:class-Hopf-type}, constancy of the principal curvatures follows from the homogeneity proved in \Cref{coro-class-homo-SnSm-SnHm}.
	
	In \Cref{thm:local-class-SnSm}\ref{item:local-torus}, the geodesic curvature is constant: zero for an irrational geodesic, and of absolute value \(1/r\) for a circular lift of radius \(r\).
\end{proof}

\noindent
\textbf{Acknowledgements.}
The first author is grateful to Qichao Li for his helpful discussions and constructive comments.

\noindent
\textbf{AI disclosure.}
The authors devised the proof strategies and consulted AI tools to refine the exposition, interpret relevant literature, examine selected arguments, and identify suitable algebraic methods for the rigidity proofs in Section \ref{sec:rigidity-C=0}. They have checked the final arguments and attributions and take full responsibility for the manuscript.

\end{document}